\documentclass[11pt,letterpaper]{article}
\usepackage[letterpaper,left=1.11in,right=1.11in,top=1.06in,bottom=1.05in,headheight=0pt,headsep=0pt]{geometry}
\usepackage{amsmath,amssymb,amsthm,booktabs}
\usepackage{microtype}
\usepackage{enumitem,etoolbox}
\usepackage[hypertexnames=false,hidelinks]{hyperref}
\hypersetup{pdftitle={A proof of the Gaitsgory\textendash Raskin characteristic cycle identity in geometric Langlands for central quotients of SL\textunderscore n},
 pdfauthor={Steven Rayan},pdfsubject={Research manuscript, version 21},
 bookmarksdepth=2}
\renewcommand{\S}{\ensuremath{\mathsection}}

\newcommand{\gauss}[2]{\genfrac{[}{]}{0pt}{}{#1}{#2}_{\!u}}
\newcommand{\SL}{\mathrm{SL}}
\newcommand{\PGL}{\mathrm{PGL}}

\setlist[enumerate]{leftmargin=2.15em,itemsep=2pt,topsep=4pt}
\allowdisplaybreaks[1]
\numberwithin{equation}{section}
\newtheorem{thm}{Theorem}[section]
\newtheorem{hyp}[thm]{Hypothesis}
\newtheorem{prop}[thm]{Proposition}
\newtheorem{lem}[thm]{Lemma}
\newtheorem{cor}[thm]{Corollary}
\theoremstyle{definition}
\newtheorem{ex}[thm]{Example}

\newcommand{\CC}{\mathbb C}
\newcommand{\ZZ}{\mathbb Z}
\newcommand{\PP}{\mathbb P}
\newcommand{\cO}{\mathcal O}
\newcommand{\cM}{\mathcal M}

\newcommand{\cA}{\mathcal A}
\newcommand{\cZ}{\mathcal Z}
\newcommand{\cQ}{\mathcal Q}
\newcommand{\cR}{\mathcal R}
\newcommand{\mm}{\mathfrak m}
\newcommand{\GL}{\mathrm{GL}}
\newcommand{\Gm}{\mathbb G_m}
\newcommand{\vct}[1]{\boldsymbol{#1}}
\newcommand{\pair}[2]{\langle #1,#2\rangle}
\newcommand{\dual}{^{\vee}}
\newcommand{\arx}[1]{\href{https://arxiv.org/abs/#1}{arXiv:#1}}
\newcommand{\doi}[1]{\href{https://doi.org/#1}{doi:#1}}
\DeclareMathOperator{\tr}{tr}
\DeclareMathOperator{\im}{im}
\DeclareMathOperator{\ord}{ord}
\DeclareMathOperator{\Spec}{Spec}

\DeclareMathOperator{\Ext}{Ext}
\DeclareMathOperator{\Hom}{Hom}
\DeclareMathOperator{\End}{End}
\DeclareMathOperator{\len}{length}
\DeclareMathOperator{\Pic}{Pic}
\DeclareMathOperator{\Sym}{Sym}
\DeclareMathOperator{\gr}{gr}
\DeclareMathOperator{\Bun}{Bun}
\DeclareMathOperator{\Nilp}{Nilp}

\DeclareMathOperator{\rk}{rk}

\DeclareMathOperator{\CCyc}{CC}
\DeclareMathOperator{\divisor}{div}

\begin{document}
\title{\vspace{-2.3em}A proof of the Gaitsgory--Raskin\\[3pt]characteristic cycle identity in geometric Langlands\\[3pt]for central quotients of $\SL_n$\thanks{This work was developed through a collaborative, experimental approach with several versions of OpenAI's ChatGPT reasoning models. The final section describes the human and machine contributions and a review with Anthropic's Claude-Fable.}}
\author{Steven Rayan\thanks{Centre for Quantum Topology and Its Applications (quanTA) and Department of Mathematics and Statistics, University of Saskatchewan, Saskatoon, Canada. \href{mailto:rayan@math.usask.ca}{\texttt{rayan@math.usask.ca}}}}
\date{\today}
\maketitle

\begin{abstract}
For a smooth complex projective curve of genus at least two we
prove the Gaitsgory--Raskin characteristic cycle identity
in geometric Langlands for every central quotient of $\SL_n$.
For each irreducible parameter the cycle of the canonical Hecke
eigensheaf equals the scheme cycle of the Hitchin zero fibre in
every degree. Hecke modifications determine the coefficients at
generically regular nilpotent fields. Cuspidality and a local index
argument recover the remaining coefficients without loss of
$\ell$-adic precision. For $\GL_n$ we compute the full cycle in
rank three and the constant subregular multiplicities in all ranks
$n\ge3$. In genus two both a transverse local ring and a pencil of
rank-three extensions give multiplicity $126$ where the virtual
value is $243/2$. For fixed rank, genus and residue cardinality, two
congruence counts on a good local model determine the multiplicity.
For oriented labels $\nu>g-1$ we compute the poles of the local
zeta function and the monodromy of a general transverse deformation. We track valuations at primes dividing the rank as the genus varies. For a connected complex reductive group the
gcd of the scheme coefficients is expressed in terms of the dual
group. For $\GL_n$ it is $n/\gcd(n,d)$, the divisibility of the
smooth fibre class and the period and index of the generic fibre.
We compute the change of period and index after marking spectral
fibres, including for fixed norm.
In Lean~4 we prove the recurrence, strict convexity and unique
minimum of the subregular binomial sum, a rank-three valuation
formula, the finite counting identity at every depth for positive
shifted labels, and recovery from two counts under the stated
hypotheses. We also formalise the arithmetic of kernel flags. The geometric
identification of lengths and the comparison of characteristic
cycles lie outside the formalisation.

\end{abstract}

\begingroup
\setcounter{tocdepth}{1}
\setlength{\parskip}{0pt}
\footnotesize\linespread{0.99}\selectfont
\makeatletter
\patchcmd{\l@section}{1.0em}{0.16em}{}{}
\makeatother
\tableofcontents
\endgroup
\setcounter{tocdepth}{2}

\section{Introduction}\label{intro}
Let $C$ be a smooth connected complex projective curve of genus $g\ge2$,
let $K$ be its canonical bundle and put $p=g-1$. For a connected
complex reductive group $G$, the zero fibre $\Nilp_G$ of the Hitchin map
on $T^*\Bun_G$ enters geometric Langlands in two ways. Its reduction
specifies the allowed singular support on the automorphic side.
Its scheme structure assigns an integer to each irreducible component,
giving the locally finite cycle
\[
 [\Nilp_G]=\sum_Z m_Z[Z],\qquad
 m_Z=\len_{\cO_{\Nilp_G,\eta_Z}}\cO_{\Nilp_G,\eta_Z}.
\]
We read these lengths on smooth charts. The coefficient $m_Z$ is
one precisely when the fibre is generically reduced along $Z$.
Knowing the support of a cycle leaves these coefficients undetermined.

For an irreducible $H$-local system $\sigma$, where $H$ is the Langlands dual of $G$, let
$\mathcal F_\sigma$ denote the canonical Hecke eigensheaf.
Throughout we use the full canonical object with the multiplicities
of its simple constituents given in \cite[Theorem~6.1.3(4)]{GR1}.
The equality
\begin{equation}\label{expect}
 \CCyc(\mathcal F_\sigma)=[\Nilp_G]
\end{equation}
identifies each of these lengths with the dimension of a normalised
generic microstalk. Gaitsgory and Raskin prove \eqref{expect} for
$G$ with connected centre and on the neutral spectral component in
general \cite[Theorems~6.1.3(5), 6.2.2 and 6.2.3]{GR1}. They expect
the equality without the restriction on the centre. Raskin's
lectures, recorded by Chen \cite[\S4.3, p.~15]{RaCh}, state the
identity without that qualification. Here we use the hypotheses of the cited theorems in \cite{GR1}.
Their constancy result compares parameters in the same
irreducible component of the spectral stack. For $H=\SL_n/\mu_k$,
a parameter with a nonzero obstruction to lifting to $\SL_n$
lies outside the neutral component. We address the comparison
across these components for every divisor $k$ of $n$.

Which coefficients of the cycle must we compute directly? For $\GL_n$ and the central quotients of $\SL_n$, a
nilpotent field with a single Jordan block over the function field
$\CC(C)$ determines a full kernel flag. Hecke modifications give
access to the coefficients of these components. Other components, including the zero section,
are missed entirely by restricting to these fields. Theorem~\ref{rigidity}
shows that for complexes with nilpotent singular support the missing
coefficients are uniquely determined once one also knows the stalk
Euler function on bundles induced from proper Levi subgroups. For
canonical eigensheaves with irreducible parameter this function
vanishes there by cuspidality. Thus a comparison of the full-flag
coefficients suffices, even for two parameters that cannot be
connected by deformation through irreducible local systems.

Consider a direct sum of two general degree-zero line bundles
on a curve of genus two. In a smooth chart of $\Bun_{\GL_2}$,
the locus of bundles admitting a nonzero nilpotent Higgs field
has two local branches at this point.
Each conormal has coefficient $4$. Vanishing of the stalk Euler
characteristic at the direct sum then forces the zero-section
coefficient to be $4+4=8$ (Example~\ref{ex:twobranches}).
In higher rank one must also distinguish components whose fields
have several Jordan blocks. The same principle yields a finite
recursion in terms of local Euler obstructions on the bundle
space. It gives a way to study the scheme multiplicities using
the projections of the reduced components.

\subsection{The characteristic cycle comparison}
For $\delta\in\pi_1(G)$, viewed as a character of $Z(H)$, we obtain
\begin{equation}\label{introcontent}
 \gcd_{Z\ \mathrm{over}\ \Bun_G^\delta}m_Z
 =
 \gcd_{\substack{V\ne0\\ Z(H)\ \mathrm{acts\ by}\ \delta}}\dim V .
\end{equation}
The representations on the right are finite-dimensional algebraic $H$-modules. One direction uses a family of representations of a free quotient of the surface group. The other uses the action of Hecke operators on stalk Euler characteristics. In particular, a nontrivial central character of order two can force divisibility by $2^\ell$ when $H=\mathrm{Spin}_{2\ell+1}$. Theorem~\ref{gcd} and Proposition~\ref{prop:nonneutral} also give bounds on the characteristic cycle without assuming \eqref{expect}.

The next statement combines Theorems~\ref{regcentral}, \ref{allA}
and \ref{thm:everytypea}. We use the normalisation of
\cite[Theorem~6.3.2 and its proof]{GR1} for the microstalk of a perverse sheaf.
In particular a generic microstalk is concentrated in degree zero
and its dimension equals the corresponding cycle coefficient.

\begin{thm}\label{fronthecke}
Suppose $hk=n\ge2$, $G=\SL_n/\mu_h$, $H=\SL_n/\mu_k$, and $\sigma$
is an irreducible $H$-local system of any topological type.
\begin{enumerate}[label=\textup{(\roman*)}]
\item On every component where the field is generically regular
nilpotent, let $b_i$ be the degrees of the arrow divisors of the
kernel flag on a general linear lift at a general point. Then
\[
 \dim\mu_\xi(\mathcal F_\sigma)=m_Z
     =\prod_{i=1}^{n-1}\binom ni^{b_i}\qquad(\xi\in Z\text{ general}).
\]
\item On the entire cotangent stack, in all degrees, one has
\[
       \CCyc(\mathcal F_\sigma)=[\Nilp_G].
\]
In particular every normalised generic microstalk has dimension
equal to the scheme multiplicity at its component.
\item In every rank the gcd of \emph{all} characteristic cycle
coefficients over degree $\delta$ is $n/\gcd(n,j)$, where
$j\bmod n$ is the pullback of $\delta$ along $\mu_n\to Z(H)$.
\end{enumerate}
\end{thm}

The product in (i) was obtained for very stable full flags by
Hausel and Hitchin \cite[Corollaries~1.4 and~5.15]{HH}. Our calculation on the stack includes
arbitrarily large defects. A second proof of the scheme coefficient
uses cyclic quotients on the spectral thickening and the local length
calculation of Ferudun \cite{Fer}. In Section~\ref{sec:regular} we reverse
the modifications, starting at a Kostant point, and compute a local
intersection number on the Hecke correspondence. Colliding the
modification points gives a spherical operator even when an individual
modification does not preserve the determinant.

To pass from (i) to (ii), we subtract the cycle for a neutral
parameter. This cancellation is essential. A split Higgs chain may
lie on several components, even when only one of them contributes
to the difference. Lemma~\ref{triangular} orders the possible
specialisations of kernel flags so that a real local index formula
can detect one remaining coefficient at a time. The argument allows
the Jordan type to drop at finitely many points of $C$. Corollary~\ref{recur}
makes the resulting recursion explicit. Evaluating the Euler
obstruction integrals is a separate problem. The subregular calculation
below gives direct formulas without those integrals. Part (iii) follows from
\eqref{introcontent}, and Section~\ref{sec:typeacontent} gives
an independent spectral proof.

For $\GL_n$ the gcd in \eqref{introcontent} is $n/\gcd(n,d)$. In Section~\ref{sec:integral} we obtain the same integer from stable full flags alone, from the class of a smooth fibre in ordinary integral homology, and from the index of the generic fibre.

\subsection{Subregular coefficients}
Now take $G=\GL_n$ with $n\ge3$. We impose no restriction on $d$. Consider the locus where the Jordan type of $\Phi$ is $(n-1,1)$ \emph{at every point} of $C$. Set $m=n-1$. There are intrinsic line bundles
\[
 U=(\im\Phi^{m-1})K^{1-m},\quad W=\ker\Phi/U,\quad
 L=E/\ker\Phi^{m-1}\simeq UK^{m-1}.
\]
We write products for tensor products. Put
\[
 A=KWU^{-1},\qquad B=KLW^{-1},\qquad
 \nu=\deg B,\qquad AB=K^n .
\]
Here $\nu\equiv-d\bmod n$. Duality replaces $(d,\nu)$ by $(-d,2np-\nu)$. After dualising if necessary we take $\nu\le np$. The notation $Z_\nu$ refers to the closure in the chosen orientation, with degree understood. Write
\[
 k=\nu-p,\qquad T=2mp-1,\qquad N=(2n-1)p=T+g,\qquad
 L_j(t)=1+t+\cdots+t^{j-1}.
\]
Thus $N=h^0(K^n)$ counts the last Hitchin equations. In the
subregular calculation $k$ always denotes the shifted label. The
divisor $k$ of $n$ in the group notation is local to the discussion
of central quotients.

\begin{thm}\label{main}
For each integer $\nu\le np$ with $\nu\equiv-d\pmod n$, the closure $Z_\nu$ is a component of the global nilpotent cone. Its generic multiplicity is
\begin{equation}\label{bin}
 M_{n,g}(\nu)=n^g\sum_{j=0}^{T}\binom Tj\,m^{\max\{j-k,k-1-j\}} .
\end{equation}
It meets the stable Higgs locus exactly when $\nu>0$ in the chosen orientation. The same formula holds on the coarse
moduli space of stable Higgs pairs whenever this intersection is nonempty.
\end{thm}

For $k\le0$ the multiplicity is $m^{-k}n^N$. For $k>0$ we have
\begin{equation}\label{correction}
 M_{n,g}(\nu)-m^{-k}n^N
 =n^g\sum_{j=0}^{k-1}\binom Tj
        \left(m^{k-1-j}-m^{j-k}\right)>0 .
\end{equation}
Since $m\ge2$ and $\gcd(m,n)=1$, the comparison value $m^{-k}n^N$
is nonintegral for $k>0$. For the stable fixed chains of
Section~\ref{sec:fixed}, where $\gcd(n,d)=1$ and $0<\nu<np$,
this value is the limit at $t=1$ of the character quotient of Hausel
and Hitchin. In that setting $k>0$ is the wobbly range.
Their multiplicity theorem assumes very stability. Formula~\eqref{correction}
computes the difference between the actual length and the virtual
value beyond that hypothesis.

\begin{thm}\label{localmain}
Let $D$ be the generic Artinian local ring of the zero fibre along $Z_\nu$ on a smooth chart. Write $H_D$ for the Hilbert series of the associated graded ring for the maximal ideal.
\begin{enumerate}[label=\textup{(\roman*)}]
\item For $k\le0$ this graded ring is a complete intersection, with
$H_D(t)=L_m(t)^{-k}L_n(t)^N$.
\item For $k>0$ let $r=T-k$, $s=k-1$. At a general closed point take a transverse slice after eliminating the equations with independent differentials. In suitable regular parameters $c,\vct u,\vct v,\vct z$, in blocks of sizes $1,r,s,g$, the remaining ideal $I$ in the regular local ring $(R,\mm)$ satisfies
\begin{equation}\label{normalpowers}
 \overline{I^a}=\overline{J^a}\quad(a\ge1),\qquad
 J=(c,\vct u)(c,\vct v)+\mm^n .
\end{equation}
The bars denote integral closure. The inequalities in Lemma~\ref{inequalities} describe these ideals explicitly.
\item At $k=1$ the series is
\begin{equation}\label{hilbfirst}
 H_D(t)=\frac{L_n(t)^N+(t+\cdots+t^{n-2})L_n(t)^g}{L_m(t)} .
\end{equation}
\end{enumerate}
\end{thm}

The associated grading in \eqref{hilbfirst} measures order of vanishing. The equivariant quotient uses weights of the scaling action. For $k=1$ the difference is already visible in genus two and rank three, where the equivariant quotient gives $243/2$ at one and the scheme length is $126$. At $k=2$ the higher-rank example $(n,g,d,\nu)=(4,2,1,3)$ gives $1\,920$. In this example $R/J$ has length $72$ and $R/\overline J$ has length $69$.

The local obstacle is that the subregular surface equation $PQ+Z^n=0$ is written in moving frames on $C$. Its factors need not be global sections on the transverse slice. We show how to choose parameters simultaneously for both factors up to the required order. We then exclude cancellation by restricting to entire zero schemes of sections, allowing nonreduced divisors. A separate argument controls the Hilbert series, since equality of integral closures alone does not determine it.

\subsection{What local counts determine}\label{sec:adicintro}

There are two ways to ask a $p$-adic question about a multiplicity.
One can count solutions of the equations defining the fibre over
finite local rings, or one can study the prime divisors of the
complex length itself. We use $\ell$ for the prime throughout these
calculations, reserving $p$ for $g-1$.

For example, take the rank-three slice of length $126$ above.
Over a good local model with residue field of size $q$ there are
$q^9$ solutions modulo the cube of the maximal ideal reducing to
the marked point. The other oriented label with $k>0$ in this rank and
genus is $\nu=3$ ($k=2$). It requires $d\equiv0\pmod3$ and gives $q^7(2q-1)$ solutions and has length $90$.
For fixed $n\ge3$, $g$ and $q$, Theorem~\ref{thm:congruence}
recovers the oriented label from the counts at depths two and three. We determine the reduced
denominator of the local zeta function and compute the monodromy
on the nearby transverse fibre. In the first example a general
line gives $36$ cycles of length three and three of length six.
Their total size is the generic microstalk dimension.

There is also a sharp distinction between $k=1$ and $k\ge2$.
At $k=1$, for every prime $\ell\mid n$ the valuation of the
multiplicity is exactly $g v_\ell(n)+v_\ell(n-2)$. At every fixed
$k\ge2$ the excess above this value can be made arbitrarily large
simultaneously at all primes dividing $n$ in one degree class
depending on $n,k$ (Theorem~\ref{thm:adicwall}). In rank three the labels
$k=1,2$ give valuations $g$ and $g+v_3(8g-3)$ at three.
For the entire cycle Proposition~\ref{prop:precision} shows that
the passage from full flags to the other coefficients preserves
congruences at every precision.

The distinction between a length and its numerical expression
also determines the scope of our formal proofs. Starting with
the right hand side of \eqref{bin}, we prove in Lean~4 the
recurrence \eqref{eq:reverse} for all integer labels and the
valuation at $k=2$ in rank three for every $g\ge2$. Section~\ref{sec:scope} explains where these proofs begin and
which steps require geometric input.

For regular components the same binomial products appear as degrees
of individual multisections for the general markings in the range of
Section~\ref{sec:markedindex} and as lengths of families of opers.
We determine the change of period and index under intermediate
extensions of the marked splitting field, and the distribution of
local point degrees on an oper family near infinity. Finally
Section~\ref{sec:adicflags} studies the counts of flags themselves.
For instance, in genus two at reduced slope denominator $q=2^a$,
$a\ge1$, the strict and weak counts first differ in parity at
rank $q^2$.

These local calculations use models of the slice and of the oper
equations. The characteristic-cycle comparison is over $\CC$.

\subsection{Scope and related work}
Bozec's Jordan types \cite{Bo} distinguish constant subregular components from those with intermediate torsion. We do not evaluate the latter numerically in general. The distinction disappears in rank three. There we give all the coefficients, including on the unstable part of the stack. For higher rank, other Jordan partitions and components with additional torsion remain beyond the individual formula \eqref{bin}. The common divisor in \eqref{introcontent} involves all of them.

The rank-three problem arises from \cite[Equation~(5.17)]{HH}. Pe\'on-Nieto \cite[Remark~8.3]{PN} attributes the rank-three very-stability criterion to joint work with Pauly listed there as in preparation. Our proof of the lengths is independent of that criterion. Bai and Fang \cite[Corollary~2.4 and Remark~2.6]{BF} obtain nonreducedness results for irregular components. The integral calculation below is related to their discussion of imprimitive fibre classes in \cite[\S5]{BF}. A transverse-ring calculation for twisted rank-two Higgs bundles over the projective line appears in \cite[Theorem~9.9]{R}. The constant subregular calculation here uses the canonical twist and genus at least two throughout.

There are two further ways to see the first wobbly multiplicity.
In Appendix~\ref{app}, the determinant on an explicit curve gives
matching bounds on the length. In Appendix~\ref{app:pencil}, we
count projective nilpotent fields in a pencil of extensions and
recover the same length as a residual contribution. Neither argument
uses the general formula \eqref{bin}. In all ranks, Section~\ref{sec:schur}
gives a derivation of the local transition estimates using minors.

On the stable-bundle space Example~\ref{stableexample} gives a
microstalk of dimension $126$. For a $\PGL_3$-parameter with nonzero
obstruction in genus three, Example~\ref{projectiveexample} gives
dimension $29\,538$ for a twisted perverse sheaf. Section~\ref{sec:counting}
uses an Erd\H{o}s--Ginzburg--Ziv type count to enumerate stable
flags at every slope. Their multiplicity polynomials lead to the
integral ideal identity conjectured by Ito (Corollary~\ref{cor:ito}).

Appendix~\ref{sec:opers} proposes a route to \eqref{expect} for
semisimple groups conditional on Hypothesis~\ref{op:hyp}.
Independently, Appendix~\ref{sec:vec} constructs families of
projective opers realising the flag polynomials. Strict stability
of the flags implies irreducibility of the local systems.

\paragraph{Dependence of the proofs.}
Theorem~\ref{fronthecke}\textup{(ii)} uses the neutral comparison
\eqref{eq:neutral}, the Kostant normalisation in
Section~\ref{sec:heckegcd}, the regular calculation of
Theorem~\ref{regcentral} and the uniqueness argument of
Theorem~\ref{rigidity}. The direct calculation of scheme lengths
in Sections~\ref{sec:flag}--\ref{sec:graded} is independent of that
uniqueness argument. Section~\ref{sec:moduli} brings the two
calculations together to determine microstalk dimensions.
None of these results uses Hypothesis~\ref{op:hyp}.

\subsection{What the Lean proofs establish and why their scope is limited}\label{sec:scope}

The formal proofs address implications that can be stated using
integers, finite sums and lists. We chose this starting point because
the same discrete arguments recur for unbounded ranks, genera or
labels. It also lets us state exactly which hypotheses must come
from geometry. The \hyperref[sec:lean]{list of formal proofs} gives
the theorem names. All other arguments in this paper are given
in the text. We explain the separation on the main examples.

\paragraph{From flags to integers.}
In Lemma~\ref{triangular} a loss of saturation becomes an integer
$r_j(x)$. Lean proves the comparison of the gap sums and the
vanishing of the local losses from the stated inequalities.
Obtaining those inequalities requires extending determinants over
a surface, comparing torsion lengths under specialisation and
placing the defects on the split representative. A list of
integers records none of the sheaves or maps needed to justify
these steps. Extending the formal proof would require constructing
the relative kernels and proving that their degrees and local
lengths satisfy the hypotheses of the discrete lemmas.

\paragraph{From a slice to a length.}
For $k>0$ the passage to \eqref{bin} factors as
\[
 \len(R/I)=e(J)
   =N!\operatorname{vol}(\mathbb R_{\ge0}^N\setminus\mathcal P)
   =n^g f_k .
\]
For this chain of equalities the Lean proof starts with the polynomials
$F_{T,h}$ obtained \emph{after} integration in
Section~\ref{sec:volume}. It proves the final polynomial
simplification and the consequences for the sequence $f_k$.
An end-to-end proof would also need the local equations of the
Hitchin map, the exclusion of cancellation, the reduction of ideals
and the lattice-point limit and integration. For
Theorem~\ref{thm:congruence}, Lean counts finite words by the first
nonzero column and proves the resulting identity at arbitrary depth.
The passage from a smooth integral model to this finite problem uses
\'etale coordinates, the comparison of orders of $I$ and $J$, and
residue digits in a discrete valuation ring. These are arguments
about schemes and local rings that the finite model does not encode.

\paragraph{From lengths to characteristic cycles.}
Even an independent formal computation of every length would
leave \eqref{expect} to prove. Its left side involves a canonical
eigensheaf on a stack. The present files have no definitions of that
object, the Hecke correspondences or the microlocal index pairing.
One would need to construct these objects, compare the normalisations
on smooth charts and supply the geometric Langlands and index
theorems used in Sections~\ref{sec:gcd}--\ref{sec:rigidity}.
We have not introduced those results as Lean axioms.

\paragraph{Other results.}
Strict convexity controls the sequence $f_k$, whereas the Boolean
assertion quantifies over all increasing gradings and uses an
extremal set theorem. The proofs about densities require lifting
roots over local fields. The period and index require Galois descent
of Picard classes. The flag enumeration and oper calculations use
generating series and families of differential operators, respectively.
We restricted the formal development to the common integer calculations.
The Python scripts test finite instances of further results.

The filtered comparison in Appendix~\ref{sec:opers} has a separate
status. It remains a mathematical hypothesis even in the argument
on paper and is not used for the type~A comparison.

\setcounter{tocdepth}{1}

\section{The common divisor of a global nilpotent cycle}\label{sec:gcd}

In this section $G$ is any connected complex reductive group and $H$ is its Langlands dual. We work on the whole stack of bundles on $C$, still with $g\geq2$. Write
\[
 \Delta_G=\pi_1(G)=X^*(Z(H)),\qquad
 D_H(\delta)=\gcd\{\dim V\mid 0\ne V\in\operatorname{Rep}(H)_\delta\}.
\]
Here $\pi_1$ denotes the algebraic fundamental group, and the subscript on finite-dimensional algebraic representations prescribes the central character. Every such character occurs, since it lifts to a weight and the Weyl group acts trivially modulo the root lattice. Duality gives $D_H(-\delta)=D_H(\delta)$.

Let $\Nilp_G^\delta$ be the scheme-theoretic Hitchin zero fibre on $T^*\Bun_G^\delta$. For a locally finite integral cycle $A$, let $\operatorname{cont}(A)$ be the nonnegative generator of the ideal of $\ZZ$ generated by all its coefficients. On a stack these coefficients may be read on smooth charts. For an irreducible $H$-local system $\sigma$, write $\mathcal F_\sigma$ for the canonical Hecke eigensheaf of \cite[\S6.1]{GR1} and set
\[
 b_\sigma(\delta)=\operatorname{cont}
 \left(\left.\CCyc(\mathcal F_\sigma)\right|_{T^*\Bun_G^\delta}\right).
\]
Irreducibility means that the monodromy is contained in no proper parabolic subgroup. We use complex Betti local systems and the Riemann--Hilbert identification in \cite[\S4.2, diagram (4.2), and \S\S6.1--6.3]{GR1}. We call a parameter neutral if it belongs to the component containing the trivial local system.

\begin{thm}\label{gcd}
For every $\delta\in\Delta_G$ one has
\begin{equation}\label{eq:globalgcd}
 \operatorname{cont}[\Nilp_G^\delta]=D_H(\delta).
\end{equation}
For every irreducible $\sigma$,
\[
 b_\sigma(\delta)\mid D_H(\delta).
\]
There is equality for neutral $\sigma$, in particular for every irreducible $\sigma$ when $Z(G)$ is connected. The integer $b_\sigma(\delta)$ is also the gcd of the stalk Euler characteristics of $\mathcal F_\sigma$ on $\Bun_G^\delta$.
\end{thm}

Two directions of geometric Langlands enter the proof. On the spectral side we pull back a vector bundle to a family of free group representations. Its fibres are dual to normalised microstalks. We extend this pullback across the reducible locus as a coherent sheaf. Its fibre in equivariant $K$-theory at the trivial tuple gives divisibility. On the automorphic side we transport the divisibility of Euler characteristics by Hecke operators to the Kostant component, whose coefficient is one.

\subsection{The spectral bundles and their central characters}

We recall the inputs of Gaitsgory and Raskin, using the geometric Langlands equivalence proved in the series concluding with \cite{GR5}. Let $\xi$ be a general complex point on an irreducible component of the reduced global nilpotent cone, in its smooth locus away from other components. By \cite[Theorem~6.3.2 and \S\S6.3.3--6.3.4]{GR1}, the normalised microstalk functor is corepresented by $\mu\delta_\xi$. We specify the shift by the duality in \cite[\S6.3.4]{GR1}.
Put $c_G=\dim\Bun_G-\dim\Bun_{N,\rho(K)}$, where the second
stack is the Whittaker stack described in Section~\ref{sec:heckegcd}.
Write $\mathsf L_{\rm coarse}$ for the coarse Betti Langlands functor.
On the irreducible spectral locus set
\[
 \mathcal E_\xi=\left.\mathsf L_{\rm coarse}(\mu\delta_\xi)
                          [c_G]\right|_{\rm irred}.
\]
Indeed, the full eigensheaf corresponds to $\sigma_*\CC[-c_G]$
by \cite[\S6.1.1 and the proof of Theorem~6.1.3(4)]{GR1}.
Moving the shift from the target to the source of derived Hom changes
its sign. Thus the shift above is opposite to the one displayed in
\cite[\S6.3.3]{GR1} and recovers the duality of \S6.3.4.
\[
 \begin{aligned}
 \operatorname{RHom}(\sigma^*\mathcal E_\xi,\CC)
   &\simeq\operatorname{RHom}\big(\mathsf L_{\rm coarse}(\mu\delta_\xi),
                                    \sigma_*\CC[-c_G]\big)\\
   &\simeq\operatorname{RHom}(\mu\delta_\xi,\mathcal F_\sigma)
    \simeq\mu_\xi(\mathcal F_\sigma).
 \end{aligned}
\]
For the second isomorphism one can restrict to the irreducible
locus by adjunction, since the target is pushed forward from
$\sigma$ and coarsening is an equivalence there.
The restriction is perfect by \cite[\S6.3.4]{GR1}.
Its derived fibres are concentrated in degree zero by perversity
and the exactness of the normalised microstalk. It therefore gives
a vector bundle on classical families, with
\begin{equation}\label{eq:microrank}
 \dim(\mathcal E_\xi|_\sigma)=\dim\mu_\xi(\mathcal F_\sigma)
 =\operatorname{mult}_\xi\CCyc(\mathcal F_\sigma).
\end{equation}
For every neutral irreducible $\sigma$, \cite[Theorems~6.2.2--6.2.3]{GR1} give
\begin{equation}\label{eq:neutral}
 \CCyc(\mathcal F_\sigma)=[\Nilp_G].
\end{equation}
Indeed the characteristic cycle is constant on irreducible components of the spectral stack, and the component containing the trivial system has a parameter with the asserted cycle. When $Z(G)$ is connected the derived subgroup of $H$ is simply connected and \cite[Theorem~6.1.3(5)]{GR1} applies to every irreducible parameter.

We choose the sign in $\Delta_G=X^*(Z(H))$ so that a Hecke
operator shifts degree by the central character of its indexing
representation. More explicitly, in the convention of
\cite[\S1.7.4]{GLC2} the Schubert kernel at $t^\gamma$
corresponds to highest weight $-w_0\gamma$, with $w_0$ the longest
Weyl group element. All strata in its support have index congruent
to $\gamma$ modulo coroots. The character of the representation
is the class of $-\gamma$, and reversing the two projections
reverses the degree shift. This choice of sign leaves all the
divisibility statements unchanged.

\begin{lem}\label{lem:spectralweight}
If $\xi$ lies over $\Bun_G^\delta$, then $Z(H)$ acts on $\mathcal E_\xi$ by $\delta$.
\end{lem}
\begin{proof}
Let $\mathfrak X$ be the Betti stack of $H$-local systems and let $\operatorname{ev}_x\colon\mathfrak X\to BH$ be evaluation at a fixed point $x\in C$. The objects $\operatorname{ev}_x^*V$, for $V$ irreducible, generate $\operatorname{QCoh}(\mathfrak X)$. Indeed $\mathfrak X$ is the quotient by $H$ of the derived affine scheme of framed representations, obtained by imposing the surface relation on $H^{2g}$. The derived Hom complexes from these objects detect the $H$-isotypical summands of the underlying module, since $H$ is linearly reductive. The centre acts trivially on the framed representation scheme, so the detection works separately in each central weight.

Write $P$ for the Betti vacuum Poincar\'e object projected to nilpotent singular support. It is supported on the bundle component of topological degree zero. The torus bundle in the Whittaker construction is obtained by applying the sum of the positive coroots to a theta characteristic, and this cocharacter has trivial image in $\pi_1(G)$. Projection to nilpotent singular support respects the open and closed degree decomposition. The corepresenting object $\mu\delta_\xi$ belongs to the summand of degree $\delta$, since its functor vanishes on all other summands.

For the coarse Betti Langlands functor $\mathsf L_{\mathrm{coarse}}$, the adjunction of \cite[Proposition~3.2.3 and \S\S3.3--3.4]{GR1} gives
\[
 \operatorname{RHom}\big(\operatorname{ev}_x^*V,
            \mathsf L_{\mathrm{coarse}}(\mu\delta_\xi)\big)
 \simeq
 \operatorname{RHom}\big(\mathsf H_{V,x}(P),\mu\delta_\xi\big).
\]
The right side vanishes unless $V$ has central character $\delta$. The generation argument proves purity of this weight for the coarse transform. On the irreducible locus the coarsening functor identifies the spectral category with quasi-coherent sheaves as in \cite[\S\S3.4.5, 6.3.3--6.3.4]{GR1}. Restriction and the normalising shift therefore give the assertion.
\end{proof}

\subsection{A family of free group representations}

\begin{lem}\label{lem:equivariantgcd}
Let a connected reductive group $K_0$ act on a smooth irreducible affine variety $Y$ with a fixed point $y$. Assume that $Z(K_0)$ acts trivially on $Y$. If a $K_0$-equivariant vector bundle of central weight $\chi$ and rank $b$ exists on a nonempty invariant open $U\subset Y$, then $D_{K_0}(\chi)\mid b$.
\end{lem}
\begin{proof}
For the open immersion $j\colon U\hookrightarrow Y$ and the given bundle $E$, choose finitely many sections of $j_*E$ generating $E$ on $U$. This is possible by affineness of $Y$ and quasi-compactness of $U$. They lie in a finite-dimensional $K_0$-submodule $W$ of global sections by rationality of the action. The image of $\cO_Y\otimes W\to j_*E$ is an equivariant coherent extension of weight $\chi$. It is perfect since $Y$ is smooth. Its derived fibre at $y$ has finite-dimensional cohomology representations, all of weight $\chi$. Their alternating dimension is the rank of the perfect complex, which is constant on $Y$ and equals $b$ on $U$. This proves the divisibility even when $y$ is outside $U$.
\end{proof}

Take $Y=H^g$ with the simultaneous conjugation action and let $U$ denote the tuples contained in no common proper parabolic. For each conjugacy class of maximal proper parabolics, represented by $P_0$, the excluded locus is the proper image of
\[
 H\times^{P_0} P_0^g\longrightarrow H^g .
\]
Indeed this is the projection of the closed incidence in $H/P_0\times H^g$, of dimension $g\dim H-(g-1)\dim(H/P_0)<g\dim H$. Thus $U$ is open and nonempty. In a surface presentation with relation $\prod_{i=1}^g[a_i,b_i]=1$, set the $a_i$ equal to the given tuple and every $b_i$ equal to $1$. This family extends over $Y$ and includes the trivial representation. It lies in the neutral component. Equivalently, the tuples lift freely to the product of the simply connected cover of the derived group with the connected central torus, whose local-system stack is irreducible by the result recalled in \cite[\S6.2.1]{GR1}.

Pull back $\mathcal E_\xi$ along $[U/H]\to\mathfrak X$. By \eqref{eq:microrank}, \eqref{eq:neutral} and Lemma~\ref{lem:spectralweight}, this is an equivariant bundle of rank the scheme multiplicity at $\xi$ and weight $\delta$. Applying Lemma~\ref{lem:equivariantgcd} at the identity tuple gives
\begin{equation}\label{eq:lowercentral}
 D_H(\delta)\mid\operatorname{mult}_\xi[\Nilp_G^\delta].
\end{equation}
This use of an extension avoids any assertion about the Langlands transform being locally free at the trivial representation.

\subsection{The reverse divisibility by Hecke operators}\label{sec:heckegcd}

On any smooth finite-type chart the gcd of the coefficients of a characteristic cycle equals the gcd of the associated stalk Euler characteristics. In fact, for a compatible Whitney stratification with connected strata $S$, the local index formula \cite[Corollary~3.43, equation~(60)]{MS} expresses the Euler function as
\[
 \sum_S (-1)^{\dim S} m_S\,\operatorname{Eu}_{\overline S},
\]
where $m_S$ is the coefficient of the closed conormal and $\operatorname{Eu}$ is the local Euler obstruction. The matrix of these integer functions on the strata is triangular with diagonal entries $\pm1$. Normalised smooth pullback preserves the multiplicities and changes the Euler function at most by a sign. The half-twist can be trivialised using a theta characteristic by \cite[\S\S1.1.2--1.1.6]{GR1}. The two divisibility conditions are therefore equivalent on the stack, chart by chart. This proves the assertion about Euler characteristics in Theorem~\ref{gcd}.

Fix any irreducible $\sigma$ and let $a$ be a positive common divisor of its characteristic cycle coefficients in degree $\delta$. For an irreducible representation $V$ of central character $-\delta$ apply the Hecke operator at $x$ to the degree-$\delta$ restriction of $\mathcal F_\sigma$. All stalk Euler characteristics of the result in degree zero are divisible by $a$. To see this, fix the output bundle. The fibre of the Hecke correspondence on the support of the kernel is a finite-dimensional projective Schubert variety, after a choice of local trivialisation. The integrand is locally the pullback of the input tensored with the Satake kernel, as in \cite[\S\S3.4, 4.4, equations~(4.6)--(4.7)]{NY}. Its stalk Euler characteristics are products up to sign. This computation is local and uses the twisted Hecke action of \cite[\S\S1.1--1.2, 3.2]{GR1}. Proper base change and integration of the Euler function over this fibre give the claim. The projection is representable, so there is no division by stabiliser orders.

By the Hecke eigenproperty the result in degree zero is the restriction of $\mathcal F_\sigma$ tensored with the vector space $V_{\sigma,x}$, up to the convention for shifts. Its cycle thus has coefficients divisible by $a$.

\paragraph{Normalisation at the chosen Kostant point.}
The following normalisation is valid for every irreducible parameter. Fix a theta characteristic and a Whittaker datum. Let
$\mathcal W=\Bun_{N,\rho(K)}$ be the stack of Borel bundles with
torus bundle identified with the one obtained by applying the sum
of the positive coroots to the theta characteristic. Put
$d_G=\dim\Bun_G$, $h=\dim\mathcal W$, and let $Z_*$ be the component
through the corresponding Kostant point. It lies over degree zero
since the defining cocharacter is a sum of coroots. We claim that
\[
 \operatorname{mult}_{Z_*}\CCyc(\mathcal F_\sigma)=1.
\]

Work in the de Rham realisation, with spectral stack
$\mathfrak X_{\rm dR}$ and point
$\sigma\colon\Spec\CC\to\mathfrak X_{\rm dR}$. Write $P_{\rm GR}$
for the vacuum Poincar\'e object of \cite[\S1.3.7]{GR1}.
The left adjoint of $\mathsf L_{\rm coarse}$ takes the structure
sheaf to $P_{\rm GR}$. Thus \cite[\S\S1.3.8, 1.4.2--1.4.6]{GR1} gives
\[
 \operatorname{RHom}(P_{\rm GR},-)
 \simeq R\Gamma(\mathfrak X_{\rm dR},\mathsf L_{\rm coarse}(-)).
\]
Here $\mathsf L_{\rm coarse}=\Psi_{\Nilp,\{0\}}\circ\mathsf L_G$
takes values in quasi-coherent sheaves
\cite[Corollary~1.6.5]{GR1}. For the full canonical object,
\[
 \mathsf L_{\rm coarse}(\mathcal F_\sigma)
     \simeq \sigma_*\CC[h-d_G].
\]
Indeed \cite[\S6.1.1]{GR1} defines the eigenobject in the fibre
by $\CC[h-d_G]$ and the forgetful functor by $\sigma_*$. The
commutative diagram in the proof of
\cite[Theorem~6.1.3(4), p.~41]{GR1} gives precisely this
identification on the restricted spectral component of $\sigma$.
Its inclusion into the full spectral category of quasi-coherent
sheaves takes the point pushforward to the same point pushforward
by \cite[\S\S2.3.5--2.3.7]{GR1}. This uses irreducibility alone.
In particular one retains the entire regular representation of the
stabiliser in that diagram. By adjunction with $\sigma^*$ we obtain
\[
 \operatorname{RHom}(P_{\rm GR},\mathcal F_\sigma)
 \simeq R\Gamma(\mathfrak X_{\rm dR},\sigma_*\CC)[h-d_G]
 \simeq \CC[h-d_G].
\]

To compare with F{\ae}rgeman--Raskin, trivialise the half-twist using
\cite[\S\S1.1.2--1.1.5]{GR1}. On $\mathcal W$ this trivialisation
and the one of \cite[Corollary~1.3.4]{GR1} differ by a constant line.
Indeed their ratio is a $\mu_2$-torsor, and a strictly dominant
cocharacter contracts the unipotent extension data to the split
point. The two signs of the character are exchanged by a constant
torus element whose simple roots are all $-1$. It lifts from the
adjoint torus over $\CC$ and leaves the map to $\Bun_G$ unchanged
up to isomorphism. The exponential of \cite[\S2.7.1]{FR} is in
cohomological degree $-1$, so its shift by $[-2]$ is the exponential
of \cite[\S1.3.7]{GR1}. Formula~(5.4.1) of \cite{FR} therefore
gives $P_{\rm FR}\simeq P_{\rm GR}[h]$ up to a constant line.
Consequently the first Whittaker coefficient in the convention of
\cite{FR} is a line in degree $d_G$.

The hypotheses of \cite[Theorem~6.1.2.1]{FR} hold by
\cite[Theorem~6.1.3(1)--(3)]{GR1}. Constructibility is tested on
smooth affine charts as in \cite[\S2.2.3]{FR}. The index formula gives
\[
 (-1)^{d_G}
 =\chi\operatorname{RHom}(P_{\rm FR},\mathcal F_\sigma)
 =(-1)^{d_G}\operatorname{mult}_{Z_*}\CCyc(\mathcal F_\sigma),
\]
proving the claim. Regular Riemann--Hilbert preserves
this cycle. We take the component through the chosen point,
as in \cite[\S1.4.1]{FR}.
Indeed the calculation in \cite[\S6.2.4, p.~33]{FR} restricts the
associated graded to the Kostant section, whose intersection with
the zero fibre is that point. The local rank calculation takes
place on the smooth component through it. For the good filtration one may restrict to a
quasi-compact open containing the image of $\mathcal W$, since
the latter stack is of finite type by the successive extensions
in the root-height filtration. When the centre is
disconnected, degree alone need not distinguish the components of
the everywhere regular locus, so we do not use the degree criterion
of \cite[Remark~2.5.6.2]{FR}.

Applying the divisibility above to $Z_*$ now gives
$a\mid\dim V$ for every such $V$.

In particular the degree-$\delta$ cycle is nonzero, and taking the gcd gives
\[
 b_\sigma(\delta)\mid D_H(-\delta)=D_H(\delta).
\]
For a neutral irreducible parameter, \eqref{eq:neutral} and \eqref{eq:lowercentral} now prove Theorem~\ref{gcd}.

\subsection{Examples and a non-neutral bound}

For $\GL_n$ one has
\begin{equation}\label{eq:gcdgl}
 D_{\GL_n}(d)=\frac{n}{\gcd(n,d)}.
\end{equation}
The determinant of a representation of dimension $b$ and scalar weight $d$ is a power of the determinant, so $n\mid bd$. Conversely fix a prime $p_0$, write $h=p_0^{v_{p_0}(n)}$, and let $0\le r<h$ represent $d$ modulo $h$. The exterior power $\bigwedge^h\CC^n$ has dimension prime to $p_0$. For $0<r<h$ we have
\[
 v_{p_0}\binom nr=v_{p_0}(n)-v_{p_0}(r)
\]
by $\binom nr=(n/r)\binom{n-1}{r-1}$, since $v_{p_0}(n-i)=v_{p_0}(i)$ for $0<i<h$. The same calculation gives the assertion for $h$. Tensor $\bigwedge^r\CC^n$ with enough copies of $\bigwedge^h\CC^n$ to attain degree $d$ modulo $n$, then use a determinant power to attain $d$ exactly. This realises the required valuation for each prime, including $r=0$. Restricting to $\mathrm{SL}_n$ gives the same gcd for scalar class $d\bmod n$, since every character of $\mathrm{SL}_n$ is trivial and the determinant argument again applies. For $H=\mathrm{SL}_n/\mu_k$, $k\mid n$, one simply restricts to classes $j\in k\ZZ/n\ZZ$, since all representations of those classes descend.

For an example outside type A, let $G$ be adjoint of type $C_\ell$, $\ell\ge2$. Then $H=\mathrm{Spin}_{2\ell+1}$ and the nontrivial class has $D_H=2^\ell$. The fundamental representations other than spin are exterior powers of the standard orthogonal representation and have trivial central character. The spin representation has dimension $2^\ell$ and nontrivial character. Products of the fundamental representations span the representation ring over $\ZZ$ by highest-weight induction, respecting central characters. Every product of nontrivial total character therefore has a spin factor.

Immediately after \cite[Theorem~6.1.3]{GR1}, Gaitsgory and Raskin express the expectation that the characteristic cycle identity extends to groups with disconnected centre. The next result tests that prediction on spectral components outside the neutral one.

\begin{prop}\label{prop:nonneutral}
Suppose $H=\mathrm{SL}_n/\mu_k$ with $k\mid n$. Let $\zeta\in\mu_k$ be the lifting obstruction of an irreducible $\sigma$ to $\mathrm{SL}_n$, let $e$ be its order and put $m=n/e$. Write $j\in k\ZZ/n\ZZ$ for the pullback of $\delta$ to $\mu_n$. Then
\begin{equation}\label{eq:nonneutral}
 \frac{m}{\gcd(m,j)}\ \bigm|\ b_\sigma(\delta)\
 \bigm|\ \frac{n}{\gcd(n,j)}.
\end{equation}
If $\gcd(e,n/\gcd(n,j))=1$, the content of the characteristic cycle equals that of the scheme cycle. In particular this equality holds for all $\delta$ and all irreducible $\sigma$ if $\gcd(k,n/k)=1$.
\end{prop}
\begin{proof}
The upper bound was proved above. For $n=2$ and $k=1$ every
parameter is neutral and Theorem~\ref{gcd} applies. For $n=2$ and
$k=2$ we have $j=0$, so the upper divisor is one and both bounds
are one. We can therefore assume $n\ge3$. This avoids the genus-two
exception of type $A_1$ in the connectedness theorem. In this range
the irreducible local systems of a given obstruction form a connected locus by \cite[Proposition~4.1.6 and Theorem~4.3.2]{GR5}, using Riemann--Hilbert over $\CC$. In the surface presentation the obstruction is the product of the commutators of arbitrary lifts of the generators. Changing the choice of lifts by central elements leaves it unchanged.

Choose $X,Y\in\mathrm{SL}_e$ with $XYX^{-1}Y^{-1}=\zeta I_e$ by taking a diagonal matrix with consecutive powers of $\zeta$ and a cyclic permutation matrix, and rescaling to determinant one. These generate the full matrix algebra since the diagonal eigenvalues are distinct and the permutation is transitive. For $(A,B)\in\mathrm{SL}_m^2$ take the first two pairs of lifted generators to be
\[
 (X\otimes A,Y\otimes I_m),\qquad (I_e\otimes B,I_n),
\]
and all remaining generators to be identities. Their images in $H$ give the prescribed obstruction. On the nonempty open where $A^e,B$ have no common proper nonzero invariant subspace, the representation is irreducible. Indeed the generated algebra contains $I_e\otimes A^e$ and $I_e\otimes B$, hence $I_e\otimes\End(\CC^m)$ by Burnside's theorem. It then contains $X\otimes I_m$ and $Y\otimes I_m$, proving the claim. Nonemptiness follows by taking $A$ diagonal with distinct $e$th powers of the entries and $B$ a rescaled cyclic permutation. The case $m=1$ is immediate.

Conjugation by $\mathrm{SL}_m$ on this family acts through $I_e\otimes\mathrm{SL}_m$. Its centre acts on the pulled-back bundle $\mathcal E_\xi$ by $t\mapsto t^j$. Its rank equals the coefficient at $\xi$ for $\sigma$ by \eqref{eq:microrank} and constancy on this connected locus. Lemma~\ref{lem:equivariantgcd} on $\mathrm{SL}_m^2$ at $(I_m,I_m)$ proves the lower divisibility. Putting $D=n/\gcd(n,j)$, the lower divisor is $D/\gcd(D,e)$ by prime valuations. Finally $D\mid n/k$ and $e\mid k$, proving the last assertion.
\end{proof}

For example, take $H=\mathrm{SL}_6/\mu_2$ and $G=\mathrm{SL}_6/\mu_3$. For parameters of nontrivial lifting obstruction the gcd on either nonzero automorphic component is exactly three. This determines an integral invariant of the predicted cycle on each component. Equality of the individual coefficients is a stronger question.

\subsection{The content on every spectral component in type A}\label{sec:typeacontent}

The argument here is independent of the comparison in Section~\ref{sec:rigidity}. The loss of a factor in \eqref{eq:nonneutral} can be eliminated. The determinant of the spectral bundle is an \emph{algebraic} line bundle in the Betti complex structure. We use this fact on an algebraic two-torus and then use the topology of a stack with fixed determinant.

\begin{thm}\label{thm:everytypea}
Let $H=\mathrm{SL}_n/\mu_k$ with $k\mid n$, and $G=\mathrm{SL}_n/\mu_{n/k}$. For every irreducible $\sigma$, with arbitrary obstruction to lifting, and every $\delta\in\pi_1(G)$ pulling back to $j\in k\ZZ/n\ZZ$ on $\mu_n$, one has
\[
 b_\sigma(\delta)=\operatorname{cont}[\Nilp_G^\delta]
 =\frac{n}{\gcd(n,j)} .
\]
\end{thm}

For $\zeta\in\mu_n$, let
\[
 R_\zeta=
 \left\{(A_1,B_1,\ldots,A_g,B_g)\in\mathrm{SL}_n^{2g}
       \ \middle|\ \prod_i[A_i,B_i]=\zeta I_n\right\}^{\mathrm{irr}},
 \qquad \mathfrak R_\zeta=[R_\zeta/\mathrm{SL}_n].
\]
Here the superscript excludes tuples with a common proper nonzero invariant subspace, and the group acts by simultaneous conjugation. In particular the stabiliser is $\mu_n$.

\begin{lem}\label{lem:bettiline}
For $n\geq3$, any algebraic line bundle on $\mathfrak R_\zeta$ has trivial stabiliser character on the locus of unitary tuples.
\end{lem}
\begin{proof}
We use ordinary integral cohomology of the associated topological stacks. Fix $x\in C$ and choose $d_0$ so that the monodromy around $x$ of residue $-d_0 I_n/n$ gives the specified scalar relation, taking account of the orientation of the boundary loop. Set $L=\cO_C(d_0 x)$. Equip $L$ with the logarithmic connection for which its canonical meromorphic section is horizontal. Its residue is $-d_0$.

Let $\mathfrak B$ be the stack of rank-$n$ bundles with a specified determinant isomorphism to $L$, and $\mathfrak B^s$ its stable open. Over $\mathfrak B^s$ take the stack $\mathfrak D$ of logarithmic connections with pole at $x$, the scalar residue just fixed and the prescribed determinant connection. This is an affine bundle modelled on the cotangent bundle. Indeed local connections with these data differ by regular traceless endomorphism-valued one-forms, and the obstruction group $H^1(C,\End_0(E)K)$ vanishes by stability and Serre duality. This argument applies in families by base change.

Monodromy on the punctured curve gives a continuous map of analytic stacks
\[
 \mathfrak D\longrightarrow\mathfrak R_\zeta^{\mathrm{an}}.
\]
Use a base point away from $x$ and frames of determinant the prescribed horizontal section there. Locally at $x$ the scalar polar part can be removed by tensoring with a fixed rank-one logarithmic connection, leaving a regular flat connection on the disc. An invariant subspace would thus extend to a logarithmic subbundle with the same scalar residue. Taking its determinant gives slope $d_0/n$, contradicting stability. Conversely a unitary tuple gives such a connection by taking the flat bundle on the punctured surface and filling the disc with the specified scalar logarithmic model. Its underlying holomorphic bundle is stable by the unitary form of the Narasimhan--Seshadri theorem \cite{NS,AB}. One can see stability directly by modifying the flat metric by a scalar near $x$ so that it extends smoothly. The resulting Chern curvature is central, and the slope inequality is strict unless the subbundle is parallel. These constructions preserve scalar automorphisms. In a family of framed unitary tuples the filling can be chosen continuously by parallel transport from the framed base point along a fixed path to the disc.

We claim that
\begin{equation}\label{eq:detHtwo}
 H^2(\mathfrak D,\ZZ)\simeq H^2(\mathfrak B^s,\ZZ)
 \simeq H^2(\mathfrak B,\ZZ)\simeq\ZZ.
\end{equation}
The first isomorphism follows from contractibility of affine fibres. For the second, the map to the stack of projective bundles is smooth since the derivative on traceless endomorphisms is an isomorphism. Stability is detected on the projective bundle. Hence the complement has complex codimension at least two by \cite[Proposition~4.3.5]{GR5}, applied to $\mathrm{PGL}_n$. On smooth charts relative cohomology with these supports vanishes below degree four by stratification and the Thom isomorphism. Applying cohomological descent to a smooth atlas gives the same vanishing on the stack.

For the last isomorphism use the gauge description \cite[\S\S2, 5, 6, 8]{AB}. With the determinant fixed, the space of Dolbeault operators on a fixed smooth bundle is affine, and the complex determinant-one gauge group retracts by polar decomposition onto the unitary determinant-one gauge group $\mathcal G$. Thus $\mathfrak B$ has the homotopy type of $B\mathcal G$. The group $\mathcal G$ is the space of sections of a bundle with fibre $\mathrm{SU}(n)$ and conjugation transitions. The fibre is $2$-connected with $\pi_3=\ZZ$, on which the transitions act trivially. Cellular obstruction theory over $C$ shows that $\mathcal G$ is connected. For loops based at the identity section the same argument on the three-dimensional pair gives
\[
 \pi_1(\mathcal G)=
 H^3(S^1\times C,\{1\}\times C\,;\ZZ)=\ZZ.
\]
Indeed sections are unique up to homotopy on the relative two-skeleton and their differences on three-cells are taken modulo coboundaries. Hurewicz and universal coefficients now give \eqref{eq:detHtwo}.

We construct a two-cycle detecting this group on which every algebraic Betti line has zero first Chern number. Write $e=\ord(\zeta)$ and $m=n/e$. Let $X,Y\in\mathrm{SU}(e)$ be the clock and shift matrices of commutator $\zeta I_e$, using scalar factors to fix the determinants. Take $D\in\mathrm{SU}(m)$ diagonal with distinct $e$th powers of its diagonal entries. Our first pair is constant,
\[
 (A_1,B_1)=(X\otimes D,Y\otimes I_m).
\]
Its invariant subspaces are exactly sums of the $m$ coordinate blocks of dimension $e$. Indeed $A_1^e$ separates the blocks and $X,Y$ act irreducibly on each. Choose $c_0\in S^1$ with $c_0^3\ne1$. For $(a,b)\in(\CC^*)^2$ our second pair consists of the simultaneous conjugates by a fixed $S\in\mathrm{SU}(n)$ of
\[
 \operatorname{diag}(a,a^{-1},1,\ldots,1),\qquad
 \operatorname{diag}(c_0 b,b^{-1},c_0^{-1},1,\ldots,1).
\]
All remaining generators are identities. The second diagonal matrix is never scalar. As $b$ varies there are only finitely many possible partitions of the coordinates into its eigenspaces. For each partition and each proper nonzero sum of first-pair blocks, invariance under the conjugated matrix is a proper closed condition on $S$. Indeed a non-scalar diagonal matrix fails to preserve some subspace of any prescribed intermediate dimension and the unitary group acts transitively on that Grassmannian. Each bad locus is a proper real-analytic subset of the connected group $\mathrm{SU}(n)$ and has empty interior. We may therefore avoid the finitely many such loci simultaneously. This gives an algebraic map $(\CC^*)^2\to R_\zeta$.

Its compact real torus $T=(S^1)^2$ gives a family in $\mathfrak D$ by the unitary construction. To verify that its class detects \eqref{eq:detHtwo}, let $\mathcal V$ be the universal vector bundle on $C\times\mathfrak D$. We claim
\[
 \left|\int_{C\times T}c_2(\mathcal V)\right|=2.
\]
Cut off the second handle along a separating circle, placing $x$ on the other side. Its boundary holonomy is the identity for the whole family. Trivialise along this circle by parallel transport from the frame. The complementary family is constant, including the logarithmic filling at $x$. On capping each side using this boundary trivialisation, the two Chern numbers add, as follows by gluing connections trivial on a collar and integrating their Chern forms. The constant side contributes zero. On the capped second handle $C_2$, a topological two-torus, the family splits in the fixed diagonalising frame. The first two line bundles have first Chern classes $u,-u$ and the others have zero first Chern class. Up to a simultaneous sign,
\[
 u=\alpha\smile s+\beta\smile t
 \ \in H^2(C_2\times T,\ZZ),
\]
where $\alpha,\beta$ and $s,t$ are the degree-one bases dual to the handle and parameter circles. Indeed the varying holonomies along the handle generators are $a,b$ in the first line, up to constants. Their winding numbers give the displayed mixed classes by clutching along the two sides of a fundamental square. The restriction to the parameter torus at the framed point is trivial. Thus the second Chern number is the integral of $-u^2$, of absolute value two. In particular $c_2(\mathcal V)/[C]$ pairs nontrivially with $T$, so evaluation on $T$ is injective on the free rank-one group in \eqref{eq:detHtwo}.

An algebraic line bundle on $\mathfrak R_\zeta$ pulls back to a trivial line bundle on $(\CC^*)^2$ because the Laurent polynomial ring is factorial. Its first Chern number on the compact torus $T\subset(\CC^*)^2$ therefore vanishes. By injectivity of evaluation on $T$, its first Chern class pulls back to zero on $\mathfrak D$. At any unitary tuple we may restrict further to the classifying stack of its scalar automorphisms. The map from characters of $\mu_n$ to $H^2(B\mu_n,\ZZ)=\ZZ/n\ZZ$ given by first Chern class is an isomorphism. This proves the lemma.
\end{proof}

\begin{proof}[Proof of Theorem~\ref{thm:everytypea}]
For $n=2$ either $H$ is simply connected or $D_H(\delta)=1$ for every $\delta$, so Theorem~\ref{gcd} suffices. For $n\ge3$ take the obstruction $\zeta\in\mu_k$ of $\sigma$. Map $\mathfrak R_\zeta$ to the irreducible spectral stack by passage to $H$. All images have the same obstruction as $\sigma$, so $\mathcal E_\xi$ has constant rank $b_\xi=\operatorname{mult}_\xi\CCyc(\mathcal F_\sigma)$ there by \cite[Proposition~4.1.6 and Theorem~4.3.2]{GR5} and \eqref{eq:microrank}. The action of the scalar stabiliser on this pullback factors through
$\mu_n\to Z(H)$, even when the image local system has extra
automorphisms. Thus the determinant has character $t\mapsto t^{jb_\xi}$
by Lemma~\ref{lem:spectralweight}. Lemma~\ref{lem:bettiline} at a unitary tuple gives $n\mid jb_\xi$. This holds for every $\xi$ of degree $\delta$. The reverse divisibility in Theorem~\ref{gcd} completes the proof.
\end{proof}

For $H=G=\mathrm{SL}_4/\mu_2$, take $\zeta=-1$ and the nonzero automorphic degree. The theorem gives content two even though the obstruction has order two. The comparison of individual coefficients in Theorem~\ref{allA} uses a different argument.

\section{Generically regular components and projective parameters}\label{sec:regular}

We now calculate individual coefficients. We begin with $G=\GL_n$
or $\SL_n$, $n\ge2$, and write $H$ for its dual group. Write $\mathcal U_G$ for
the open in $\Nilp_G$ on which the field is regular nilpotent at the generic
point of $C$. This condition allows the Jordan type to change at finitely
many points. Use the increasing kernel flag
\[
 0=F_0\subset F_1\subset\cdots\subset F_n=E,\qquad
 F_i=\ker\Phi^i,\qquad L_i=F_i/F_{i-1}.
\]
Let $D_i$ be the zero divisor of the induced arrow
$L_{i+1}\to L_i K$, and put $b_i=\deg D_i$. Thus
\begin{equation}\label{eq:detflag}
 L_{i+1}=L_iK(-D_i),\qquad
 \det E=L_1^nK^{n(n-1)/2}(-\Delta),\qquad
 \Delta=\sum_{i=1}^{n-1}(n-i)D_i .
\end{equation}
All cycles on this open are restrictions of cycles in the cotangent stack.
Throughout Sections~\ref{sec:regular} and~\ref{sec:rigidity}, the complexes
whose cycles we take have bounded constructible cohomology with
finite-dimensional stalks on each smooth finite-type chart.

\begin{thm}\label{reggl}
For $G=\GL_n$ in every degree, the coefficient in $[\Nilp_G]$ of a
component meeting $\mathcal U_G$ is
\begin{equation}\label{eq:regprod}
 B(\vct b)=\prod_{i=1}^{n-1}\binom ni^{b_i},
\end{equation}
where the degrees are taken at a general point. This is also the
coefficient of $\CCyc(\mathcal F_\sigma)$ for every irreducible
$\GL_n$-local system $\sigma$.
\end{thm}

\begin{thm}\label{regsl}
For $G=\SL_n$ and every irreducible $\PGL_n$-local system $\sigma$,
\[
 \left.\CCyc(\mathcal F_\sigma)\right|_{\mathcal U_G}
   =\left.[\Nilp_G]\right|_{\mathcal U_G}.
\]
The individual coefficients are \eqref{eq:regprod}. The assertion
includes parameters with nonzero obstruction to lifting to $\SL_n$.
\end{thm}

The product in \eqref{eq:regprod} occurs for the very stable full flags
of \cite[Corollaries~1.4 and~5.15]{HH}. Here we work also over unstable bundles and with arbitrary
defect degrees. The issue for $\SL_n$ is that a single fundamental
modification generally changes the determinant. We will move several
modification points together, using an ordinary spherical Hecke operator
only after their total degree has been corrected.
For the relation at the level of singular support, see
F{\ae}rgeman and Raskin \cite[Theorem~9.1.0.1]{FR}. They use Hecke
operators to reach the Kostant component from generically regular
support. Their Proposition~9.2.4.1 gives a single point after
reduction in a local intersection. To compute the coefficient we
must also control the tangent intersection on the reduced branch.

\subsection{Flags and specialisation}
Call the defects simple if the sum $\sum_iD_i$ is reduced. A point with
every $D_i=0$ will be called defect-free.

\begin{lem}\label{lem:regularflags}
Every component meeting $\mathcal U_G$ has simple defects at a general
point. At any point with simple defects the reduced nilpotent cone is
smooth, and the kernel flag extends on this reduced space in a
neighbourhood of the point. Such a point is on the same component as
the split chain with the same lines and arrows.
\end{lem}
\begin{proof}
Consider the stack of subbundle flags with a strictly flag-lowering
field and nonzero successive arrows. It is smooth over the stack of
lines and arrows in \eqref{eq:detflag}, with determinant trivialisation
when required. Indeed, let $\mathfrak u$ be the sheaf of endomorphisms
lowering the flag by at least one step, and $\mathfrak u^2$ the sheaf
lowering it by at least two. Relative deformations are controlled by
\[
 \mathfrak u\xrightarrow{[\Phi,-]}\mathfrak u^2 K
\]
in degrees zero and one. In local adapted frames the changes of
unipotent transition functions lie in the first term and the changes
of the field preserving its first superdiagonal lie in the second.
For a square-zero lifting problem the failure of the lifted transitions
and fields to glue therefore gives an obstruction in the second
hypercohomology. The differential is generically onto. In fact the
centraliser of a regular nilpotent in $\mathfrak u$ consists of its
first $n-1$ positive powers, so the rank is $\dim\mathfrak u^2$.
The cokernel is torsion and the obstruction group vanishes on the
curve. This proves smoothness. The base is smooth over the product
of symmetric powers of $C$ by \eqref{eq:detflag}, using the smoothness
of the Picard stack and, for $\SL_n$, the \'etaleness of taking $n$th
powers locally on Picard varieties. Thus simple defects are dense in
the flag stack for each choice of degrees.

For clarity we justify passage to the unflagged space, particularly at
split chains. Work on a smooth finite-type chart over the generically
regular locus. For each set of flag degrees take the closure of the
subbundle incidence in the relative flag Quot scheme of subsheaves.
The projection is proper. Only finitely many sets of degrees occur on
the chart, by flattening the cokernels of the finitely many universal
powers of the field so that their kernels commute with base change.
The projections cover the reduced locus since the kernel flag is
unique. This proves the generic assertion.

Fix a point with simple defects. A limiting flag $F'_j$ above it has
saturation $F_j$ by uniqueness over the function field. At $x\in C$
let $r_j=\len_x(F_j/F'_j)$, with $r_0=r_n=0$. We claim that
\begin{equation}\label{eq:minusculeineq}
 \ord_x D_i-2r_i+r_{i-1}+r_{i+1}\ge0
 \qquad (1\le i<n).
\end{equation}
Take a trait realising the specialisation in the closure, with generic
flag a subbundle flag. On the resulting regular surface the universal
subsheaves are locally free by flatness and fibrewise local freeness.
Off a finite subset of the special fibre, the arrows are maps between
the successive determinant lines
$\det F'_j\otimes(\det F'_{j-1})^{-1}$, with the target twisted by $K$.
These maps extend across the omitted points by normality. On the
special fibre the $j$th determinant line differs from $L_j$ by the
local factor $t^{r_j-r_{j-1}}$ in a uniformiser $t$. The order of the
extended $i$th arrow gives \eqref{eq:minusculeineq}.

If some $r_i$ is positive, take a maximal interval on which the positive
maximum is attained. At its two ends the second difference
$2r_i-r_{i-1}-r_{i+1}$ is at least one, or at least two at a singleton.
This contradicts simplicity. Hence the limiting flag is saturated.
All preimages in the proper closures are therefore the one subbundle
flag. After shrinking the chart, the boundary of the flag incidence is
absent by properness. Its projection is unramified, since an infinitesimal
flag over a fixed pair is uniquely determined on the dense open of
regularity by the kernels and then everywhere by the subbundle condition.
It is also universally injective. A proper universally injective
unramified morphism is a closed immersion \cite[Tag~04XV]{Stacks}. The smooth flag space thus
identifies locally with the reduction.

Finally, deform to the split flag by conjugating the transitions by the
diagonal with entries $s^{-j}$ on the $j$th line, and the field by the
same diagonal after scaling it by $s^{-1}$. The first superdiagonal
survives and all higher ones vanish at $s=0$. The determinant transition
functions and their trivialisation can be kept fixed. This family has
the same simple defects throughout, so it lies on one component.
\end{proof}

At a defect-free point the scheme fibre itself is smooth. Indeed for
the deformation complex of the Higgs pair the cokernel sheaf of the
commutator identifies by the characteristic differentials with
$\bigoplus_j K^j$, for $1\le j\le n$ in the general linear case and
$2\le j\le n$ in the special linear case. This follows in a cyclic
frame by varying the last column. The map on tangent spaces is onto,
since the second cohomology of the centraliser sheaf vanishes. Equivalently,
the infinitesimal deformations in the fibre consist locally of changes
of Jordan frames, with no gluing obstruction on a curve. More explicitly,
over any local Artin thickening with zero characteristic coefficients a
lift of the cyclic vector still gives a Jordan frame by Cayley--Hamilton.
In the determinant-one case adjust its determinant by a scalar root
locally. The automorphism group of this model is smooth, given by
invertible truncated polynomials in the Jordan block, of constant
coefficient in $\mu_n$ when the determinant is fixed. Its torsors on
the curve are unobstructed. In particular the coefficient here is one.

\subsection{A transverse Hecke calculation}
Fix distinct points $x_a$ labelled by integers $1\le i_a<n$. Write
$D_i=\sum_{i_a=i}x_a$, $l_a=n-i_a$ and $e=\sum_a i_a l_a$. For
$\SL_n$ assume $n\mid\deg\Delta$, set $d_M=\deg\Delta/n$ and choose $M$ with
$M^n\simeq\cO(\Delta)$. For $\GL_n$ put $M=\cO$. Use a correspondence
\[
 X\xleftarrow{\ P\ } Z\xrightarrow{\ Q\ } Y
\]
between the input and output stacks of bundles. An output $E$ and
subspaces $W_a\subset E_{x_a}$ of dimensions $i_a$ give
\[
 E'=\ker\left(E\longrightarrow\bigoplus_a E_{x_a}/W_a\right),
 \qquad Q=E,\quad P=E'M.
\]
The quotient spaces here denote skyscraper sheaves. In the special
linear case the chosen root identifies the two determinants. Both maps
are smooth proper representable of relative dimension $e$, as is seen
for $P$ by the inverse elementary modifications. For a complex
$\mathcal K$ on $X$ with nilpotent singular support put
\[
 \mathsf T_{\vct x,M}\mathcal K=RQ_*P^*\mathcal K[e].
\]
We work with Betti sheaves after trivialising the half-twist as in
\cite[\S\S1.1.2--1.1.6]{GR1}. At a smooth point $\xi$ of the
reduced nilpotent cone write $m_\xi(\mathcal K)$ for the signed
coefficient of its component in the characteristic cycle, including
zero if the component is absent.

\begin{lem}\label{lem:transHecke}
Let $\xi=(E,\Phi)$ be a split defect-free chain. At the modification
$W_a=F_{i_a}(x_a)$ let $\xi'$ denote the chain induced on $E'M$.
Then $\xi'$ is split with simple defects $D_i$, and
\begin{equation}\label{eq:transHecke}
 m_\xi(\mathsf T_{\vct x,M}\mathcal K)=m_{\xi'}(\mathcal K).
\end{equation}
\end{lem}
\begin{proof}
The cotangent condition is equality of the pullbacks of the two
covectors to $Z$. It says that the fields agree away from the marked
points under the modification, with the line twist suppressed, and
extend to both lattices. Indeed the infinitesimal automorphism sheaf
of the modification consists of endomorphisms of $E$ preserving the
$W_a$ at the marked points, with trace zero for $\SL_n$. Its first
cohomology is the tangent space of deformations. By Serre duality
the two maps on cotangents are inclusions into sections of the dual
of this sheaf twisted by $K$. The description also holds in families
over dual numbers, using the two-term complexes of derived sections
for the tangent and cotangent complexes. Locally, extension to $E'$
means precisely that $\Phi(x_a)W_a\subset W_a\otimes K_{x_a}$.
A single Jordan block has a unique invariant subspace of each
dimension over the residue field. This gives uniqueness of $W_a$
on geometric points only. For example, if $Jv_2=v_1$ and $Jv_1=0$,
the line spanned by $v_1+\epsilon v_2$ is $J$-invariant over
$\CC[\epsilon]/(\epsilon^2)$. In an adapted
frame the first $i_a$ generators are unchanged and the remaining
generators are multiplied by a local parameter. This gives exactly
the asserted defects. In particular both points are smooth on the
reduction by Lemma~\ref{lem:regularflags}.

Take a smooth scheme chart $V\to Y$ through $\xi$ and set
$Z_V=Z\times_Y V$. Write $q:Z_V\to V$ and $p':Z_V\to X$ for the
maps. If the chart $a:V\to Y$ has relative dimension $r$, then $p'$
is smooth of relative dimension $r+e$ and $q$ is proper. On this
chart proper base change gives
\[
 a^*(\mathsf T_{\vct x,M}\mathcal K)[r]
       \simeq Rq_*((p')^*\mathcal K[r+e]).
\]
Our convention is $\CCyc(\CC_U[\dim U])=[T_U^*U]$. Thus the
smooth inverse image sign cancels the shift sign, and proper direct
image uses the complex intersection orientation
\cite[Proposition~3.46 and Theorem~3.51, (67)]{MS}. Local changes
of the line twists have degree zero. We use the shifted smooth pullbacks on charts of
\cite[Theorem~6.3.2 and its proof]{GR1}. Inside $T^*Z_V$ let $\Lambda$ be the smooth
germ obtained by pulling the reduced input component back along $p'$.
We claim that its intersection with $q^*T^*V$ is transverse and
projects locally isomorphically to the lifted output component.
In this assertion $q^*T^*V$ is the cotangent subbundle embedded by
$dq$. An output chart covector in the intersection descends to the
stack cotangent, also to first order. In fact its pullback annihilates
the relative tangent directions of $Z_V\to Z$, since it comes from $X$.
These directions are the pullback of $T_{V/Y}$, and annihilating the
image of $T_{V/Y}\to T_V$ cuts out the stack cotangent on the chart.

A tangent vector to the intersection maps to the tangent space of
the output nilpotent cone, since the characteristic coefficients
agree on the punctured curve and hence on $C$, also over the dual
numbers. To prove injectivity fix the output covector and deform one
$W_a$ as a graph $\epsilon T$, with $\epsilon^2=0$. Write $i=i_a$
and choose the local frame $v_1,\ldots,v_n$ of the output adapted to
its flag. The input generators are
\[
 v_j+\epsilon\sum_{h>i}T_{hj}v_h\quad(j\le i),
 \qquad t v_h\quad(h>i).
\]
Since the deformation belongs to the reduced input component, its
rank-$i$ flag step extends as a subbundle by
Lemma~\ref{lem:regularflags}. On the punctured disc this step is the
span of $v_1,\ldots,v_i$, expressed in the displayed generators by the
graph $-\epsilon T/t$. Its projection to the first $i$ coordinates is
invertible on the disc by reduction modulo $\epsilon$. Thus its graph
must be regular, forcing $T=0$. The argument applies independently
at every point, and the input covector is then fixed by agreement
off the points.

The same constraint holds over local Artin rings on the reduced
branch. After untwisting, the flag step maps to $F_i$ off the marked
section, hence on the disc by torsion-freeness with respect to the
disc parameter in $E/F_i$. This map of bundles of rank $i$ is
invertible on the special fibre. Nakayama's lemma makes it invertible
on the disc. Conversely, using the canonical planes on the smooth
defect-free output germ gives a family in the reduced input, since
its base is reduced. One must perform this last factorisation before
pulling back to an infinitesimal test ring.

Now $\dim\Lambda=\dim V+e$ and the subbundle has codimension $e$.
The tangent intersection thus has dimension at least $\dim V$.
The injection just proved has target of dimension $\dim V$, since
the output is defect-free. It follows that equality holds.
Hence the intersection is transverse and its
projection has invertible differential there. The lift is unique,
and properness excludes further contributions near the output
covector. The smooth inverse image formula and the proper direct image
formula for cycles \cite[Theorem~3.51 and Proposition~3.46]{MS} give
\eqref{eq:transHecke} with local intersection multiplicity one.
Equivalently, choose a holomorphic test function whose differential
meets the output Lagrangian transversely at the indicated covector.
Its pullback by $q$ meets $\Lambda$ transversely at the unique lift.
Vanishing cycles commute with proper direct image and the local index
formula then gives the same coefficient
\cite[Proposition~4.19 and equation~(77)]{MS}. The shift $[e]$ is
exactly what converts the shift of the output chart to that of the
input smooth pullback.
\end{proof}

\subsection{The general linear coefficients and passage to fixed determinant}\label{sec:regglproof}

\begin{proof}[Proof of Theorem~\ref{reggl}]
By Lemma~\ref{lem:regularflags} we may compute at a split chain with
simple defects. By \eqref{eq:detflag} this is the input obtained from
the defect-free chain with lines $L_1,L_1K,\ldots,L_1K^{n-1}$ by the
specified modifications. The output degree is $d+\deg\Delta$.

Fix an irreducible general linear parameter. Each single modification
has a minuscule Schubert variety as its output fibre. This is a
Grassmannian consisting of one orbit. The simple Satake kernel on
this orbit is a shifted line, with representation of dimension
$\binom ni$ for a subspace of dimension $i$ (equivalently one uses
the complementary exterior power)
\cite[\S4 and Theorem~7.3]{MV}.
For the half-twisted action we use \cite[\S\S6.3.4--6.3.5, (9.1), (9.5)
and \S9.5.1]{GLys} with trivial auxiliary gerbe. The spherical
category in (9.1) already includes the square-root gerbe of the
adjoint determinant. In both examples of \cite[\S\S6.3.4--6.3.5]{GLys}
one has $T^\sharp=T$ and $G^\sharp=G$, so the full coweight
lattice occurs and the dual group is the ordinary dual group.
We use (9.5) only on the hearts. An irreducible representation
therefore gives a simple spherical perverse sheaf. At a fixed
point of the curve these kernels are intermediate extensions of
shifted lines on their orbits
\cite[Proposition~IV.6.3 and Lemma~IV.7.6]{Reich}.
In particular the restriction to the open orbit has Euler
characteristic $\pm1$. The graded square root of
\cite[Remark~5.2.3]{GLys} suffices on the fixed Grassmannian
after forgetting the grading. Changes of local trivialisation
tensor stalks by lines in degree zero. Thus on Euler functions the
single modification agrees up to a fixed shift sign with the
corresponding Hecke operator, by the fibre integration of
Section~\ref{sec:gcd}. This argument only concerns one point at
a time and does not trivialise the factorisation twist of
\cite[Remark~1.1.6]{GR1}.

For distinct points the elementary correspondences compose to our
correspondence, with the shifts adding to $e$. The eigenproperty
and the local index formula therefore multiply the characteristic
cycle by $\pm B(\vct b)$, comparing the indicated degrees.
By \cite[Theorem~6.1.3(5)]{GR1} and \cite{GR5} the input and output
eigensheaf cycles are the corresponding effective scheme cycles.
The output has coefficient one on the defect-free chain.
Lemma~\ref{lem:transHecke} identifies the resulting coefficient with
the input scheme multiplicity. This fixes the positive sign and
proves \eqref{eq:regprod}. The empty list gives the defect-free case.
\end{proof}

\paragraph{A second proof of the scheme coefficient.}
The preceding proof uses geometric Langlands for $\GL_n$ to compute
the scheme multiplicity. We give a direct algebraic argument for
this part of Theorem~\ref{reggl}. We use the method of varying
factors of \cite[Theorem~9.9]{R}. The local Hilbert scheme calculation
is due to Ferudun \cite[Theorem~1]{Fer}. We include its short proof
to specify the scheme structure and explain the transfer to
the full stack, including unstable underlying bundles.

\paragraph{A smooth presentation.}
Let $\pi:Y\to C$ be the spectral thickening of the zero section with
algebra $\bigoplus_{j=0}^{n-1}K^{-j}$ and multiplication truncated at
degree $n$. Write $z$ for the local fibre coordinate. Regard the
nilpotent pair as a module $\mathcal E$ on $Y$, by Cayley--Hamilton.
Work at a split simple-defect representative supplied by Lemma~\ref{lem:regularflags}.
Choose a sufficiently positive reduced divisor $D$ disjoint from all
defects and put $P=L_1(D)$. Locally near the pair,
$H^1(E^\vee P)=0$. Adjoining a map $\lambda:E\to P$ is therefore a
vector bundle construction. Projection to the top coefficient gives
\[
 \Hom_Y(\mathcal E,\pi^*(PK^{n-1}))\simeq\Hom_C(E,P).
\]
The inverse in local coordinates is
$v\mapsto\sum_{j=0}^{n-1}\lambda(\Phi^jv)z^{n-1-j}$.
It intertwines $\Phi$ with $z$ and patches with the indicated twists.
Take the open of fibrewise generically invertible maps. They are
injective with finite flat cokernel in families, by the fibrewise
flatness criterion. Dividing the image by the target line gives an
ideal of finite colength on $Y$.

Conversely the kernel of a finite flat quotient of this line is a
bundle over $C$ after pushforward, by base flatness and fibrewise
torsion-freeness on the smooth curve. Its characteristic polynomial
is $t^n$ off the support, hence everywhere since the determinant of
the inclusion is a relative nonzerodivisor. This reasoning works over
nonreduced bases. The single equation $\Phi^n=0$ on its own would
not justify that conclusion. The open stack of injections is thus
an open of the Hilbert scheme of $Y$ for fixed $P$. Its map to the nilpotent stack
is smooth. Smooth pullback preserves generic cycle coefficients. 

\paragraph{Local contributions.}
Take $\lambda$ to be the first projection times the section of $D$.
At an arrow defect of index $i$, in a local base parameter $x$, its
image ideal is $(x,z^{n-i})$ by substitution in the formula above.
At a point of $D$ it is $(x)$, of colength $n$. Disjoint supports
separate formally by lifting idempotents. For a part of length $m$,
complete the chart with basis $1,z,\ldots,z^{m-1}$ at $(x,z^m)$.
Over a local Artin test algebra with maximal ideal $\mathfrak n$,
write $x=q(z)$ with $\deg q<m$ and coefficients in $\mathfrak n$.
The relation for $z$ is a monic polynomial $f$ of degree $m$
dividing $z^n$ and reducing to $z^m$. Conversely $z$ and $q(z)$
are nilpotent, so these data define a quotient of the completed
local algebra. The coefficients of $q$ are free formal parameters.
Completion preserves the generic length here, since the ranks
of the successive quotients of the nilradical filtration on the
smooth reduced germ are unchanged by completion.

Write $fg=z^n$ with $g$ monic of degree $n-m$. Give each coefficient
the weight of its distance from the leading term. The $n$ coefficient
equations have weights $1,\ldots,n$ and only one common geometric
zero, since the only monic factors are powers of $z$. They form a
regular sequence. Evaluating the weighted Hilbert series at one gives
\[
 \frac{n!}{m!(n-m)!}=\binom{n}{m}.
\]
The auxiliary parts $m=n$ contribute one. The result on the full
generically regular locus, using Lemma~\ref{lem:regularflags}, is
$\prod_i\binom ni^{b_i}$. The scheme argument makes no assertion
about the characteristic cycle of a non-neutral eigensheaf.

\paragraph{Why three and two both appear.}
For $n=3$, $m=2$, the remainder of $z^3$ modulo $z^2+az+b$ is
$(a^2-b)z+ab$. After removing the smooth $q$-directions the ambient factor is $\CC[a]/(a^3)$.
Forcing a double root imposes the additional discriminant equation
$a^2-4b=-3a^2=0$, giving length two. For $x=q_0+q_1 z$ the
discriminant in the $x$ coordinate has the extra unit $q_1^2$
at a general point of the moving-support locus. Bai and Fang \cite[Theorem~3.5 and Remark~3.6]{BF}
report the lower bound and question equality. Luan \cite[Corollary~5.11]{Luan} states the smaller value. Ferudun \cite[\S5]{Fer} explicitly
distinguishes the two lengths. The comparison is local to the
generically regular calculation. More generally, imposing $f=(z-a)^m$ gives
$\CC[a]/(a^{n-m+1})$ by the Taylor expansion of $z^n$ at $a$.
The length $126$ in Appendix~\ref{app} concerns a different Jordan type.

\paragraph{Passage to fixed determinant.}
The scheme coefficients for $\SL_n$ follow at once. Tensor product
gives a surjection
\[
 \Bun_{\SL_n}\times\Bun_{\Gm}^0\longrightarrow\Bun_{\GL_n}^0 .
\]
Taking a root of the determinant is finite \'etale on Picard
varieties, with a $\mu_n$-gerbe of choices of the power
isomorphism. The map has zero relative tangent complex. On
cotangents the pulled-back nilpotent scheme is the product of the
special linear nilpotent scheme with the zero section of the Picard
stack. The trace equation eliminates the scalar field and the
remaining invariants restrict to the special linear ones.
Thus the multiplicities are unchanged. It remains to compare the
eigensheaf cycles for arbitrary projective parameters.

\subsection{Moving the points with fixed determinant}
In this subsection $G=\SL_n$. Allow the points to coincide, keeping
the labels and the order of the modifications. Use the finite \'etale
cover of $C^a$ for a list of $a$ points given by
\begin{equation}\label{eq:roots}
 S=\left\{(\vct x,[M])\mid [M]^n=
       [\cO(\textstyle\sum_j l_jx_j)]\right\},
 \qquad [M]\in\Pic^{d_M}(C).
\end{equation}
Locally on $S$ choose the root line bundle and its power isomorphism.
Define the family of correspondences by successive elementary
modifications starting at the output bundle, with tensoring by $M$
only at the end. Both projections to a bundle stack times the base
are towers of Grassmann bundles, locally on the root cover. We continue to use the shift $[e]$
for the functor on each fibre.

We use the covector estimate underlying Nadler--Yun
\cite[Remark~5.2.2 and Theorem~6.1.1]{NY}. Their iterated correspondence
\cite[(6.1)]{NY} is defined over the entire Cartesian power of the
curve. We give the argument for the elementary modifications here
so that the estimate can be used after changing the endpoints of
the correspondence.

\medskip
\noindent\textbf{Lemma (ordered modifications on charts).}
\emph{Let $\mathcal H$ parametrise a chain of general linear
modifications ($a\ge1$) $E_0\supset E_1\supset\cdots\supset E_a$, with
$E_j$ the elementary modification of $E_{j-1}$ at $x_j$ of
colength $l_j$. Let $q,p,\pi$ record $E_0,E_a,\vct x$ respectively.
At a geometric point suppose}
\[
 (dp)^*\phi_a=(dq)^*\phi_0+(d\pi)^*\theta,
 \qquad \theta\in T^*_{\vct x}C^a.
\]
\emph{If $\phi_a$ is nilpotent then $\phi_0$ is nilpotent and
$\theta=0$, even when some $x_j$ coincide. This implication holds
after \'etale base change of the parameter space and can be tested
on smooth charts of the output.}
\begin{proof}
Write $\mathcal B_j$ for the bundle stack in the degree of $E_j$
and $\mathcal H_j$ for step $j$, with projections $q_j,p_j,\pi_j$
to $\mathcal B_{j-1},\mathcal B_j,C$. Each bundle projection is
smooth by the Grassmann bundle description in the two directions.
Thus the ordinary iterated fibre product over the intermediate
$\mathcal B_j$ computes the derived fibre product. At the chosen
point write $T^*\mathcal X$ for $H^0$ of the fibre of its cotangent
complex $\mathbb L_{\mathcal X}$. The cotangent triangle gives
the exact sequence
\[
 0\longrightarrow\bigoplus_{j=1}^{a-1}T^*\mathcal B_j
 \xrightarrow{\ \delta\ }\bigoplus_{j=1}^{a}T^*\mathcal H_j
 \longrightarrow T^*\mathcal H
 \longrightarrow\bigoplus_{j=1}^{a-1}H^1(\mathbb L_{\mathcal B_j}).
\]
Here $H^{-1}(\mathbb L_{\mathcal H})=0$ by smoothness, and the
$j$th summand maps by $(-(dp_j)^*,(dq_{j+1})^*)$ into the two
adjacent factors. In particular, the difference of the two sides
of the hypothesised equality, formed first in the middle direct
sum, is $\delta(\phi_1,\ldots,\phi_{a-1})$. This gives
\[
 (dp_j)^*\phi_j=(dq_j)^*\phi_{j-1}+(d\pi_j)^*\theta_j,
 \qquad 1\le j\le a,
 \qquad \theta=(\theta_1,\ldots,\theta_a).
\]
The summands $T^*_{x_j}C$ remain independent on a diagonal. No
tangent space has been restricted to that diagonal.

Starting at $j=a$, apply the one-point calculation
\cite[(5.6)--(5.7)]{NY}. Indeed, restriction to the fixed-point
correspondence identifies the two fields off $x_j$, as in
Lemma~\ref{lem:transHecke}. Thus $\phi_{j-1}$ is nilpotent and
preserves the defining plane $W\subset (E_{j-1})_{x_j}$. In a
frame adapted to $W$, keep $E_{j-1}$ fixed and move the point from
$t=0$ to $t=\epsilon$, $\epsilon^2=0$. The inclusion matrix changes
from $\operatorname{diag}(I_{i_j},tI_{l_j})$ to
$\operatorname{diag}(I_{i_j},(t-\epsilon)I_{l_j})$. Its logarithmic
variation on the punctured disc is, up to sign,
$t^{-1}\operatorname{diag}(0,I_{l_j})$. The Serre pairing is the
residue of its trace against the field, hence up to sign the trace
on $(E_{j-1})_{x_j}/W$. This vanishes by nilpotence. The equation
at step $j$ now gives $\theta_j=0$. Descending induction proves
the assertion, which is unchanged by an \'etale parameter map.

For the chart assertion write $Y=\mathcal B_0\times C^a$,
$f=(q,\pi)$ and $u:V\to Y$ for a smooth atlas. Put
$\mathcal H_V=\mathcal H\times_Y V$ with maps $f_V$ to $V$ and
$v$ to $\mathcal H$. The two cotangent sequences at a lift begin
\[
\begin{aligned}
 0&\longrightarrow T^*Y\xrightarrow{(du)^*}T^*V
                       \longrightarrow\Omega_{V/Y},\\
 0&\longrightarrow T^*\mathcal H\xrightarrow{(dv)^*}T^*\mathcal H_V
                       \longrightarrow\Omega_{\mathcal H_V/\mathcal H}.
\end{aligned}
\]
The displayed relative cotangent spaces identify by smooth base change. Hence if
$(df_V)^*\eta=(dv)^*(dp)^*\phi_a$, then $\eta$ has zero relative
part and descends uniquely to $(\phi_0,\theta)$ on $Y$. Injectivity
of $(dv)^*$ gives the required equality on $\mathcal H$. This
argument applies to any such smooth change of output. It also
applies across a finite \'etale gerbe, whose relative cotangent
complex vanishes.
\end{proof}

\begin{lem}\label{lem:movingsl}
If $\mathcal K$ has nilpotent singular support, the characteristic
cycle of $\mathsf T_{\vct x,M}\mathcal K$ is constant on each connected
component of $S$, including at collisions.
\end{lem}
\begin{proof}
For the empty list the base is finite and discrete. Otherwise work
on a neighbourhood in $S$ admitting the root data. Write $P_S$
and $Q_S$ for the maps to the input and output stacks times $S$.
Form
\[
 \mathcal A=R(Q_S)_*P_S^*(\mathcal K\boxtimes\CC_S)[e].
\]
The singular-support estimates for smooth pullback and proper direct
image \cite[Propositions~5.4.4--5.4.5]{KS},
\cite[(5.1)--(5.3)]{NY} apply on each smooth output chart by
proper base change. In fact the projection from the pulled-back
correspondence to the input is smooth. By the chart argument above,
a possible output covector $(\psi,\theta)$ therefore satisfies
\[
 (dQ_S)^*(\psi,\theta)=(dP_S)^*(\phi,0)
\]
at some lift, with $\phi$ nilpotent. Shifts and local changes of the
half-twist by lines do not affect this estimate.

Adjoin the degree-zero Picard stack with line $T$ to the whole
diagram, giving both covectors zero Picard part. On the output and
input use respectively
\[
 (E,T)\longmapsto ET,\qquad
 (E'M,T)\longmapsto (E'M)T M^{-1}=E'T.
\]
These maps to the general linear stacks in degrees $0$ and $-nd_M$
are \'etale over $S$ in the sense of vanishing relative cotangent
complex. Indeed each choice amounts to a determinant root, finite
\'etale on Picard varieties with a $\mu_n$-gerbe of power
isomorphisms. Tensoring the uncorrected chain by $T$ identifies
the enlarged correspondence with the pullback of $\mathcal H$
over $S$ from its output. The differential on bundles uses the
splitting into scalar and traceless endomorphisms, so the two
covectors correspond to traceless general linear fields. In a
parameter direction $w$ the extra input pairing from $M^{-1}$ is
\[
 -\langle\tr\phi,d[M](w)\rangle=0,
 \qquad d[M](w)\in H^1(C,\cO_C).
\]
The output map is independent of $M$. Thus the equality becomes
exactly the one in the preceding lemma over $S$, proving
$\psi$ nilpotent and $\theta=0$. Only the cotangent equality has
been transported. No descent of $\mathcal K$ to the general linear
bundle stack is needed.

Consequently the singular support of $\mathcal A$ lies in
$\Nilp_{\SL_n}\times 0_S$. On a smooth bundle chart choose a
$\mu$-stratification whose union of conormals contains the pulled-back
nilpotent cone. As in the proof of \cite[Proposition~6.3.2]{NY},
the complex is locally constant along the product of each stratum
with the base. Its fibrewise stalk Euler functions, and hence its
fibrewise characteristic cycles, are locally constant in $S$.
Proper base change identifies the fibres with the stated functors.
Root representatives with power isomorphism are locally isomorphic,
so the cycles agree on overlaps and are constant on each connected
component.
\end{proof}

\begin{lem}\label{lem:neutralcollision}
For every irreducible $\PGL_n$-local system $\sigma$ one has
\begin{equation}\label{eq:neutralcollision}
 \CCyc(\mathsf T_{\vct x,M}\mathcal F_\sigma)
   =\left(\prod_j\binom n{i_j}\right)\CCyc(\mathcal F_\sigma)
\end{equation}
at all points of \eqref{eq:roots}.
\end{lem}
\begin{proof}
First suppose the list is nonempty. Let all points coincide at
$x$ and take $M=\cO(d_M x)$.
On the punctured disc the modification is then determinant preserving,
since the length $nd_M$ is cancelled by the scalar translation by
$t^{-d_M}$. The underlying correspondence is the ordered convolution of
the general linear modifications followed by this translation.
Its image lies in the neutral component of the general linear
affine Grassmannian, identified topologically on complex points with
the special linear Grassmannian. Indeed a lattice of determinant valuation
zero has a basis of determinant one after a change of basis over the
power series ring. On corresponding Schubert varieties the proper
map is bijective on complex points, hence a homeomorphism preserving
the orbit stratifications. This suffices for the Betti calculation.
On a fixed output fibre let $f$ be the stalk Euler function of
the proper direct image from the ordered convolution variety to
the final Grassmannian, with shift $[e]$. Changing the output
trivialisation acts on the intermediate lattices, so $f$ is constant
on orbits. Its support lies in a finite union of Schubert varieties.

For each orbit in this union let $f_\lambda$ be the Euler function
of the half-twisted simple Satake kernel indexed by the dominant
coweight $\lambda$, in the normalisation of the fixed-point Hecke
action. As in the general linear calculation, changes of
trivialisation contribute lines in degree zero. Each $f_\lambda$ is
constant on orbits and supported on the corresponding orbit closure.
Its value on the open orbit is $\pm1$, since the restriction there
is a shifted line by the fixed-point argument in
Section~\ref{sec:regglproof}. Thus the
$f_\lambda$ form an integral triangular basis of the orbit-constant
functions on this union. Write $f=\sum_\lambda a_\lambda f_\lambda$.
The integers $a_\lambda$ are independent of the output bundle and
of the parameter $\sigma$.

The tautological trivialisation of $\cO(d_M x)$ off $x$ identifies
the endpoint bundles there compatibly with their determinants.
In particular the input depends only on the final modification.
By the projection formula the output Euler function is obtained
by integrating the input Euler function against $f$
\cite[\S4.4]{NY}. Expanding in the above basis and using the
Hecke eigenproperty shows that the result is the Euler function
of $\mathcal F_\sigma$ multiplied by the scalar
\[
       A_0=\sum_\lambda a_\lambda\dim V_\lambda ,
\]
where $V_\lambda$ is the corresponding representation of the dual
group. The local index formula \cite[Corollary~3.43]{MS} gives the
same scalar on characteristic cycles.

To evaluate $A_0$, take a neutral irreducible parameter. The
component of $S$ through the chosen diagonal root surjects onto
$C^a$, since the cover is finite \'etale and $C^a$ is connected.
Move to a distinct-point configuration in that component. By
Lemma~\ref{lem:movingsl} the output cycle is unchanged.
At a split Kostant output, Lemma~\ref{lem:transHecke} and
\eqref{eq:neutral} identify the coefficient with the input scheme
multiplicity. By the general linear calculation and passage to
fixed determinant this is $\prod_j\binom n{i_j}$. The defect-free
coefficient of the eigensheaf is one. This determines $A_0$ for
every $\sigma$ and proves \eqref{eq:neutralcollision} at the
canonical diagonal root.

Write $\tau_A$ for tensoring by $A\in\Pic^0(C)[n]$ with a choice of
trivialisation of $A^n$. At a diagonal point with
$M=\cO(d_M x)A$ the functor instead applies $\tau_A^*$ to the input
before the corrected convolution. Since tensoring every bundle in
the chain by $A$ preserves the uncorrected modification, this equals
$\tau_A^*$ applied to the previous output.

For the two labels with lengths $1,n-1$, the cover \eqref{eq:roots}
is connected. Indeed, keep the second point fixed. Varying the first
gives the Abel map up to translation, inducing a surjection on
fundamental groups to that of the Jacobian by the period description.
The pulled-back multiplication-by-$n$ cover has transitive monodromy.
Lemma~\ref{lem:movingsl} now equates the diagonal cycles at
$M=\cO(x)$ and $M=\cO(x)A$. Cancelling the factor $n^2$ yields
\[
 \CCyc(\tau_A^*\mathcal F_\sigma)=\CCyc(\mathcal F_\sigma).
\]
An independent argument works for each semisimple $G$ considered
here. For a $Z(G)$-torsor $A$, \cite[Theorem~5.1.7]{GR5} identifies
central translation with the spectral action of an inverse line
bundle $\mathcal L_A^{-1}$. On the eigenfibre of
\cite[\S6.1.1]{GR1} this operation tensors by
$\sigma^*\mathcal L_A^{-1}$. Forgetting the eigenstructure commutes
with the action by the projection formula for $\sigma_*$. The fibre
is a one-dimensional vector space, so the cycle is unchanged by
regular Riemann--Hilbert. This also applies to the intermediate
quotients below.

Finally every connected component of the finite \'etale cover for
an arbitrary nonempty list surjects onto the connected base and
therefore contains a diagonal point. The result follows from the
diagonal calculation and Lemma~\ref{lem:movingsl}. For the empty
list the root $M$ is $n$-torsion and the assertion is exactly the
translation invariance just proved.
\end{proof}

\subsection{The special linear coefficients}
\begin{proof}[Proof of Theorem~\ref{regsl}]
The scheme coefficients were computed above by passage to fixed determinant.
For the characteristic cycle, fix a split Kostant chain with first
line $L_*$ and coefficient one as in Section~\ref{sec:gcd}.
For a defect-free chain, \eqref{eq:detflag} gives
$L_1^n\simeq K^{-n(n-1)/2}$. They form a torsor under
$\Pic^0(C)[n]$ of cardinality $n^{2g}$. Tensoring by these torsion
lines translates the entire split chain. The cycle invariance just
proved therefore gives coefficient one for each choice. Given a split
chain with simple defects, take $M=L_1L_*^{-1}$. Equation
\eqref{eq:detflag} supplies $M^n\simeq\cO(\Delta)$. The chain is
the input obtained from the chosen Kostant output by the indicated
modifications and correction by $M$. Lemmas~\ref{lem:transHecke}
and \ref{lem:neutralcollision} give \eqref{eq:regprod}. The passage
to the general point follows from Lemma~\ref{lem:regularflags}.
\end{proof}

The comparison for projective parameters uses no lifting of $\sigma$.
It determines the terms for fields regular over the function field
of $C$. The components with smaller generic Jordan blocks require
other arguments.

\subsection{Intermediate central quotients}\label{sec:regcentral}

The determinant correction can also be made before taking a central
quotient. This gives a comparison even for a Hecke correspondence whose
final spherical kernel has nonzero topological degree.

\begin{thm}\label{regcentral}
Let $hk=n$, $G=\SL_n/\mu_h$ and $H=\SL_n/\mu_k$.
For every irreducible $H$-local system $\sigma$ and in every degree,
\[
 \left.\CCyc(\mathcal F_\sigma)\right|_{\mathcal U_G}
       =\left.[\Nilp_G]\right|_{\mathcal U_G}.
\]
Here $\mathcal U_G$ means regularity at the generic point of the curve.
The coefficient is \eqref{eq:regprod}, with the defects read on any
general linear lift of the associated projective bundle.
\end{thm}
\begin{proof}
Introduce the group
\[
 \widehat G=\{(A,z)\in\GL_n\times\Gm\mid\det A=z^k\},
 \qquad
 1\longrightarrow\Gm\xrightarrow{\ t\mapsto(tI,t^h)\ }
 \widehat G\longrightarrow G\longrightarrow1 .
\]
Indeed $(S,t)\mapsto(tS,t^h)$ from $\SL_n\times\Gm$ has kernel the
antidiagonal $\mu_h$. An object of $\Bun_{\widehat G}$ is
$(E,R,\det E\simeq R^k)$. Changing a lift by a line $T$ gives
$(ET,RT^h)$. The map to $\Bun_G$ is smooth and surjective. The
lifting obstruction is the image of the obstruction to an $\SL_n$
lift under $H^2(C,\mu_h)\to H^2(C,\Gm)$, which is zero by the
Kummer sequence since the class of a point generates
$H^2(C,\mu_h)\simeq\ZZ/h\ZZ$. Infinitesimal obstructions vanish
by $H^2(C,\cO)=0$. Over the components of $\Bun_{\GL_n}$ on
which $k$ divides the degree, the choice of a root class is finite
\'etale by multiplication by $k$ on Picard varieties. The stack of
roots over these choices is a $\mu_k$-gerbe. The forgetful map
$\Bun_{\widehat G}\to\Bun_{\GL_n}$ is smooth of relative dimension
zero and formally \'etale. We use
\'etale in this stack sense.

The nilpotent scheme over $\Bun_{\widehat G}$ is simultaneously the
base change of the nilpotent scheme for $G$ and the \'etale pullback
of that for $\GL_n$. Indeed the trace equation kills the central
coordinate and the traceless adjoint bundle comes from $G$. Twisting
by a line leaves the arrow divisors unchanged. The scheme coefficients
and the smoothness and splitting assertions for simple defects
therefore follow from the general linear calculation. For splitting,
one can keep $R$ fixed along the flag deformation, since it preserves
the determinant.

Use the lengths $l_j=n-i_j$ and write $b=\sum_j l_j$. Assume $k\mid b$.
Take $M^k\simeq\cO(\Delta)$ and define a correspondence with output
$(E,R)$ and input $(E',RM^{-1})$ on lifts. As before, $E'$ denotes
the final sublattice after the ordered modifications. Changing the
output lift by $T$ changes the input by the same central $T$.
Consequently the correspondence descends to $\Bun_G$. More explicitly,
the choices of subspaces are unchanged by a central tensor factor,
and two lifts of the same bundle differ by a line torsor with its
canonical identification on the overlap. These identifications
satisfy descent under tensor product of torsors. The inverse lattice
construction with the line correction reversed shows that pulling
back from either endpoint to $\Bun_{\widehat G}$ gives exactly the
correspondence on lifts. It is smooth proper representable over both
endpoints. The input degree in $\pi_1(G)$ is allowed to differ from
the output degree.

For distinct points, Lemma~\ref{lem:transHecke} holds for this
correspondence. In fact one may first make the smooth base change on
the output just described, with the corresponding smooth pullback
on the input, and then use the \'etale comparison to $\GL_n$.
The relative dimensions for the two smooth pullbacks agree.
The cotangent equations are the traceless equations in the general
linear calculation. The proof of Lemma~\ref{lem:movingsl} applies
over the $k$th-root cover as well. After the same smooth base change
one forgets $R$ at the output and $RM^{-1}$ at the input. Both
forgetful maps are \'etale over the parameter space, and this is the
ordinary family of general linear modifications. The nilpotent
covectors have zero central coordinate, so the varying line correction
introduces no parameter covector. Hence the cycles are constant on
each component of the cover.

We compute the action on Euler functions at the diagonal, taking
$M=\cO((b/k)x)$. The two bundles with their determinant roots are
identified off $x$ by the modification and the canonical
trivialisation of $M$. Over a fixed output trivialised on the disc
the local convolution maps into the $G$-Grassmannian. Its image in
the projective linear Grassmannian is the ordinary general linear
lattice convolution modulo homothety. To see exactly which
Grassmannian components enter, take the convention in which a
sublattice of colength $b$ has determinant valuation $b$. The
component of the $\GL_n$-Grassmannian of valuation $b$ and the
component of the $G$-Grassmannian indexed by $b/k\bmod h$ both map
bijectively on geometric points to the component of the
$\PGL_n$-Grassmannian indexed by $b\bmod n$. For the former,
there is a unique lattice of valuation $b$ in each homothety class
of that residue. For the latter, the image of $\pi_1(G)$ in
$\ZZ/n\ZZ$ is $k\ZZ/n\ZZ$. A diagonal lattice of valuation $b$
lifts by adjoining the root $t^{b/k}$ of its determinant. The
positive projective loop group lifts over the disc since units
have $k$th roots, and the kernel of $G\to\PGL_n$ consists of
constant central elements on the punctured disc. This proves the
assertion by elementary divisors. On corresponding Schubert
varieties these maps are proper and bijective on geometric points,
hence give homeomorphisms on complex points preserving the orbit
stratifications.

Changing the output trivialisation acts through the projective
group on the intermediate subspaces and compatibly on the final
modification. Hence the shifted direct image from the convolution
has an Euler function constant on $G[[t]]$-orbits in this component.
The triangular expansion in Lemma~\ref{lem:neutralcollision} again
shows that the operator multiplies the eigensheaf cycle by a scalar
independent of $\sigma$, now comparing the designated input and
output degrees. Evaluate it for a neutral parameter at a split
Kostant output. Move the points apart on the component through the
canonical root and apply the transverse calculation on lifts.
The scheme comparison above gives $\prod_j\binom n{i_j}$ for the
input coefficient and one at the output, so the scalar is again
$\prod_j\binom n{i_j}$.

For $A\in\Pic^0(C)[k]$ with a power trivialisation, replacing $R$
by $RA$ defines an automorphism of $\Bun_G$ by the same descent.
It commutes with the modifications. The two lengths $1,n-1$ have
total $n$, and the $k$th-root cover for these lengths is connected
by the Abel map argument above. Comparing the diagonal roots as in
Lemma~\ref{lem:neutralcollision} therefore gives invariance of the
whole cycle under these automorphisms. The diagonal calculation now
holds on every component of the $k$th-root cover for any list with
$k\mid b$.

Finally, represent the chosen Kostant chain by $(E_*,\cO)$ with
first line $L_*$. A split chain on a lift $(E,R)$ can be centrally
twisted to have first line $L_*$. Then \eqref{eq:detflag} gives
$R^k\simeq\cO(-\Delta)$, in particular $k\mid b$. Take $M=R^{-1}$.
This chain is precisely the input obtained from the Kostant output.
For the empty list use the torsion invariance just proved. The
transverse calculation and the Kostant coefficient one give the
assertion in all cases.
\end{proof}

\subsection{The zero section and the complete comparison in rank two}

The missing zero-section term can be determined by cuspidality once
all the other terms have been compared. This observation avoids a
generic-rank assumption on the eigensheaves.

\begin{lem}\label{cuspzero}
Let $G$ be a connected reductive group of positive semisimple rank.
On a given degree component of $\Bun_G$, suppose that the cycles of
two canonical eigensheaves for irreducible parameters agree off the
zero section. Then the cycles agree everywhere on that component.
\end{lem}
\begin{proof}
Choose a maximal torus $T$ and represent the degree by a
cocharacter of $T$. Applying this cocharacter to a line bundle of
degree one gives a $T$-bundle inducing a point of the required
component. The torus is a proper Levi because the semisimple rank is
positive. Both stalk Euler functions vanish there by
Lemma~\ref{levizero}, whose proof uses only cuspidality and the
contraction of the parabolic stack.

Pass to a smooth finite-type chart through this point.
By the local index formula \cite[Corollary~3.43]{MS}, a difference
of cycles equal to $a$ times the zero section gives the constant
difference of Euler functions $(-1)^{\dim\mathrm{chart}}a$ on the
chart with its perverse normalisation. The two vanishing Euler characteristics
force $a=0$. The degree component of $\Bun_G$ is smooth and
connected, so this determines the entire zero-section coefficient.
\end{proof}

\begin{thm}\label{sl2full}
For every irreducible $\PGL_2$-local system $\sigma$, including those
with nonzero obstruction in $H^2(C,\mu_2)$, the canonical eigensheaf on
$\Bun_{\SL_2}$ satisfies
\[
 \CCyc(\mathcal F_\sigma)=[\Nilp_{\SL_2}].
\]
Its generic rank is $2^{3p}$. At a general nonzero nilpotent covector
of defect degree $b$ the normalised microstalk has dimension $2^b$.
\end{thm}
\begin{proof}
A nonzero nilpotent field in rank two is generically regular. Apply
Theorem~\ref{regsl} to $\sigma$ and to a neutral irreducible parameter,
then apply Lemma~\ref{cuspzero} and \eqref{eq:neutral}. The coefficient
at the zero section is $2^{h^0(K^2)}$ by
\cite[Remark~6.1.4]{GR1}. The other coefficients are \eqref{eq:regprod}.
\end{proof}

The two numerical multiplicities in rank two agree with Hitchin's
calculation on the Higgs moduli space \cite[Proposition~6]{HC}.
The comparison above also treats projective parameters with nonzero
obstruction on the full bundle stack.

In higher rank one has to treat nonzero fields with several
Jordan blocks. In rank three the extra partition is $(2,1)$.
We will replace the single torus bundle by a collection
of split points indexed by kernel flags.

\section{Cuspidality determines the remaining coefficients}\label{sec:rigidity}

We prove a uniqueness statement for integral cycles. On a smooth chart
take the ordinary stalk Euler function of a constructible complex,
with the smooth dimension shift understood. The statement is additive,
so differences of complexes are allowed. Trivialisations of the half-twist
do not affect the Euler function.

\begin{thm}[Determination by the regular locus]\label{rigidity}
Let $n\ge2$ and let $G=\GL_n$ or $\SL_n/\mu_h$ with $h\mid n$. Suppose that two
constructible complexes on $\Bun_G$ have nilpotent singular support
and that their stalk Euler functions agree on bundles obtained by
extension of structure group from proper Levi subgroups. If their
characteristic cycles agree on $\mathcal U_G$, then they agree on
all of $T^*\Bun_G$. It suffices to impose these assumptions on the
degree under consideration.
\end{thm}

We will use the following consequence.
\begin{thm}[Comparison in type A]\label{allA}
For $G=\SL_n/\mu_h$, $hk=n\ge2$, $H=\SL_n/\mu_k$, and every irreducible
$H$-local system $\sigma$, one has, in every degree,
\[
        \CCyc(\mathcal F_\sigma)=[\Nilp_G].
\]
In particular \eqref{eq:microrank} is independent of the lifting
obstruction on the spectral side at every component of the nilpotent
cone.
\end{thm}

There are two ingredients in Theorem~\ref{rigidity}. First, an invariant
real test function detects the coefficient at a split covector when
only one smooth branch of the \emph{difference} remains. Second,
one must find such covectors even though a split point may belong to
several components of the nilpotent cone. To do this we order the
degrees of the square arrows between successive kernel quotients.
The order is important because these degrees are unbounded on the
stack.

\subsection{Euler functions on Levi bundles}
\begin{lem}\label{levizero}
For a connected complex reductive group the stalk Euler function
of a canonical eigensheaf with irreducible parameter vanishes at
every bundle induced from a proper Levi.
\end{lem}
\begin{proof}
Write $\mathcal F$ for the eigensheaf. Take a parabolic with Levi
$M$ and the diagram
\[
 \Bun_G\xleftarrow{\,u\,}\Bun_P\xrightarrow{\,v\,}\Bun_M,
 \qquad i\colon\Bun_M\longrightarrow\Bun_P,\quad vi=1 .
\]
The section is induced by $M\hookrightarrow P$. Cuspidality
\cite[Lemma~5.4.6 and the proof of Theorem~6.1.3(4), p.~41]{GR1}
gives $v_*u^!\mathcal F=0$. Indeed, by
\cite[Theorem~14.2.2]{GLC3} the spectral transforms of Eisenstein
series for a proper parabolic are supported on systems admitting a
proper parabolic reduction. Their restrictions to the irreducible
locus vanish. Hence they have zero derived Hom into the point
pushforward for $\sigma$. By adjunction the corresponding constant
term vanishes.
Here $v_*$ denotes de Rham direct image. Fix a Levi degree and
restrict to a quasi-compact open in $\Bun_M$. The extension data
over it are bounded, by the filtration of the unipotent radical
with successive vector group quotients. The map $v$ is safe and
$v_{\mathrm{dR},*}=v_\Delta$ \cite[Remark~0.2.9 and \S4.1.6]{DG}.
The calculation is local over these opens and uses no direct image
to a point from the whole of $\Bun_P$. The twists on
$\Bun_P$ are identified by \cite[\S\S8.1.2--8.1.7]{GLC3}.
After this identification the shift and translation in the constant
term are invertible and do not affect vanishing. Use a theta characteristic to trivialise the half-twists globally
on $\Bun_G$ and $\Bun_M$ as in \cite[\S\S1.1.2--1.1.5]{GR1},
using the Levi trivialisation pulled back by $v$ on $\Bun_P$.
A difference of the two trivialisations on $\Bun_P$ tensors by
a rank-one local system and leaves Euler functions unchanged.

Drinfeld and Gaitsgory's contraction result gives $v_*=i^*$ on this
category \cite[Proposition~4.1.5(1) and \S4.1.6]{DG}. Indeed
conjugation by the contracting cocharacter acts by inner automorphisms
on $P$ away from zero, so the monodromicity condition there is automatic,
and $v$ is safe. Consequently $i^*u^!\mathcal F=0$.

For clarity, it is only at the level of Euler functions that we now
replace $u^!$ by ordinary inverse image. Under Riemann--Hilbert,
Verdier duality preserves stalk Euler functions for complex
constructible complexes. One verification uses the local Morse
duality formula \cite[(25), Theorem~3.12 and Example~3.27]{MS}.
The real Morse indices on a complex stratum for opposite functions
have equal parity, and the generic complex normal Morse data have
the same Euler number for opposite generic conormals. Thus the
normal Morse Euler numbers agree and determine the same constructible
function. Equivalently one can use duality of characteristic cycles
and the local index formula. This calculation is local on smooth
charts, whose real relative dimensions are even. From
$u^!=\mathbb D u^*\mathbb D$ it follows that the Euler function of
$i^*u^!\mathcal F$ at a Levi bundle is, up to the convention for
shifts, the Euler function of $\mathcal F$ at its induced bundle.
\end{proof}

\subsection{Testing a virtual cycle at a fixed covector}

\begin{lem}\label{circle}
Let a circle act holomorphically near a fixed point $x$ of a smooth
complex variety $X$. Let $\varphi$ be an invariant complex
constructible integer-valued function vanishing on the fixed locus
near $x$. At a fixed cotangent vector $(x,\xi)$ suppose that its
characteristic cycle is locally an integer $a$ times a single smooth
complex conic Lagrangian through that vector. Then $a=0$.
\end{lem}
\begin{proof}
Use local equivariant holomorphic coordinates centred at $x$, obtained
by averaging a coordinate map with identity differential against the
tangent representation. Use a circle-invariant Hermitian norm and set
\[
 f(v)=\operatorname{Re}\xi(v)+c\|v\|^2 .
\]
We identify the complex cotangent bundle with the real cotangent
bundle by taking real parts. Under this identification the real
characteristic cycle has the same support and the same local
coefficient up to an ambient orientation sign
\cite[Definition~3.34, (47) and Example~3.37]{MS},
\cite[Corollary~0.3 and its proof]{Sch}. Indeed, over a smooth complex stratum of dimension
$s$ in dimension $N$, taking real parts reverses one coordinate in
each of $N-s$ complex conormal directions. Together with the complex
cycle sign $(-1)^s$ this gives the same factor $(-1)^N$ for all strata,
up to the fixed choice of ambient orientation. The comparison extends
by continuity on a smooth branch. We explain the choice of the real quadratic term.
Let $\Lambda$ be the real Lagrangian tangent space at the indicated
point and $U$ its projection to the base tangent space. The vertical
part of $\Lambda$ is $U^\perp$ in the dual space. Modulo that
annihilator the lifts in $\Lambda$ give a symmetric form on $U$.
The Hessian of $f$ restricted to $U$ minus this form is nonsingular
for all sufficiently large real $c$. Thus the graph of $df$ meets
the branch transversely, only at $(x,\xi)$ after shrinking. The
local intersection number with the cycle is $\pm a$.

To apply the index theorem to a signed difference, realise
$\varphi$ locally as the stalk Euler function of a bounded complex.
On a finite adapted stratification take extensions by zero of
constant sheaves with the prescribed absolute multiplicities,
shifting by one for negative values. Additivity identifies the
resulting cycle with the cycle of $\varphi$.

Use the real local index formula of Sch\"urmann
\cite[Theorem~0.1, Remark~0.1 and (6)]{Sch}. For a sufficiently
small closed ball $B$ centred at $x$ and then small $\epsilon>0$,
the intersection number, up to sign, is
\begin{equation}\label{realtest}
 \varphi(x)-\int_{B\cap\{f=-\epsilon\}}\varphi\,d\chi .
\end{equation}
We integrate using compactly supported Euler characteristic on
constructible pieces of the closed local Milnor fibre.
Crucially the isolation hypothesis in that formula concerns the
support of the characteristic cycle of $\varphi$. It does not
require isolation for the singular supports of two complexes
representing a difference.

The integral is zero. The level set and the ball are invariant.
For every prime larger than all absolute nonzero weights on the
coordinate space the cyclic subgroup of that order acts freely
outside the circle-fixed part. On each nonzero level of $\varphi$
the compactly supported Euler characteristic is therefore divisible
by that prime, by additivity and the finite covering formula
for subanalytic sets. It is divisible by every sufficiently large
prime, so it vanishes. The fixed part contributes zero by hypothesis.
This proves the lemma.
\end{proof}

We describe the chart used to apply this lemma. For $G=\GL_n$ take
a presentation of a neighbourhood of $E$ by bundles with a frame
of $H^0(C,E(N))$, for a sufficiently positive twist so that $H^1$
vanishes and evaluation is onto. This is a smooth Quot chart. For
a central quotient use the smooth cover by $\widehat G$ of
Section~\ref{sec:regcentral} and also frame $R$ at one point of $C$.
Locally this is a smooth scheme chart. Indeed the root class is a
finite \'etale choice, and with the root rigidified the determinant
isomorphism requires a nonzero scalar. At a split Higgs bundle
\[
       (E,\Phi)=(E_1,\Phi_1)\oplus(E_2,\Phi_2)
\]
with both ranks positive, use the circle acting on the two spaces
of sections with weights $\rk E_2$ and $-\rk E_1$. It fixes the
framed point under change of frame because the corresponding
automorphism of $E$ has determinant one and acts trivially on $R$.
It fixes the covector since it commutes with the field.
At nearby fixed points the kernel of the evaluation quotient is
invariant. The two weight spaces therefore split the quotient into
subbundles of locally constant ranks, both positive. Such a point
projects to a proper Levi bundle, including in the central quotient,
where one uses the image of the block Levi in $\widehat G$.
The Euler functions pulled back from the stack are invariant,
since the frame changes are over the identity of the stack.
For the smooth chart $X\to\Bun_G$, the pulled-back cotangent stack
is the closed subspace of $T^*X$ annihilating the image of
$T_{X/\Bun_G}\to T_X$, also at points with stabilisers. The
normalised smooth inverse image carries a component to this subspace
with the same local coefficient \cite[Theorem~6.3.2 and its proof]{GR1}. This explains
why the chart tests the stack coefficient.
Thus the difference of the pulled-back Euler functions vanishes
on the fixed locus, as required in Lemma~\ref{circle}.

\subsection{Kernel flags and split representatives}

We first work in the general linear stack, with arbitrary fixed
degree. For a nilpotent pair set
\[
 K_j=\ker\Phi^j,\quad U_j=K_j/K_{j-1},\quad c_j=\rk U_j,
 \qquad 0=K_0\subset\cdots\subset K_s=E,
\]
where $s$ is the largest generic Jordan block length. Here $K$ alone
continues to denote the canonical bundle. Put $U_{s+1}=0$. The maps
$U_{j+1}\to U_jK$ are injective as sheaf maps. The multiplicity of
the length $j$ is $c_j-c_{j+1}$. Call such a length occupied if
this difference is positive. Put
\begin{equation}\label{deflabels}
 d_j=\deg U_j-\deg U_{j+1}+2p c_{j+1}.
\end{equation}
Thus $d_j$ is the degree of the cokernel of
$U_{j+1}K^{-1}\to U_j$. For unoccupied $j$ this is a square
injection and $d_j$ is nonnegative. At occupied lengths there is
no sign restriction. The partition and these integers determine
all kernel degrees recursively. As a check, telescoping gives
\[
 \sum_{j=1}^{s} j d_j
    =\deg E+2p\sum_{j=1}^{s-1}j c_{j+1}.
\]
In particular, realising the labels realises the prescribed total degree.

\begin{lem}\label{flagbranch}
For each nonempty numerical stratum with these data the stack of
pairs with a subbundle flag of the indicated ranks and degrees,
a strictly flag-lowering field and generically injective successive
arrows is smooth and irreducible. Its geometric points have exactly
the prescribed kernel flag. It contains the split pairs described
below.
\end{lem}
\begin{proof}
Build the graded bundles and arrows downwards. Given $U_{j+1}$,
choose a coherent quotient $Q_j$ of rank $c_j-c_{j+1}$ and degree
$d_j$, then an extension
\[
 0\longrightarrow U_{j+1}K^{-1}\longrightarrow U_j
   \longrightarrow Q_j\longrightarrow0
\]
with locally free middle term. The stack of coherent sheaves of
fixed rank and degree on a smooth curve is smooth and irreducible,
as used in \cite[\S2.2]{Bo}. The stack of extensions is locally a
vector bundle stack, since the relative derived Hom has amplitude
$[0,1]$ on the fibres. The locally free condition is open. Thus
the graded data form a smooth irreducible stack.

The lifting argument of Lemma~\ref{lem:regularflags} works with these
block sizes. For completeness, over the function field let $e$
denote the first block superdiagonal of $\Phi$, $\mathfrak p$ the
flag-preserving algebra, and $\mathfrak u$ its strictly lowering
ideal. The centraliser of $e$ preserves its kernel flag and has
dimension $\sum_j c_j^2$ by the Jordan-block calculation
$\dim\Hom_{\CC[t]}(\CC[t]/t^a,\CC[t]/t^b)=\min(a,b)$ after base
extension. As $\dim\mathfrak p-\dim\mathfrak u=\sum_j c_j^2$,
$[e,-]\colon\mathfrak p\to\mathfrak u$ is onto. Taking homogeneous
parts for the flag grading shows that
$[e,-]\colon\mathfrak u\to\mathfrak u^2$ is onto, where the latter
space consists of blocks lowering by at least two steps. The
filtration gives the same surjectivity for $\Phi$ over the function
field. Thus the cokernel sheaf is torsion, and the obstruction group
in degree two of the relative two-term complex vanishes. This gives
smoothness over the graded data. The diagonal deformation in
Lemma~\ref{lem:regularflags} joins each lift to the split graded lift
in its fibre by an $\mathbb A^1$-family. Indeed a block from $U_j$ to
$U_i$ acquires a factor $s^{j-i}$ on transitions and $s^{j-i-1}$
on the field, leaving the successive arrows unchanged. The geometric fibres are consequently
connected, which together with smoothness gives irreducibility.
Over the function field the flag is the kernel flag by injectivity
of the successive compositions. Saturation gives equality on $C$.
\end{proof}

For any two consecutive occupied lengths $b<L$, allowing $b=0$
below the smallest one, call $b<j<L$ a gap. Empty gaps are allowed.
Construct a direct sum of line-bundle strings, one string for each
Jordan block, numbered from the bottom of each string. For every
gap choose a single string of length $L$. In this string put a
divisor of degree $d_j$ at arrow $j$ for every $b<j<L$. Choose
all the divisors reduced and mutually disjoint across the whole
construction. All other arrows have zero divisor. This assignment
to the \emph{shortest available length exceeding $j$} matters below.
The next line up a string is the preceding line tensored with $K$
and twisted down by the corresponding divisor. At occupied $L$
the cokernel in \eqref{deflabels} consists of the top lines of
length $L$ strings, since no other arrow has a defect at that
index. Choose their degrees to have sum $d_L$ and choose the bottom
lines accordingly. This realises all the labels, hence the prescribed
total degree. When the partition has at least two blocks, this gives
a fixed covector of the kind just described.

\subsection{An order on specialisations}

For each gap set
\begin{equation}\label{gapdata}
 D_L=\sum_{b<j<L} d_j,\qquad
 W_L=\sum_{b<j<L}(L-j)d_j .
\end{equation}
Order the pairs $(D_L,W_L)$ lexicographically, reading gaps in
\emph{decreasing} order of $L$, with smaller integers first. This is
a well-order on the resulting tuples, including when some degrees
at occupied lengths are unbounded.
The tuple alone need not distinguish numerical labels. We need
only the following implication for a specialisation to the chosen
split pair, where the placement of the divisors matters.

\begin{lem}\label{triangular}
Suppose that a family over a discrete valuation ring has the split
pair above as special fibre, and the same generic Jordan partition
on both curves. Then either the tuple \eqref{gapdata} of the generic
fibre is strictly earlier, or the kernel degrees all agree and the
kernel flag extends as a subbundle flag.
\end{lem}
\begin{proof}
Use primes for the generic fibre. On the regular surface given by
the curve over the trait take the kernels of the powers of the family
field. They are locally free. Indeed the image is torsion-free, so
the kernel has depth two at closed points by the depth lemma.
The image is flat over the trait, hence the special restriction
$F_j$ of each kernel injects into $E$ and lies in $K_j$. It has the
same rank by the partition assumption. Put
\[
 r_j(x)=\len_x(K_j/F_j),\qquad
 r_j=\sum_xr_j(x)=\deg K_j-\deg K'_j\ge0,\qquad r_0=r_s=0 .
\]
We can work with geometric residue fields, counting geometric lengths.
In a gap the degree formula gives
\begin{equation}\label{gapdiff}
 d'_j-d_j=-2r_j+r_{j-1}+r_{j+1}.
\end{equation}

Proceed from the largest length downwards, assuming $r_L=0$ at the
start of a step. This holds initially since $K_s=E$. Thus $F_L=K_L$.
The inclusion of the relative $L$th kernel has full rank on both
fibres, so this kernel is a subbundle. On it
consider the map $\Phi^{L-1}$ with target the same bundle tensored
with $K^{L-1}$. For a map of vector bundles $f\colon V\to W$ on
a curve the torsion length of its cokernel is
\[
 \tau(f)=\deg W-\deg V+\deg\ker f+\deg\ker f^\vee .
\]
Indeed, if $I$ is the image and $\overline I$ its saturation, then
$\deg I=\deg V-\deg\ker f$ and
$\deg\overline I=\deg W+\deg\ker f^\vee$, since
$(W/\overline I)^\vee=\ker f^\vee$. Subtracting gives the formula.
In a family
of constant generic rank each of the kernel degrees can only increase
on the special fibre, by the same restriction argument. Here the
kernel on each fibre is the $(L-1)$st kernel of the original field.
Thus
\begin{equation}\label{torsjump}
       \tau_{\rm sp}-\tau_{\rm gen}\ \ge\ r_{L-1}.
\end{equation}

At the split point $\tau_{\rm sp}=D_L$. Shorter strings are killed
for $L>1$. Longer strings have no defects among their bottom $L$
terms, by the choice of where to place each divisor. On the strings
of length $L$ the contributions are exactly the specified divisors.
For $L=1$ the map is the identity. In the generic fibre the induced
map from $U'_L$ into $U'_1K^{L-1}$ is a composite of injections.
The first part down to $U'_{b+1}K^{L-b-1}$ consists of square
injections with total determinant degree $D'_L$. Subsequent injections
cannot decrease the torsion length, since the cokernel of the first
part embeds in the cokernel of the composite after the relevant
twists. Enlarging the target from $K'_1$ to $K'_L$ adds a locally
free quotient. Therefore
\[
                 D'_L\le D_L-r_{L-1}.
\]
If the inequality of the two $D$'s is strict, the comparison is
finished. Otherwise $r_{L-1}=0$. For an empty gap this already says
$r_b=0$. For a nonempty gap, summing \eqref{gapdiff} gives
$D'_L-D_L=r_b-r_{b+1}-r_{L-1}+r_L$. Thus $r_b=r_{b+1}$.
Weighting the same differences by $L-j$ gives
\[
 W'_L-W_L=(L-b-1)r_b-(L-b)r_{b+1}+r_L=-r_b .
\]
Once again either the tuple is earlier or $r_b=0$, allowing us to
continue.

If all pairs agree we have $r_j=0$ at every occupied length. To
treat the interior of a gap use the determinant of the square
arrow between the relative kernel quotients. Off the finitely many
points where the special restrictions are unsaturated it is a
section of the line bundle formed from determinants of the relative
kernels, with the appropriate canonical twist. It extends by normality
of the surface. At a point $x$ on the special curve let $e_j(x)$ be
the multiplicity of the chosen divisor at arrow $j$. As in
\eqref{eq:minusculeineq} the determinant line for the $j$th graded
piece changes by order $r_j(x)-r_{j-1}(x)$. Regularity of the section
therefore gives
\[
  2r_j(x)-r_{j-1}(x)-r_{j+1}(x)\le e_j(x).
\]
On a gap the nonnegative integers $r_j(x)$ vanish at the two ends
and $\sum_{b<j<L}e_j(x)\le1$. A positive maximum would require a
contribution at both ends of a maximal plateau, or at least two at
a singleton. Hence all $r_j(x)$ vanish. The relative kernels are
then subbundles by the fibre criterion, proving the lemma.
\end{proof}
\begin{ex}
Consider strings of lengths $5,2,1$. The top gap has two unoccupied
indices, $3,4$. In the numerical comparison take
$r_2=r_3=1$, $r_4=r_5=0$. Then $d'_3=d_3-1$ and $d'_4=d_4+1$,
so the first sum $D_5$ cannot distinguish the labels, whereas
$W'_5=W_5-1$. This example concerns the inequalities and does not
require existence of a degeneration with these data. It explains
the use of the second sum even when all specified defects are simple.
\end{ex}

\subsection{Isolation of the branch and proof of the comparison}

\begin{proof}[Proof of Theorem~\ref{rigidity}]
Consider the difference of the two cycles. For the central quotient
pull it back smoothly to $\Bun_{\widehat G}$, working in a fixed
degree of $R$ as in Section~\ref{sec:regcentral}. Indeed, the class
of $\deg R$ modulo $h$ is independent of the lift and locally
constant on the base by smooth surjectivity. Tensoring by $T$
replaces $R$ by $RT^h$, so any degree in this class is possible.
The pulled-back nilpotent cone is the determinant-root cover of the general linear
nilpotent cone, and the Euler functions have the fixed-set property
proved above. We use the same argument with the identity cover in
the general linear case.

If the difference is nonzero, choose among its nonzero components
a maximal generic partition in dominance order, and among these
for that partition one with least tuple \eqref{gapdata}. This choice
is possible without a boundedness hypothesis. The partition has at
least two blocks by the regular-locus assumption. On a dense open
the kernel ranks and degrees are constant, by flattening the
cokernels of the powers of the universal field. Use this numerical
label for the split construction.

We justify that the chosen component can be tested at a lift of the
split point. On the general linear stack the flagged stratum of
Lemma~\ref{flagbranch} has irreducible closure and contains the
general points of any component with that label in its image.
The flag in a family exists on the constant-rank and constant-degree
flattening stratum by taking the kernels. In particular the closure
of the image is the entire component whenever the label occurs
generically on a component. On the determinant-root cover, each
connected component of the flagged stratum maps onto the general
linear one. In fact taking the class of the root gives a finite
\'etale cover of root classes. The stack of roots over it is a
$\mu_k$-gerbe, inducing a homeomorphism on underlying spaces.
The source is smooth, so each connected component is irreducible.
Each component of the finite \'etale cover is open and closed and
surjects onto the connected base. Choose the component containing the generic flagged lift.
The closure of its image is the chosen component by maximality of
irreducible components. It therefore contains a lift of our split
point.

Work in a smooth finite-type chart through this lift. Any other
branch with nonzero coefficient through the point must have a
generic partition dominating the chosen one, since ranks of powers
can only drop in specialisation. It must have the same partition
by maximality. Realise the specialisation from its dense numerical
stratum by a trait, after field extension if needed \cite[Tag~054F]{Stacks}. By
Lemma~\ref{triangular} and minimality of the tuple it has the same
kernel degrees and no loss of saturation.

Here is the local scheme argument showing that only one smooth
reduced branch with that label can occur. Let $X$ be the smooth bundle
chart above. Work over the pullback of the nilpotent cone in
$T^*X$, where the universal pair is defined. In the full relative flag
Quot scheme take the reduced closure of the locus of subbundle
flags of the chosen ranks and degrees for which the field strictly
lowers the flag and the successive arrows are generically injective.
The lowering condition is closed on the subbundle locus, and generic
injectivity on each curve is open. Thus the incidence is open in
its closure. The projection of the closure is proper. Every point over the
chosen split point is reached by a trait from the incidence. The
generic flag on the trait is the kernel flag. The relative kernels
are flat subsheaves with flat quotients over the trait, so uniqueness
in the Quot scheme identifies the limiting flag with their special
restrictions. Lemma~\ref{triangular} for equal labels makes this the
unique saturated kernel flag. In a neighbourhood over the chart
the boundary of the incidence is therefore absent by properness.
On the incidence the projection is universally injective and
unramified. The flag is unique over any algebraically closed field by
the kernel description. A vertical tangent vector in step $j$
is a section of $\mathcal H\!om(F_j,E/F_j)$ killed by the map
induced by $\Phi^j:E/F_j\to EK^j$. This map is injective as a
sheaf by generic injectivity and torsion-freeness, so the tangent
vector vanishes.
A proper universally injective unramified morphism is a closed
immersion \cite[Tag~04XV]{Stacks}. Its source is smooth by Lemma~\ref{flagbranch} and smooth
base change. Thus all branches with the specified generic label
through the point belong to one smooth germ. Indeed the image
germ lies in the nilpotent cone, which is Lagrangian on the chart.
Since it contains a branch of dimension $\dim X$, it has that
dimension and agrees with the branch. Other nonzero branches
can be excluded by shrinking, since the cycle is locally finite.

On the chart the difference of cycles is consequently a nonzero
multiple of that smooth Lagrangian near the split covector. The
circle constructed after Lemma~\ref{circle} fixes the covector
and the difference of Euler functions vanishes on the fixed set.
Lemma~\ref{circle} gives a contradiction. This proves the theorem.
\end{proof}

\begin{proof}[Proof of Theorem~\ref{allA}]
Compare $\mathcal F_\sigma$ with the canonical eigensheaf for a
neutral irreducible parameter, whose existence and cycle were
recalled in Section~\ref{sec:gcd}. Both have nilpotent singular support.
The regular coefficients agree by Theorem~\ref{regcentral}. Both
Euler functions vanish on bundles from proper Levis by
Lemma~\ref{levizero}. Apply Theorem~\ref{rigidity} and
\eqref{eq:neutral}, then \eqref{eq:microrank}.
\end{proof}

\begin{cor}\label{euleruniqueness}
For the groups of Theorem~\ref{rigidity}, all canonical eigensheaves
for irreducible parameters have the same stalk Euler function on each
degree component. This function is determined by the full-flag
numbers \eqref{eq:regprod}, nilpotent singular support and its
vanishing on bundles induced from proper Levis.
\end{cor}
\begin{proof}
Apply the theorem and the inversion of characteristic cycles on
constructible functions \cite[Corollary~3.43]{MS} on each smooth chart.
\end{proof}

The result concerns the whole canonical eigensheaf. When the parameter
has extra automorphisms, \cite[Theorem~6.1.3(4)]{GR1} decomposes
this object into simple summands with representation-theoretic
multiplicities. The comparison does not separate their individual
cycles. The proof also gives a procedure for computing individual
multiplicities when the geometry of the bundle projections is known.

\subsection{A finite recursion for the other multiplicities}\label{sec:recursion}

There is a numerical version of the uniqueness argument. It replaces
unknown scheme lengths by local Euler obstructions of \emph{reduced}
subvarieties in a bundle chart. We give the construction for $\GL_n$.
The smooth determinant comparison of Section~\ref{sec:regcentral}
then gives the coefficients on all the central forms considered here.

\begin{cor}\label{recur}
Starting with \eqref{eq:regprod}, the multiplicity on any specified
component can be expressed by finitely many Euler integrals of local
Euler obstruction functions. The calculation only uses the reduced
nilpotent cone, kernel flags and the projection to the bundle stack.
\end{cor}
\begin{proof}
The initial components are those with one Jordan block at the generic
point. Otherwise take the split test point for the chosen component
$Z$ as above. Use the finite-type framed
chart $X$ above with its circle action and test covector $(x,\xi)$. The argument with equal labels in the proof
of Theorem~\ref{rigidity} gives a single smooth branch $\Lambda_0$
for the chosen label at this covector, even before subtracting cycles.
List the irreducible Lagrangians $\Lambda_i$ in the chart cycle,
writing $m_i$ for their coefficients, with $m_0=m_Z$. Each is the
closure of the conormal to a smooth dense open of its reduced base
projection closure $Y_i$. Indeed conicity and the Lagrangian condition
make the tautological form vanish on the smooth part. Generic smoothness
of the projection onto its image then gives the conormal description
by dimension. Put
\[
 e_i=(-1)^{\dim Y_i}\operatorname{Eu}_{Y_i},
\]
extended by zero outside $Y_i$. Thus $\CCyc(e_i)=[\Lambda_i]$
by \cite[Corollary~3.43 and (59)]{MS}. If a projection has several local branches,
use its full obstruction function on this chart.

Choose $f$ as in Lemma~\ref{circle}, using the tangent of
$\Lambda_0$ at the test covector. Define a linear functional by
\[
 J_f(e)=e(x)-\int_{\{\|v\|\le\eta,\ f(v)=-\epsilon\}}e\,d\chi,
 \qquad 0<\epsilon\ll\eta\ll1 .
\]
Use common sufficiently small radii for the finite list, possible
by subanalytic triviality. Sch\"urmann's formula gives
$J_f(e_0)=\pm1$ and $J_f(e_i)=0$ if $\Lambda_i$ misses $(x,\xi)$.
The earlier branches through the point need not have isolated
intersections with the graph. We use the Euler integral itself
for them, without asserting a transverse intersection.

We can determine the diagonal sign. Let $U\subset T_xX$ be the
image of $T_{(x,\xi)}\Lambda_0$ under projection. Then
\[
                J_f(e_0)=(-1)^{\dim_{\CC}U}.
\]
Indeed $\xi$ annihilates $U$ by vanishing of the tautological form.
In the linear coordinates of Lemma~\ref{circle}, scale the symmetric
form describing the tangent Lagrangian over $U$ to zero. This gives
a path of complex Lagrangian planes, since the real description
uses the real part of a complex symmetric bilinear form. For $c$
sufficiently large, the graph of the Hessian remains transverse
throughout, so the local intersection sign is unchanged.
The final plane is tangent to the conormal of the linear space
$U$ at $(x,\xi)$. Its signed obstruction function is
$(-1)^{\dim_{\CC}U}\mathbf 1_U$. The restriction
$f|_U=c\|v\|^2$ has empty negative fibre. Applying the real index
formula with the same orientations proves the sign assertion.

Moreover each $\Lambda_i$ is invariant. The circle acts through
the connected group of frame changes, which preserves the cone
and hence each member of its finite set of components. Thus $Y_i$
and $e_i$ are also invariant. The finite cyclic subgroup argument
in Lemma~\ref{circle}, applied separately to the nonfixed part of
each integral, allows us to integrate over the fixed locus alone.
Only bundles split by the two weight spaces enter these integrals.

The Euler function $\sum_i m_i e_i$ of a canonical eigensheaf is
invariant and vanishes on the local fixed set. This uses the known
general linear identity \cite[Theorem~6.1.3(5)]{GR1} and
Lemma~\ref{levizero}. As in \eqref{realtest}, the functional vanishes
on this sum. Therefore
\begin{equation}\label{recformula}
 m_Z=-\frac{1}{J_f(e_0)}
       \sum_{\substack{i\ne0\\(x,\xi)\in\Lambda_i}}m_i J_f(e_i).
\end{equation}
Every term on the right has strictly dominating partition or the same
partition with strictly earlier gap tuple, by Lemma~\ref{triangular}
and the unique-branch argument. Repeating the process gives a
finitely branching tree with no infinite path, since there are
finitely many partitions and each tuple order is well-founded.
Such a tree is finite. This proves the assertion.
\end{proof}

Formula~\eqref{recformula} is a topological reduction. Evaluating its
obstruction functions can still be difficult. For the constant
subregular family the direct local calculation that follows avoids
these integrals and retains information on the Artinian ring that
is lost upon taking a characteristic cycle.

\begin{ex}[Recovering the zero section from two local branches]\label{ex:twobranches}
Take $g=n=2$ and $G=\GL_2$ in degree zero. Let $E=A\oplus B$,
where $A,B$ are general degree-zero lines. In particular $A\ne B$.
Choose a smooth framed chart of dimension $N$ in the semistable
bundle locus and a lift $x$ of $E$. We calculate the zero-section
multiplicity $m_0$ without using the generic-rank formula.

A nonzero nilpotent field on a nearby bundle $E'$ has saturated
kernel $L$ and induces a nonzero arrow $E'/L\to LK$. Its defect
degree is $b=2+2\deg L$. Hence $b=0$ or $2$ by semistability.
To exclude $b=0$, observe that this case requires
$L^2=\det(E')K^{-1}$. At $E$ none of the roots admits a nonzero
map to $E$. Indeed $AL^{-1}$ and $BL^{-1}$ have degree one,
and their squares are $AB^{-1}K$ and $BA^{-1}K$. For general
$AB^{-1}$ both squares avoid the image of the theta divisor
under the finite squaring map
$\Pic^1(C)\to\Pic^2(C)$. This excludes sections of either line.
The exclusion persists nearby by semicontinuity on the finite
\'etale cover parametrising the classes of the roots. Thus even
a limit from the defect-free locus cannot contribute here.

For $b=2$ consider the relative Quot scheme of rank-one,
degree-zero quotients. It is proper, and all its quotients are
locally free. Indeed torsion of positive length would give a
line quotient of negative degree after removing torsion,
contradicting semistability. The fibre at $x$ consists of the
two choices of kernel $A$ and $B$, since a nonzero map between
degree-zero lines is an isomorphism. At the flag with kernel $A$
the relative tangent and the cokernel of the tangent map to the
chart are, respectively,
\[
 H^0(A^{-1}B)=0,\qquad H^1(A^{-1}B)\simeq\CC.
\]
These follow from the exact sequence of the endomorphisms
preserving $A$ inside $\mathcal{E}\!nd(E)$ with quotient $A^{-1}B$,
and Riemann--Roch. The source is smooth because deformations
of a filtered bundle on a curve have no degree-two obstruction.
The reversed ordering has the same properties. Consequently the
two germs map isomorphically onto smooth analytic hypersurface
germs, with independent normal directions given by the two
off-diagonal summands of $H^1(\mathcal{E}\!nd(E))$. Properness
excludes further germs. After shrinking, kernel and quotient
remain nonisomorphic on both germs.

By Serre duality the conormals at $x$ consist of fields induced
by $B\to AK$ and $A\to BK$, respectively. The same description
with the variable kernel and quotient holds along each germ.
It accounts for every nonzero nilpotent field nearby. Each
conormal therefore has coefficient $\binom21^2=4$ by
\eqref{eq:regprod}, irrespective of whether the two branches
belong to the same global component. Evaluating the inverse
characteristic-cycle formula at $x$ now uses the value one of
the Euler obstruction on each smooth germ. The Euler function
vanishes at this split bundle by Lemma~\ref{levizero}, whence
\[
       0=(-1)^N m_0+2(-1)^{N-1}4 .
\]
Thus $m_0=8$, in agreement with $2^{3(g-1)}$. This computation
only uses a general split point and makes no smoothness assertion
at coincident summands or on the excluded theta loci.
\end{ex}

\subsection{Congruences for the full characteristic cycle}\label{sec:adicrigidity}

The diagonal coefficient $\pm1$ in \eqref{recformula} allows
reconstruction modulo any prime power. Work on one degree component, and let $A$ be an integral
linear combination of characteristic cycles of constructible
complexes with nilpotent singular support as in Theorem~\ref{rigidity}. Denote the
same combination of their stalk Euler functions by $\varphi_A$, using
the smooth chart convention there. Write $A_{\rm reg}$ for its
restriction to $\mathcal U_G$. For an integral cycle or an
integer-valued function let $v_\ell$ be the minimum valuation of its
coefficients or values, with minimum $+\infty$ for zero.

\begin{prop}\label{prop:precision}
For every prime $\ell$,
\[
 v_\ell(A)=\min\left\{v_\ell(A_{\rm reg}),
      \ v_\ell(\varphi_A|_{\rm Levi})\right\},
\]
where the second entry uses all bundles induced from proper Levis.
In particular, on the subgroup with vanishing Levi Euler functions,
restriction to $\mathcal U_G$ preserves the $\ell$-adic distance and
is injective after completion. Every individual coefficient modulo
$\ell^b$ can be recovered from finitely many regular coefficients
modulo $\ell^b$ on this subgroup.
\end{prop}
\begin{proof}
The integral inversion formula \cite[(60)]{MS} shows that
divisibility of every coefficient of $A$ by $\ell^b$ implies
divisibility of every stalk Euler value by $\ell^b$. Restriction
preserves divisibility as well. This proves the inequality $\le$.
Conversely, assume both data are divisible by $\ell^b$. If a
coefficient fails this test, choose its partition and gap tuple as
in the proof of Theorem~\ref{rigidity}, now among coefficients
nonzero modulo $\ell^b$. Use the same split point and the functional
$J_f$ of Corollary~\ref{recur}. Its value on $\varphi_A$ is divisible
by $\ell^b$, since the integral localises to the fixed set. Branches
missing the covector contribute zero. Every other incident branch
except the chosen one contributes a multiple of $\ell^b$ by the
ordering and isolation argument. The chosen branch has diagonal entry $\pm1$.
This contradicts our choice. All these tests apply on the framed
chart of the determinant-root cover as well. For zero Levi data
the same finite recursion gives the final assertion. The completion uses
the distance induced by the ambient coefficients.
\end{proof}

Here and below reduction concerns integral cycles of complex sheaves.
We make no assumption about the existence of lattices in the
eigensheaves. For general linear bundles there is a particularly
short list of initial data when the rank is a prime power.

\begin{cor}\label{cor:primeinitial}
Let $n=\ell^a$, $a\ge1$, and $R=[d]_n$ be the least nonnegative
residue of $d$. Put $b=\min(a,v_\ell(d))$ and divide the canonical
cycle in degree $d$ by $\ell^{a-b}$. At precision $\ell^u$,
$u\ge1$, the recursion for this normalised cycle needs only flags
with at most $u$ defects if $R\ne0$, and at most $u-1$ if $R=0$.
Modulo $\ell$ just one full-flag label remains. For $R=0$ it is the
empty label, of coefficient one. Otherwise it is one defect at
index $R$, with coefficient
\[
       (-1)^{R-1}(R/\ell^b)^{-1}\quad\text{in }\mathbb F_\ell .
\]
\end{cor}
\begin{proof}
Divisibility follows from \eqref{eq:gcdgl}. The recursion is integral
and homogeneous, hence still holds after division. At index $i$ the
cost in valuation is $a-v_\ell(i)\ge1$ by the binomial calculation
in Section~\ref{sec:gcd}. If $R\ne0$, at least one index has
$v_\ell(i)\le b$ since their sum is $d$ modulo $n$. It pays the
entire normalising exponent. Each remaining defect costs at least
one. For the surviving single defect reduce
$\binom{n-1}{R-1}$ using $(1+z)^n=1+z^n$ over $\mathbb F_\ell$.
The congruence on the sum follows from \eqref{eq:detflag}.
\end{proof}

For fixed rank, degree and precision this gives a finite list of
regular inputs on the whole bundle stack. It leaves the local Euler
integrals in the recursion to be evaluated. When $n$ has another
prime factor, $i=\ell^{v_\ell(n)}<n$ has valuation cost zero.
Adding $n$ such defects repeatedly preserves degree residue and
valuation, so the same finiteness of the regular inputs fails.

\section{Constant subregular components}\label{sec:flag}

Let $n\geq3$ and $m=n-1$. We use the zero fibre on the stack of rank-$n$
bundles of degree $d$, with no restriction on $d$. We say that a pair
has \emph{constant subregular type} if its Higgs field has Jordan blocks
$(m,1)$ at every point of $C$. In particular, the images and kernels of
all its powers are subbundles, with the appropriate twists.
In families we impose the ranks of these powers scheme-theoretically
by the determinantal rank strata. Their images and kernels are then
locally direct summands and commute with base change. For such a
pair put
\[
 U=(\im\Phi^{m-1})K^{1-m},\quad
 V=\ker\Phi,\quad W=V/U,\quad L=E/\ker\Phi^{m-1}.
\]
The power $\Phi^{m-1}$ identifies $L$ with $UK^{m-1}$. The intersection
of $V$ with $(\im\Phi)K^{-1}$ is $U$. There are two canonical extensions
\begin{equation}\label{extensions}
 \begin{gathered}
 0\longrightarrow U\longrightarrow V\longrightarrow W\longrightarrow0,\\
 0\longrightarrow W\longrightarrow E/((\im\Phi)K^{-1})
   \longrightarrow L\longrightarrow0 .
 \end{gathered}
\end{equation}
Write $\beta,\alpha$ for their respective classes and set
\begin{equation}\label{AB}
 A=KWU^{-1},\qquad B=KLW^{-1},\qquad AB=K^n,\qquad
 \nu=\deg B .
\end{equation}
Serre duality identifies $\beta\in H^1(KA^{-1})$ and
$\alpha\in H^1(KB^{-1})$ with linear functionals on $H^0(A)$
and $H^0(B)$, respectively.

The line factors of the long chain, read from the kernel upwards, are
$U,UK,\ldots,UK^{m-1}$. There is also the factor $W$. Thus
$d=m\deg U+m(m-1)p+\deg W$. With $\mu=d/n$ and $\delta=\nu/n$ we obtain
\begin{equation}\label{degreesUW}
 \deg U=\mu-mp+\delta,\qquad
 \deg W=\mu+m(p-\delta),\qquad
 \deg W-\deg U=2mp-\nu .
\end{equation}
In particular $\nu\equiv-d\pmod n$. Transposition of the field on
$E\dual$ preserves the characteristic polynomial and exchanges the
roles of $U,L$ after taking duals. It exchanges $A,B$ and sends
$(d,\nu)$ to $(-d,2np-\nu)$. We may therefore compute with $\nu\le np$,
using $d$ for the degree in this orientation.

\subsection{The stratum and its extension data}

\begin{prop}\label{dense}
For each integer $\nu\equiv-d\pmod n$ the constant subregular pairs
of that label form a smooth irreducible stratum of stack dimension
$n^2p$. Its closure is a component $Z_\nu$ of the global nilpotent cone,
and these are all the components whose general pair has constant
subregular type. At the general point the lines $U,W$ are general in
their Picard varieties, and the two extension classes in
\eqref{extensions} may be taken independently general before division
by scalar changes of frames.
\end{prop}

\begin{proof}
Use the description of the nilpotent stack of coherent sheaves in
\cite[\S2.1, Proposition~2.4 and Corollary~2.5]{Bo}, restricted to the
open of vector bundles. In its notation the filtration is given by
$F_i=(\im\Phi^i)K^{-i}$. The successive quotients $F_i/F_{i+1}$,
after twisting by $K^i$, form a chain of epimorphisms. Its first term
is the middle term of the second sequence in \eqref{extensions}.
The next $m-1$ nonzero terms are all $L$, and all maps between these
lines are isomorphisms. Thus the numerical kernels defining Bozec's
Jordan type are $[W]$ in position one, $[L]$ in position $m$, and zero
elsewhere. Conversely, in that stratum the open where these two
kernels are line bundles gives exactly the constant type under
consideration. Indeed then the successive quotients are locally free,
and all the ranks are preserved on passage to fibres. This open is
nonempty for every label, as witnessed by the direct sum of the long
chain and $W$ with zero field on $W$. Bozec's result gives the
component and dimension assertions.

For the assertion about general data, fix the lines $U,W$ and identify
the long-chain factors with the stated twists. Locally the field is the
standard shift on the chain, with zero on the complementary vector.
Relative to such a splitting the group of changes of frame commuting
with the field and inducing the identity on $U,W$ has the form
\[
 \begin{pmatrix}
  1+\sum_{j=1}^{m-1} t_j\Phi^j&b_0\\
  a_0&1
 \end{pmatrix},\qquad
 t_j\in K^{-j},\quad b_0\in UW^{-1},\quad a_0\in WL^{-1}.
\]
Here $b_0$ maps into the bottom line and $a_0$ factors through the top
line. Projection to $(b_0,a_0)$ is an epimorphism onto the additive
group of $UW^{-1}\oplus WL^{-1}$. The kernel is central and identified
by the finite logarithm with $\bigoplus_{j=1}^{m-1}K^{-j}$.
The projected gluing classes are precisely $(\beta,\alpha)$.
They lift freely in the sense of existence, since the obstruction lies
in second cohomology of the central kernel on a curve. Equivalently one
can choose representatives on a two-affine cover, lift their common
transition to the indicated matrices and glue. Varying $U,W$ as well
gives dominance over the two independent extension spaces wherever
their dimensions are constant. This proves the generality assertion.
\end{proof}

In the orientation $\nu\le np$, put $k=\nu-p$,
$\lambda=\max(0,-k)$, $N=(2n-1)p$, and $T=2mp-1$. Each of $A,B$
is general in its Picard variety subject to $AB=K^n$. Since
$\deg A=2np-\nu\ge np$, Riemann--Roch gives
\begin{equation}\label{rr}
 h^0(A)=N-\nu,\qquad h^1(A)=0,\qquad
 h^0(B)=\max(k,0),\qquad h^1(B)=\lambda .
\end{equation}
In particular $\beta\ne0$ for general data. For $k>0$ we also have
$\alpha\ne0$, and $r=h^0(A)-1$, $s=k-1$ satisfy $1+r+s=T$.

\subsection{Stability}

\begin{prop}\label{stabconstant}
The general pair of $Z_\nu$ is stable precisely for $0<\nu<2np$.
At $\nu=0,2np$ it is strictly semistable, and outside this closed
interval it is unstable. For $0<\nu<np$ the stable locus also contains
the pair formed by the first extension in \eqref{extensions} for
general $\beta$ and the split upper lines $UK,\ldots,UK^{m-1}$, with
the usual shift into $U\subset V$.
\end{prop}

\begin{proof}
By duality take $\nu\le np$. The invariant plane $V$ has degree
$2\mu-(m-1)\delta$, giving the obstruction at $\nu\le0$.
Suppose now $0\le\delta\le p$. Every invariant line lies in $V$.
The line $U$ has degree strictly below $\mu$. A line of degree at least
$\mu$ projecting nontrivially to $W$ lifts $W(-D)$ for an effective
divisor $D$ of degree $j\le m(p-\delta)$. This forces $\beta$ into
\[
 \ker\big(H^1(UW^{-1})\longrightarrow H^1(UW^{-1}(D))\big),
\]
of dimension at most $j$. Varying $D$ gives dimension at most $2j$,
strictly less than $h^0(A)$ since
$N-\nu-2m(p-\delta)=p+(n-2)\delta>0$.

Let $F$ be a saturated invariant subbundle of rank $2\le a\le m$.
It lies in $\ker\Phi^a$ and contains
$J_{a-1}=(\im\Phi^{m-a+1})K^{-(m-a+1)}$.
Indeed over the function field its intersection with a long Jordan
summand has dimension at least $a-1$ and is invariant, hence contains
the bottom $a-1$ vectors. Saturation extends the inclusion over $C$.
The quotient $\ker\Phi^a/J_{a-1}$ is an extension of $UK^{a-1}$
by $W$, as seen by applying $\Phi^{a-1}$. The line $F/J_{a-1}$
either lies in $W$ or maps nontrivially to $UK^{a-1}$. Adding the
degrees of the bottom $a-1$ factors in \eqref{degreesUW} gives,
respectively,
\[
 \deg F-a\mu\le
 \begin{cases}
 -(m-a+1)\big(\delta+(a-2)p\big),\\
 a\big(\delta-(m-a+1)p\big).
 \end{cases}
\]
These bounds are nonpositive and both are strict for $0<\delta<p$.
At $\delta=p$ the only possible equality is in the second case for
$a=m$. It would split the second sequence of \eqref{extensions},
excluded by $\alpha\ne0$. For $0<\delta<p$ no condition on the
remaining extension data was used, which proves the assertion about
the split upper lines.
Since stability is open, the general-point test decides whether
the irreducible component meets the stable locus.
\end{proof}

\section{A smooth ambient space and the normal directions}\label{sec:jets}

\subsection{Framing and the equations of the fibre}
Fix a general point of $Z_\nu$ of constant subregular type, oriented so
that $\nu\le np$. We construct a smooth ambient space also when the
Higgs pair has nonscalar automorphisms. Choose a reduced effective
divisor $D_*$ of sufficiently large degree that
$H^0(\mathcal{E}\!nd(E)(-D_*))=0$. This is possible by twisting a fixed
bundle by successively more negative divisors and holds on an open
neighbourhood by semicontinuity. Put $r_*=n^2\deg D_*$.

The space of frames along $D_*$ is a smooth cover of the bundle stack
of relative dimension $r_*$. On the chosen open it is an algebraic
space, since an automorphism inducing the identity along $D_*$ differs
from the identity by a section of $\mathcal{E}\!nd(E)(-D_*)$. Work on an
\'etale scheme chart $X$ of this space. It is smooth of dimension
$n^2p+r_*$, either by the deformation complex of a framed bundle or by
the vanishing of $H^2$ on $C$ and Riemann--Roch for
$\mathcal{E}\!nd(E)(-D_*)$. Denote the universal bundle by $\mathcal E$ and
the projection from $C\times X$ by $\pi_X$. Take the total space of
\[
 (\pi_X)_*\big(\mathcal{E}\!nd(\mathcal E)\otimes K(D_*)\big).
\]
This is a vector bundle of rank $n^2p+r_*$ by Serre duality, base
change and the vanishing used to choose $D_*$. Its total space is
smooth of dimension $2(n^2p+r_*)$.

In this space the ordinary Higgs fields are cut out scheme-theoretically
by vanishing of the residues. The framing makes these $r_*$ scalar
equations, with the sum of the traces identically zero by the residue
theorem. Retain $r_*-1$ equations by omitting one diagonal entry.
Write the characteristic polynomial of an ordinary field as
$t^n+\sum_{i=1}^n h_i t^{n-i}$ and put $H=(h_1,\ldots,h_m)$.
For each $i$ choose $h^0(K^i)$ distinct points off $D_*$ at which
evaluation identifies $H^0(K^i)$ with the sum of the corresponding
fibres. Such points can be chosen successively, at each step decreasing
the dimension of the remaining space by one. Evaluating the characteristic
coefficient of the ambient meromorphic field at these points and using
the inverse linear isomorphism gives a lift of $h_i$ to the ambient
space. We use the same notation for the lift. The last coefficient
has $N$ coordinates, and all its differentials vanish at the central
pair because the field has rank $n-2$ everywhere.

The residue equations and the lifted characteristic coefficients give
$r_*-1+(n^2p+1)=n^2p+r_*$ equations for a smooth chart of the
scheme-theoretic nilpotent fibre. Here smoothness of the chart morphism
is relative to the stack. Its source may be nonreduced. Write $x$ for
a general framed point of the component, away from other components
and smooth on the reduction. By Proposition~\ref{dense} the reduced
component in the chart has dimension $n^2p+r_*$. In particular the
equations form a local complete intersection there.

\begin{lem}\label{slice}
At a general such $x$ the intersection of the fibre with a smooth
complementary slice transverse to the reduced component has the generic
length and generic local Hilbert series of the component. One may
first eliminate any independent linear parts of the fibre equations.
\end{lem}
\begin{proof}
The generic ranks of the successive quotients of the nilradical
filtration are unchanged on smooth charts. In fact smooth pullback
of the reduction is reduced, and flatness identifies the pulled-back
filtration and its quotients. Work on the open of the chart where the
reduction is smooth with one component. Write $\mathcal P$ for the
nilradical there. Shrink the open so that all the finitely many nonzero
$\mathcal P^i/\mathcal P^{i+1}$ are locally free over the reduction.

In the completed local ring of the fibre at $x$, the equations of the
slice generate a power series subring mapping isomorphically to the
completed reduction, by transversality. The extended nilradical is the
nilradical of the completion, since the quotient is regular. Its
successive quotients are free over the power series subring with their
generic ranks. Induction up the finite filtration makes every filtered
piece free over the subring. Quotienting by the slice parameters
therefore preserves the filtration exact sequences, and the image of
the nilradical is the maximal ideal of the slice algebra. Its graded
dimensions, and hence its length, are the asserted ones. Equations
with independent linear parts can be used as ambient coordinates
vanishing on the fibre, giving the last assertion.
\end{proof}

\subsection{The tangent complex}
Write $\cZ,\cQ$ for the kernel and cokernel sheaves of
\[
 \mathcal{E}\!nd(E)\xrightarrow{[\Phi,-]}\mathcal{E}\!nd(E)K .
\]
These are vector bundles because the orbit type is constant. The
centraliser $\cZ$ has rank $m+3=n+2$. Locally its long diagonal block
is a polynomial of degree less than $m$ in the shift, its short
diagonal block is scalar, and its two off-diagonal blocks are as in
the proof of Proposition~\ref{dense}. The coefficients of the two
diagonal scalars are intrinsic. In their common kernel the off-diagonal
entries give the quotient $UW^{-1}\oplus WL^{-1}$, with kernel the
strictly positive powers of the shift. Consequently
\[
 \deg\cZ=-m(m-1)p-2(m-1)p=-(n+1)(n-2)p,\qquad
 \chi(\cZ)=-n^2p .
\]

The space of first-order unframed deformations up to infinitesimal
isomorphism is the first hypercohomology of this two-term complex.
Indeed the changes of bundle transitions are a \v{C}ech $1$-cocycle
in $\mathcal{E}\!nd(E)$ and the differences of the local changes of
field are its commutators with $\Phi$. Changes of local frames give
the coboundaries. The local-to-global sequence on the curve gives
\begin{equation}\label{tangent}
 0\longrightarrow H^1(\cZ)\longrightarrow
 \mathbb H^1\big(\mathcal{E}\!nd(E)\to\mathcal{E}\!nd(E)K\big)
 \longrightarrow H^0(\cQ)\longrightarrow0 .
\end{equation}
Forgetting the framing on first-order deformations is surjective.
Its kernel has dimension $r_*-h^0(\cZ)$, since changes of framing
are taken modulo infinitesimal automorphisms and the latter inject
upon restriction to $D_*$. Thus the kernel of the map from the tangent
space of the framed ordinary Higgs locus to $H^0(\cQ)$ has dimension
$r_*-\chi(\cZ)=n^2p+r_*$. Variations in the constant stratum lie in
this kernel, as the field keeps its local Jordan frame. To see this
in families one uses the image subbundles of the powers of the field
on the smooth reduced stratum and lifts generators of $L,W$ locally.
Dimension gives equality with the tangent space of the reduced
component. It follows that $H^0(\cQ)$ is the normal quotient in the
tangent space of the framed ordinary Higgs locus, even when that locus
is singular.

The differentials of $H$ give an exact sequence of sheaves
\begin{equation}\label{twoexact}
 0\longrightarrow\cR\longrightarrow\cQ
   \longrightarrow\bigoplus_{i=1}^m K^i\longrightarrow0,
 \qquad
 0\longrightarrow K\longrightarrow\cR\longrightarrow
 A\oplus B\longrightarrow0 .
\end{equation}
For the first surjection one may vary the coefficients of the
degree-$m$ companion polynomial of the long block, leaving the extra
line unchanged. The characteristic polynomial then varies by $t$
times the change of the companion polynomial. For the second sequence
use the companion frame in Section~\ref{sec:normal}. With $H=0$ the
three linear entries $a,b,z_{\rm loc}$ there give all variations modulo
commutators. Indeed frame normalisation puts every variation into this
form, and the kernel has rank $n+2-m=3$. The entries $a,b$ transform
as sections of $A,B$ and the remaining transition is \eqref{zglue}.
Hence the connecting map to $H^1(K)\simeq\CC$ is
$(a,b)\mapsto\pair{\alpha}{b}-\pair{\beta}{a}$ up to a common sign.
It is surjective because $\beta\ne0$.

\subsection{The partially eliminated equations}
The normal quotient of the kernel of the differentials of the residue
and $H$ equations by the tangent space of the reduced component is
$S=H^0(\cR)$, with
\begin{equation}\label{S}
 0\longrightarrow H^0(K)\longrightarrow S\longrightarrow
 \big\{(a,b)\in H^0(A)\oplus H^0(B)\mid
     \pair{\beta}{a}=\pair{\alpha}{b}\big\}
 \longrightarrow0 .
\end{equation}
By \eqref{rr}, $\dim S=N+\lambda$. The full tangent kernel has
dimension $n^2p+r_*+N+\lambda$. There are $n^2p+r_*-N$ equations
before the last coefficient, so their differentials have rank defect
$\lambda$. Choose invertible constant linear combinations of these
equations and impose a maximal set with independent differentials.
Their zero set is smooth near $x$ and will be denoted by $Y$.
The $\lambda$ remaining combinations, called the residual equations,
have zero differential on $Y$. Together with the $N$ coordinates of
the lifted $h_n$ they cut out the fibre on $Y$.

In $Y$ take a smooth slice of dimension $N+\lambda$ complementary to
the reduced component at $x$. Its tangent space identifies with $S$.
Let $R$ be its regular local ring, with maximal ideal $\mm$, and let
$I$ be the ideal of the fibre on the slice. For $k>0$ there are no
residual equations, so the entire family on $Y$ is an ordinary Higgs
family satisfying $H=0$. For $k\le0$ one must allow for the residual
equations before drawing that conclusion.

\section{Companion coordinates and changes of frame}\label{sec:normal}

Section~\ref{sec:schur} gives an alternative construction from
minors. We first use a cyclic vector, which also gives a convenient
way of lifting jets when $k\le0$.

We work over nilpotent thickenings of the point $x$. On an affine open of $C$
trivialise $K$ and choose a frame of the central pair consisting of a long
Jordan chain starting at $v$ and a complementary vector $w$ killed by the
field. The vectors $v$ and $w$ project to local frames of $L$ and $W$,
respectively, and the last vector of the chain spans $U$. We lift these
vectors across the thickening. In this section $\Psi$ denotes a varying
ordinary Higgs field in the chosen trivialisation. For a pair known only to a
given order, every matrix construction below is made to that order.

\subsection{The local equations}
Set $e_i=\Psi^i v$ for $0\le i<m$. Together with $w$ these vectors form a
frame. Write $Z$ for the coefficient of $w$ in $\Psi w$. There is a unique
replacement
\[
 w\longmapsto w+\sum_{i=0}^{m-2} d_i e_i
\]
such that $(\Psi-Z)w=Qv$ for a function $Q$. Indeed the coefficients of
$e_{m-1},\ldots,e_1$ can be cancelled successively, starting with $d_{m-2}$.
This operation leaves $Z$ unchanged. We retain $w$ for the new vector and
call the resulting frame normalised.

Put
\[
 f_H(t)=t^n+\sum_{i=1}^m h_i t^{n-i},\qquad
 D_{Z,H}(t)=\frac{f_H(t)-f_H(Z)}{t-Z}.
\]
Then for a unique $P$ the normalised frame satisfies
\begin{equation}\label{char}
 \begin{gathered}
 D_{Z,H}(\Psi)v=Pw,\qquad (\Psi-Z)w=Qv,\\
 \det(t-\Psi)=f_H(t)-f_H(Z)-PQ,\qquad h_n=-f_H(Z)-PQ .
 \end{gathered}
\end{equation}
In fact, writing $D(\Psi)v=Pw$ with $D$ monic of degree $m$, expansion
of the characteristic determinant gives $(t-Z)D(t)-PQ$. Evaluating at $Z$
and subtracting gives $D=D_{Z,H}$. Conversely the two relations specify all
columns of the matrix in the frame. At $x$ the entries $P,Q,Z$ and all
$h_i$ vanish. In particular, for $H=0$ the remaining equation is
$PQ+Z^n=0$.

\subsection{Transition estimates}
Write $\mathfrak b$ for the ideal of the central fibre in the coefficient
ring on a curve chart. Let $P',Q',Z'$ be the coordinates after a change of
normalised frame, using the same trivialisation of $K$. All congruences
below refer to ordinary powers of $\mathfrak b$.

\begin{lem}\label{frameest}
If $H=0$, there are units $u_P,u_Q$ and functions $d_P,d_Q$ such that
\begin{equation}\label{transition}
 P'\equiv u_P P,\qquad Q'\equiv u_Q Q,\qquad
 Z'-Z\equiv d_P P+d_Q Q\pmod{\mathfrak b^m}.
\end{equation}
The central values of the coefficients give the linear transition on the
normal directions. In particular the linear parts of $P,Q$ transform as
sections $a,b$ of $A,B$. If $z_i,z_j$ denote the linear parts of $Z$ on
two opens, expressed in a common frame, then
\begin{equation}\label{zglue}
 z_i-z_j=\alpha_{ij} b-\beta_{ij}a .
\end{equation}
Here $\beta_{ij}$ represents the extension of $W$ by $U$, and
$\alpha_{ij}$ the extension of $L$ by $W$.
\end{lem}

\begin{proof}
We can do the calculation universally with $P,Q,Z$ independent, using the
matrix in \eqref{char} with $H=0$ and the entries of a change of frame
as further variables. We localise where the central frames are defined.
This permits us to determine the coefficients of the congruences before
specialising to families in which some of the linear parts vanish.
Write
\[
 v'=F(\Psi)v+\rho w,\qquad
 w'_{\rm raw}=G(\Psi)v+\delta w,\qquad \deg F,\deg G<m .
\]
Here $F(0)$ and $\delta$ are units. In the central fibre $G(t)$ is a
multiple of $t^{m-1}$ because the complementary vector is killed by the
central field. Normalise $w'_{\rm raw}$ as above to obtain $w'$. Let
$\pi$ be the linear functional killing $\Psi^j v'$ for $0\le j<m$ and
taking $w$ to one. This is well defined since the corresponding vectors
together with $w$ are a basis. Also $\pi(w')$ is a unit, and
\[
 P'\pi(w')=\pi(\Psi^m v').
\]

First work modulo $P$ and put $D_Z(t)=D_{Z,0}(t)=
\sum_{i=0}^m Z^{m-i}t^i$. The long chain now spans an invariant summand
as a vector bundle with the induced companion endomorphism
$D_Z(\Psi)v=0$. Put $\ell_i=\pi(e_i)$. For $0\le j<m$ we have
\begin{equation}\label{weightedframe}
 0=\pi\big(\Psi^j F(\Psi)v\big)
   +\rho\left(Z^j+Q\sum_{i<j}Z^{j-1-i}\ell_i\right).
\end{equation}
The coefficient matrix for $\ell_0,\ldots,\ell_{m-1}$ in these equations
has $(j,i)$ entry in $\mathfrak b^{\max(0,j-i)}$. Indeed the remainder
of $t^q$ upon division by $D_Z(t)$ is homogeneous of degree $q$ in
$t,Z$ if nonzero, and the displayed term involving $Q$ has the same
bound. Modulo $\mathfrak b$ the matrix is upper triangular with diagonal
$F(0)$. Matrices with these bounds are closed under sums and products,
so the inverse satisfies the same bounds by Cayley--Hamilton. The right
hand side in row $j$ is $-\rho Z^j$, hence $\ell_i\in\mathfrak b^i$.
Consequently
\[
 \pi(\Psi^m v')=\pi(D_Z(\Psi)v')
 =\rho\left(nZ^m+Q\sum_{i=0}^{m-1}(m-i)Z^{m-1-i}\ell_i\right)
 \in\mathfrak b^m\pmod{P}.
\]
This proves $P'\in(P)+\mathfrak b^m$.

The transpose has a normalised frame starting at $e_{m-1}^*$ with
complement $w^*$, where the stars refer to the dual basis. In fact
\[
 (\Psi^{\rm t}-Z)w^*=P e_{m-1}^*,\qquad
 D_Z(\Psi^{\rm t})e_{m-1}^*=Q w^* .
\]
For the second identity, $D_Z(\Psi)e_i=P\Psi^i w$ has zero
$e_{m-1}$ coefficient for $i<m$, whereas the corresponding coefficient
of $D_Z(\Psi)w$ is $Q$. Applying the first calculation to the transpose
gives $Q'\in(Q)+\mathfrak b^m$.

To treat $Z'$, reduce modulo $(P,Q)+\mathfrak b^m$. In this quotient
$D_Z(Z)=nZ^m=0$, so evaluation at $Z$ factors through the companion
algebra. The functional
\[
 \pi\big(J(\Psi)v+h w\big)=h-\rho J(Z)/F(Z)
\]
has the required values and satisfies $\pi\Psi=Z\pi$. Applying it to
$(\Psi-Z')w'=Q'v'$ gives $Z'=Z$ in the quotient.

It remains to identify the linear transition. Write $f,\delta_0,\rho_0,\gamma$
for the central values of $F(0),\delta,\rho$ and the coefficient of
$t^{m-1}$ in $G$, respectively. Modulo $\mathfrak b^2$ one obtains
\[
 P'=\frac{f}{\delta_0}P,\qquad Q'=\frac{\delta_0}{f}Q,
 \qquad Z'-Z=\frac{\gamma}{\delta_0}P-\frac{\rho_0}{f}Q .
\]
For the first formula apply $\pi$ to $D_Z(\Psi)v'$ and keep linear
terms. For the second use the transpose, or project $(\Psi-Z')w'$
onto the coefficient of $v$. For the third use
$Z'\pi(w')=\pi(\Psi w'_{\rm raw})$, with
$\pi(v)=-\rho_0/f$ and $\pi(e_i)=0$ for $i>0$ on the central fibre.
In particular the multipliers of $P,Q$ are units.
The central change from frame $i$ to frame $j$ adds
$(\gamma/\delta_0)e_{m-1}$ to the lift of $W$ and
$(\rho_0/f)w$ to the lift of $L$ modulo the other long-chain vectors,
after removal of the line transitions. These are precisely the two
extension cocycles in \eqref{zglue}. Restoring the trivialisation of $K$,
the coefficient $P$ to first order lies in $K^m W L^{-1}=A$, the
coefficient $Q$ in $K L W^{-1}=B$, and the diagonal transition for $Z$
is that of $K$.
\end{proof}

\subsection{Simultaneous choice of parameters for \texorpdfstring{$k>0$}{k>0}}
In this range all the equations for the residues and $H$ vanish on $Y$.
On the transverse slice let $\mm$ denote the maximal ideal of $R$.
Choose a splitting of \eqref{S} and bases
$A_0,\ldots,A_r$ of $H^0(A)$ and $B_0,\ldots,B_s$ of $H^0(B)$
such that $\beta(A_i)=\alpha(B_i)=0$ for positive indices in the respective
ranges and $\beta(A_0)=\alpha(B_0)=1$. Lift the resulting linear coordinates
to regular parameters $c,\vct u,\vct v,\vct z$ where
$|\vct u|=r$, $|\vct v|=s$ and $|\vct z|=g$. The linear terms are
\begin{equation}\label{linAB}
 a=cA_0+\sum_{i=1}^r u_i A_i,\qquad
 b=cB_0+\sum_{i=1}^s v_i B_i .
\end{equation}
The local functions $P$ and $Q$ agree with these expressions to first
order. For $m>2$ this alone gives insufficient control of higher orders.

\begin{prop}\label{straight}
The parameters can be chosen with the prescribed linear parts so that
on every normalised chart
\begin{equation}\label{straightideals}
 P\in(c,\vct u)+\mm^m,\qquad Q\in(c,\vct v)+\mm^m .
\end{equation}
More precisely $P$ is congruent modulo $\mm^m$ to a linear combination of
$c,\vct u$ with local function coefficients reducing to $A_0,\ldots,A_r$,
and similarly for $Q$ with $c,\vct v$ and $B_0,\ldots,B_s$.
\end{prop}
\begin{proof}
The claim holds modulo $\mm^2$. Suppose it holds modulo $\mm^j$ with
$2\le j<m$. Work modulo $\mm^{j+1}$, using the current regular parameters.
On $c=\vct u=0$ the degree-$j$ term of $P$ transforms by the central
transition of $A$ by \eqref{transition}, since all lower terms vanish
there. It therefore gives a section-valued homogeneous polynomial
$P_j^0(\vct v,\vct z)$ in $H^0(A)$. Similarly on $c=\vct v=0$ we
obtain $Q_j^0(\vct u,\vct z)$ in $H^0(B)$.

On their common subspace $c=\vct u=\vct v=0$ the terms of both $P,Q$
below degree $j$ vanish. The degree-$j$ differences of $Z$ are then given
by \eqref{zglue} with $a,b$ replaced by
$P_j^0(0,\vct z),Q_j^0(0,\vct z)$. This follows from the last congruence
in \eqref{transition}, including the ordinary diagonal change of $K$.
Those differences are a coboundary. Pairing with $1\in H^0(\cO_C)$ by
Serre duality gives
\[
 \beta(P_j^0(0,\vct z))=\alpha(Q_j^0(0,\vct z)).
\]
This is precisely the compatibility for correcting the shared coordinate
$c$. Write $p_0,\ldots,p_r$ and $q_0,\ldots,q_s$ for the coordinates
of $P_j^0,Q_j^0$ in the two bases. Add
\[
 p_0(\vct v,\vct z)+q_0(\vct u,\vct z)-p_0(0,\vct z)
\]
to $c$, add $p_i(\vct v,\vct z)$ to $u_i$ and add
$q_i(\vct u,\vct z)$ to $v_i$. These changes preserve the linear parts.
In the new parameters the degree-$j$ residuals on the respective subspaces
are zero, since substitution in terms of degree at least two affects only
orders $j+1$ and above. This proves the induction. The choices require
only finitely many polynomial corrections, so they give regular parameters
in $R$. The assertion on the coefficients follows by comparing linear
terms.
\end{proof}

\subsection{Jets on the smooth ambient space for \texorpdfstring{$k\leq0$}{k <= 0}}
Now $H^0(B)=0$. Write $\mathcal R_A$ for the bundle of infinitesimal
normal directions with $H=0$ and $b=0$. By \eqref{zglue},
\begin{equation}\label{RAlow}
 0\longrightarrow K\longrightarrow\mathcal R_A\longrightarrow A
 \longrightarrow0,\qquad H^1(\mathcal R_A)=0 .
\end{equation}
Indeed $H^1(A)=0$ and the boundary $H^0(A)\to H^1(K)$ is the nonzero
functional $\pm\beta$. In this range residual equations can include
conditions that the ambient field be holomorphic. We consequently begin
on $Y$ itself, before imposing a transverse slice.

\begin{lem}\label{extendjet}
Each tangent vector in $T_xY$ lifts to a jet over $\CC[t]/(t^m)$ of a
framed ordinary Higgs pair with all characteristic coefficients zero.
The jet can be chosen with $Q=0$ in every normalised chart.
\end{lem}
\begin{proof}
The first-order pair exists by the definition of $T_xY$. Its $Q$ term
vanishes because $H^0(B)=0$. We may use two affine open sets covering
$C$ on which the central pair has adapted frames and $K$ is trivial.
Indeed choose a frame on a dense affine open and choose another near
its finite complement. For the latter choice the line bundles and the
successive splittings in an adapted frame can be trivialised over the
semilocal ring at the missing points, then spread to an affine neighbourhood.
To see this directly, choose a generator of $L$ there and lift it to $v$.
Choose a lift $w$ of a generator of $W$ in the kernel of the field.
The chain from $v$ and the vector $w$ give a basis at each omitted
point and hence on a neighbourhood. Frames lift across nilpotent
thickenings on affine opens.

Suppose the pair has been constructed modulo $t^j$ with $2\le j<m$.
On each open lift $P,Z$ arbitrarily through degree $j$ and use
\eqref{char} with $H=Q=0$ to define the matrices. The constant
characteristic coefficient vanishes modulo $t^{j+1}$ because $Z^n$
does. On the intersection lift the change of frame of the given pair,
using its two columns for $v'$ and $w'$ as the new cyclic vector and
raw complementary vector on the first chart. The lifted columns exist
because the intersection is affine. Complete them to a normalised frame
using the field on the first chart. This frame reduces to the prescribed
one modulo $t^j$. Its $Q'$ is zero modulo $t^{j+1}$ by
Lemma~\ref{frameest}. The only discrepancies with the prescribed
second matrix are now the degree-$j$ terms of $P',Z'$.

Changing either lift of $P,Z$ by terms of degree $j$ affects the
discrepancy by the linear transition of \eqref{RAlow} applied to these
corrections. In fact the frame normalisation is regular in the input
matrix and the two chosen columns, and a change in degree $j$ is
transformed by its differential at the central fibre modulo $t^{j+1}$.
Thus the discrepancy is a \v{C}ech $1$-cochain in $\mathcal R_A$ on
the two-open cover. There is no triple-overlap condition. Its class
vanishes by \eqref{RAlow}, so we may correct the lifts on the two opens.
Rebuilding the normalised frame from the same lifted columns now gives
the required isomorphism on the overlap. The framing at $D_*$ lifts
freely over the new base. This proves the induction. For $m=2$ the
initial first-order pair already suffices.
\end{proof}

\begin{prop}\label{lowjet}
On $Y$ the $\lambda$ residual equations for the residues and $H$ have
order at least $m$ at $x$, and the $N$ equations lifting $h_n$ have
order at least $n$. Let $\xi\in T_xY$ annihilate the degree-$m$ parts of
the residual equations. The degree-$n$ part of the lifted $h_n$ evaluated
at $\xi$ is a global section of $K^n$ given locally by
\begin{equation}\label{lowcoefficient}
 -\big(a(\xi)Q_m+z_{\rm loc}(\xi)^n\big),
\end{equation}
where $Q_m$ is a local coefficient of a lift through degree $m$.
These conclusions restrict to the smooth transverse slice.
\end{prop}

\begin{proof}
Every jet of Lemma~\ref{extendjet} lies in $Y$ and kills all the
equations modulo $t^m$. Since $Y$ is smooth, any nonzero initial form
of smaller degree would evaluate nontrivially on some tangent vector
and hence on its jet in that degree. This proves the lower bound $m$
for all equations.

The central field has rank $n-2$, so the differential of the determinant
is zero at every point of $C$. In particular the coefficient in degree
$j$ of the determinant of a lifted field depends only on its matrix
through degree $j-1$ for $j\ge1$. At the evaluation points off $D_*$
this applies to the ambient matrices as well. For $j=m$, use the jets of
Lemma~\ref{extendjet}. In each local chart we may lift the matrix one
order further by retaining $Q=H=0$ in \eqref{char}, so $h_n=-Z^n$
vanishes through degree $m$. The same is true at each evaluation point
for any lift of the jet in $Y$. Thus the degree-$m$ part of each lifted
$h_n$ equation vanishes on every tangent vector.

Now lift $\xi$ to a smooth ambient jet in $Y$ through degree $m$.
The residual equations vanish through this degree by hypothesis.
Consequently the jet is an ordinary framed Higgs pair with $H=0$
modulo $t^{m+1}$. In every normalised chart $Q$ vanishes through
degree $m-1$. Indeed, if it vanishes through degree $j-1$ for $j<m$,
its degree-$j$ terms glue to a global section of $B$ by
\eqref{transition}, hence are zero. Write $Q_m$ for its degree-$m$
term. On each chart lift the normalised matrix through degree $n$
using \eqref{char} with $H=0$. Its degree-$n$ constant characteristic
coefficient is \eqref{lowcoefficient}.

These last local lifts need not define a global pair. After lifting
the change of frame on an overlap their matrices agree through degree
$m=n-1$. The vanishing of the differential of the determinant therefore
makes the degree-$n$ coefficients agree on the overlap as sections of
$K^n$. At the chosen evaluation points these coefficients agree with
those of the ambient lift by the same argument. Evaluation determines
the global section, proving the assertion. All order estimates were
proved on $Y$, so restriction to a smooth slice simply restricts the
indicated homogeneous terms.
\end{proof}

\subsection{A second derivation from minors}\label{sec:schur}

The estimates controlling the last Hitchin coefficient can also be
proved with no choice of companion frame. We give this argument
because the estimates enter the length and congruence formulas in
every rank. Only the determinant and its derivative will be needed.
The parameter induction in Proposition~\ref{straight} and the divisor
arguments of Section~\ref{sec:compare} are common to the two methods.

\paragraph{Two rows and two columns.}
Let $N_0$ be the central matrix on a basis
$e_0,\ldots,e_{m-1},w$, with $N_0 e_i=e_{i+1}$ for $i<m-1$
and $N_0 e_{m-1}=N_0 w=0$. Lift the basis arbitrarily. In $tI-\Psi$
take the submatrix $B_*(t)$ on rows $e_1,\ldots,e_{m-1}$ and
columns $e_0,\ldots,e_{m-2}$. Its determinant is a unit near $t=0$.
Put $d(t)=(-1)^{m-1}\det B_*(t)$, the sign accounting for moving the
first row past the pivot. In the remaining rows $e_0,w$ and columns
$e_{m-1},w$ let
\[
 S_*(t)=
 \begin{pmatrix}A_*(t)&B_1(t)\\ C_1(t)&D_*(t)\end{pmatrix}
\]
be the Schur complement. Then
$\det(tI-\Psi)=d(t)\det S_*(t)$.
At the centre $d=1$ and $S_*=\operatorname{diag}(t^m,t)$.
Thus $D_*(\tau)=0$ defines a unique root reducing to zero in the
completed parameter ring, or on any infinitesimal thickening. Set
\[
 P=-C_1(\tau),\qquad Q=-d(\tau) B_1(\tau),\qquad Z=\tau.
\]
These letters denote the functions constructed from minors throughout
this subsection. When $H=0$ evaluation at $\tau$ gives exactly
\[
                  -h_n=PQ+Z^n .
\]

\paragraph{Linear terms.}
At $N_0$ the differentials of $h_i$, $1\le i\le m$, are
$X\mapsto-\tr(N_0^{i-1}X)$, by differentiating the determinant.
They are independent and in particular $X_{0,m-1}=0$ on their
common kernel. Both off-diagonal rectangular blocks adjoining
$B_*(0)$ vanish at the centre. It follows immediately that
\[
 dP(X)=X_{w,m-1},\qquad dQ(X)=X_{0,w},\qquad dZ(X)=X_{w,w}.
\]
These forms kill $[N_0,\End(\CC^n)]$ and are independent on the
common kernel. For the last form use a diagonal variation with the
opposite entry on the long block. Since the centraliser has dimension
$m+3$, they are coordinates on the three-dimensional quotient.
This also proves the local linear assertion of \eqref{twoexact}.

On replacing the central generators by
$e'_0=f e_0+\sum_{i=1}^{m-1}f_i e_i+\rho w$ and
$w'=\gamma e_{m-1}+\delta w$, the new last vector of the long
block is $f e_{m-1}$. The projections to the $e'_0,w'$
coordinates are $f^{-1}e_0^*$ and
$\delta^{-1}(w^*-\rho e_0^*/f)$, respectively. Consequently, on the tangent
space to $H=0$, where $X_{0,m-1}=0$, one has to first order
\[
 P'=(f/\delta)P,\qquad Q'=(\delta/f)Q,\qquad
 Z'-Z=(\gamma/\delta)P-(\rho/f)Q.
\]
Changes of the lifted frames contribute only commutators at this
order. Scaling the local field by $b$ and the adapted basis by
$e_i\mapsto b^i e_i$ scales $t$ by $b$ and $(P,Q,Z)$ by
$(b^m,b,b)$. In particular the twists and the cocycles are exactly
those in Lemma~\ref{frameest}.

\paragraph{Orders under arbitrary changes of frame.}
First work universally in the formal matrix space $H=0$ at $N_0$.
Adjoin the displayed central frame parameters with $f\delta$
invertible, and a further change $I+Y$ reducing to the identity.
Write $\mathfrak b$ for the ideal of the central family, including
the entries of $Y$. The independent differentials just computed
make this a power series ring over the central frame parameter
ring with $P,Q,Z$ among its parameters. In particular the associated
graded ring of the quotient by $(P)$ is a domain. In the quotient
of the completed ring by $(P)$ one has
\[
     P'Q'=Z^n-(Z')^n\in\mathfrak b^n,\qquad
     \ord_{\mathfrak b}Q'=1 .
\]
Hence $P'\in(P)+\mathfrak b^{n-1}$. Interchanging $P,Q$ gives
$Q'\in(Q)+\mathfrak b^{n-1}$. The multipliers are units by the
linear calculation. Making this cancellation before specialisation
allows either linear part to vanish in a particular family.

Reduce next modulo $(P,Q)+\mathfrak b^{n-1}$. At $t=\tau$ the
two off-diagonal entries and $D_*$ vanish. Differentiating the
determinant in $t$ and evaluating there yields
\[
       0=n\tau^{n-1}=d(\tau)A_*(\tau)\partial_t D_*(\tau).
\]
The factors $d(\tau)$ and $\partial_t D_*(\tau)$ are units since
both specialise to $1$ at the centre. Thus $S_*(\tau)=0$ and
all $(n-1)$-minors of $\tau I-\Psi$ vanish in this quotient, by
invertible block elimination. Their ideal is invariant under change
of frame. The new lower right Schur entry at $\tau$ is a bordered
minor divided by a unit, so it vanishes too. Uniqueness of the
root gives $Z'=Z$ in this quotient. This proves all three estimates
of \eqref{transition}.

\paragraph{Application to the two ranges.}
For $k>0$, the induction in Proposition~\ref{straight} uses only
these estimates and their linear parts. Thus its conclusion holds
in these coordinates, and the proof of Proposition~\ref{orderval}
uses precisely the determinant identity above. This gives a second
derivation of the comparison with $J$, including the cases of
multiplicity $90$, $1\,920$ and $29\,538$.

For $k\le0$ one can also carry out the lifting in
Lemma~\ref{extendjet} with these minors. On each affine open the
matrix germ $H=Q=0$ is smooth by the differential calculation,
and $h_n=-Z^n$ there. At the step from order $j-1$ to order $j<m$,
lift the two local matrices in this germ and lift the transition
matrix arbitrarily. The estimate for $Q'$ ensures that the
transported matrix still has $Q=0$ through order $j$. Modulo
commutators, the discrepancy is therefore a cochain in the bundle
$\mathcal R_A$ of \eqref{RAlow}. Its class vanishes. Lift the local
corrections through the surjective tangent maps on the affine
opens, and remove the remaining commutator by an order-$j$ change
of transition on their affine intersection. This gives the required
jet. In Proposition~\ref{lowjet} local prolongations with $H=0$
exist by the same smoothness, and the vanishing of the differential
of the determinant gives \eqref{lowcoefficient} as before.

\section{Divisors and orders of the equations}\label{sec:compare}
\subsection{Two exclusions on the curve}
We give the two genericity arguments used in comparing the product term with the $n$th power. The curve itself need not be general.

\begin{lem}\label{cube}
For general $B\in\Pic^\nu C$ and $A=K^nB^{-1}$ there are no nonzero
$a\in H^0(A)$, $b\in H^0(B)$ and $\omega\in H^0(K)$ with $ab=-\omega^n$.
\end{lem}
\begin{proof}
The divisor of $b$ must be a subdivisor of $n\divisor(\omega)$. The incidence of such subdivisors over $\PP H^0(K)$ has finite fibres, including when $\omega$ has multiple zeros. Its image in $\Pic^\nu C$ has dimension at most $g-1<g$.
\end{proof}

\begin{lem}\label{jets}
Let $M$ be a general line bundle of degree $f>g-1$ and let $\gamma$ be general in $H^1(KM^{-1})$. For $0\ne w\in H^0(M)$ let $D_w$ be its zero scheme and let $\partial_w$ be the boundary in
\[
 0\longrightarrow KM^{-1}\xrightarrow{\,w\,}K
   \longrightarrow K|_{D_w}\longrightarrow 0 .
\]
There is no pair $(w,y)$ with $y\in H^0(K|_{D_w})$, $y^n=0$ in $H^0(K^n|_{D_w})$ and $\partial_w y=\gamma$.
\end{lem}
\begin{proof}
Over the nonspecial open of $\Pic^f C$ the spaces $H^1(KM^{-1})$ form a vector bundle of rank $f+1-g$ by base change, with total dimension $f+1$. Fix a multiplicity pattern $k_1+\cdots+k_l=f$ and choose distinct ordered points $x_1,\dots,x_l$. For $D=\sum k_jx_j$ take $M=\cO(D)$ with its canonical section. A jet in $K|_D$ has zero $n$th power precisely when its order at $x_j$ is at least $\lceil k_j/n\rceil$ for every $j$. These jets, with their reduced structure, form a vector bundle of rank $f-\sum_j\lceil k_j/n\rceil$ over the configuration space, restricted to nonspecial $M$.

The connecting maps in families are algebraic. Locally one may identify $\cO(D)$ with the corresponding Poincar\'e bundle. Changing the identification rescales $w$, hence rescales the boundary by an inverse scalar, leaving the image of the vector space of admissible jets unchanged. There is thus no extra dimension for a choice of scale. The image of this incidence in the total space has dimension at most
\[
 l+f-\sum_j\lceil k_j/n\rceil\leq f.
\]
Taking the closures for the finitely many patterns gives a proper closed subset.
\end{proof}

Both exclusions hold after extension of the ground field, since the excluded closed sets arise from algebraic incidences. The second exclusion is invariant under nonzero rescaling of $\gamma$. We apply it to $(A,\beta)$ and, when $k>0$, to $(B,\alpha)$. These conditions hold simultaneously. Each projection from the family of Jordan frames and transition data to the relevant pair of a line bundle and a class is dominant before taking scalar quotients, by \eqref{AB} and the construction in Section~\ref{sec:flag}.

\subsection{The case \texorpdfstring{$k\leq0$}{k <= 0}}
Consider the degree-$m$ parts of the $\lambda=-k$ residual equations and the degree-$n$ parts of the $N$ final equations on the slice.

\begin{prop}\label{low}
These forms constitute a homogeneous regular sequence, with quotient of Hilbert series $L_m(t)^\lambda L_n(t)^N$.
\end{prop}
\begin{proof}
Let a vector of $S$ annihilate all the indicated forms. Proposition~\ref{lowjet} gives $aQ_m+z_{\rm loc}^n=0$. If $a\ne0$, then \eqref{zglue} makes the restrictions of $z_{\rm loc}$ to $D_a$ a single section with vanishing $n$th power and boundary $\pm\beta$. This contradicts Lemma~\ref{jets}. If $a=0$, the local sections give a global differential with zero $n$th power. Thus the vector vanishes by \eqref{S}.

There are $N+\lambda$ forms in as many variables. Since their only common zero is the origin they form a system of parameters in a polynomial ring and hence a regular sequence. They generate the initial ideal. Indeed one can successively quotient by the equations, since a nonzerodivisor initial form makes multiplication strict with the appropriate filtration shift. Multiplying the contributions of the degrees $m$ and $n$ gives the asserted series.
\end{proof}
To pass to the generic point, consider the homogeneous relations of the associated graded ring. More explicitly, on the open used in Lemma~\ref{slice}, multiplication gives surjections from the symmetric powers of $\mathcal P/\mathcal P^2$ to the successive graded pieces. Their kernels commute with base change there. In each degree the relation spaces modulo products with linear forms have constant rank after shrinking once more, by generic freeness. Only finitely many degrees occur before the graded pieces vanish, together with the next degree. Thus the numbers and degrees of minimal homogeneous relations at the generic point agree with those at a general closed point. The generic polynomial presentation thus has $N+\lambda$ minimal relations in as many variables. Its Artinian quotient is a complete intersection. This proves part~\textup{(i)} of Theorem~\ref{localmain}. In particular the length is $m^{-k}n^N$.

\subsection{The case \texorpdfstring{$k>0$}{k>0}}
Write $I$ for the ideal of the last coefficient on the slice. From \eqref{char} and Proposition~\ref{straight} one has $I\subset J$ for $J$ in \eqref{normalpowers}. Indeed $P$ lies in $(c,\vct u)+\mm^m$ and $Q$ in $(c,\vct v)+\mm^m$, and $m+1=n$. Membership may be tested by evaluation at points determining a section of $K^n$.

\begin{prop}\label{orderval}
For a local map from $R$ to a discrete valuation ring with generic point away from the closed point let $h,i,j$ be the respective orders of $\mm,(c,\vct u),(c,\vct v)$. The zero ideal has order $+\infty$. Then
\begin{equation}\label{ordeq}
 \ord I=\min(i+j,nh)=\ord J.
\end{equation}
\end{prop}
\begin{proof}
We can complete the valuation ring and extend its residue field. Fix a uniformiser $\pi$. Computing the frames modulo $\pi^{nh+1}$ reduces the argument to the nilpotent thickenings considered above. Leading coefficients of a global section can be tested on the curve over the residue field. We use the sign convention $-h_n=PQ+Z^n$.

When $i<mh$, the term of order $i$ in $P$ is a nonzero section $a_i$ of $A$ by Proposition~\ref{straight}. For $i\ge mh$ one has order at least $mh$ in every chart. The corresponding assertions hold for $Q$ with $j$ and $B$. If $i+j<nh$, both strict bounds hold and the product of the leading sections is nonzero on the geometrically integral curve. This proves the assertion in that case.

Suppose $i,j>h$ and $i+j\ge nh$. The term at order $h$ is purely in the free one-form direction in \eqref{S}. Thus $Z$ has a nonzero global leading coefficient $\omega$. If $i+j>nh$ the coefficient at $nh$ is $\omega^n$, since $\min(i,mh)+\min(j,mh)>nh$. At equality both $i,j<mh$ and the coefficient is $\omega^n+a_i b_j$. Lemma~\ref{cube} excludes cancellation.

Finally suppose $i=h$ and $j\ge mh$. In order $nh$ the local expression has the form
\[
 a_h Q_{mh}+z_{\rm loc}^n
\]
with $z_{\rm loc}$ evaluated at the leading tangent vector. If it were zero, restriction to the entire divisor $D_{a_h}$ would give a section whose $n$th power vanishes. The leading term of $b$ at order $h$ vanishes, so \eqref{zglue} identifies its boundary with $\pm\beta$. Lemma~\ref{jets} excludes this possibility. For $j=h$ and $i\ge mh$ interchange $A,\beta$ and $B,\alpha$. These cases exhaust all possibilities.
\end{proof}
\begin{cor}\label{reduction}
The ideal $I$ is a reduction of $J$. In particular $\len(R/I)=e(J)$, where $e$ denotes Hilbert--Samuel multiplicity.
\end{cor}
\begin{proof}
On $\widetilde Y=\operatorname{Bl}_J(\Spec R)$ the ideal $J\cO_{\widetilde Y}$ is invertible. If $I\cO_{\widetilde Y}$ failed to generate it, the closed failure locus would meet the closed fibre by properness. Through a point there choose a morphism from the spectrum of a discrete valuation ring carrying its generic point to the generic point of $\widetilde Y$ \cite[Tag~054F]{Stacks}. Dividing the generators of $I$ by a local generator of $J\cO_{\widetilde Y}$ would give elements of positive order, contrary to Proposition~\ref{orderval}.

Thus the graded quotient of the Rees algebra $R[Jt]$ by the homogeneous ideal generated by $It$ has empty Proj, hence its sufficiently high pieces vanish. It follows that $J^a=IJ^{a-1}$ for all large $a$. In particular $I$ is $\mm$-primary and $I^a\subset J^a\subset I^{a-a_0}$ for a fixed $a_0$ and all large $a$. Comparing leading coefficients gives $e(I)=e(J)$. The $N$ generators of $I$ are a system of parameters in the regular ring $R$ of dimension $N$. They form a regular sequence, so the higher Koszul homology vanishes. The multiplicity formula \cite[Tag~0AZZ]{Stacks} now gives $e(I)=\len(R/I)$.
\end{proof}

\section{Integral closure and the multiplicity formula}\label{sec:volume}
For the integral closure and volume calculations assume $k>0$. In this range $r=T-k\ge s=k-1\ge0$, including the symmetric case $r=s$ at $\nu=np$.

\begin{lem}\label{inequalities}
For a monomial write $x,U',V',w$ for its degrees in $c,\vct u,\vct v,\vct z$, respectively. Put $l=x+U'+V'$ and $D=l+w$. The integral closure $\overline{J^a}$ is generated by the monomials satisfying
\begin{equation}\label{ineq}
 \begin{aligned}
 D+(n-2)(x+U')&\ge na,\\
 D+(n-2)(x+V')&\ge na,\\
 2D+(n-2)l&\ge 2na.
 \end{aligned}
\end{equation}
For the ordinary power $J^a$ the corresponding conditions are
\[
 x+U'\ge b,\qquad x+V'\ge b,\qquad l\ge2b,\qquad
 b=\max\left(0,\left\lceil\frac{na-D}{n-2}\right\rceil\right).
\]
\end{lem}
\begin{proof}
A product of $q$ quadratic factors and $a-q$ factors of degree $n$ requires $D\ge na-(n-2)q$. Hence the least possible $q$ is $b$. One can allocate $b$ factors from $(c,\vct u)(c,\vct v)$ precisely when
\[
 (b-U')_++(b-V')_+\le x,\qquad y_+=\max(y,0).
\]
This is equivalent to the three indicated inequalities. They imply $D\ge2a$ when $D<na$, so $b\le a$. There is enough remaining degree to supply the other $a-b$ factors. Conversely any larger allocation contains an allocation of size $b$.

Dropping the ceiling gives \eqref{ineq}. For any monomial satisfying these rational bounds, raising it to the power $n-2$ gives membership in $J^{a(n-2)}$. Hence the monomial is integral over $J^a$. For the converse, work in the power series completion. Each left hand side in \eqref{ineq} defines a positive weight valuation by taking the least weight of any term. An element integral over $J^a$ meets all three bounds by applying each valuation to an integral equation. Thus every term satisfies the bounds. Faithfully flat contraction of the monomial ideal gives the assertion in $R$.
\end{proof}

Since $I$ reduces $J$, every $I^a$ reduces $J^a$ by the same eventual power identity. Multiplication on a sufficiently high power of $J^a$, which is faithful, gives integrality by the determinant trick. This proves \eqref{normalpowers}. Equivalently the normalised Rees algebra of $I$ is $\bigoplus_{a\ge0}\overline{J^a}t^a$. Indeed $R[t]$ is normal and the normalisation is graded, by scaling $t$ and separating homogeneous terms by interpolation. The degree-$a$ assertion follows by taking homogeneous parts in an integral equation.

When $n=3$ every power of $J$ is integrally closed. For $n\ge4$ the monomial $cz_1^{n-2}$ is outside $J$, but its square is in $J^2$ since $2(n-2)\ge n$. This explains the second bar in \eqref{normalpowers}.

\subsection{Volume calculation}
Let $\mathcal P$ be the polyhedron in the nonnegative orthant given by \eqref{ineq} with $a=1$. It is the Newton polyhedron of $J$ by clearing denominators in the allocation argument. The complement is bounded with boundary of measure zero. Counting lattice points in the complement of $a\mathcal P$ and dividing by $a^N$ gives its volume in the limit. This also computes the ordinary multiplicity. Indeed, for $a\ge1$ the inequalities for $\overline{J^{a+1}}$ imply the rounded bounds for $J^a$, so
$\overline{J^{a+1}}\subset J^a\subset\overline{J^a}$.
Thus
\[
 e(J)=N!\operatorname{vol}\big(\mathbb R_{\ge0}^N\setminus\mathcal P\big).
\]
For fixed total $z$-degree $0\le w<n$, the section in the first $T$ coordinates is $(1-w/n)\mathcal P_0$, by moving $w$ to the right hand side in each inequality. For $w\ge n$ it is the full orthant. The factor contributed to the normalised complementary volume by the last $g$ variables is
\[
 \frac{(T+g)!}{T!(g-1)!}\int_0^n w^{g-1}(1-w/n)^T\,dw=n^g .
\]
At $w=0$ the bounds become
\[
 l\ge2,\qquad ml-(n-2)U'\ge n,\qquad ml-(n-2)V'\ge n.
\]
The region $l<2$ contributes $2^T$. For $2\le l\le n$ the two additional regions where one of the last two inequalities fails have disjoint interiors, since $2(ml-n)\ge(n-2)l$. For a block of size $h>0$ put $y$ equal to the total degree outside that block. Its additional region has $0\le y\le1$ and block degree between $2-y$ and $n-my$. Its contribution is
\begin{align*}
 &\frac{T!}{h!(T-h-1)!}\int_0^1 y^{T-h-1}
       \big[(n-my)^h-(2-y)^h\big]\,dy\\
 &\qquad=F_{T,h}(n)-F_{T,h}(2),\qquad
 F_{T,h}(b)=\sum_{i=0}^h\binom{T-1-i}{h-i}b^i .
\end{align*}
Expand $(y+b(1-y))^h$ and integrate each term to get the identity. For $h=0$ the difference is zero. For $h<T$ summing the geometric series gives
\[
 F_{T,h}(b)=[X^h]\frac{(1+X)^T}{1-(b-1)X}
 =\sum_{j=0}^h\binom Tj(b-1)^{h-j}.
\]
Since $r+s=T-1$, $F_{T,r}(2)+F_{T,s}(2)=2^T$. Consequently
\[
 \begin{aligned}
 e(J)&=n^g\big(F_{T,r}(n)+F_{T,s}(n)\big)\\
 &=n^g\left(\sum_{j=0}^{k-1}\binom Tj m^{k-1-j}
                      +\sum_{j=k}^T\binom Tj m^{j-k}\right).
 \end{aligned}
\]
In the second line we reversed the index in the $r$ sum. This proves \eqref{bin} for $k>0$ by Corollary~\ref{reduction} and Lemma~\ref{slice}. For $k\le0$ the binomial theorem and Proposition~\ref{low} give the same formula, completing Theorem~\ref{main}.

\begin{cor}\label{threshold}
For $k>0$ the log canonical threshold of the last ideal on the smooth slice is
\[
 \min\left\{\frac{N+(n-2)k}{n},\frac{2N+(n-2)T}{2n}\right\}.
\]
\end{cor}
\begin{proof}
Use invariance under integral closure and the monomial formula \cite[Example~1.9 and Property~1.15]{Mus}. Evaluate the inequalities on the diagonal and use $r\ge s=k-1$.
\end{proof}

\subsection{An extremal count and a recurrence}\label{sec:erdos}
Put $H=mp$, so $T=2H-1$. Extend the numerical expression
\eqref{bin} to both orientations and set
\[
 f_k=n^{-g}M_{n,g}(p+k),\qquad k\in\ZZ.
\]
The extension uses $f_{2H-k}=f_k$, by complementation in the
binomial sum. Consecutive $k$ may correspond to different
degree classes. There is a way of calculating the whole sequence
from the middle levels of a Boolean lattice.

\begin{prop}\label{prop:erdos}
Let $E_T(a)$ be the largest size of a family of subsets of a
$T$-element set with no chain of $a+1$ members. Then
\begin{align}
 f_H&=2^T+(m-1)\sum_{r=1}^{H-1}m^{r-1}
                  \big(2^T-E_T(2r)\big),\label{eq:middle}\\
 m(f_{k-1}+f_{k+1})-(m^2+1)f_k
     &=(m-1)\binom{T+1}k.\label{eq:reverse}
\end{align}
Use zero outside the binomial range. The sequence is strictly
convex and the minimum occurs only at the self-dual label $\nu=np$.
More generally, among strictly inclusion-increasing integer functions
$w$ on this Boolean lattice, the minimum of
\[
 \sum_S m^{\max(w(S),-1-w(S))}
\]
is $f_H$, attained only by $w(S)=|S|-H$.
\end{prop}
\begin{proof}
By Erd\H{o}s's chain theorem \cite[Theorem~5]{Er}, $E_T(a)$ is the
sum of the $a$ largest entries of the binomial row, taking the
whole row if $a\ge T+1$. The strip $-r\le w<r$ contains at most
$2r$ members of any chain. The centred grading $|S|-H$ attains
the bound $E_T(2r)$ simultaneously for every $r$. Expand
$m^e=1+(m-1)\sum_{r=1}^e m^{r-1}$ for the exponent $e$ above.
Sum over all $r\ge1$. Only finitely many terms are nonzero,
and each counts the complement of a strip with positive weight.
For the centred grading the terms vanish for $r\ge H$. This
proves \eqref{eq:middle} and minimality. Since each excess is
nonnegative, equality of the totals forces equality at every
level. In particular equality for $r=H$
forces $-H\le w\le H-1$ everywhere. On each maximal chain all
$2H$ values must occur in order, proving uniqueness.

Apply the left side of \eqref{eq:reverse} to
$m^{\max(j-k,k-1-j)}$ as a function of $k$. It vanishes except
at $j=k-1,k$, where it is $m-1$. Pascal's identity gives the
recurrence. Consequently
$m(f_{k-1}-2f_k+f_{k+1})=(m-1)^2 f_k+(m-1)\binom{T+1}k>0$.
\end{proof}

The centre and symmetry start the recursion. In genus two and
rank three, $E_3(2)=6$, so $f_2=8+(8-6)=10$. Equation
\eqref{eq:reverse} gives $f_1=14$ and $f_0=27$. Multiplying by
nine gives $90$ in degree zero and the two values $126,243$ in
Table~\ref{table} after orientation. In rank four, $E_5(2)=20$
and $E_5(4)=30$ give $f_3=68$ and then $f_2=120$, hence
$M_{4,2}(3)=1\,920$. The chain theorem supplies the extremal
count. The identification with lengths uses the geometric
reduction above.

\subsection{Local congruences on the transverse slice}\label{sec:slicecongruence}

Keep the notation of Theorem~\ref{localmain}. To distinguish a residue
characteristic from $p=g-1$ we write $\ell$ for the prime. Take the pointed
smooth slice after elimination in Section~\ref{sec:jets}, of dimension
$D=N+\max(0,-k)$, with the ideal $I$ of the fibre on it. Spread out
this germ with its point and parameters over a finitely generated
subring of $\CC$. Below we allow any map from this ring, after one
localisation, to the integers $\cO$ of a finite extension of
$\mathbb Q_\ell$. Let $\pi$ be a uniformiser and $q$ the residue
cardinality. For data over a number field this includes every finite
place outside a finite set and all finite extensions there.

Write $C_a$ for the number of solutions of $I$ modulo $\pi^a$ reducing
to the marked point. These are counts on the slice, without the free
directions along the reduced component. For $k>0$ write
$\mathcal J=\{\!\{r,s\}\!\}$ for the multiset of the two block sizes.

\begin{thm}\label{thm:congruence}
For $k>0$ put $b=\lceil a/n\rceil$, $h=\lceil a/2\rceil$ and
$t=q^{-1}$. For $a\ge1$ one has
\begin{equation}\label{eq:congruence}
 q^{-Na}C_a=t^{gb}\left(t^{Th}+
 \sum_{j\in\mathcal J}(1-t^j)\sum_{i=b}^{h-1}t^{ji+(T-j)(a-i)}\right).
\end{equation}
The outer sum counts both blocks even when $r=s$.
For fixed $n,g$ and known $q$, the two numbers $C_2,C_3$ recover the oriented
label $k$ in the full range, and hence the multiplicity
\eqref{bin}. For known $q$ and $k>0$, $C_2,C_3,C_4$ even recover
$n,g,k$ without prior knowledge of the rank and genus.
\end{thm}
\begin{proof}
Shrink the slice about the point so that its parameters give an
\'etale map to affine space taking the point to zero. For $k>0$ also
retain $I\subset J$ and a single equality $J^{e+1}=IJ^e$ from
Corollary~\ref{reduction}. All these data and identities descend
after adjoining finitely many coefficients and inverting finitely
many nonzero elements. In particular the last equality needs only
finitely many expressions of ideal generators. For $k\le0$ retain
the order bounds of Proposition~\ref{lowjet} in the parameter ideal.
Formal \'etaleness identifies the lifts at each depth with the parameter
vectors reducing to zero. For any such $\cO$-point the two
ideals $I,J$ when $k>0$ have equal orders by the power identity,
including infinite order at zero. This uses no assertion about
commutation of integral closure with reduction.

Normalise Haar measure to give $\cO^N$ volume one. By the
definition of $J$, every coordinate must have order at least $b$,
and the two orders of $(c,\vct u)$ and $(c,\vct v)$ must sum to at
least $a$. The last $g$ coordinates give $t^{gb}$. If both orders
are at least $h$ the other coordinates give $t^{Th}$. Otherwise the
smaller order $i<h$ is attained in just one block, of size $j$, since
$c$ must have order at least $a-i>i$. The volume in this block is
$(1-t^j)t^{ji}$ and the other $T-j$ coordinates give
$t^{(T-j)(a-i)}$. This proves \eqref{eq:congruence}.

Every equation has order at least two, so $C_2=q^D$. This detects
$k<0$ for known $n,g$ and gives $k$ in that case. For $k=0$ all
equations have order at least three, giving $C_3=q^{2N}$. For $k>0$,
\[
 C_3=q^{N+g}(q^r+q^s-1).
\]
This is strictly decreasing in $k$ since $r+s=T-1$ and $r\ge s$.
It starts at $q^{2N-1}$ for $k=1$.

Now keep $q$ fixed and assume only $k>0$. We recover $N$ from $C_2$ and recognise
$k=1$ by $C_3=q^{2N-1}$. For $k>1$ the
parenthesis in $C_3$ is prime to $\ell$, so
$v_\ell(C_3)/v_\ell(q)=N+g$ determines $g$. For $k=1$,
\eqref{eq:congruence} gives
\[
 C_4=\begin{cases}
 q^{2N},& n=3,\\
 q^{3N-2}+(q-1)q^{2N+g-1},& n\ge4 .
 \end{cases}
\]
The first case is recognised by $C_4=q^{2N}$, since the second
value is larger. In the second case $3N-2>2N+g-1$, so the valuation again gives
$g$. In all cases $N=(2n-1)(g-1)$ determines the missing parameter.
\end{proof}

Knowing $q$ matters in the full range. For $n=4$ and $g=3$,
the pairs $(k,q)=(0,\ell^{15})$ and $(-1,\ell^{14})$ both give
$(C_2,C_3)=(\ell^{210},\ell^{420})$. Indeed $N=14$ and the two
slice dimensions are $14$ and $15$, with no quadratic equations
in either case.

For $n=3$ and $g=2$, the labels $k=1,2$ of multiplicities
$126$ and $90$ give $q^9$ and $q^7(2q-1)$ solutions modulo
$\pi^3$, respectively. The recovery
uses the specific family of transverse ideals in this paper.

\begin{prop}\label{prop:lowdensity}
For $k\le0$ let $F$ be the vector of $-k$ initial forms of degree
$m$ from Proposition~\ref{low} in the chosen parameters. On the
unit sphere $U=\mathcal O^D\setminus(\pi\mathcal O)^D$ put
$Z_F(V)=\int_U V^{\ord F(y)}\,dy$, taking the integrand to be
zero for infinite order. With $X=q^{-D}Y^m$ one has
\[
 \int_{(\pi\mathcal O)^D}Y^{\ord I(x)}\,dx
   =(1-q^{-D})\frac{XY}{1-XY}
      +\left(\frac{X}{1-X}-\frac{XY}{1-XY}\right)Z_F(XY).
\]
In particular for $k=0$, $C_a=q^{N(a-\lceil a/n\rceil)}$ for all
$a\ge1$.
\end{prop}
\begin{proof}
After a further localisation the forms of degrees $m$ and $n$
have no common projective zero in the special fibre. Indeed the
projective incidence has closed image and its generic fibre is empty
by Proposition~\ref{low}. For $x=\pi^h y$ with $h\ge1$, $y\in U$,
the order-$m$ equations after division by $\pi^{mh}$ agree with
$F(y)$ modulo $\pi^h$. If $F(y)$ vanishes modulo $\pi$, one of the
remaining equations has order exactly $nh$. Consequently
\[
 \ord I(x)=mh+\min\{h,\ord F(y)\}.
\]
For $w=\ord F(y)$ sum $X^hY^{\min(h,w)}$ separately over
$1\le h\le w$ and $h>w$, then integrate over $U$. At $k=0$
the vector is empty, so $w=\infty$ and $\ord I(x)=nh$.
\end{proof}

\subsection{Poles of the local Igusa zeta function}\label{sec:igusa}
For an ideal with generators $f_i$ we use $Y=q^{-\sigma}$, so
$Y^{\ord I(x)}=(\max_i |f_i(x)|)^\sigma$ for $|\pi|=q^{-1}$.
We start in $\operatorname{Re}\sigma>0$. In the following calculation
$t=q^{-1}$, $b=\lceil a/n\rceil$ and $h=\lceil a/2\rceil$ as before.

\begin{thm}\label{thm:actualpoles}
Suppose $k>0$. Put
\[
 \lambda_*=\frac{T}{2}+\frac{g}{n},\qquad
 \lambda_j=\frac{N+(n-2)(T-j)}{n},\qquad
 d_j=g+2j-T,\qquad
 L_j'=\begin{cases}1&d_j=0,\\ n&d_j\ne0.\end{cases}
\]
With $L=\operatorname{lcm}(2,n)$ the reduced denominator of
$P(Y)=\sum_{a\ge1}q^{-Na}C_aY^a$, normalised at zero, is
\begin{equation}\label{eq:actualpoles}
 (1-q^{-L\lambda_*}Y^L)
 \prod_{j\in\{r,s\},\ j>0}(1-q^{-L_j'\lambda_j}Y^{L_j'}).
\end{equation}
The product runs over distinct positive sizes, without repetition. The same denominator holds
for the local integral $\int_{(\pi\cO)^N}Y^{\ord I(x)}\,dx$.
All poles are simple. The smallest pole modulus is $q$ to the
power of the log canonical threshold in Corollary~\ref{threshold}.
\end{thm}
\begin{proof}
Since $T$ is odd, $B_j=(1-t^j)/(1-t^{2j-T})$ is defined. Summing
\eqref{eq:congruence} gives
\[
 q^{-Na}C_a=
 \sum_{j\in\mathcal J}B_j t^{\lambda_j a+d_j(b-a/n)}
   +t^{\lambda_* a+g(b-a/n)}
     \begin{cases}E,&a\text{ even},\\ O,&a\text{ odd},\end{cases}
\]
where $E=1-\sum B_j$, $O=t^{T/2}-\sum B_j t^{j-T/2}$, with
both blocks counted. The distinct exponents $\lambda$ yield
different radii, since $\lambda_j-\lambda_*=(n-2)(T/2-j)/n$.
For a term $t^{\lambda a}w_a$ of period $l$ in the weight, the
pole at $Y=q^\lambda\zeta$, $\zeta^l=1$, survives exactly when
$\sum_{a=1}^l w_a\zeta^a\ne0$, by geometric summation.
For $j>0$ with $d_j\ne0$ this sum up to a nonzero constant is
$\sum_{a=1}^n(q^{d_j/n}\zeta)^a\ne0$. If $d_j=0$ the weight
is constant.

For the remaining term, substitution gives $E,O\ne0$ and
\[
 R=\frac EO=q^{(1-r+s)/2}
 \frac{q^{r+1}+q^r-1-q^{r-s}}{q^{r+1}+q^{s+1}-q-1}>0 .
\]
Choose an extension of $v_\ell$ to algebraic numbers and rescale
it to a valuation $v$ with $v(q)=1$. The denominator of the fraction is a unit. For $r=s$
we get $v(R)\ge1/2$, and for $r>s$ we get
$v(R)=(1-r+s)/2\le-1/2$ since $r-s$ is even.
For odd $n$, the Chinese remainder theorem separates the Fourier
sum over $2n$ into the nonzero geometric sum for $d=g$ and a
factor $E\pm O$, nonzero since $R\ne1$.

For even $n$, pair the odd and even terms in the sum over $n$.
Writing $z=q^{g/n}\zeta$ gives
$q^{-g}z(O+Ez)\sum_{i=0}^{n/2-1}z^{2i}$. Cancellation would
require $R=q^{-g/n}$, hence $r>s$ and $n(r-s-1)=2g$ by
valuation. The fraction in the display for $R$ would have to be one.
The numerator minus the denominator is
$(q^s-1)(q^{r-s}-q)$, forcing $s=0$. But then
$n(r-1)=n(2(n-1)(g-1)-3)>2g$ for even $n\ge4$.
Thus every indicated pole survives. Finally the integral is
$q^{-N}+(1-Y^{-1})P(Y)$ by differencing the tails, and all
radii exceed one. Taking $\min(\lambda_r,\lambda_*)$ gives the
last assertion.
\end{proof}

\subsection{From the local poles to transverse monodromy}\label{sec:localmono}

For a monomial ideal the normal fan gives candidates for the real
parts of Igusa poles \cite[\S2 and Theorem~1.4]{HMY}. Here one can
also compute the complex monodromy of the original equations on the
slice. Retain $k>0$. Let $F$ be the map from the complex slice to
$\CC^N$ given by the $N$ coordinates of the final Hitchin coefficient.
For a general $b\in\CC^N$ follow the local solutions of
$F(x)=\tau b$ around a small circle about $\tau=0$.

\begin{thm}\label{thm:localmono}
On the $M_{n,g}(\nu)$ sheets, the monodromy has the following
cycle counts, with $L=\operatorname{lcm}(2,n)$.
\[
 \begin{array}{ccl}
 \text{Length}&\text{Number}&\text{Contribution}\\[2pt]
 L & \displaystyle\frac{2n^g}{L}\binom{T-1}{s}&\text{central facet}\\[5pt]
 n & n^g F_{T-1,j-1}(n)&\text{each positive block size }j\text{ in }\mathcal J
 \end{array}
\]
Here $F_{T,h}$ is as in the volume
calculation, both blocks count when $r=s$, and counts of equal
lengths are added. This permutation gives the Verdier monodromy
of $I$ on a general normal direction, up to inversion. In particular,
if $\sigma_0$ is a pole of the integral in Theorem~\ref{thm:actualpoles}
after $Y=q^{-\sigma}$, then $\exp(2\pi i\operatorname{Re}\sigma_0)$
is a monodromy eigenvalue there.
\end{thm}
\begin{proof}
The map $F$ of complex analytic germs is finite since the zero fibre is isolated, and flat
since the source is smooth and the parameters form a regular sequence.
Its degree is the length in Corollary~\ref{reduction}. Blow up zero
in the target and normalise the pullback to the source. Flat base
change identifies the pullback with the blow-up of $I$. Its
normalisation is the normalised blow-up of $J$ by
\eqref{normalpowers} and is finite over the blown-up target.
For the corresponding algebraic diagram one may shrink the source
to the quasi-finite flat locus about the marked point. The same
blow-up and normalisation describe the exceptional fibre there.
Finiteness at the point can also be read on completions, since
the pulled-back parameters generate a primary ideal for the maximal
ideal. We use no finiteness assertion for the uncompleted local rings.

The parameters of the slice are \'etale coordinates. We may therefore
compute the normalised blow-up of $J$ in the affine monomial model,
since normalisation commutes with \'etale base change and the marked
point has residue field $\CC$. The exceptional primes are indexed by the compact facets $Q$ of
$\mathcal P$. Write $e_Q$ for the integral distance of $Q$ from zero,
measured by its primitive normal. The pullback of the target exceptional
divisor has order $e_Q$ there, and the map of the exceptional prime
to $\PP^{N-1}$ has degree the normalised lattice volume of $Q$. Volumes in
the affine span of $Q$ use the induced lattice and the factor $(N-1)!$.
Here is a direct verification in the local coordinates. The
normalised Rees algebra of the affine monomial model is the
monomial algebra of the cone over
$\mathcal P$ with its degree-zero orthant. A compact facet cuts
out the face algebra with degree-$a$ basis indexed by
$aQ\cap\ZZ^N$. The corresponding valuation is the primitive
normal on monomials, with minimum $e_Q$ on $J$. These are all
the exceptional primes by the normal fan description
\cite[\S2]{HMY}. The pulled-back hyperplane bundle is the
tautological $\cO(1)$, since $I$ and $J$ generate the same
invertible ideal there. The leading term of the face algebra's
Hilbert function therefore gives the degree assertion. Equivalently,
$e_Q$ times this degree is the normalised volume of the pyramid
$\operatorname{conv}(0,Q)$.

Each exceptional prime dominates the target exceptional divisor
by finiteness. Over a general direction all such primes are disjoint
and smooth, the normalisation is smooth and the restrictions are
\'etale. Local analytic coordinates then give the map
$(z,w)\mapsto(z^{e_Q},w)$, by extracting an $e_Q$th root of a unit.
Thus each point above the direction contributes one $e_Q$-cycle.
For the Verdier interpretation use the deformation to the normal
cone \cite[\S2]{VPV}. By flat base change this has equations
$F(x)=\tau y$. Near $y=b$ with $\tau\ne0$ small its sheets over a
ball in $y$ form the same covering as at $b$, since the directions
stay in the above open and the map is finite. As $\tau\to0$ all
solutions tend uniformly to the marked point on a smaller ball.
Thus the nearby fibre consists of disjoint contractible pieces
permuted as asserted.

It remains to compute the pyramid volumes. In the first $T$
coordinates the central facet is given by $l=2$. For each positive
block of size $j$, writing $y$ for the total degree outside the
block and $x$ for its own degree, there is also the facet
$x+my=n$, $0\le y\le1$. These are precisely the compact facets
by \eqref{ineq}. The full facets are their joins with the simplex
of degree $n$ in the last $g$ coordinates. Thus the respective
distances are $L$ and $n$, and the pyramid volumes acquire the
factor $n^g$ as in the volume calculation. The block pyramid in
the first $T$ coordinates has $y\le x\le n-my$, $0\le y\le1$.
Its normalised volume is
\[
 \frac{T!}{j!(T-j-1)!}\int_0^1 y^{T-j-1}
       \big((n-my)^j-y^j\big)\,dy
 =F_{T,j}(n)-\binom{T-1}{j}=n F_{T-1,j-1}(n).
\]
Subtracting these volumes from $F_{T,r}(n)+F_{T,s}(n)$ leaves
$2\binom{T-1}s$ for the central pyramid, also when $s=0$.
Dividing by the respective distances proves the counts.
Finally every real part in the pole formula is an integer
multiple of $1/L$, and the central cycles realise every $L$th
root of unity.
\end{proof}

For $n=3,g=2,k=1$ this gives $36$ triples and three sextuples on
the $126$ sheets. The same number is a microstalk dimension by
Corollary~\ref{microcor}. The permutation here acts on the local
Hitchin fibre. Identifying this action on the microstalk would
require a further comparison.

At $k=0$ the same construction gives $n^{N-1}$ cycles of length $n$.
Indeed the $N$ initial forms of degree $n$ have no common projective
zero by Proposition~\ref{low}. They give a finite homogeneous map of
degree $n^N$ by the regular sequence calculation. Choose $b$ with
reduced fibre for this map. Substituting $\tau=w^n$, $x=wX$ and
dividing by $w^n$ lifts each of the $n^N$ solutions uniquely near
$w=0$ by the implicit function theorem. The deck action on the
initial solutions is scalar multiplication by $n$th roots of unity
up to inversion, and is free.

\begin{cor}\label{cor:localpc}
Let $k>0$. Fix an $\ell$-adic realisation of the slice and a
general direction $b$ as above over a finite extension
$F_0/\mathbb Q_\ell$. After a finite enlargement of $F_0$, for every sufficiently
small $\tau\in F_0^\times$ the transverse sheets near the marked
point are a disjoint union of the finite \'etale schemes
$z^e=\tau$, one for each cycle of length $e$ in
Theorem~\ref{thm:localmono}. Their least closed-point degree and
index both equal
\[
                 [F_0(\tau^{1/n}):F_0].
\]
\end{cor}
\begin{proof}
Use the algebraic blow-up diagram above. Enlarge $F_0$ to contain
the $L$th roots of unity, the points over the direction $b$ and,
at each point, an $e$th root of the value of the unit multiplying
the $e$th power of the normal parameter. The same coordinate changes
now converge on small nonarchimedean balls by the implicit function
theorem, since the characteristic is zero. To see that these charts exhaust the geometric sheets,
take the algebraic inverse image of the target line near the
marked point. There the map is \'etale on the punctured inverse image
near the fibre by the local normal forms. Thus the line section
is generically reduced, and it is Cohen--Macaulay by flatness.
The sum of the orders of $\tau$ on its normalisation is its
intersection length with $\tau=0$. Indeed the quotient of the
semilocal normalisation by the local ring has finite length.
Multiplication by $\tau$ on this quotient has kernel and cokernel
of equal length. Applying the snake lemma gives the assertion.
The branches found over $b$ already account for this length,
so on every branch the coordinate above gives $\tau=z^e$.
Finiteness of normalisation keeps lifts of sufficiently close
points in the union of these charts. Indeed the affine coordinates
upstairs satisfy monic equations with bounded coefficients, and
a function vanishing on the fibre has a power in the extended
maximal ideal. Applying this to products of the ideals of the
points above the origin proves the assertion uniformly over
finite extensions.
All root fields contain $F_0(\tau^{1/n})$, and a block with
$j=r>0$ provides a field equal to it. This gives both assertions.
The resulting distribution under variation of the unit part
of $\tau$ is \eqref{eq:operlocal} with $D=n$.
\end{proof}

\subsection{Valuations of subregular multiplicities as the genus varies}\label{sec:adicwall}

Fix $n$ and $k\ge1$ and vary the genus subject to $k\le m(g-1)$.
For each prime $\ell\mid n$ put
\[
 v=v_\ell,\quad e=v(n),\quad \delta=v(n-2),\quad c=v(2),
 \qquad \epsilon_\ell(g)=v\big(M_{n,g}(g-1+k)\big)-ge-\delta .
\]
Here $v(\ell)=1$. In particular $p$ continues to denote $g-1$.
The following distinction between the first and subsequent values
of $k$ persists in a suitable fixed degree class.

\begin{thm}\label{thm:adicwall}
All $\epsilon_\ell(g)$ are nonnegative. For $k=1$ they vanish identically.
For each $k\ge2$ one can fix a degree class $d\bmod n$ such that
every tuple of sufficiently large integers $(r_\ell)_{\ell\mid n}$
is attained as $(\epsilon_\ell(g))_{\ell\mid n}$ on a set of genera of positive
natural density with $g-1+k\equiv-d\pmod n$.
\end{thm}

\begin{proof}
Set $h=k-1$, $X=T-1=2mp-2$, $\lambda=n^2/m$. The correction in
\eqref{correction} can be written
\begin{equation}\label{eq:adicpolynomial}
 m^k f_k=n^T+(m-1)m^h P_h(X),\qquad
 P_h(X)=\sum_{a=0}^h\lambda^a\binom{X-2a}{h-a}.
\end{equation}
Indeed, subtract $n^T$ and divide by $(m-1)m^h$. The resulting sum
is the coefficient of $z^h$ in
\[
 \frac{(1+z)^{T+1}}{(1-mz)(1-z/m)}
 =\frac{(1+z)^X}{1-\lambda z/(1+z)^2}.
\]
The binomials in $P_h$ are polynomials, also for negative arguments.
Since $m$ is an $\ell$-adic unit, continuity from the nonnegative
integers gives $P_h(\ZZ_\ell)\subset\ZZ_\ell$. As $eT>\delta$ and
$P_0=1$, this proves nonnegativity and the assertion at $h=0$.
For fixed $h$, $v(P_h(X))=O(\log g)$ since $m^hP_h(X)$ is a
positive integer of polynomial growth. Consequently
\begin{equation}\label{eq:excess}
 \epsilon_\ell(g)=v(P_h(X))
\end{equation}
for all sufficiently large $g$. When $n$ is a power of $\ell$
this holds for every admissible genus. Indeed the correction
$(m-1)m^h P_h(X)$ is strictly between zero and $n^T$.
For the upper bound, in the sum
$\sum_{i=0}^h\binom Ti(m^{2h+1-i}-m^i)$ use $2h+1\le T$
to bound each difference by $m^{T-i}$. The binomial theorem
then gives the strict upper bound.

We construct a simple zero in the range of $X$ over $\ZZ_\ell$.
Suppose $h\ge1$, let $D=\lfloor\log_\ell h\rfloor$, $L=D+1$,
and choose
\[
 j=\begin{cases}
 \ell^D-1&\ell\ne2,\\
 \max(0,2^D-2)&\ell=2.
 \end{cases}
\]
For $0\le j<h$ the derivative $A_j$ of $\binom Xh$ at $j$ satisfies
\[
 -v(A_j)=b_j=v\left(h\binom{h-1}j\right)\le D .
\]
Indeed $b_j=v(h!)-v(j!)-v((h-1-j)!)$, and each power of $\ell$
up to $h$ contributes at most one. We claim that
\[
 Q(Y)=\frac{P_h(j+\ell^L Y)}{\ell^L A_j}\in\ZZ_\ell[Y],
 \qquad Q(Y)\equiv Y+Q(0)\pmod\ell.
\]
The term $a=0$ is $Y\prod_{0\le i<h,\ i\ne j}
(1+\ell^L Y/(j-i))$. For $1\le a\le h$ with $2a\le j$ the
binomial again vanishes at $X=j$. Relative to $A_j$ its derivative,
including $\lambda^a$, is up to sign
\[
 \lambda^a\frac{h!}{(h-a)!}\frac{(h-j+a-1)!}{(h-j-1)!}
                 \frac{(j-2a)!}{j!}.
\]
The valuation of $j!/(j-2a)!$ equals that of $(2a)!$ for odd $\ell$
and of $(2a+1)!$ for $\ell=2$, by the choice of $j$.
Both are strictly less than $2a$ in their respective valuations.
The remaining linear factors after normalisation are congruent
to one, so this term vanishes modulo $\ell$.

If $2a>j$, then $2a\ge L$ by the choice of $j$.
The polynomial $\binom{j+\ell^L Y-2a}{h-a}$ has integral
coefficients and constant reduction. To see this, expand by
Vandermonde's identity and use, for $1\le i\le h$,
\[
 \binom{\ell^L Y}{i}=(-1)^{i-1}\frac{\ell^L Y}{i}
        \prod_{t=1}^{i-1}(1-\ell^L Y/t)\in\ell\ZZ_\ell[Y].
\]
Since $v(\lambda^a)\ge L\ge L-b_j$, this proves the claim.

Hensel lifting gives a unique zero $\alpha_j$ of $P_h$ in
$j+\ell^L\ZZ_\ell$. Indeed $Q$ is an isometry, since its divided
difference reduces to one. Thus on this ball
\[
 v(P_h(X))=v(X-\alpha_j)-b_j.
\]
Moreover $\alpha_j\equiv j\pmod{\ell^{2e}}$ since
$v(P_h(j))\ge2e$. Put $p_\ell=(\alpha_j+2)/(2m)\in\ZZ_\ell$,
using the even choice of $j$ at two.
Choose $d\equiv-k-p_\ell\pmod{\ell^e}$ for each $\ell\mid n$.
For $r_\ell+b_j\ge\max(L,e+c)$ the condition
\[
 v_\ell(p-p_\ell)=r_\ell+b_j-c
\]
imposes this degree class and gives $\epsilon_\ell(g)=r_\ell$ for large
$g$. By the Chinese remainder theorem these conditions have joint
density $\prod_{\ell\mid n}(1-\ell^{-1})\ell^{c-r_\ell-b_j}$,
where $j,b_j,c$ are chosen at each prime.
\end{proof}

Each of these components meets the stable Higgs locus by
Theorem~\ref{main}. By Corollary~\ref{microcor} the generic
microstalk dimensions have the same valuations.
For $k=2$ the root is $-n^2/m$, so $p_\ell+1=n(n-2)/(2m^2)$.
This is divisible by $\ell^e$ even at two, and one can take
$d\equiv-1\pmod n$. For example, $n=6$, $g=12$ give
$(\epsilon_2,\epsilon_3)=(6,2)$ since $mP_1(X)=576$ and $T=109$.
In rank three,
$P_1(X)=(8g-3)/2$, so $\epsilon_3(g)=v_3(8g-3)$ in every genus.
In particular the density of $\epsilon_3(g)=r$ is $2/3^{r+1}$ for $r\ge0$.

Keep $h=k-1$ and $X=2mp-2$. For any fixed $\ell\mid n$ put
$b_j=v_\ell(h\binom{h-1}j)$ for $0\le j<h$.

\begin{cor}\label{cor:adictail}
For a fixed $\ell\mid n$, if $h\ge1$ and $h<\ell^B$, $B=2e+v(h)$, then the polynomial $P_h$
splits into distinct linear factors over $\mathbb Q_\ell$.
For $r\ge B$ the natural density of genera with $\epsilon_\ell(g)\ge r$
is exactly
\[
 \sum_{\substack{0\le j<h\\ \ell^c\mid j}}\ell^{c-r-b_j}.
\]
\end{cor}
\begin{proof}
Use every $0\le j<h$ with $L=B$. Since $B-b_j\le 2e$,
Vandermonde's argument applies to all $a\ge1$. This gives one
root in each of $h$ disjoint balls. Outside their union,
$v(P_h(X))=v(\binom Xh)$ by factorisation, as the leading
coefficient is $1/h!$. This valuation is at most $B-1$.
Indeed for each $1\le t<B$ the count of $0\le j<h$ congruent
to $X$ modulo $\ell^t$ exceeds $\lfloor h/\ell^t\rfloor$ by at
most one, and higher powers contribute zero. Inside each accessible
ball the required congruence is $X\equiv\alpha_j\pmod{\ell^{r+b_j}}$,
of density $\ell^{c-r-b_j}$. Now use \eqref{eq:excess}.
\end{proof}

\begin{prop}\label{prop:squarefree}
For every $n\ge3$ and $h\ge1$ the polynomial $P_h$ is squarefree.
Consequently, for any $\ell\mid n$ there is a positive rational
number $C$ such that the natural density of genera with
$\epsilon_\ell(g)\ge r$ equals $C\ell^{-r}$ for all sufficiently large $r$.
\end{prop}
\begin{proof}
Switch primes. Choose a prime $q\mid m$ with $q$ odd if possible.
Write $w=v_q$, $t=m/n^2$, $d_0=w(t)>0$. Put
\[
 R(y)=h!t^h P_h(y/t)
 =h![z^h]\frac{(1+tz)^{y/t}}{1-z/(1+tz)^2}
 =\sum_{i=0}^h\frac{h!}{i!}\prod_{a=2h-2i}^{2h-i-1}(y-at).
\]
Let $\alpha$ be any root over $\overline{\mathbb Q}_q$ and
$\gamma=w(\alpha)$. Monicity gives $\gamma\ge0$, while
$\gamma<1/(q-1)$. Otherwise each term with $i>0$ would have
valuation strictly greater than $w(h!)$, since
$w(i!)=\sum_{a\ge1}\lfloor i/q^a\rfloor<i/(q-1)$.

Use $\zeta=n^2$, so $\zeta=(1+t\zeta)^2$ and $w(\zeta)=0$.
In differentiating the coefficient expression at $y=\alpha$
we may subtract $\log(1+t\zeta)/t$ times $R(\alpha)=0$. Thus
\[
 R'(\alpha)=h![z^h](1+tz)^{\alpha/t}G(z),\qquad
 G(z)=\frac{\log(1+tz)-\log(1+t\zeta)}
                 {t(1-z/(1+tz)^2)}=\sum_{i\ge0}G_i z^i.
\]
The logarithm at $1+t\zeta$ is given by its convergent $q$-adic
series. Factoring the denominator with
$(1+tz)^2-z=(1-z/\zeta)(1-t^2\zeta z)$ gives
\[
 w(G_i)\ge id_0-\lfloor\log_q(i+1)\rfloor .
\]
Indeed the coefficient of $z^i$ in the divided difference
of $\log(1+tz)/t$ at $z,\zeta$ is a sum over $a\ge i+1$ of
$(-t)^{a-1}\zeta^{a-1-i}/a$. Its termwise bound
$(a-1)d_0-\lfloor\log_q a\rfloor$ is nondecreasing.
The remaining factor $-\zeta(1+tz)^2/(1-t^2\zeta z)$ has
coefficient valuations at least $id_0$.

Relative to $h\gamma$, the valuation of the term from $G_i$ is
\[
 w(G_i)+w\left(h!/(h-i)!\right)-i\gamma,
\]
as $w(\alpha-at)=\gamma$. We consider only $i\le h$. For odd $q$ or $d_0\ge2$, $G_0$
is a unit by the logarithm series, and every $i\ge1$ gives
strictly positive relative valuation. Indeed
$id_0-\lfloor\log_q(i+1)\rfloor\ge i/(q-1)$, using
$1+u(q-1)\le q^u$ for integers $u\ge0$.

The remaining case is $n=3$, $q=2$, $d_0=1$. Here
$w(G_0)=1$ since $2\log 3=\log 9$, and $G_1$ is a unit
by comparing linear coefficients after multiplying by
$1-z/(1+tz)^2$. The first two relative valuations are $1$ and $w(h)-\gamma$.
They are distinct, since for even $h$ reduction of $R$ modulo two
gives $y^h$ and hence $\gamma>0$. For $i=2$ the lower bound
$1+w(h)-2\gamma$ exceeds $w(h)-\gamma$. For $i=3$ the bound
$1+w(h(h-1)(h-2))-3\gamma$ exceeds one for even $h$, and exceeds
$-\gamma$ for odd $h$. For $i\ge4$ the relative valuation exceeds
one since $w(h!/(h-i)!)\ge w(i!)\ge1+\lfloor\log_2(i+1)\rfloor$,
as follows by summing the floors. In all cases the least valuation
is attained once, proving $R'(\alpha)\ne0$.

Return to $\ell\mid n$. Write $F=h!m^hP_h$, $A=v_\ell(h!)$
and $D=v_\ell(\operatorname{disc}F)$, with discriminant one
in degree one. We give a threshold for the density formula.
The leading coefficient of $F$ is a unit, so all its roots are
integral. Suppose $r+A>D$ and $v_\ell(P_h(X))\ge r$.
Choose a closest root $\alpha$ in an algebraic closure. For
$\beta\ne\alpha$ the ultrametric inequality gives
$v_\ell(X-\beta)\le v_\ell(\alpha-\beta)$, so
\[
 \sum_{\beta\ne\alpha}v_\ell(X-\beta)
 \le v_\ell(F'(\alpha))\le D/2 .
\]
Consequently $v_\ell(X-\alpha)>D/2$. The closest root is unique
and hence rational over $\mathbb Q_\ell$. Conversely, the condition
at a rational root is exactly
$v_\ell(X-\alpha)\ge r+A-v_\ell(F'(\alpha))$, since on that
ball all other distances are constant. These balls are disjoint.
As $p$ runs through the positive integers, $X=2mp-2$ is
equidistributed modulo every $\ell^a$ on $\ell^c\ZZ_\ell$, since
$m$ is a unit and $c=v_\ell(2)$. Thus \eqref{eq:excess} and
residue counting give the constant
\[
 C=\sum_{\substack{P_h(\alpha)=0\\ \alpha\in\ell^c\ZZ_\ell}}
       \ell^{c+v_\ell(P_h'(\alpha))}.
\]
Theorem~\ref{thm:adicwall} provides at least one such root.
\end{proof}

For a prescribed $d\bmod n$, write $C_{\ell,d}$ for the same
sum restricted to $(\alpha+2)/(2m)\equiv-d-k\pmod{\ell^e}$.
Take $r_\ell$ large enough at each prime that $r_\ell+A>D$ and
$r_\ell+A-\lfloor D/2\rfloor\ge e+c$ with the corresponding local
constants. Then the density among \emph{all} genera of the joint
conditions $p+k\equiv-d\pmod n$ and $\epsilon_\ell(g)=r_\ell$ for
every $\ell\mid n$ is exactly
\[
 \prod_{\ell\mid n} C_{\ell,d}(1-\ell^{-1})\ell^{-r_\ell}.
\]
Indeed each ball now fixes the local degree class. Subtracting the
next smaller balls and using the Chinese remainder theorem gives
the product. A zero factor excludes that degree class at these
precisions, apart from any finite exceptions to \eqref{eq:excess}.

\section{Hilbert series at the first positive value of \texorpdfstring{$k$}{k}}\label{sec:graded}
Suppose $k=1$, so $\nu=g$, $s=0$ and $r=T-1$. We bound each
graded piece using determinantal equations and the two divisor
exclusions. The bounds sum to the multiplicity computed from the
volume of $J$ in Section~\ref{sec:volume}, forcing equality in
every degree and giving \eqref{hilbfirst}.

\subsection{Terms of degree \texorpdfstring{$n$}{n}}
Write $b_*=B_0$ and $a_i=A_i$ for the chosen sections of \eqref{linAB}, so $b=cb_*$ and $a=ca_0+\sum u_i a_i$. Use the independent vectors $a_i b_*$ as part of a basis of $H^0(K^n)$, leaving $g$ complementary vectors. Take coordinates of $-h_n$. The quadratic parts are $c^2,cu_i$ and zero in the complementary directions. Every homogeneous term below degree $n$ belongs to $(c^2,c\vct u)$ by \eqref{normalpowers} and the inclusion $I\subset J$. We can therefore write the generators as
\begin{equation}\label{system}
 f_0=c^2+O(\mm^n),\quad f_i=cu_i+O(\mm^n)\ (1\le i\le r),\quad
 g_j=O(\mm^n)\ (1\le j\le g).
\end{equation}
Indeed subtract multiples of the first $r+1$ generators with coefficients of positive order, in increasing degrees $3,\ldots,n-1$. Each row operation matrix is the identity modulo $\mm$. On $c=0$ these changes preserve the degree-$n$ terms since all the generators there already have order at least $n$. Write $T_0,D_i,P_j$ for the degree-$n$ parts on $c=0$ of $f_0,f_i,g_j$, respectively, in $S_0=\CC[\vct u,\vct z]$. Locally their vector is
\begin{equation}\label{jet}
 a Q_m+z_{\rm loc}^{\,n}
\end{equation}
by \eqref{char} and Proposition~\ref{straight}, since $Q$ restricted to $c=0$ has order at least $m$. Put
\[
 B_{\rm gr}=\CC[\vct z]/(P_j(0,\vct z)\mid 1\le j\le g),\]
\[
 Q_0=S_0\Big/\left(P_1,\ldots,P_g,T_0,\,
 I_2\begin{pmatrix}u_1&\cdots&u_r\\ D_1&\cdots&D_r\end{pmatrix}\right),
\]
where $I_2$ means the ideal of the two-row minors.

\begin{lem}\label{q0}
The rings $B_{\rm gr}$ and $Q_0$ are Artinian. Their Hilbert series are
\[
 H_{B_{\rm gr}}(t)=L_n(t)^g,\qquad
 H_{Q_0}(t)=L_n(t)^{g+1}\frac{L_n(t)^r-t^m}{L_m(t)}.
\]
\end{lem}
\begin{proof}
When $\vct u=0$ the degree-$n$ vector at $c=0$ is $\omega^n$ for the free form $\omega$. Its projection modulo $b_* H^0(A)$ cannot vanish for $\omega\ne0$ by Lemma~\ref{cube}. Hence the $g$ defining forms of degree $n$ of $B_{\rm gr}$ are a regular sequence.

At a common zero of the equations for $Q_0$ with $\vct u\ne0$, the vector $(D_i)$ is proportional to $(u_i)$. The whole degree-$n$ vector is then a scalar multiple of $b_*\sum u_i a_i$. But on the zero divisor of $a'=\sum u_i a_i$ the vector restricts to $z_{\rm loc}^n$ by \eqref{jet}. The resulting section with zero $n$th power has boundary $\pm\beta$, contradicting Lemma~\ref{jets}. This proves the claim of finite length also for $Q_0$.

To compute its series start with the generic determinantal ring
\[
 B'=\CC[\vct u,\vct y]\Big/I_2
 \begin{pmatrix}u_1&\cdots&u_r\\ y_1&\cdots&y_r\end{pmatrix},
 \qquad \deg u_i=1,\quad\deg y_i=n .
\]
It has dimension $r+1$ and is Cohen--Macaulay by the theorem of Eagon and Northcott \cite{EN} for maximal minors of expected height. For clarity, the rank-one parametrisation $u_i=Xw_i$, $y_i=Yw_i$ has image of dimension $r+1$. Modulo the minors, a monomial using $a$ entries of the first row and $b$ of the second is determined by the multiset of its $a+b$ column indices. The relations exchange indices between rows, and distinct multisets give linearly independent images for fixed $(a,b)$. This also proves the parametrisation has precisely the stated kernel. Hence
\[
 H_{B'}(t)=\sum_{a,b\ge0}\binom{r-1+a+b}{a+b}t^{a+nb}
 =\frac{(1-t)^{-r}-t^m(1-t^n)^{-r}}{1-t^m}.
\]
Adjoin the $g$ degree-one variables $\vct z$. The $r+g+1$ forms of degree $n$
$y_i-D_i$, $P_j$ and $T_0$ form a homogeneous system of parameters by the finite-length result. They are a regular sequence. Multiplication of the last display by $(1-t^n)^{r+g+1}/(1-t)^g$ yields the asserted series.
\end{proof}

\subsection{A bound on every graded piece}
Let $G=\gr_{\mm}(R/I)$, using the image of $\mm$ for the filtration. In $G$ the relations $c^2=cu_i=0$ hold. The ideal generated by $c$ is a graded quotient of $B_{\rm gr}$ shifted up by one degree. Indeed multiplication by $c$ kills the terms involving $c$ or $\vct u$ in the degree-$n$ initial forms of $g_j$. In $G/(c)$ the degree-$n$ classes $P_j$ vanish. Taking the degree-$(n+1)$ parts of
\[
 u_i f_0-c f_i,\qquad u_i f_j-u_j f_i
\]
and reducing modulo $c$ gives the relations $u_iT_0=0$ and $u_iD_j-u_jD_i=0$. They hold also when the degree-$(n+1)$ part is identically zero. Since $P_j=0$ in this quotient and $u_iT_0=0$, we obtain $P_j(0,\vct z)T_0=0$. Therefore the ideal generated by $T_0$ in $G/(c)$ is a graded quotient of $B_{\rm gr}$ shifted up by $n$, and the further quotient by $T_0$ is a quotient of $Q_0$. Coefficientwise we get
\begin{equation}\label{squeeze}
 H_G(t)\ \preceq\ H_{Q_0}(t)+(t+t^n)H_{B_{\rm gr}}(t)
        =\frac{L_n(t)^{N}+(t+\cdots+t^{n-2})L_n(t)^g}{L_m(t)}.
\end{equation}
Here $g+r+1=N$. The right hand side is a polynomial by its construction.

The bound shows that $I$ is $\mm$-primary. It is generated by a system of parameters, so $\len(R/I)=e(I)\ge e(J)$ by $I\subset J$. The volume computation in Section~\ref{sec:volume} gives $e(J)=(n^N+(n-2)n^g)/m$ for $k=1$. This is the value of the right hand side of \eqref{squeeze} at one. Equality of the totals forces equality in every degree. Lemma~\ref{slice} proves \eqref{hilbfirst}, completing the proof of Theorem~\ref{localmain}.

\section{Very stable chains and the wall}\label{sec:fixed}

Assume here that $(n,d)=1$ and $0<\nu<np$ in the chosen orientation.
Consider the fixed Higgs bundle
\[
 F=\left(V\oplus UK\oplus\cdots\oplus UK^{m-1},\Phi_0\right)
\]
of Proposition~\ref{stabconstant}, for general $U,W,\beta$. The field
shifts down the long chain and enters $U\subset V$ at the bottom.
For each pair in a dense open of $Z_\nu$, the limit at infinity
is the fixed pair $F$ formed from its own data $(U,W,\beta)$. Indeed,
conjugate $t\Phi$ by the automorphism of the local splitting
with weight zero on $V$ and weight $i$ on $UK^i$. This fixes
the original shift. In the gluing matrices of Proposition~\ref{dense},
the $j$th power of the shift acquires the factor $t^{-j}$ and the
entry from $L$ to $W$ the factor $t^{1-m}$. These terms vanish at
infinity for $j>0$, while the entry representing $\beta$ survives.

We call a fixed pair very stable if its attracting cell at zero
meets the nilpotent cone only at that pair, and wobbly otherwise.

\begin{prop}\label{fixedprop}
The Hausel--Hitchin character quotient at $F$ is
\begin{equation}\label{virtual}
 \frac{L_n(t)^N}{L_m(t)^k}.
\end{equation}
For $k\le0$ the general $F$ is very stable. For $k>0$ every point
of its connected fixed component is wobbly.
\end{prop}

\begin{proof}
With the compensating weights just specified, $\cZ$ has nonpositive
weights. Indeed its off-diagonal arrows have weights zero and $1-m$,
and its powers of the shift have nonpositive weight. The trace pairing
identifies $\cQ$ with $K\cZ^\vee$ with an extra weight one. Hence
\eqref{tangent} identifies the positive tangent space with $H^0(\cQ)$.
In \eqref{twoexact} the terms $K,A$ in $\cR$ have weight one, and
$B$ has weight $m$. This follows by reading an infinitesimal
variation from $U$ to $W$ and from $W$ to $L$, respectively, with
the extra weight one on the field. Since $\alpha=0$ and $\beta\ne0$,
the map to $H^1(K)$ is still onto. Thus \eqref{S} has weight-one
dimension $g+h^0(A)-1=N-k$ and weight-$m$ dimension $\max(k,0)$.
Also $H^1(\cR)=H^1(B)$ has dimension $\lambda$ and weight $m$.
The cokernel on sections of the first surjection of \eqref{twoexact}
is all of $H^1(\cR)$. Indeed $H^1(\cQ)$ is dual to $H^0(\cZ)$ up
to weight and is one-dimensional by stability. The map to $H^1(K)$
from the trace term is onto, hence an isomorphism.

Relative to the Hitchin base, the changes in the positive tangent
dimensions at weights $1,m,n$ are therefore $N-k,k,-N$, with zero
change elsewhere. The quotient of symmetric-algebra characters is
\[
 (1-t^n)^N(1-t^m)^{-k}(1-t)^{k-N},
\]
giving \eqref{virtual}. The dimensions are locally constant on the
smooth fixed locus. For $k>0$, a primitive $m$th root of unity gives
a pole, since $(m,n)=1$. Very stability would imply polynomiality by
\cite[Corollary~5.4]{HH}.

For the displayed pair one can also see wobbliness directly when
$k>0$. Choose $0\ne b\in H^0(B)$ and extend the composite
$V\twoheadrightarrow W\xrightarrow{b} LK$ by zero on the other
summands to a Higgs field $\psi$. Then $\Phi_0+s\psi$ is nilpotent.
For $s\ne0$ it takes $W$ through the long chain into $U$, giving
one Jordan block at the generic point. Stability holds near $s=0$
by openness. The compensating action sends $s$ to $t^m s$, so
these pairs lie in the attracting cell of $F$.

For $k\le0$, use the attracting cell of $F$ at zero. It is smooth at
$F$ with the positive tangent space just computed \cite[Proposition~2.1 and (2.7)]{HH}.
At a stable point the framed ordinary Higgs locus is smooth of the
expected dimension. Thus the $r_*-1$ residue equations are independent
and can be imposed first. The differential of $H$ has the same image
on the attracting cell as on the ordinary locus because all its target
weights are positive. Use the same maximal independent projection of
$H$ on both. On the positive tangent space $H^0(\cQ)$ the
kernel is $H^0(\cR)=S$ by \eqref{twoexact}. After imposing the
independent equations we obtain a smooth germ in the cell with
that tangent space. The framed stable chart maps smoothly to
stable moduli, so this germ lifts \'etale-locally through the chosen
framing to $Y$. Thus Proposition~\ref{lowjet} applies without
requiring the split fixed pair to be general in the reduced
component. The proposition needs $H^0(B)=0$
and the generality of $(A,\beta)$, and makes no generality assumption
on the other gluing classes in this range. Consequently the
common-zero argument of Proposition~\ref{low} makes $F$ an isolated
point of the intersection of its attracting cell with the nilpotent
cone. Any other point of this intersection would supply a nonconstant
scaling orbit tending to $F$. This proves very stability.
\end{proof}

In particular the first wobbly value, when it is admissible, has a
finite correction to the character calculation even at the level of
graded dimensions. Equation~\eqref{hilbfirst} adds
$(t+\cdots+t^{n-2})L_n(t)^g$ to the numerator of \eqref{virtual}.
The grading on the resulting polynomial is the maximal-ideal grading
at the generic point.

\section{Hecke eigensheaves on moduli spaces}\label{sec:moduli}

\subsection{The two stable opens}
Let $\cM_{n,d}$ be the coarse moduli space of semistable Higgs pairs
of rank $n$ and degree $d$, let $\cM^s_{n,d}$ be its stable open,
and write $M^s_{n,d}$ for the moduli space of stable vector bundles.
There are open inclusions
\[
 T^*M^s_{n,d}\ \subset\ \cM^s_{n,d}\ \subset\ \cM_{n,d}.
\]
The first one requires stability of the underlying bundle.
All Hecke functors in this article act on bundle stacks. Even one
elementary modification can leave the stable open.

\begin{prop}\label{descent}
Let $\sigma$ be an irreducible $\GL_n$-local system.
After trivialisation of the half-twist the restriction of the Betti
eigensheaf to the stable-bundle stack is $\pi^*P_{\sigma,d}[-1]$ for
a perverse sheaf $P_{\sigma,d}$ on $M^s_{n,d}$, where $\pi$ is the
coarse map. Its characteristic cycle is the scheme cycle of the
Hitchin zero fibre in $T^*M^s_{n,d}$. On the larger stable-Higgs open
the stack characteristic cycle descends to the scheme cycle in
$\cM^s_{n,d}$. The same multiplicities hold on every component
meeting the respective open.
\end{prop}
\begin{proof}
The stable-bundle stack is a scalar $\Gm$-gerbe. On an analytic
trivialisation with section $s$, the perverse sheaf on the base is
$s^*\mathcal F_\sigma[1]$, since $s$ is smooth of relative dimension
one. Two sections are locally isomorphic. Their isomorphisms form
a $\Gm$-torsor and induce a unique comparison downstairs. Indeed
pullback with the dimension shift along this torsor is fully faithful
on perverse sheaves. Locally this follows from adjunction,
$H^0(\Gm,\CC)=\CC$ and vanishing of negative Ext between perverse
sheaves, applied to the higher cohomology of the fibre. Uniqueness
gives the cocycle condition and perverse descent. The same local
description on the atlas recovers the claimed shifted pullback.
The cotangent stack here is the pullback of the coarse cotangent
bundle, since scalars act trivially and the infinitesimal scalar
action on the base vanishes. Smooth pullback of cycles and
\eqref{eq:neutral} give the first assertion.

On the stable-Higgs open the map to $\cM^s_{n,d}$ is again a scalar
gerbe. Equivalently, adding a frame at a point gives a $\GL_n$-torsor
over the stack and a $\PGL_n$-torsor over the coarse space. The
Hitchin equations pull back to the same equations, and smooth
pullback preserves the generic lengths. Thus the cycle descends as
asserted. This last construction is on covectors and does not require
an extension of $P_{\sigma,d}$ as a sheaf on the Higgs moduli space.
\end{proof}

\begin{cor}\label{microcor}
For any $n\ge3$ and $d$, the generic normalised microstalk of the
canonical $\GL_n$-eigensheaf at $Z_\nu$ has dimension $M_{n,g}(\nu)$
in the chosen orientation. The spectral bundle $\mathcal E_\xi$ has
this rank throughout the irreducible locus. At any such component
meeting $T^*M^s_{n,d}$ this is also the dimension for $P_{\sigma,d}$.
The corresponding assertions for regular components hold with
$B(\vct b)$ in place of $M_{n,g}(\nu)$.
\end{cor}
\begin{proof}
Apply \eqref{eq:microrank}, \cite[Theorem~6.1.3(5)]{GR1},
Theorems~\ref{main} and \ref{reggl}, and Proposition~\ref{descent}.
\end{proof}

The same local equations compute the scheme coefficient after
fixing the determinant and removing the trace, and after passage
to any central quotient in type A on which the chosen component
lifts as in Section~\ref{sec:regcentral}. Indeed the trace varies independently in $H^0(C,K)$ via
$\Phi=\Phi_0+\frac1n\tr(\Phi)\operatorname{id}_E$ with $\Phi_0$
traceless. Tensoring by a line varies the determinant smoothly and
fixes the field.
Consequently Theorem~\ref{allA} gives the same subregular
microstalk dimensions on these stacks for \emph{all} irreducible
parameters. In particular the subregular terms of \eqref{cycle},
read on determinant-compatible lifts, also compute microlocal
ranks for projective parameters with nonzero lifting obstruction.
For a fixed-determinant lift use the original degree of that lift
to compute the raw labels.

\subsection{The complete general linear cycle in rank three}
Let $Z_0^{\rm bun}$ denote the zero section. The general linear
zero-section coefficient, in every degree, is
\begin{equation}\label{zeroc}
 z_{n,g}=\prod_{i=2}^n i^{(2i-1)p}
\end{equation}
by \cite[Remark~6.1.4]{GR1}. For $n=3$ let $Z_{a,b}^{\rm fl}$
denote the closure of the regular locus with $a=b_2$, $b=b_1$,
in the notation of \eqref{eq:detflag}. Use $Z_\rho$ with the
\emph{original} degree and raw value $\rho=\deg B$, before choosing
an orientation.

\begin{thm}\label{rankthree}
In every degree $d$, for every irreducible $\GL_3$-local system
$\sigma$, the cycle on $T^*\Bun_{\GL_3}^d$ is
\begin{equation}\label{cycle}
 \begin{aligned}
 \CCyc(\mathcal F_\sigma)|_d
 &=2^{3p}3^{5p}[Z_0^{\rm bun}]
  +\sum_{\substack{a,b\ge0\\2a+b\equiv d\ (3)}}
       3^{a+b}[Z_{a,b}^{\rm fl}]\\
 &\quad+\sum_{\rho\equiv-d\ (3)}
       M_{3,g}(\min(\rho,6p-\rho))[Z_\rho].
 \end{aligned}
\end{equation}
On $\cM^s_{3,d}$ retain exactly the flags with $2a+b<6p$ and
$a+2b<6p$, and the subregular terms with $0<\rho<6p$, as well
as the zero section restricted to the stable open.
\end{thm}
\begin{proof}
The three generic partitions are $(1,1,1),(3),(2,1)$.
For $(2,1)$ the Jordan classes of \cite[\S2.1]{Bo} at lengths
one and two both have rank one. There is no intervening class
of rank zero. Each numerical stratum is irreducible
\cite[Corollary~2.5]{Bo} and contains the constant-type open of
Proposition~\ref{dense}. Thus this exhausts the
subregular terms. For the regular partition, the stack of flagged
pairs with specified degrees is irreducible. Its base of lines and
arrows is a Picard stack times the two symmetric powers. The
relative map is smooth by Lemma~\ref{lem:regularflags}, and every
point is joined within its fibre to the split flag by the
diagonal deformation in that lemma. Hence the fibres are connected,
and smoothness and the split section give irreducibility. The
generic flag is unique. The simple-defect open maps locally onto
the reduction by the same lemma, so these are exactly the indicated
components. The coefficients follow from \eqref{zeroc}, Theorem~\ref{reggl}
and Theorem~\ref{main}.

A regular chain has only the terminal line and plane as proper
nonzero saturated invariant subbundles, by the single Jordan block
over the function field. Its source has degree $(d+6p-2a-b)/3$,
the next line has degree smaller by $2p-a$, and the last line
has degree smaller again by $2p-b$. This gives both strict slope
bounds and the congruence. Proposition~\ref{stabconstant} gives
the other restrictions. Compare \cite[Corollaries~5.1, 5.4 and 5.6]{FHP}
for the coprime labels.
\end{proof}

\begin{cor}\label{cor:rankthreeadic}
Modulo $3^g$ the entire cycle \eqref{cycle} consists of the full
flags with $a+b<g$, with their displayed coefficients. Modulo
$3^{g+1}$ one also keeps the flags with $a+b=g$. The subregular
terms that first appear at this precision have oriented $k\ge1$,
and are exactly those for which every ternary digit of $k-1$ is
at most the corresponding digit of $4(g-1)-2$. Their coefficients
modulo $3^{g+1}$ are
\[
      -3^g\binom{4(g-1)-2}{k-1}.
\]
\end{cor}
\begin{proof}
The zero-section valuation is $5p\ge g+1$, and for $k\le0$ the
subregular valuation is also $5p$. For $k>0$ reduce
\eqref{eq:adicpolynomial} modulo three. Only the first summand of
$P_{k-1}$ survives and $(m-1)/m\equiv-1$. The digit test follows
by expanding $(1+z)^X=\prod_i(1+z^{3^i})^{X_i}$ in
$\mathbb F_3[z]$, where $X=4p-2=\sum_i X_i3^i$.
\end{proof}

\begin{cor}\label{count}
For $3\nmid d$ the coarse zero fibre has $g(2g-1)$ components,
of which $2p$ are two-step components. Among the latter,
$p+\lfloor p/3\rfloor$ have oriented $\nu>p$.
\end{cor}
\begin{proof}
After orientation each integer in $(0,3p)$ prime to three occurs
once, the sign of the degree specifying the orientation. The
two-step counts follow by removing multiples of three from
$(0,3p)$ and $(p,3p)$. For the flags set $j=\min(a,b)$,
$\delta=|a-b|$. The congruence selects one ordering for each
$\delta$ prime to three. The inequalities become $3j+2\delta<6p$.
For $\delta=3i+1,3i+2$, $0\le i<p$, there are respectively
$2p-2i$ and $2p-2i-1$ choices of $j$. This gives $p(2p+1)$ flags.
Adding $2p$ and one proves the assertion.
\end{proof}

\begin{ex}\label{stableexample}
In degree one the component $Z_2$ meets the cotangent bundle of
the stable-bundle space in every genus. Here
$\deg U=1-2p$, $\deg W=2p-1$, $\deg L=1$ and $\deg V=0$.
A line of nonnegative degree in $V$ would lift $W(-D)$ with
$\deg D=j\le2p-1$. As in Proposition~\ref{stabconstant} the bad
extension classes have dimension at most $2j\le4p-2<5p-2=h^0(A)$.
Thus $V$ is stable for general $\beta$. Take any nonsplit extension
of $L$ by $V$, which exists by Riemann--Roch, and use the field
$E\to L=UK\hookrightarrow EK$. A line of degree at least one
would split the extension. A plane contained in $V$ has degree at
most zero, and any other plane meets $V$ in a line of degree at most
$-1$, so also has degree at most zero. This proves stability of $E$.
In genus two, at a general such covector, the perverse sheaf
$P_{\sigma,1}$ therefore has a microstalk of dimension $126$.
By \eqref{zeroc} its generic local-system rank on the stable-bundle space is $1944$.
\end{ex}

\subsection{Genus two}
In rank three for $(g,d)=(2,1)$ the first wobbly value is $\nu=2$ with $\deg L=1$. The ideal $J$ is $(c^2,cu_1,cu_2)+\mm^3$ in five variables. Its colength is $18$, whereas its Hilbert--Samuel multiplicity is $126$. In this case the minors in Lemma~\ref{q0} give just one quartic, and $Q_0$ is a complete intersection of degrees $3,3,3,4$. Its length is $108$. The two copies of $B_{\rm gr}$ contribute $9$ each. More precisely,
\begin{equation}\label{g2}
 \begin{split}
 H_D(t)&=1+5t+12t^2+21t^3+26t^4+26t^5\\
       &\hspace{18pt}+19t^6+11t^7+4t^8+t^9 .
 \end{split}
\end{equation}
Table~\ref{table} lists the six components of the stable Higgs zero fibre.
The chain types record the ranks from source to target in degree one.
We orient the subregular labels separately, as indicated. The final
row illustrates the difference in \eqref{correction}. The two
calculations in Appendices~\ref{app} and~\ref{app:pencil} explain
this entry using the local determinant and a global family of
extensions, respectively.

\begin{table}[ht]
\centering
\caption{Cycle coefficients in genus two and degree one.}\label{table}
\smallskip
\begin{tabular}{@{}llrr@{}}
\toprule
Chain type & Label & Virtual value at one & Multiplicity\\
\midrule
$(3)$ & Zero field & $1944$ & $1944$\\
$(1,1,1)$ & $(a,b)=(0,1)$ & $3$ & $3$\\
$(1,1,1)$ & $(a,b)=(2,0)$ & $9$ & $9$\\
$(1,1,1)$ & $(a,b)=(1,2)$ & $27$ & $27$\\
$(2,1)$ & $\nu=1$ after duality & $243$ & $243$\\
$(1,2)$ & $\nu=2$ & $243/2$ & $126$\\
\bottomrule
\end{tabular}
\end{table}

\subsection{Fixed determinant, central character and descent}

For $G=\SL_n$ let $S^s$ denote the coarse moduli space of stable
bundles with determinant $\cO_C$, and $\mathfrak S^s\to S^s$
the stack with a determinant trivialisation. This is a $\mu_n$-gerbe.
We call a perverse sheaf of pure inertia character $\chi$ on this
gerbe a $\chi$-twisted perverse sheaf on $S^s$.
We use the action of the centre on the identity functor as in
\cite[\S5.1.2]{GR5}, with $\pi_1$ the algebraic fundamental group
of the reductive group. We apply this action in the de Rham category
and then use regular Riemann--Hilbert. By
\cite[Theorem~6.1.3(1)--(3)]{GR1} this gives a perverse sheaf
with the same inertia action.

\begin{cor}\label{twistedmod}
For every irreducible $\PGL_n$-local system $\sigma$ the restriction
of the canonical eigensheaf is a twisted perverse sheaf on $S^s$.
Its character is the obstruction class of $\sigma$ under
$\pi_1(\PGL_n)=X^*(\mu_n)$ in the convention of \cite[\S5.1]{GR5}.
Its characteristic cycle, read in $T^*S^s$, is the scheme cycle of
the trace-free fixed-determinant Hitchin zero fibre there. In
particular this cycle is independent of the twist. The restriction
descends to an ordinary perverse sheaf precisely for zero obstruction.
\end{cor}
\begin{proof}
By \cite[Theorem~5.1.5]{GR5} the projectors for the action of the
centre coincide with the spectral component projectors. The inverse
image of the point pushforward for $\sigma$ belongs to the indicated
summand. Trivialising the half-twist by a theta characteristic
introduces no scalar character here. Indeed the action of a central
element on the square root of the determinant line has square one
and is constant on the connected stack. At the trivial bundle the
action extends to $\SL_n$, which has no nontrivial character.
On an \'etale trivialisation of the gerbe the assertion about
characteristic cycles follows from Theorem~\ref{allA}. On overlaps
the finite inertia acts by scalars, preserving the cycle. The
zero-section coefficient \eqref{zeroc} is positive, so the
restriction is nonzero. Descent through the gerbe is then equivalent
to triviality of the character, as one sees on each product chart
with $B\mu_n$.
\end{proof}

\begin{ex}\label{projectiveexample}
Take $n=g=3$ and determinant $\cO_C$. For a projective parameter
with either nonzero obstruction class, the generic rank on $S^s$
in the twisted sense is $2^6 3^{10}=3\,779\,136$. There is a
component with nonzero generic covector on $T^*S^s$ with microstalk
dimension
\[
      M_{3,3}(3)=\frac{3^{10}+3^3}{2}=29\,538 .
\]
Indeed take $U$ general of degree $-3$, $L=UK$ of degree one,
and $W=(UL)^{-1}$ of degree two. Then $\nu=3$, $k=1$ and
$A$ has degree nine. Generality in the Picard varieties needed for
the computation follows from surjectivity of multiplication by
three on the Jacobian.

Take a general extension $V$ of $W$ by $U$. A line of degree
at least $-1$ would lift $W(-D)$ for $\deg D\le3$, with the union
of possible extension classes of dimension at most $6<7=h^0(A)$.
Thus all lines in $V$ have degree at most $-2$. For a general
extension $E$ of $L$ by $V$ no $L(-D)$ with $\deg D\le1$ lifts.
Indeed the prohibited classes have dimension at most
$3\deg D\le3$ in $H^1(VL^{-1})$ of dimension seven, since the
kernel for a fixed $D$ has dimension at most $2\deg D$.
Thus $E$ has no nonnegative line. Any plane either lies in $V$ of
degree $-1$, or has degree at most $-2+1=-1$ by intersecting $V$.
Hence $E$ is stable. The composite $E\to L=UK\hookrightarrow EK$
is trace-free of constant type $(2,1)$. The component through
general such data therefore meets the stable-bundle open. The
numbers follow from Corollary~\ref{twistedmod} and
Theorem~\ref{main}, using the smooth determinant comparison above.
\end{ex}

\subsection{What the comparison detects in an eigensheaf}
Let $S_\sigma$ be the classical automorphism group of the parameter
and use the decomposition of \cite[Theorem~6.1.3(4)]{GR1}. At every
component of a group covered by Theorem~\ref{allA}, additivity gives
\begin{equation}\label{packet}
 m_Z=\sum_{\rho\in\operatorname{Irr}(S_\sigma)}
          \dim(\rho)\,\dim\mu_\xi(\mathcal F_{\sigma,\rho}).
\end{equation}
Here $\xi$ is general on $Z$. In particular, at a defect-free
component exactly one simple constituent contributes, and both its
microstalk and the corresponding representation have dimension one.
For any constituent occurring at a regular component, $\dim\rho$
is bounded by the product in \eqref{eq:regprod}. At a constant
subregular component it is bounded by \eqref{bin}. These are constraints
on the individual summands. No identification of the contributing
character at different defect-free components is implicit in them.

\section{Integral fibre classes and the generic index}\label{sec:integral}

Let $G=\GL_n$, $n\ge2$, and write $D=n^2p+1$ and
$\cA=\bigoplus_{i=1}^nH^0(K^i)$. We use the proper Hitchin morphism
$h\colon\cM_{n,d}\to\cA$ \cite{Hi,Ni}. Put $q=n/\gcd(n,d)$.

In coprime degree Bai and Fang \cite[Theorem~0.1]{BF} exclude a
component of multiplicity one. In this case the Hitchin map is
proper and equidimensional, the source is smooth and K\"ahler,
the base is smooth and the general fibre is a complex torus.
Thus \cite[Corollary~1.3]{CKV} rules out gcd one. We compute the
exact divisor and also treat noncoprime degree.

\begin{thm}\label{integralthm}
In arbitrary degree the following integers all equal $q$.
\begin{enumerate}[label=\textup{(\roman*)}]
\item The gcd of the coefficients of the stable-Higgs cycle of
Proposition~\ref{descent}, even if restricted to the full flags.
\item The divisibility of the class of a smooth general fibre $F$
in $H_{2D}(\cM_{n,d},\ZZ)$, equivalently the positive generator of
the image of $H^{2D}(\cM_{n,d},\ZZ)\to H^{2D}(F,\ZZ)=\ZZ$.
\item The index of the generic fibre over $\CC(\cA)$, defined as
the gcd of degrees of its closed points. Its period as a torsor
under the spectral Jacobian has the same value.
\end{enumerate}
\end{thm}

\begin{proof}
Let $R$ be the representative of $d\bmod n$ in $[0,n-1]$.
For each partition of $R$ take $b_i$ to be the number of parts $i$.
For $R=0$ use the empty partition. Choose simple disjoint divisors
of these degrees. By \eqref{eq:detflag} the degrees are admissible.
The source line $L_n$ has degree
\[
 \deg L_n=d/n+(n-1)p-R/n.
\]
The average degree of the first $a$ lines from the source is at
least $d/n+(n-a)p-R/n>d/n$ for $1\le a<n$, by the arrow equations.
The only saturated invariant subbundles are the terminal segments.
Thus all the resulting chains are stable. Their total defect
divisors are reduced, so the chains are very stable by
\cite[Theorem~4.16]{HH}. In particular their multiplicities can
also be read directly from \cite[Corollaries~1.4 and~5.15]{HH}, reversing
the order of the lines. This gives a proof of the full-flag input
to this section independent of the comparison in
Sections~\ref{sec:regular} and~\ref{sec:rigidity}.

The coefficients $\prod_i\binom ni^{b_i}$ have gcd $q$. Theorem~\ref{gcd}
gives divisibility even for all components together. For the other
direction fix a prime $\ell$, set $H=\ell^{v_\ell(n)}$, and write
$R=uH+v$ with $0\le v<H$. Take $u$ parts of size $H$ and one of
size $v$ if $v>0$. If $H=n$ then $u=0$. The calculation in
\eqref{eq:gcdgl} gives exactly the required $\ell$-adic valuation.
This proves (i).

The reduced core $h^{-1}(0)_{\rm red}$ is a deformation retract even
in the singular case by \cite[Proposition~2.10]{FGN}. Its top
integral homology is free on the fundamental classes of the
$D$-dimensional components. To check the dimensions, stable pairs
form a smooth space of dimension $2D$ by the deformation complex
and stability. The stable zero fibre is pure of dimension $D$ by
the stack dimension theorem \cite{Bo} and scalar rigidification.
Every strictly polystable pair is a direct sum of stable pairs of
ranks $n_i$ of equal slope. It lies in the zero fibre exactly when
each summand does. For any such decomposition with $s\ge2$ parts,
\[
 D-\sum_i(n_i^2p+1)=2p\sum_{i<j}n_in_j-(s-1)>0 .
\]
These finitely many types give strictly smaller dimensions for the
core and, with dimensions doubled, for the ambient space.
Consequently all top components meet the stable locus. Removing
the intersections, singular strata and lower-dimensional pieces
leaves disjoint connected oriented smooth parts. The removed set
has real dimension at most $2D-2$, so the Borel--Moore exact
sequence and compactness give the stated basis.

Cap the top Borel--Moore fundamental class of $\cM_{n,d}$ with the
pullback of the positive point generator in $H_c^{2D}(\cA,\ZZ)$.
Its support is compact by properness. Representing the generator
at a general value gives the ordinary class $[F]$, while the Thom
class at zero gives the coordinates in the core basis. Indeed the
pullback of the relative class in $H^{2D}(\cA,\cA\setminus\{0\})$
caps into $H_{2D}(h^{-1}(0)_{\rm red},\ZZ)$ and the pushforward
of this class is $[F]$. At a general
stable point of a component the coordinate is the local degree on
a complementary complex $D$-disc. The restricted map is a finite
germ between smooth spaces of equal dimension, hence flat. Its
degree equals the length of the transverse intersection, which is
the generic multiplicity by the nilradical filtration argument of
Lemma~\ref{slice}. That argument applies to every component on
this smooth stable open. Thus (i) proves the
divisibility statement. The general fibre is a Picard variety of
a smooth connected spectral curve \cite{BNR}. The universal
coefficient theorem surjects cohomology onto the integral dual of
homology, giving the restriction assertion.

Finally let $\Sigma$ be the generic spectral curve and
$\pi_\Sigma\colon\Sigma\to C_{\CC(\cA)}$ its cover. The generic
fibre is $\Pic^e(\Sigma)$ with $e=d+n(n-1)p$ by equality of Euler
characteristics. For a closed point of degree $b$, tensor its
geometric conjugates. This gives a rational point of $\Pic^{be}(\Sigma)$
by Galois descent of the Picard \emph{point}, without choosing a
universal line bundle. By Woolf's rational-section theorem
\cite[Theorem~1.2, Proposition~5.3 and Corollary~5.5]{W} applied in Higgs degree $be-n(n-1)p$, outside $(n,g)=(2,2)$ such points
come from line bundles on the total space of $K$. These pull back
from $C$, so $n\mid be$, giving $q\mid b$. In the exceptional case
even $d$ needs no lower bound. For odd $d$ the total space of the
Hitchin fibration is smooth. The Borel--Moore class of the closure
of the closed point is Poincar\'e dual to an ordinary degree-$2D$
cohomology class. Its pairing with a general fibre is $b$ by generic
\'etaleness. Part (ii) then gives $2\mid b$.

Conversely fix $x\in C$ and a line bundle $M$ of degree $(e-R)/n$.
The generic cover is \'etale over $x$. For a partition as above,
independently choose an unordered subset of $i$ geometric points
above $x$ for each part of size $i$, distinguishing repeated parts.
Add all the chosen points with multiplicities to obtain a divisor
$D'$. The map sending the choices to
$\pi_\Sigma^*M\otimes\cO_\Sigma(D')$ is Galois equivariant.
Pushing forward the full finite set of choices gives a zero-cycle
of degree $\prod_i\binom ni^{b_i}$. Their gcd is $q$, proving the index assertion.

The period of $\Pic^e(\Sigma)$ is the least positive $b$ such
that $\Pic^{be}(\Sigma)$ has a rational point, by the addition
law on Picard torsors. The same rational-section argument gives
$q\mid b$, while pullback from $C$ gives a point for $b=q$.
In the exceptional case with $d$ odd, period one would give a
rational point, contradicting the index calculation. This
finishes (iii).
\end{proof}

Outside $(n,g)=(2,2)$, the proof of Theorem~\ref{thm:markedindex}
below with one marked point and $H=\mathfrak S_n$ gives a second
proof of part~\textup{(iii)}. Only the exceptional case of that
argument uses the unmarked result.

The same exterior-power dimensions thus occur in the Hecke calculation,
in a basis of integral homology and in explicit multisections. For
instance $n=6$ and $d=2$ give degrees $15$ and $36$ from the partitions
$2$ and $1+1$. Their gcd is three, although neither construction has
degree three. The index assertion concerns zero-cycles with integer
coefficients and imposes no claim about the least effective degree.

\subsection{Period and index after marking spectral fibres}
\label{sec:markedindex}

We now determine the change of index after adjoining spectral data at
fixed points of $C$. The distinction between the gcd and the degree
of a single multisection is already visible with one marked point.

Retain $e=d+n(n-1)p$ and $q=n/\gcd(n,d)$. Let $K_0$ be the function field of the full or trace-free Hitchin base.
Use the generic spectral cover $\pi\colon\Sigma\to C_{K_0}$, and let
$Y$ be either $\Pic^e(\Sigma)$ or its fibre under the norm over a
fixed $B\in\Pic^e(C)(\CC)$. The latter gives fixed determinant
$B K^{-n(n-1)/2}$, since $\pi_*\cO_\Sigma=\bigoplus_{i=0}^{n-1}K^{-i}$.
It is a torsor under the Prym. Indeed the dual of the norm is
pullback, which is injective on Jacobians. For nontrivial $M$ of
degree zero the displayed decomposition gives
$H^0(\Sigma,\pi^*M)=0$ even geometrically. Thus the kernel of the
norm is connected.

Take $s$ general distinct points $x_a$ of $C$ and suppose
\[
 1\le s\le\min\{3p,\,2(n-1)p-2\},
 \quad\text{or}\quad (n,g,s)=(2,2,1).
\]
In particular one point is always allowed. Let $L/K_0$ be the joint splitting field of the
spectral polynomials at these points, with roots $P_{ai}$ regarded
as points of $\Sigma$. A closed point is split by $L$ if its
residue field embeds into $L$ over $K_0$.

\begin{thm}\label{thm:markedindex}
The Galois group is $\mathfrak S_n^s$. For any subgroup $H$ let $h_H$
be the gcd of the sizes of all its orbits on the $sn$ marked sheets.
Then
\[
 \operatorname{per}(Y_{L^H})=\operatorname{ind}(Y_{L^H})
          =\frac{h_H}{\gcd(h_H,e)} .
\]
The degrees over $K_0$ of closed points of $Y$ split by $L$ are
exactly
\begin{equation}\label{eq:markeddegrees}
 \prod_{a=1}^s\frac{n!}{\prod_j b_{aj}!},
 \qquad
 \sum_j b_{aj}=n,\quad b_{aj}>0,\quad \gcd_{a,j}(b_{aj})\mid e .
\end{equation}
Suppose now $n\nmid d$. The least such degree is $n$. For a prime $\ell$ put
$k_\ell=\ell^{\min(v_\ell(n),v_\ell(d))}$, with $v_\ell(0)=\infty$.
Among these degrees with valuation exactly $v_\ell(q)$ the least is
$\binom n{k_\ell}$.
\end{thm}

\begin{proof}
Translation by the trace divided by $n$ reduces the full case to the
trace-free equation with the trace as an independent affine parameter.
In each $H^0(K^i)$, $2\le i\le n$, evaluation at the $s$ points is
surjective. Indeed $h^0(K^i)=(2i-1)p$ and general points impose
independent conditions, one at a time. Choose linear splittings.
Replacing these values by ordered roots of sum zero at each point
therefore gives an affine space with independent root permutations,
of function field $L$. This proves the Galois assertion.

For each $a$, $P_{ai}-P_{aj}$ has infinite order in the Jacobian
for $i\ne j$. On the connected open of the ordered space where the
spectral curve is smooth and connected, these differences define
sections, including where roots coincide. This open contains a cyclic
cover $t^n=f$ with $f\in H^0(K^n)$ having simple zeros including
$x_a$. Such sections exist for general $x_a$ by base-point freeness
and Bertini, since the simple zero divisors of general sections sweep
out the curve. A simple zero gives total ramification and ensures
connectedness. If the difference were killed by a positive integer,
it would be a section of finite \'etale torsion, equal to zero at
this collision and hence everywhere. Distinct points on a curve of
positive genus cannot be linearly equivalent.

First exclude $(n,g)=(2,2)$. We claim that every $L$-point of the
Picard scheme has the form
\begin{equation}\label{eq:markedclasses}
 \pi^*M\otimes\cO_\Sigma\Big(\sum_{a,i}c_{ai}P_{ai}\Big),
 \qquad M\in\Pic(C)(\CC),\quad c_{ai}\in\ZZ .
\end{equation}
The marked points give an $L$-rational point of $\Sigma$, so Picard
points over $L$ are represented by line bundles. Put $X=\sum_a x_a$.
Over $C\setminus X$ the universal spectral curve on the ordered
space is an affine bundle over the total space of $K|_{C\setminus X}$
times an affine space. In fact retain the ordered roots and all
coefficients except the free part of the constant term. At a point
of $K$ over $z\notin X$ the spectral equation then prescribes just
one evaluation in $H^0(K^n(-X))$, surjective since
$\deg K^n(-X)\ge2g$. This incidence is regular and its Picard group
is pulled back from $C\setminus X$, by affine bundle invariance.
A divisor on the punctured generic curve extends by closure to a
Weil divisor on the incidence, hence a Cartier divisor. Extending the
resulting bundle from $C\setminus X$ to $C$ leaves only the marked
points to restore, proving \eqref{eq:markedclasses}.

In any relation in \eqref{eq:markedclasses}, applying a transposition
and subtracting shows that the coefficients are constant within each
fibre, by the infinite-order assertion. Consequently a permutation
fixes a class precisely when it preserves all the coefficient lists.
Indeed the coefficient differences of the two expressions sum to
zero in each fibre. Thus any $L^H$-point of the Picard scheme has
degree divisible by $h_H$, which divides $n$. Conversely orbit sums
give invariant divisors in every degree divisible by $h_H$, allowing
integer coefficients. Their norms come from $C$ over $\CC$. Any
prescribed norm of the same degree over $\CC$ is obtained by
tensoring with $\pi^*M_0$ for an appropriate
$M_0\in\Pic^0(C)(\CC)$, since multiplication by $n$ is surjective.
For example, for an invariant divisor $D'$ of degree $be$ choose
$M_0^n=B^b\otimes\operatorname{Nm}(\cO(D'))^{-1}$.
This correction does not change stabilisers.

By the tensor product law, the $b$-fold torsor class corresponds to
degree $be$ and, in the norm case, to norm $B^b$. This proves the
period formula. The period divides the index by summing conjugates.
For the opposite bound fix $\ell$ and an $H$-orbit of size $m$ with
$v_\ell(m)=v_\ell(h_H)$. Set $k=\ell^{\min(v_\ell(m),v_\ell(e))}$.
Take all $k$-subsets of this orbit, multiplying each subset divisor
by $e/k$ and correcting the norm as above. The same correction works
for every subset, as they lie over a single point of $C$. Their pushforward gives
a zero-cycle of degree $\binom mk$. The calculation following
\eqref{eq:gcdgl} gives
\[
 v_\ell\binom mk=v_\ell(m)-v_\ell(k)
                =v_\ell\big(h_H/\gcd(h_H,e)\big).
\]
Doing this at every prime proves the index formula.

The stabiliser description gives \eqref{eq:markeddegrees} by grouping
equal coefficients in each fibre. Conversely choose one coefficient
per block with weighted sum $e$ using the gcd condition. Make the
coefficients distinct within each fibre by adding multiples of $n$,
then adjust the degree by a pullback and correct the norm. This
realises the full indicated orbit.

For $(n,g,s)=(2,2,1)$ the only fields are $K_0$ and $L$. Over $L$
a marked point and the norm correction suffice. Over $K_0$ the lower
bound for the period follows by forgetting the norm and using
Theorem~\ref{integralthm}(iii), also for trace-free data by extending
to the full base. Pullbacks for even $e$ and the two marked choices
for odd $e$ give the upper bound on the index. Degree two also
occurs for even $e$, by taking two unequal coefficients summing to
$e$ and using the infinite-order assertion. This gives the same
degree list.

Finally suppose $n\nmid d$. Any nontrivial block of size $b<n$
makes the degree in \eqref{eq:markeddegrees} divisible by $\binom nb$,
so the least possible degree is $n$, attained by a single marked
sheet with coefficient $e$. If the degree has valuation $v_\ell(q)$,
then
\[
 v_\ell(q)\ge v_\ell\binom nb\ge v_\ell(n)-v_\ell(b).
\]
Thus every block size is divisible by $k_\ell$. Some block has
$k_\ell\le b\le n-k_\ell$, giving the lower bound by unimodality.
One $k_\ell$-subset with coefficient $e/k_\ell$ attains it by the
same valuation calculation. Its orbit gives a single closed point,
hence an irreducible multisection by closure.
\end{proof}

In particular, take a single defect of index $i_a$ at each
$x_a$, with $\sum_a i_a\equiv d\pmod n$. Give the two blocks
of sizes $i_a,n-i_a$ coefficients one and zero, and correct the
degree and norm by pullback. The degree of this \emph{one}
irreducible multisection is $\prod_a\binom n{i_a}$. Thus in the
marked range the general linear microstalk dimension in
\eqref{eq:regprod} occurs as an individual field degree, even with
prescribed norm.

\begin{cor}\label{cor:markedintermediate}
For a proper positive divisor $r$ of $q$, the least degree of an
intermediate field $K_0\subseteq E\subseteq L$ on which the index
drops to $r$ is
\[
 \binom n{t_r},\qquad
 t_r=\prod_{\ell\mid r}\ell^{v_\ell(d)+v_\ell(r)} ,
\]
where the product is over primes.
\end{cor}
\begin{proof}
For $E=L^H$ the valuation of the index at $\ell$ is
$\max\{0,v_\ell(h_H)-v_\ell(d)\}$, since $h_H\mid n$.
Hence $t_r\mid h_H$. At least one fibre must split into more than
one orbit. An orbit of size $b<n$ gives
$[E:K_0]\ge\binom nb\ge\binom n{t_r}$, since both $b$ and $n-b$
are multiples of $t_r$. Conversely $t_r$ is a proper divisor of $n$
and the setwise stabiliser of a $t_r$-subset of one fibre has
$h_H=t_r$, as required.
\end{proof}

For $n=6$ and $d=2$ the index is three. Among multisections split
by the marked field the minimum degree is six, whose $3$-adic
valuation equals that of the index. The minimum odd degree is
fifteen. This calculation leaves
open the minimum over extensions unrelated to the marked field.

For $n=12$ and $d=2$ the index is six. Reducing it to three
first occurs in degree $\binom{12}{3}=220$ within $L$, whereas
reducing it to two first occurs in degree $\binom{12}{4}=495$.
Adjoining just one sheet splits the torsor completely in degree
twelve. The intermediate indices here are prescribed exactly.

\begin{cor}\label{cor:markedSylow}
Fix a prime $\ell$ and write $a=v_\ell(n)$,
$b=\min\{a,v_\ell(d)\}$. If $P\le\mathfrak S_n^s$ is a Sylow
$\ell$-subgroup, the extension $E_0=L^P$ of $K_0$ has degree prime
to $\ell$. There is a tower inside $L$ of cyclic extensions of
degree $\ell$,
\[
 E_0\subset E_1\subset\cdots\subset E_{a-b},
 \qquad
 \operatorname{per}(Y_{E_j})=\operatorname{ind}(Y_{E_j})
        =\ell^{a-b-j}.
\]
In particular the index over $E_0$ is attained by one closed point.
\end{cor}
\begin{proof}
Every $P$-orbit has size $m$ a power of $\ell$. Its setwise
stabiliser in the full group contains $P$, so $\binom nm$
is prime to $\ell$ and $\ell^a\mid m$. Some orbit has size
$\ell^a$ because the orbit sizes in each fibre sum to $n$.
Fix a sheet in that orbit and take a maximal chain from $P$
down to its point stabiliser. In a finite $\ell$-group every
maximal subgroup is normal of index $\ell$ (by induction
modulo a central subgroup of order $\ell$). Thus there are $a$
steps. After $j$ steps the chosen orbit has size $\ell^{a-j}$.
For any other sheet the orbit size has decreased by a factor
dividing $\ell^j$, by orbit-stabiliser. The gcd is therefore
$\ell^{a-j}$. Apply Theorem~\ref{thm:markedindex} to the fixed
fields through step $a-b$. A point over the last field has degree
over $E_0$ dividing $\ell^{a-b}$ and divisible by the index,
so equality holds.
\end{proof}

\subsection{Completions of the groups of rational points}

The orbit calculation also determines the $\ell$-adic completions
of the Mordell--Weil groups over the intermediate fields.
This extends the comparison with Woolf \cite[Proposition~5.3]{W}
to marked fibres and isolates the extra torsion at $n=g=2$.

\begin{cor}\label{cor:markedcompletion}
Write $E=L^H$, let $J$ and $A$ be the
Jacobian of $\Sigma$ and its Prym, and let $r_H$ be the number of
$H$-orbits on all marked sheets minus $s$. For the completion
$\widehat M_\ell=\varprojlim_j M/\ell^jM$ of an abelian group, put
$T_\ell=\ZZ/2\ZZ$ if $(n,g,\ell)=(2,2,2)$ and $T_\ell=0$
otherwise. Then
\[
 \widehat{J(E)}_\ell\simeq\ZZ_\ell^{r_H}\oplus T_\ell,
 \qquad
 \widehat{A(E)}_\ell\simeq
  \ZZ_\ell^{r_H}\oplus T_\ell\oplus\big(\ZZ/\ell^{v_\ell(n)}\ZZ\big)^{2g}.
\]
\end{cor}
\begin{proof}
First suppose $(n,g)\ne(2,2)$. Let $\Lambda_H$ consist of integral coefficient lists constant on
$H$-orbits modulo adding a constant on each entire fibre. This
lattice is free of rank $r_H$. Summing over all sheets modulo $n$
defines a map to $\ZZ/n\ZZ$ with image generated by $h_H$.
Write $\Lambda_H^0$ for its kernel. By \eqref{eq:markedclasses}
and the uniqueness modulo fibre constants, the coefficient map
$J(E)\to\Lambda_H^0$ has kernel $\pi^*\Pic^0(C)(\CC)$.
It is onto even on $A(E)$ by the norm correction. On $A(E)$
its kernel is $\pi^*\Pic^0(C)[n]$. In fact the splittings may be chosen compatibly for all $H$.
Choose $W_a^n=\cO(x_a-x_1)$ on $C$. For coefficients $c_{ai}$
of total sum $nu$, put $m_a=\sum_i c_{ai}$. Send the list to
\[
 \cO_\Sigma\Big(\sum c_{ai}P_{ai}\Big)
 \otimes\pi^*\Big(\cO_C(-u x_1)\otimes\prod_a W_a^{-m_a}\Big).
\]
The norm is trivial. Adding one to every entry in a fibre does
not change the class by the equation for $W_a$. This section is
equivariant for permutations of the sheets. Both sequences split as
abelian groups since $\Lambda_H^0$ is free. Now $\Pic^0(C)(\CC)$
is divisible and its $n$-torsion is $(\ZZ/n\ZZ)^{2g}$, giving
the two completions.

For $(n,g)=(2,2)$ write $x'$ for the hyperelliptic conjugate of
the marked point $x$. The canonical pencil $C\to\PP^1$ pulls
back $\cO(1)$ to $K$ and all quadratics come from $\PP^1$ by
dimension. After trace translation the generic $\Sigma$ is the
fibre product with the smooth conic double cover of $\PP^1$
given by the square root of a general binary quadratic.
Pulling back the unique geometric degree-one class on this conic
gives a $K_0$-rational Picard point $U$ of degree two with
$2U=\pi^*K$ and norm $K$, in additive notation. Indeed a geometric
fibre over the conic maps to a canonical divisor of $C$.
For a theta characteristic $W$ the class $T=U-\pi^*W$ is therefore
in $A(K_0)[2]$ and is outside the pullback of $\Pic^0(C)$.
In fact $U$ has at least two geometric sections whereas any
pullback of a degree-one line bundle has at most one, by the
decomposition of $\pi_*\cO_\Sigma$.

Over $L$, the affine bundle argument now works off $x,x'$ since
$K^2(-x)$ is generated away from those points. For the two marked
sheets $P_i$ over $x$ the corresponding sheets over $x'$ have
classes $U-P_i$. Thus $J(L)$ is generated by the pullbacks from
$\Pic^0(C)$, $T$, and $P_1-P_2$. Indeed the total coefficient of
$P_1,P_2$ must be even and $P_1+P_2=\pi^*x$. This sum of groups
is direct since the transposition fixes the first two and negates
$P_1-P_2$, which has infinite order. Taking $H$-invariants and
then the norm kernel proves the exceptional formulas as well.
\end{proof}

For example, at $n=g=2$ this gives $A(K_0)\simeq(\ZZ/2\ZZ)^5$.
The distinction between a rational Picard point and a line bundle
is essential here. The class $T$ is represented by a line bundle
over $L$ since the marked curve has an $L$-point. It has no such
representative over $K_0$. Indeed on the unmarked base the universal
spectral incidence is an affine bundle over the total space of $K$
times the space of the lower coefficients, by base-point freeness
of $K^n$. The same divisor-closure argument would make any such
representative a pullback from $C$, contrary to the construction.

\section{Counting stable flags and their graded multiplicities}\label{sec:counting}

There are two computations one can make with the same arrow
divisors. One counts the components. The other computes the ideal
generated by the multiplicity polynomials of specified finite families. We treat both for
$\GL_n$. Throughout this section a stable flag means a generically
regular component meeting the stable \emph{Higgs} locus. We count
numerical labels, with no ordering of the points of an arrow divisor.
For the related problem of counting generically regular components
in the semistable locus for $\SL_n$ and other groups, see
Seroux \cite{Ser}. Here we keep the degree of a $\GL_n$-bundle
and distinguish strict from weak slope inequalities.

For any $n$, the labels are the nonnegative tuples $\vct b$ satisfying
\begin{align}
 \sum_{i=1}^{n-1}i b_i&\equiv d\pmod n,\label{eq:reslabel}\\
 \sum_{i=1}^{n-1}\frac{\min(a,i)(n-\max(a,i))}{n}b_i
      &<p\,a(n-a)\qquad(1\le a<n).\label{eq:strictflag}
\end{align}
Indeed \eqref{eq:detflag} gives the congruence. Subtracting $ad/n$
from $\deg F_a$ gives the left side of \eqref{eq:strictflag}
minus its right side. Over the function field the invariant
subspaces are precisely the kernels, so these are all the
stability tests. For any such tuple take the first line of the
required degree and simple disjoint divisors. The smooth flag
stack of Lemma~\ref{lem:regularflags} has irreducible base and
connected geometric fibres by the deformation to the split flag.
Thus it is irreducible. Its simple locus is open in the reduced
cone by that lemma, with a unique label, proving the assertion.

\subsection{From subset sums to strict stability}\label{sec:egz}

The author \cite[pp.~14--15]{RS} compares bounded differences
of successive chain degrees with sums of subsets of a fixed interval.
The link is particularly direct if we first distinguish a starting
position on a circle. We use the counting problem associated with
Erd\H{o}s, Ginzburg and Ziv \cite{EGZ}. Their theorem guarantees a
zero sum of prescribed size in a sufficiently long sequence. Here we
need the exact number for an interval and a prescribed residue,
as in Chern \cite[Theorem~1.1]{Ch}.

Write $t=2p$ in this subsection and fix a slope $s/q$ in lowest
terms, $q>0$. Let $A_j$ count stable flags of rank $jq$ and degree
$js$, with one label in rank one. Define
\begin{equation}\label{eq:primitive}
 D_r=\frac{1}{(t+1)r^2}\sum_{e\mid r}\mu(e)
                      \binom{(t+1)r/e}{r/e},
\end{equation}
where $\mu$ denotes the arithmetic M\"obius function. This is
the coprime count of \cite[Corollary~6.3]{R} at twist $t$.
Compare Reineke's loop-quiver calculation \cite[Theorem~7.1]{Rei}
and, for weak inequalities and the role of ranks divisible by $q$,
\cite[\S11.2, (11.6), (11.8) and Corollary~11.9]{PT}.

\begin{thm}[Stable full flags at a fixed slope]\label{thm:neck}
In $\ZZ[[z]]$ one has
\begin{equation}\label{eq:strictproduct}
 1-\sum_{j\ge1} A_j z^j=\prod_{v\ge1}(1-z^v)^{D_{vq}}.
\end{equation}
The reciprocal counts numerical lists with the weak slope
inequalities, including the empty list.
\end{thm}
\begin{proof}
For $n=jq$, $d=js$, let $T_j$ count integer lists
$(e_1,\ldots,e_n)$ of total $d$ in source-to-target order with
$w_i=t+e_{i+1}-e_i\ge0$, reading $e_{n+1}=e_1$. The starting
position is part of the list. Sort the multiset containing $n-i$
with multiplicity $w_i$ into $x_1\le\cdots\le x_{tn}$. Then
\[
  \{x_b+b:1\le b\le tn\}\subset\{1,\ldots,(t+1)n-1\},\qquad
  \sum_b(x_b+b)=d-ne_1+n^2t(t+1)/2 .
\]
Conversely the sorted subset determines the $w_i$, and the residue
condition makes $e_1$ integral and unique. This bijection works
for every positive twist $t$, including the $t=1$ interval in
\cite{RS}. For the even twist here, Chern's formula gives
\begin{equation}\label{eq:chern}
 T_j=\frac1{(t+1)n}\sum_{e\mid n} c_e(d)
                  \binom{(t+1)n/e}{n/e},\qquad
 c_e(d)=\sum_{u\mid\gcd(e,d)}u\mu(e/u).
\end{equation}
One can see the normalisation directly. For a root of unity
$\zeta$ of order $e\mid n$ the multiset generating series is
$\prod_{i=0}^{n-1}(1-y\zeta^i)^{-1}=(1-y^e)^{-n/e}$.
Its coefficient of $y^{tn}$ is
$\binom{(t+1)n/e-1}{tn/e}$. The shift $\sum_{b=1}^{tn}b$ is
zero modulo $n$ for even $t$. Fourier inversion, grouping the
roots by order, gives \eqref{eq:chern}. This is also the cyclic
multiset formula in \cite[(2.2)]{Pan}.

To impose stability, mark all minima of the cyclic partial sums of
$q e_i-s$. These sums have total increment zero. Cutting at successive
minima gives lists of slope $s/q$ with strictly positive proper
prefix sums of the increments. This is exactly the strict slope
test, since the complementary tails are the invariant bundles.
Every block has length divisible by $q$. Conversely the first
degree in any such block is at least the slope and its last degree
at most the slope, with equality for a singleton. All joining
inequalities therefore hold, including the cyclic closing inequality.
These constructions are inverse on cyclic lists.

When $\gcd(n,d)=1$, the minimum is unique since the first $n$
partial sums, starting at zero, are distinct modulo $n$. The $n$
rotations are distinct and give exactly $n$ subsets for each
stable list. In particular the bijection for $t=1$ explains the
factor of $n$ in \cite[p.~15]{RS}.

For a cyclic list with rotational stabiliser of order $b$, the
number of distinct linear representatives divided by $n$ is $1/b$.
Every rotational symmetry of the list permutes its marked minima.
Conversely a rotational symmetry of the ordered blocks gives one
of the list. Thus for $a$ blocks
the number of their ordered representatives divided by $a$ is
also $1/b$. Summing over cyclic lists in the two ways gives
\[
 \sum_{j\ge1}\frac{T_j}{jq}z^j
  =\sum_{a\ge1}\frac1a\left(\sum_{j\ge1} A_j z^j\right)^a
  =-\log\left(1-\sum_{j\ge1} A_j z^j\right).
\]
In particular $A_1=D_q$ by \eqref{eq:chern}, proving integrality of
\eqref{eq:primitive} for all $q$. Now $\gcd(n,d)=j$. Substitution of
$c_e(d)$ and writing $e=uv$ gives $T_j/(jq)=\sum_{u\mid j}D_{jq/u}/u$.
Exponentiation proves \eqref{eq:strictproduct}. For a weakly stable
linear list cut at all returns to zero, obtaining a uniquely ordered
sequence of strict lists. This proves the reciprocal assertion.
\end{proof}

For example $A_2=D_{2q}-\binom{D_q}{2}$. At rank three the
full-flag count is $p(2p+1)$ for $3\nmid d$ and $2p^2$ for
$3\mid d$, extending the flag part of Corollary~\ref{count}.
In genus two and rank six, in order of residues $0,\ldots,5$, the
counts are $121,171,168,161,168,171$. Strictly semistable objects
are not additional labels in this computation.

\subsection{Counting with a bound on the number of defects}\label{sec:gausscount}

Write
\[
 \genfrac{[}{]}{0pt}{}{n}{i}_{\!u}=\prod_{a=1}^i\frac{1-u^{n-i+a}}{1-u^a}
\]
for a Gaussian binomial, with the empty product equal to one.
For $\sum b_i\le L$ the generating polynomial for the integer
weight $\sum i b_i$ before imposing any congruence is
\begin{equation}\label{eq:cap}
 [y^L]\prod_{i=0}^{n-1}(1-yu^i)^{-1}
      =\genfrac{[}{]}{0pt}{}{n+L-1}{L}_{\!u} .
\end{equation}
The $i=0$ factor pads the multiset to size $L$. The identity follows
by separating multisets according to whether they contain $n-1$,
using the Gaussian recursion. The same root filter as above counts
the labels of residue $d$ by
\[
 F_{n,d}(L)=\frac1{n+L}\sum_{e\mid\gcd(n,L)}c_e(d)
                                  \binom{(n+L)/e}{n/e}.
\]
All these labels are stable if $L<np$, since the left side of
\eqref{eq:strictflag} is at most $La(n-a)/n$. For $L=np$ equality
requires all $np$ defects at one index $a$, forcing $d\equiv0$.
In this boundary case subtract $n-1$ for residue zero. Hence
Fredman's reciprocity $F_{n,d}(L)=F_{L,d}(n)$ \cite{Pan} also
interchanges rank and defect bound for stable flags when
$n,L\ge2$, $L<np$ and $n<Lp$.

In Table~\ref{table}, adding the two slope bounds gives $a+b<4$.
The cumulative counts $F_{3,1}(L)$ for $L=0,1,2,3$ are $0,1,2,3$.
There is one flag of each positive size through three. Since
$\binom31=\binom32=3$, the three multiplicities are $3,9,27$.
In general the label count alone does not determine the product
\eqref{eq:regprod}.

The same polynomial \eqref{eq:cap} has two further interpretations.
By Stanley's multiset version of the Erd\H{o}s--Moser problem
\cite[Corollary~4.1]{Stan}, the sum of its $a$ middle coefficients
is the largest possible number of distinct $L$-multisets drawn
from $n$ distinct real weights with at most $a$ different sums
($1\le a\le L(n-1)+1$). This extremum concerns exact sums, whereas
$F_{n,d}$ groups coefficients by residue. For $n\ge2$ and $L>0$ the polynomial
is also the graded series of the one-point oper calculation of
Theorem~\ref{thm:blocks} in rank $n+L-1$ at index $L$. This
last equality compares numbers across ranks. We turn next to
a comparison in the original rank.

\subsection{An integral ideal of multiplicity polynomials}\label{sec:rect}

For simple defects the polynomial attached to the tuple $\vct b$ is
$\prod_i\gauss{n}{i}^{b_i}$, the equivariant multiplicity in the
stable case \cite[(5.18)]{HH}. It will reappear as a filtered
oper series in Appendix~\ref{sec:vec}. Fix $L\ge1$ and $0\le R\le nL$.
We allow $L$ entries $i_j$ between $0$ and $n$ of total $R$.
Entries $0,n$ contribute one and record no defect. The others give
the $b_i$ by their frequencies. Thus the degree residue is $R\bmod n$.
If $L<np$ all the resulting flags are stable. Write $[x]_h$ for
the least nonnegative residue modulo $h$, and $\Phi_h(u)$ for the
cyclotomic polynomial.

\begin{thm}\label{thm:ideal}
The products of Gaussian binomials generate a principal ideal in $\ZZ[u]$.
\begin{equation}\label{eq:ideal}
 \left(\prod_{j=1}^L\gauss{n}{i_j}\ \Big|\
       0\le i_j\le n,\ \sum_j i_j=R\right)
  =\big(D_{n,R,L}(u)\big),
 \quad D_{n,R,L}(u)=\prod_{\substack{2\le h\le n\\{}[R]_h>L[n]_h}}\Phi_h(u).
\end{equation}
In particular at $u=1$ the valuation at a prime $\ell$ of the
gcd of the products of ordinary binomials equals
\[
    \#\{a\ge1:[R]_{\ell^a}>L[n]_{\ell^a}\}.
\]
\end{thm}

The integral assertion requires simultaneous control of the factors
that acquire common roots modulo a prime. Compare Ekedahl's argument
for the ideal of the interior entries of a Gaussian row in \cite{Mir}.
Here the total and number of entries are both fixed.

\begin{lem}\label{lem:digits}
Let $1=w_0\mid w_1\mid\cdots\mid w_b$ be strictly increasing,
with $w_b>\max(n,R)$. There is a tuple as in \eqref{eq:ideal}
for which, at every $w_a$, the number of entries with
$[i_j]_{w_a}>[n]_{w_a}$ equals
$\delta_a=\mathbf{1}_{\{[R]_{w_a}>L[n]_{w_a}\}}$.
\end{lem}
\begin{proof}
Put $p_j=w_{j+1}/w_j$ for $0\le j<b$. Denote the corresponding
digits of $n,R$ by $n_j,R_j$, and their lower remainders by
$n^{(a)},R^{(a)}$ modulo $w_a$. We require that subtraction of
the first entry from $n$ borrow into position $a$ precisely when
$\delta_a=1$, and the other subtractions never borrow. At position
$j$ the first digit must be at most $n_j-\delta_j$ if
$\delta_{j+1}=0$, and at least $n_j+1-\delta_j$ otherwise.
The other digits must be at most $n_j$. Thus possible digit sums
fill the integer interval
\[
 [A_j,B_j]=
 \begin{cases}
 [0,Ln_j-\delta_j],&\delta_{j+1}=0,\\
 [n_j+1-\delta_j,p_j-1+(L-1)n_j],&\delta_{j+1}=1.
 \end{cases}
\]
Indeed a borrow that stops requires $n_j>0$, by the defining
inequalities. If $\delta_{j+1}=1$, subtract the two lower remainders
from $R^{(j+1)}>Ln^{(j+1)}$ to get
$R_j\ge Ln_j+1-\delta_j$. Hence the first digit range is nonempty
and always $A_j\le R_j$.

Put $U_a=\sum_{j<a}B_j w_j$. We claim $U_a\ge R^{(a)}$
by induction from $a=0$. If $\delta_a=1$ the top capacity
$B_{a-1}$ is at least $p_{a-1}-1$, so induction suffices.
Otherwise take the last $c<a$ with $\delta_c=1$, or $c=0$ if
there is none. Then
\[
 U_a-U_c=L(n^{(a)}-n^{(c)})-\delta_c w_c
                  \ \ge\ R^{(a)}-R^{(c)} .
\]
For $c>0$ the strict inequality before subtracting $w_c$ is between
multiples of $w_c$. This proves the claim.

Starting with $V_b=R$, choose digit sums downwards by
\[
 x_j=\min(B_j,\lfloor V_{j+1}/w_j\rfloor),\qquad
 V_j=V_{j+1}-x_j w_j .
\]
Inductively $0\le V_j\le U_j$ and $V_j\equiv R\bmod w_j$.
Indeed if the upper bound $B_j$ is used, subtract its contribution
from $U_{j+1}$, and otherwise $V_j=R^{(j)}$. Also
$V_{j+1}\ge R^{(j+1)}$, hence $x_j\ge A_j$. Since $U_0=0$,
the sums represent $R$ exactly. Distribute each digit sum within
the prescribed ranges. There is no final borrow as $\delta_b=0$,
so every entry is at most $n$. A borrow into position $a$ is
exactly the claimed residue inequality.
\end{proof}

\begin{proof}[Proof of Theorem~\ref{thm:ideal}]
Factoring the Gaussian factorials shows that the exponent of $\Phi_h$
in $\gauss{n}{i}$ is $\mathbf{1}_{\{[i]_h>[n]_h\}}$ for $h\ge2$.
The sum of the residues of the entries is at least $[R]_h$.
This proves divisibility by $D_{n,R,L}$. If the quotients generated
a proper ideal, a maximal ideal containing it would give a common
zero $\alpha$ in a finite field of characteristic $\ell$. Indeed
the quotients are monic, so the residue field is finite as a
$\ZZ$-module. It has positive characteristic, since otherwise its additive group would contain $\mathbb Q$. The constant terms of the quotients are one, hence $\alpha\ne0$.
Let $m$ be its multiplicative order. The cyclotomic factors
vanishing there have indices $m\ell^a$ with $a\ge0$. This follows
from separability of roots of unity of order prime to $\ell$ and
$\Phi_{v\ell^a}\equiv\Phi_v^{\ell^{a-1}(\ell-1)}\bmod\ell$
for $\ell\nmid v$, $a\ge1$.

Use the chain consisting of $1$ followed by the distinct indices
$m\ell^a>1$ up to the first one exceeding $\max(n,R)$.
Lemma~\ref{lem:digits} gives one product attaining all the required
exponents at once. Its quotient cannot vanish at $\alpha$, a
contradiction. At $u=1$ each prime power $h=\ell^a$, $a\ge1$, gives
$\Phi_h(1)=\ell$, while the other indices $h>1$ give one.
\end{proof}

\begin{cor}[Rectangular Schur specialisations]\label{cor:ito}
Write $R=aL+b$, $0\le b<L$, and $M=L\binom a2+ab$.
For the Schur polynomials in $n$ variables,
\begin{equation}\label{eq:rect}
 \left(s_\lambda(1,u,\ldots,u^{n-1})\ \big|\
        |\lambda|=R,\ \lambda\subseteq(L^n)\right)_{\ZZ[u]}
       =\big(u^M D_{n,R,L}(u)\big).
\end{equation}
In particular, for $L\ge R>0$ this gives the integral ideal identity
formulated as a conjecture by Ito \cite[\S6, p.~112]{Ito},
\[
 \left(s_\lambda(1,u,\ldots,u^{n-1})\mid\lambda\vdash R\right)_{\ZZ[u]}
    =\left(\frac{1-u^n}{1-u^{\gcd(n,R)}}\right).
\]
\end{cor}
\begin{proof}
By the dual Jacobi--Trudi identity every Schur polynomial in the
rectangle is an integral combination of the products of $L$
elementary symmetric polynomials $e_{i_j}$, with $e_0=1$.
Conversely Pieri's rule adds one vertical strip per factor, so
no partition of width greater than $L$ occurs. Specialisation gives
$e_i=u^{\binom i2}\gauss{n}{i}$ by expanding
$\prod_{j=0}^{n-1}(1+yu^j)$. The least total exponent is $M$,
attained by entries as equal as possible. Divide the specialised
generators by $u^M D_{n,R,L}$. After inverting $u$ they generate
the unit ideal by Theorem~\ref{thm:ideal}. Modulo $u$ the balanced
tuple gives one. Thus no maximal ideal contains them.
For $L\ge R$ the factors left in $D_{n,R,L}$ have $h\mid n$ and
$h\nmid R$, and $M=0$. Partitions with too many rows give zero.
\end{proof}

There is a short direct check of the unrestricted case. At a
nonzero element of order $m$ in characteristic $\ell$, let $W$
be the largest of $1,m,m\ell,m\ell^2,\ldots$ dividing $n$.
Write $R=bW+v$, $0\le v<W$. In $e_W^b e_v$,
every relevant cyclotomic index $h=m\ell^j>1$ with $h\le W$
divides $W$, so its exponent is one precisely when $h\nmid R$.
For $h>W$, the residue $[n]_h$ is a positive multiple of $W$,
so neither size contributes. Thus this single product has
exactly the necessary factors at the chosen element. At zero
one uses $e_1^R$. This argument works even when $R>n$.

Ito and Okada \cite[Theorem~3.5 and Remark~3.6]{IO} give the
integer and rational-polynomial gcds and explain the issue with
specialisation. The ideal identity permits every integral
specialisation. For $0<R<n$ and $L=R$ we recover exactly the gcd
in Theorem~\ref{integralthm}(i) from its partition family.
For example, $n=6,R=2$ gives $\Phi_3\Phi_6=1+u^2+u^4$ and hence
three. The shifts $u^M$ in \eqref{eq:rect} come from elementary
symmetric functions. No grading on an automorphic microstalk is
being assumed.

\subsection{How many defects are needed?}\label{sec:lehner}

Even a family containing almost every partition in the construction
of Theorem~\ref{integralthm} can give a growing error in its gcd.
Fix a prime $\ell$ and take $n=\ell^a+1$, $R=n-2>0$. For
$1\le L\le R$ the gcd restricted to at most $L$ parts is exactly
\begin{equation}\label{eq:cut}
 \frac{n}{\gcd(n,2)}\,\ell^{\,a-\lfloor\log_\ell(L+1)\rfloor}.
\end{equation}
Indeed $[n]_{\ell^j}=1$ and $[R]_{\ell^j}=\ell^j-1$ for
$1\le j\le a$. The other primes contribute just their share of
the unrestricted gcd since the one-part value $\binom n2$ divided
by $n/\gcd(n,2)$ is a power of $\ell$. For $n=9,R=7$ the gcd
is $36$ for one or two parts, $18$ for three through six, and
$9$ only when seven parts are allowed.

Set $B_R=\sqrt{6R}/\pi$. The Erd\H{o}s--Lehner theorem
\cite[Theorem~1.1]{EL} gives limiting proportion $\exp(-e^{-x})$
for partitions of $R$ with at most
$\lfloor B_R(\log B_R+x)\rfloor$ parts, for fixed real $x$.
Consequently $L=\lfloor 2B_R\log B_R\rfloor$ retains proportion
tending to one, by comparison with every fixed $x$. Yet
\eqref{eq:cut} overestimates the gcd by a factor of order
$\sqrt R/\log R$ for fixed $\ell$. This concerns the partition
family of Section~\ref{sec:integral}, with each label counted once.

\subsection{Strict and weak counts as the denominator varies}\label{sec:adicflags}

Return to the numerical full-flag labels in Section~\ref{sec:egz}.
Write $A_j(q)$ for the strict count in \eqref{eq:strictproduct}
and $W_j(q)$ for its weak counterpart, with $W_0=1$.
Keep $t=2p$ fixed, put $h=t+1$ and fix a prime $\ell$.
We vary the reduced slope denominator $q=\ell^a M$, where
$a\ge1$ and $\ell\nmid M$. Set
\[
 \rho=v_\ell(12),\qquad \lambda_a=th\ell^{a-\rho},
 \qquad e_a=v_\ell(\lambda_a)\ge0,\qquad
 B(r)=\binom{hr-1}{r-1}.
\]
The factor $12$ is the one in Jacobsthal's binomial congruence
\cite[Lemma~5.1]{Straub}. We keep the leading term of the
binomial quotient to compare the two notions of stability.

\begin{thm}\label{thm:adicflags}
For either $X=A$ or $X=W$ and $j\ge1$ one has
\[
 v_\ell X_j(\ell^a M)\ge\max(0,e_a-v_\ell j).
\]
For fixed $M,j$ the two sequences $jX_j(\ell^a M)/\lambda_a$
have the same limit in $\ZZ_\ell$. It is
\begin{equation}\label{eq:flaglimit}
 C_\ell\sum_{d\mid j}d\ell^{v_\ell d}
 \Psi_\ell(Md/\ell^{v_\ell d}),\qquad
 \Psi_\ell(m)=\frac1{m^2}\sum_{r\mid m}\mu(m/r)r^3 B_\infty(r),
\end{equation}
where $B_\infty(r)=\lim_{a\to\infty}B(\ell^a r)$ and
\[
 C_\ell=\lim_{a\to\infty} C_{\ell,a},\qquad
 C_{\ell,a}=-\frac{\ell^\rho}{2\ell^a}
    \sum_{\substack{1\le u<\ell^a\\\ell\nmid u}}u^{-2}.
\]
If $C_\ell\Psi_\ell(M)$ is a unit then for $0\le b\le e_a$
\begin{equation}\label{eq:flagexact}
 v_\ell X_{\ell^b}(q)=e_a-b,\qquad
 v_\ell\big(W_{2\ell^b}(q)-A_{2\ell^b}(q)\big)=2(e_a-b).
\end{equation}
Under this unit hypothesis the first discrepancy modulo $\ell$ between the
strict and weak counts with $j\ge1$ occurs at rank $2q\ell^{e_a}$.
\end{thm}

\begin{proof}
Put $L=\ell^a$, $N=Lr$ with $\ell\nmid r$ and
$\epsilon=v_\ell(2)$. Write $H_a,J_a$ for the sums of $u^{-2},u^{-3}$
over the units in $[1,L)$. Replacing $u$ by $L-u$ gives
$v_\ell(J_a)\ge a-\epsilon$. Expanding $(u+kL)^{-2}$ for
$0\le k<\ell$ gives
\[
 H_{a+1}-\ell H_a\equiv -L\ell(\ell-1)J_a
     +3L^2 H'_a\sum_{k=0}^{\ell-1}k^2\pmod{\ell^{3a}},
 \qquad H'_a=\sum_{\substack{1\le u<L\\\ell\nmid u}}u^{-4}.
\]
Thus the difference lies in $\ell^{2a+1}\ZZ_\ell$ for
$\ell\ge5$ and in $\ell^{2a}\ZZ_\ell$ otherwise. Since $H_1$
vanishes modulo $\ell$ for $\ell\ge5$ by inversion and summation
of squares, $C_{\ell,1}$ is integral at every prime. This proves
convergence with $C_\ell\equiv C_{\ell,a}\pmod{\ell^a}$.

Cancelling multiples of $\ell$ gives
\[
 R=\frac{B(N)}{B(N/\ell)}
   =\prod_{\substack{1\le u<N\\\ell\nmid u}}
        (1+tN/u)\equiv1\pmod{\ell^{a+\epsilon}}.
\]
In particular $B_\infty(r)$ exists. Pair the product with its
reverse to obtain
\[
 R^2=\prod_{\substack{1\le u<N\\\ell\nmid u}}
       \left(1+\frac{thN^2}{u(N-u)}\right).
\]
The sum of $1/(u(N-u))$ over the same indices is
$-rH_a-LrJ_a$ modulo $L^2$, by writing $u=v+kL$ for
$1\le v<L$ and $0\le k<r$. For each unit $v$ the expansion is
\[
 \frac{1}{u(N-u)}\equiv -v^{-2}+(2k-r)Lv^{-3}\pmod{L^2}.
\]
Summing uses $\sum_{k=0}^{r-1}(2k-r)=-r$. Hence
\[
 \frac{R^2-1}{thN^2}\equiv-rH_a\pmod{\ell^{2a-\epsilon}},
 \qquad
 \frac{R-1}{th\ell^{3a-\rho}}\equiv
      r^3 C_\ell\pmod{\ell^a}.
\]
Indeed $2/(R+1)\equiv1\pmod{\ell^a}$ and
$\rho\ge2\epsilon$. Multiplying by $B(N/\ell)$, which agrees
with $B_\infty(r)$ modulo $\ell^a$, and pairing divisors with
and without $\ell$ in \eqref{eq:primitive} gives
\begin{equation}\label{eq:flagprimitive}
 \frac{D_{\ell^a M}}{\lambda_a}
 \equiv C_\ell\Psi_\ell(M)\pmod{\ell^a}.
\end{equation}

Put $P_j=\sum_{d\mid j}dD_{dq}$. By \eqref{eq:flagprimitive},
$P_j/\lambda_a$ is integral and agrees with \eqref{eq:flaglimit}
modulo $\ell^a$, since $\lambda_{a+c}=\ell^c\lambda_a$.
Logarithmic differentiation of \eqref{eq:strictproduct} gives
\[
 jX_j=P_j\pm\sum_{i=1}^{j-1}P_{j-i}X_i,
\]
with $+$ for $W$ and $-$ for $A$. This proves the bound. In particular, both positive-degree
series modulo $\ell$ are supported at multiples of $\ell^{e_a}$.
For fixed
$j$ every $X_i$ in this sum tends to zero, giving the limit.
For $j=\ell^b$, $b\le e_a$, all earlier $X_i$ are divisible by
$\ell$, and $P_j/\lambda_a\equiv C_\ell\Psi_\ell(M)\pmod\ell$.
This proves the first equality in \eqref{eq:flagexact}.
In $W_j-A_j=\sum_{0<i<j}A_i W_{j-i}$ at $j=2\ell^b$ the middle
term has strictly least valuation, since every other index has
valuation below $b$. At $j<2\ell^{e_a}$ at least one factor
in each summand is divisible by $\ell$.
\end{proof}

The unit test uses just $C_{\ell,1}$ and $B(r)$ modulo $\ell$.
For $M=1$ it holds at $2$ and $3$ in every genus, since
$C_{2,1}=-1$, $C_{3,1}=-5/8$ and $B(1)=1$. In genus two, for
instance, $q=2^a$ gives $e_a=a-1$. The first parity difference
is at rank $q^2$. For $q=3^a$ we have $e_a=a$, and the first
difference modulo three is at rank $2q^2$. At $q=4$ the
strict and weak counts in rank $16$ are respectively
$2\,899\,873\,824$ and $2\,972\,513\,773$.
The unit test matters. At $q=10$, $\ell=2$ in genus two we have
$e_a=0$ and $D_{10}=100\,140$, so $W_2-A_2=D_{10}^2$ is even.

\begin{cor}[First difference modulo a prime power]\label{cor:flagfirst}
Suppose $C_\ell\Psi_\ell(M)$ is a unit and fix $k\ge1$.
Put $u=\max(0,2e_a-k+1)$. The least $j\ge1$ such that
$W_j(q)\not\equiv A_j(q)\pmod{\ell^k}$ is
\[
 \begin{cases}
 \ell^{\lfloor u/2\rfloor}+\ell^{\lceil u/2\rceil},&\ell\ne2,\\
 2\cdot 2^{\lceil u/2\rceil},&\ell=2.
 \end{cases}
\]
\end{cor}
\begin{proof}
For a term $A_iW_{j-i}$ to survive, the valuations of $i$ and $j-i$,
capped at $e_a$, must have sum at least $u$. The sum of the two
corresponding powers of $\ell$ is smallest for exponents as equal
as possible, giving the first displayed expression as a lower bound.
For even $u$ use \eqref{eq:flagexact}. For $u=2b-1$ the only
possible terms at this lower bound come from the two orders of
$\ell^{b-1},\ell^b$. Each has valuation $k-1$, and their leading
residues agree by the proof of \eqref{eq:flagexact}. Thus they
survive in sum precisely for odd $\ell$. For $\ell=2$ no further
pair is possible below $2^{b+1}$, since each index there has valuation
at most $b$, forcing one to be $2^b$ and the other $2^{b-1}$.
At $2^{b+1}$ apply \eqref{eq:flagexact}.
\end{proof}

\begin{cor}[Quadratic growth of the rank]\label{cor:quadflag}
Fix $M,J\ge1$ with $\ell\nmid M$ and put $q_a=\ell^a M$.
For either $X=A$ or $X=W$, the integers $X_{\ell^{e_a}J}(q_a)$ converge in
$\ZZ_\ell$ without normalisation. More precisely, for
$a>\lfloor\log_\ell J\rfloor$,
\[
 X_{\ell^{e_{a+1}}J}(q_{a+1})\equiv X_{\ell^{e_a}J}(q_a)
            \pmod{\ell^{a-\lfloor\log_\ell J\rfloor}}.
\]
If $C_\ell\Psi_\ell(M)$ is a unit, the two limits for $J=1$ are
units and the two for $J=2$ differ by a unit.
\end{cor}
\begin{proof}
Let $F_a$ denote either side of \eqref{eq:strictproduct} or
its reciprocal at $q_a$. By \eqref{eq:flagprimitive} all Euler
exponents are multiples of $\ell^{e_a}$, so $F_a=G^{\ell^{e_a}}$
for some $G\in1+z\ZZ[[z]]$. Raising $G(z)^\ell\equiv
G(z^\ell)\pmod\ell$ to the power $\ell^{e_a}$ by successive binomial
expansions gives $F_a(z)^\ell\equiv F_a(z^\ell)\pmod{\ell^{e_a+1}}$.
Again by \eqref{eq:flagprimitive}, every
$D_{dq_{a+1}}-\ell D_{dq_a}$ is divisible by $\ell^{a+e_a+1}$.
Hence $F_{a+1}/F_a^\ell=H^{\ell^{a+e_a+1}}$ for some
$H\in1+z\ZZ[[z]]$. Differentiating shows its coefficient of
degree $i>0$ has valuation at least $a+e_a+1-v_\ell i$.
For $i\le\ell^{e_a+1}J$ this is at least
$a-\lfloor\log_\ell J\rfloor$. Since $e_a+1\ge a$, the two
congruences give the result at degree $\ell^{e_a+1}J$.
The unit assertions follow from \eqref{eq:flagexact}.
\end{proof}

\appendix
\section{A direct genus-two length in rank three}\label{app}
Here $n=3$, $g=2$, $d=1$ and $\rho=\nu=2$, so $k=1$.
We compute the length directly on a smooth curve, without the
normal form of Section~7 or the volume formula. The filtration
used to bound the length is the one underlying Section~\ref{sec:graded}.
We then compute a representative of the restricted cubic by
principal parts and compare it with interpolation.

\subsection{The pair and the five parameters}
Use the smooth projective curve
\[
 y^2=1+x(x-1)(x-2)(x-3)(x-4).
\]
The discriminant is $38569$. Take $D_0=(0,1)+(1,1)$,
$B=\cO(D_0)$ and $A=K^3B^{-1}$. In the trivialisation by $(dx/y)^3$
a basis of $H^0(K^3)$ is
\[
 1,\quad x,\quad F=x(x-1),\quad G=(4x-11)F,\quad H=y-1.
\]
The last three span $b_*H^0(A)$ for the canonical section $b_*$ of
$B$. Indeed $K\sim2\infty$, and $D_0$ consists of two points in
distinct canonical fibres, so $h^0(B)=1$. We use $F,G,H$ also for
the sections after removing $D_0$. The pencil $\langle G,H\rangle$
has no base point in $A$. In $K^3$ the only common zeros are those
of $D_0$, which are simple, and $G$ has full pole order six at infinity.

Choose a line $U$ of degree $-1$, take $L=UK$ and $W=KL/B$.
Then $KW/U=A$. Choose classes for the two extensions
\[
 0\to U\to V\to W\to0,\qquad 0\to W\to E/U\to L\to0
\]
by the functionals $\beta$ on $H^0(A)$ and $\alpha$ on $H^0(B)$
with $\ker\beta=\langle G,H\rangle$ and
$\alpha(b_*)=\beta(F)=1$. Lift the second class to an extension of
$L$ by $V$, possible since $\Ext^2(L,U)=0$. Set
$\Phi:E\to L=UK\hookrightarrow EK$.
A line of nonnegative degree in $V$ would force $\beta=0$ or
$\beta$ proportional to evaluation at a point, by lifting $W$ or
$W(-p)$ and applying duality. Both are impossible. Thus $V$ is
stable. Since $\alpha\ne0$ the upper extension is nonsplit. A line
destabilising $E$ would split it, and a plane meeting $V$ in a line
has degree at most zero. Thus $E$ is stable as well.

Order the local factors as $U,W,L$ and write $N=E_{13}$.
On the trace and second-coefficient zero locus, a variation
$N+\epsilon X$ satisfies $\tr X=X_{31}=0$. Modulo commutators
with $N$, the three free entries are
$a=X_{21}$, $b=X_{32}$ and $z=X_{22}$. Indeed these entries
annihilate the four-dimensional commutator space, and the
constrained matrix space has dimension seven. After diagonal factors
are removed, conjugation by
$\left(\begin{smallmatrix}1&\beta_{ij}&*\\0&1&\alpha_{ij}\\0&0&1
\end{smallmatrix}\right)$ changes $z$ by
$\alpha_{ij}b-\beta_{ij}a$. Thus $a,b$ are sections of $A,B$,
and a lift $z$ exists precisely if $\beta(a)=\alpha(b)$, with
freedom $H^0(K)$. Put
\[
 b=c b_*,\qquad a=cF+uG+vH.
\]
The remaining two parameters $z_1,z_2$ represent free differentials.

For clarity, the normal tangent quotient here comes from the
two-term deformation complex $[\End E\xrightarrow{[\Phi,-]}\End E K]$.
The kernel sheaf $\mathcal Z$ has rank five and degree $-4$,
by the diagonal scalars and the entries in $K^{-1},UW^{-1},WL^{-1}$.
It has one global scalar and $h^1(\mathcal Z)=10$. Changes of
transition data preserving the local Jordan type are classified
infinitesimally by this $H^1$ and unobstructed on a curve. The
local-to-global sequence surjects onto sections of the cokernel
sheaf since $H^2(\mathcal Z)=0$. Imposing the five linearised
invariants therefore leaves dimension $10+5=15$ in the smooth
20-dimensional stable Higgs space, which locally is a cotangent
bundle over stable bundles. The five equations are independent.
Take a smooth transverse five-fold in their common zero locus.
Its completed ring is $R=\CC[[c,u,v,z_1,z_2]]$ and the residual
ideal $I$ consists of the five coordinates of the determinant.

\subsection{Only a quadratic term and a restricted cubic are needed}
Along any tangent direction write
$\Psi=N+tX+t^2Y+O(t^3)$. The coefficient of $t^2$ in
$\tr\Psi^2=0$ gives $Y_{31}=-\tr(X^2)/2$. Expanding the determinant,
\[
 [t^2]\det\Psi=ab,\qquad
 [t^3]\det\Psi=\det X+aY_{32}+bY_{21}-zY_{31}.
\]
On $c=0$ the section $b$ vanishes. If $a\ne0$, reduce modulo the
\emph{whole} divisor of $a$. The matrix $X$ is then upper triangular.
Since $X_{11}+X_{33}=-z$, the cubic there is
\[
 z\left(X_{11}X_{33}+\tfrac12\tr(X^2)\right)=z^3 .
\]
The restricted lifts of $z$ glue on this divisor, with boundary
$\pm\beta$ in the sequence
$0\to KA^{-1}\xrightarrow{a}K\to K|_{\operatorname{div}(a)}\to0$.
This follows directly from the triangular conjugation above. If
$a=b=0$ identically, the cubic is the cube of a global differential.
The calculation holds for arbitrary second and higher jets of the
slice subject to the first two invariants.

\paragraph{The divisor test.}
Write $T=4x-11$ and $Q=(x-2)(x-3)(x-4)$. For finite $t\ne0$,
the equation $H=tG$ eliminates $y$. On removing the base divisor
$D_0$, the pencil member is represented by
\[
 R_t(x)=t^2 T^2 F+2tT-Q .
\]
This is scheme-theoretic even at $D_0$, since $y+1$ is a unit
there and $(1+tG)^2-y^2=F R_t$ on the curve. At $t=0$ the residual
zeros are $2,3,4$ on $y=1$ and $\infty$, all simple. At $t=\infty$
they are $(0,-1),(1,-1)$ and the two points over $11/4$, where
$y^2=2179/1024$.

The exact discriminant $\Delta(t)=\operatorname{disc}_x(R_t)$
has degree ten, preserved modulo 13, where it becomes
\[
 -2t^{10}+6t^9-5t^8+4t^7-t^6+4t^5-3t^3+6t^2+5t+4 .
\]
Its discriminant in $t$ is $6$ modulo 13. Thus $\Delta$ is
squarefree in characteristic zero. A triple root or two double
roots would force corank at least two in the Sylvester matrix
of $R_t,R'_t$ and hence a multiple discriminant zero, since the
leading coefficient is nonzero. Every pencil divisor is consequently
reduced or has just one double point and two simple points.

If $z^3=0$ on such a divisor, $z$ vanishes except possibly in the
socle at a double point $p$. Its boundary is then in the kernel of
$H^1(KA^{-1})\to H^1(KA^{-1}(p))$, the evaluation line at $p$
by Serre duality. This contradicts the choice of $\beta$.
For the pure differential case, a nonzero $\omega^3$ cannot vanish
on $D_0$, since no canonical divisor contains its two points.

The exclusion of two double points matters for this argument.
If a member had divisor $2p+2q$ with $p\ne q$, then
$p+q$ could not be canonical, since $A\not\simeq K^2$.
Consequently $h^0(A(-p-q))=h^0(\cO(p+q))=1$. Its annihilator
is the plane spanned by the two evaluations and contains $\beta$.
Two socle classes could therefore give the prescribed boundary.

\subsection{Upper bound from the associated graded ring}
In the basis $F,G,H,1,x$, write the five generators as
$f_0,f_1,f_2,g_1,g_2$, with quadratic terms $c^2,cu,cv,0,0$.
Write their cubics restricted to $c=0$ as $T_0,D_1,D_2,P_1,P_2$,
respectively. Put $S=\CC[u,v,z_1,z_2]$. The rings
\[
 B_{\rm gr}=\CC[z_1,z_2]/(P_1|_{u=v=0},P_2|_{u=v=0}),\qquad
 Q_0=S/(P_1,P_2,T_0,uD_2-vD_1)
\]
have lengths $9$ and $108$. Indeed the two binary cubics have no
common projective zero by the pure differential test. At a projective
zero of the four equations with $(u,v)\ne0$, the cubic vector
would be a multiple of $b_*(uG+vH)$. Its restriction to the divisor
of $uG+vH$ would vanish, contradicting the divisor test. Both ideals
are homogeneous systems of parameters in polynomial rings. The
degrees are $(3,3)$ and $(3,3,3,4)$.

In $\mathcal G=\operatorname{gr}_{\mm}(R/I)$ the ideal $(c)$ is
a shifted quotient of $B_{\rm gr}$, since $c^2=cu=cv=0$ and one can
multiply the initial cubics of $g_j$ by $c$. In $\mathcal G/(c)$
the $P_j$ vanish. The fourth-degree parts of
$u f_0-cf_1$, $v f_0-cf_2$, $u f_2-v f_1$ give
$uT_0=vT_0=uD_2-vD_1=0$ there. Thus $(T_0)$ in this quotient
is another shifted quotient of $B_{\rm gr}$. The final quotient is a
quotient of $Q_0$. This proves finiteness and the bound
\[
 \len(R/I)\le 9+9+108=126.
\]

\subsection{Lower bound by counting ordinary powers}
Let $J=(c^2,cu,cv)+\mm^3$. We have $I\subset J$. The five
parameters generating $I$ form a regular sequence, hence
$\len(R/I)=e(I)\ge e(J)$ by the Koszul formula \cite[Tag~0AZZ]{Stacks} and comparison of ordinary powers.
At degree $3s-j$, $1\le j\le s$, membership in $J^s$
requires at least $j$ quadratic factors and is equivalent to
having at least $j$ copies of $c$ and at least $2j$ letters among
$c,u,v$. For sufficiency remove $c^j$, choose $j$ further letters
from this group and divide the remaining $3(s-j)$ letters into
triples. All degrees at least $3s$ belong to $J^s$. Consequently
\[
 \begin{aligned}
 \len(R/J^s)
 &=\binom{3s+4}{5}-\sum_{j=1}^s\sum_{d=0}^{3(s-j)}
     (d+1)\binom{3s-2j-d+2}{2}\\
 &=\frac{s(s+1)(63s^3+207s^2+208s+62)}{60}.
 \end{aligned}
\]
Here $d$ counts the two free variables. The sum is polynomial
of degree at most five by sums of powers. Its six values for
$s=0,\ldots,5$ are $0,18,181,850,2746,7076$, which also verify
the displayed evaluation. Its fifth difference is $126$.

Thus the actual transverse length is $126$. The simultaneous
conditions used above persist on a nonempty open of the extension
data. For example, the absence of common projective zeros of the
graded equations is open by properness after locally choosing bases.
The extension data before scalar identifications vary in an
irreducible family by the successive extensions of Proposition~\ref{dense}.
Applying the generic slice argument of Lemma~\ref{slice} on this open gives
the generic coefficient on the specified curve. This last argument
does not require assuming uniqueness of a branch at a special point.
The upper bound is sharp in each degree, which recovers \eqref{g2}.
Explicitly, the bound on the series is
\[
 (1+t+t^2)^3(1+t+t^2+t^3)+(t+t^3)(1+t+t^2)^2 .
\]

\subsection{The restricted determinant cubic by principal parts}
\label{app:principalcubic}

We now compute the cubic of the geometric slice on $c=0$ up to its
natural ambiguity. Put $p_j=(j,1)$ for $j=2,3$ and $\tau=dx/y$.
Write $z,w$ for the coefficients of the free differential
$\omega=(z+wx)\tau$. As before $a=uG+vH$, with the inclusion
$A\hookrightarrow K^3$ understood when writing functions.
For $h\in H^0(A)$ one has
\[
 \beta(h)=\frac{h(p_2)+h(p_3)}8,
\]
since the evaluations of $F,G,H$ are $(2,-6,0)$ and $(6,6,0)$.
Use the transition from a disc at $p_j$ to its complement, pairing a
principal part with a section by the residue of their product.
In the frame $\tau^{-2}$ of $KA^{-1}$ there, take the principal
part $1/(8(x-j))$ for $\beta$. This uses $y(p_j)=1$.

Set
\[
 \eta=\frac{3(y+1)}{8(x-2)(x-3)},\qquad R=z+wx-u\eta .
\]
The differential $\eta\tau$ has only simple poles at $p_2,p_3$,
of residues $-3/4,3/4$. In particular it is regular at infinity.
With the conjugation convention above the outer lift minus the
disc lift is $-\beta_{\rm out,disc}a$. Thus $R\tau$ is an outer
lift, since adding $\beta_{\rm out,disc}a$ on each disc cancels its
pole. This fixes the freedom to add differentials linear in $u,v$.

For $u\ne0$, the divisor of $a$ misses both poles. Let $M$ be a
meromorphic section of $B$ with the principal parts of $R^3/a$
at $p_2,p_3$ and no other poles as a section of $B$. Such a lift
exists because $H^1(B)=0$. Choose it linearly in the principal parts.
Then the following section of $K^3$, written in the frame $\tau^3$,
represents the restricted cubic.
\[
 P^{\rm pp}=R^3-aM .
\]
Indeed it has the required restriction to the entire divisor of $a$.
The Laurent coefficients of orders $-3,-2,-1$ in $R^3/a$ are
quadratic polynomials in $u,v,z,w$. To see this, write $t=x-j$.
The coefficient of $t^{-k}$ in $R^3$ is divisible by $u^k$ for
$k>0$, while the coefficient of $t^i$ in $1/a$ has denominator
dividing a constant times $u^{i+1}$. Hence $P^{\rm pp}$ is a
polynomial cubic even at $u=0$. Its difference from the actual cubic
is in $aH^0(B)$ for $u\ne0$. In the basis $(1,x,F,G,H)$ the first
three coordinates of the difference therefore vanish identically,
and the last two satisfy $v\Delta_G=u\Delta_H$. Coprimality gives
$(\Delta_G,\Delta_H)=(u,v)Q$ for a single scalar quadratic $Q$.
Replacing $c$ by $c+Q(u,v,z,w)$ in $cu,cv$ adds $uQ,vQ$ to
the restricted cubics. On $c=0$ the term $(c+Q)^2$ has order at
least four.

Here are explicit lifts for reproducing all five coordinates.
Let $Y_{jk}$ be the Taylor polynomial of $y$ at $p_j$ of order
$k-1$ in $x-j$. For $k=1,2,3$ take
\[
 L_{jk}=\frac{y+Y_{jk}}{(x-j)^k}-(y+1)C_{jk},\qquad
 (C_{j1},C_{j2},C_{j3})=
 \left(\frac{1-j}{x}+\frac{j}{x-1},
       -\frac1x+\frac1{x-1},0\right).
\]
The numerator in the first term removes the pole at the conjugate
point. The correction removes the pole at infinity and introduces
only the poles allowed by $D_0$. At $p_j$ the leading coefficient
is two. Match principal parts in decreasing pole order using these
six functions. In this choice $P^{\rm pp}_G=w^3/4$.
The script \texttt{HitchinLanglands\_cubic\_v15.py} gives the five
coordinates. Modulo $32003$ the degree-ten multiples of the first
three and of $vP^{\rm pp}_G-uP^{\rm pp}_H$ have rank
$286=\binom{13}{3}$, hence also full rank over $\mathbb Q$.
This gives a second test of the absence of a common projective zero.

For comparison with the interpolation below,
$H\eta=3F(x-4)/8$, so on substituting $(u,v)=(\xi H,-\xi G)$
the result is $(z+wx-3\xi F(x-4)/8)^3$. To use $q_0=3F(x-4)$
put $\widehat P=P^{\rm pp}(-8u,-8v,z,w)$. The representative
obtained below by setting the free coefficients to zero is
\[
 \widehat P-(uG+vH)
 \big(2176u^2-124uv-276uw-84uz\big).
\]
Indeed the parenthesis is the part of $\widehat P_H$ divisible by
$v$, divided by $v$. This comparison concerns the restricted cubic.
It makes no choice of the higher jets of the geometric slice.

\subsection{Comparison with cubic interpolation}
In the rescaled coordinates above put $q_0=3F(x-4)$. On the incidence
$uG+vH=0$, the restricted cubic in these coordinates satisfies
\begin{equation}\label{incidence}
 P(\xi H,-\xi G,z,w)=(z+wx+\xi q_0)^3 .
\end{equation}
The coefficient of $\xi^a$ is interpreted in $H^0(K^3A^a)$, with the appropriate powers of $dx/y$ restored. For each $0\leq a\leq3$ and $0\leq j\leq 3-a$, solve for the expansion of
\[
 \binom3a\binom{3-a}j x^j q_0^a
 \quad\text{in the span of}\quad
 bH^i(-G)^{a-i}\quad(b\in\{1,x,F,G,H\},\ 0\leq i\leq a).
\]
Reduce every polynomial in $y$ modulo the curve equation. Each linear system
over $\mathbb Q$ has kernel dimension $a$. For $a\ge1$ let
$V_0=\langle G,H\rangle\subset H^0(A)$. Taking the $a$th symmetric
power of the evaluation map of this base-point-free pencil and
tensoring by $K^3$ gives an exact sequence
\[
 0\to B\otimes\Sym^{a-1} V_0\otimes\det V_0
 \longrightarrow K^3\otimes\Sym^a V_0
 \longrightarrow K^3 A^a\to0 .
\]
Indeed the kernel of evaluation is $A^{-1}\otimes\det V_0$ and
$K^3A^{-1}=B$. Now $h^0(B)=1$ and $h^1(B)=0$, so the map on
sections is onto with the stated kernel dimension. For $a=0$ the
map is the identity. The ambiguity in $P$ is $(uG+vH)$ times a scalar quadratic in $u,v,z,w$, since this gives $a$ independent kernel elements in degree $a$ for each $j$.

Use the ordered basis $(1,x,F,G,H)$ and write $P=(P_0,P_1,P_2,P_3,P_4)$. The ideal
\[
 (P_0,P_1,P_2,vP_3-uP_4)\ \subset\ \mathbb Q[u,v,z,w]
\]
does not depend on the ambiguity. The Hilbert function through degree ten, obtained by rational row reduction, is
\[
 (1,4,10,17,22,22,17,10,4,1,0).
\]
This checks the absence of a projective common zero for this pencil. For a solution of \eqref{incidence} with the free coefficients in the linear systems set to zero, take the five coordinate polynomials of
\[
 P+(0,0,c^2,cu,cv).
\]
To keep the same quadratic coefficients while replacing the
restricted cubic by $\widehat P$, substitute
$(c,u,v,z,w)\mapsto64(-8c,-8u,-8v,z,w)$ and divide all five
generators by $64^3$. Indeed $(64\cdot8)^2=64^3$. The quadratic
change of $c$ just described then selects the interpolated
representative at the level of restricted cubics.

Row reduction of their monomial multiples through degree ten, with the lowest-degree columns first, gives the coefficients in \eqref{g2} followed by a zero. Vanishing of the tenth graded piece implies vanishing of all higher pieces by Nakayama's lemma in the local algebra. This calculation concerns a polynomial representative. No identification with the full geometric ideal is needed.

\paragraph{Further numerical checks.}
For $J=(c,\mathbf u)(c,\mathbf v)+\mm^n$ with block sizes $1,r,s,g$,
the accompanying script counts ordinary powers at total degree
$d=na-(n-2)j+l$ with $1\le j\le a$ and $0\le l<n-2$.
For block degree $w$ in $c,\mathbf u,\mathbf v$, it counts
$w\ge2j$ with both overlapping block totals at least $j$.
Indeed one may assign the private letters first, then supply each
deficit from the shared letters $c$. At $w\ge2j$ the two failure
sets are disjoint. Stars and bars gives the two subtractions in the
code. Below degree $2a$ every monomial survives. Above or at $na$
none survives. The resulting nested sums are polynomial for $a\ge0$
by sums of powers, with degree bounded by the dimension by growth.
Taking the appropriate forward difference gives $90$, $1920$ and
$29538$ for $(n,g,k)=(3,2,2),(4,2,2),(3,3,1)$.
These additional computations test the monomial ideal only.

\section{A proposed extension via critical localisation}\label{sec:opers}

Let $G$ be connected semisimple over $\CC$, let $H$ be its Langlands dual,
and let $g\geq2$. We consider the expectation following
\cite[Theorem~6.1.3]{GR1} that
\begin{equation}\label{op:goal}
 \CCyc(\mathcal F_\sigma)=[\Nilp_G]
 \qquad\text{for every irreducible $H$-local system $\sigma$ on $C$}.
\end{equation}
The argument of Theorem~\ref{allA} treats central quotients of $\SL_n$ by a different method. For other groups the issue is comparison across the components of the stack
$\operatorname{LS}_H$ when $Z(G)$ is disconnected.
We work in the de Rham setting and fix a theta characteristic.
The proposed argument below is conditional on the filtered comparison
in Hypothesis~\ref{op:hyp}. We separate the calculations on each side
of the equivalence so that this comparison can be checked independently.
The numbering in \cite{GLC2} refers to arXiv:2405.03648v3.

\subsection{One insertion and a choice of coordinates}

Fix a maximal torus and positive roots on each side, compatibly with duality.
For any class in
\[
 \pi_1(H)=X_*(T_H)/Q_H^\vee=X^*(T_G)/Q_G
\]
choose a dominant representative $\lambda$ which is zero or minuscule
on each simple factor. Here $Q_H^\vee$ and $Q_G$ are the coroot and
root lattices. Indeed, the closed fundamental alcove for the affine
Weyl group of $H$ meets each orbit. Its integral points pair with
every positive root of $H$ by $0$ or $1$. Affine Weyl transformations
preserve the original class and the lattice $X_*(T_H)$.
Write $V_\lambda$ for the irreducible $G$-module of highest weight
$\lambda$ and $r=\dim V_\lambda$.

Choose $x\in C$. Let $m_j$ be the exponents of $\mathfrak g$,
with repetitions, and $a_j=m_j+1$. Choose homogeneous
Drinfeld--Sokolov coordinates indexed by $j$, using a basis of the
centraliser of a principal nilpotent. We write a meromorphic $H$-oper
in these coordinates as $(q_j)$, with $q_j$ a differential of degree
$a_j$ after subtraction of a fixed regular reference oper. This choice
takes account of the projective connection in degree two. We use the
rigidified opers of \cite[\S\S3.1.1--3.1.7, 17.1.4]{GLC2}, for which
the induced torus bundle is identified with $K^{\rho_H^\vee}$ on the
oper locus. In particular the oper coordinates parametrise a scheme
at fixed pole bounds. Here $\rho_H^\vee$ is half the sum of the positive
coroots of $H$ and $K$ is the canonical bundle of $C$.

For each $j$ take $N_j=h^0(C,K^{a_j})$ auxiliary points $y_{jk}$
so that evaluation gives an isomorphism
\begin{equation}\label{op:eval}
 H^0(C,K^{a_j})\xrightarrow{\ \sim\ }
 \bigoplus_{k=1}^{N_j} K^{a_j}|_{y_{jk}} .
\end{equation}
All the points can be taken distinct and away from $x$. At each step
choose a point outside the zero set of a nonzero section in the current
kernel. Choose local parameters at all the marked points. Denote their
set, including $x$, by $S$. Write $b=(b_{jk})$ for arbitrary complex
numbers in the resulting trivialisations.

At $x$ put the critical Weyl module $\mathbb V_\lambda$, induced from
$V_\lambda$ with the arc group acting through evaluation. At each $y_{jk}$
put a critical vacuum module. Write $M$ for their external product.
The Feigin--Frenkel isomorphism gives an endomorphism $z_{jk}$ of the
vacuum factor corresponding to $q_j(y_{jk})$. These operators commute,
since the insertions are disjoint. Define
\begin{equation}\label{op:koszul}
 M_b=\operatorname{Kos}\big(M;(z_{jk}-b_{jk})_{j,k}\big).
\end{equation}
Our convention places the target of a single map in degree zero.
Equivalently, take the external product of the individual two-term
complexes with $\mathbb V_\lambda$. This specifies the entire
complex before applying any functor.

\subsection{The finite oper calculation}

We distinguish the insertion label $\lambda$ from its oper label
$\lambda_{\rm op}$. Depending on the convention for duality these
are related by $\lambda_{\rm op}=\lambda$ or
$\lambda_{\rm op}=-w_0\lambda$, where $w_0$ is the longest Weyl
element. We take $\lambda_{\rm op}=\lambda$ as in the proof
of \cite[Lemma~7.3.10, (7.11)]{GLC2}. Opposition preserves
$r$ and permutes the classes under consideration.

Let $W_b=W_b(\lambda_{\rm op})$ be the scheme of meromorphic opers regular away from $x$,
$\lambda_{\rm op}$-regular at $x$ in the sense of \cite[\S2]{FG}, satisfying
$q_j(y_{jk})=b_{jk}$. The local definition uses a gauge in which
the connection takes the form
\begin{equation}\label{op:reg}
 \partial_t+\sum_i t^{\langle\alpha_i,\lambda_{\rm op}\rangle}f_i+v(t),
 \qquad v(t)\in\mathfrak b_H[[t]],
\end{equation}
where $\alpha_i$ are the simple roots of $H$ and $f_i$ are the
corresponding negative root vectors. The local Lie algebra calculation
can be made on the adjoint group. The torus modification in
\eqref{op:reg} exists for $H$ because $\lambda_{\rm op}\in X_*(T_H)$.

\begin{lem}\label{op:finite}
The scheme $W_b$ is a zero-dimensional complete intersection of
length $r$. The equations for the prescribed leading poles, trivial
monodromy and auxiliary values form a regular sequence on the affine
space of opers with poles of order at most $a_j$ in coordinate $j$ at $x$.
\end{lem}
\begin{proof}
For each $j$, the group $H^1(C,K^{a_j})$ vanishes, so all principal
parts can be independently prescribed. Together with \eqref{op:eval}
this gives affine coordinates consisting of the principal parts and
the auxiliary values. In a local Drinfeld--Sokolov gauge write the
coefficient, including the reference contribution, as
\[
 \sum_{n\leq m_j} u_{j,n}\,t^{-n-1}.
\]
The fixed residue class of $-(\lambda_{\rm op}+\rho_H^\vee)$ prescribes
$u_{j,m_j}$, including the usual degree-two correction. See
\cite[\S2, restriction following (2.2)]{FG} and the residue calculation before
\cite[Lemma~4]{FFR}. After the auxiliary values and these leading
coefficients have been fixed, the free variables are
\[
 u_{j,n},\quad 0\leq n<m_j,\qquad
 \mathrm{wt}(u_{j,n})=m_j-n .
\]
Every coefficient with $n<0$ is affine linear in the free variables
for that same $j$. Its weight is therefore at most $m_j$, strictly
less than its local scaling weight $m_j-n$.

For completeness, the local no-monodromy equations of
\cite[discussion preceding Lemma~4 and Lemma~5]{FFR} have one
polynomial for each positive root $\beta$ of $H$, homogeneous before
substitution of the regular coefficients, of weight
$\langle\beta,\lambda_{\rm op}+\rho_H^\vee\rangle$. Under $t\mapsto st$ the term
$u_{j,n}t^{-n-1}(dt)^{a_j}$ acquires the factor
$s^{a_j-n-1}=s^{m_j-n}$. In particular repeated exponents give
equal weights for a fixed $n$.
Only finitely many jets enter. By the strict inequality just proved,
the highest weighted forms after substitution are obtained by setting
all coefficients with $n<0$ to zero. These are precisely the
one-point equations with nilpotent shift of
\cite[Lemma~5 and Theorem~1]{FFR}, applied factor by factor.
Their common zero set is zero-dimensional and invariant under
scaling with positive weights. A nonzero solution would have a
one-dimensional orbit, so only the origin occurs.
There are $\sum_j m_j$ variables
and the same number of equations, so the initial forms are a
regular sequence in the polynomial ring.

We check that these local polynomials give the scheme structure
before interpolation. Keep the coefficients with $n<0$ as independent
variables of filtration degree zero. The same leading forms remain
a regular sequence over this polynomial ring. For the full scaling
grading, in which every $u_{j,n}$ with $n<m_j$ has degree $m_j-n$,
the resulting quotient thus has character
\[
  \prod_{\beta>0}(1-u^{\langle\beta,\lambda_{\rm op}+\rho_H^\vee\rangle})
  \prod_{a\ge1}(1-u^a)^{-\rk H}.
\]
The polynomials vanish on the $\lambda_{\rm op}$-regular locus,
which is reduced by \cite[Lemma~2]{FG}. This gives a graded
surjection to its coordinate ring. Formula~(5.3) of \cite{FG}
gives exactly the displayed character for that ring. Each graded
piece is finite dimensional, so the surjection is an isomorphism.
In particular the local equations can be pulled back with their
scheme structure even at a multiple solution.

Filter the Koszul complex by weight, shifting each generator by the
weight of its equation. The associated graded is exact in negative
degrees. Successive reduction of leading terms, which terminates
because the weights are positive, gives the same exactness and identifies
the associated graded quotient with the initial complete intersection.
Its length is
\[
 \frac{\displaystyle\prod_{\beta>0}
        \langle\beta,\lambda_{\rm op}+\rho_H^\vee\rangle}
      {\displaystyle\prod_j m_j!}
 =\prod_{\beta>0}
   \frac{\langle\beta,\lambda_{\rm op}+\rho_H^\vee\rangle}
        {\langle\beta,\rho_H^\vee\rangle}
 =\dim V_{\lambda_{\rm op}}=r .
\]
The first expression follows by evaluating the weighted Hilbert series
at $1$. The multiset of heights of the positive roots is the union of
$1,\ldots,m_j$ over $j$, by the principal $\mathfrak{sl}_2$
decomposition. The last equality is the Weyl dimension formula for
$G$. The eliminated linear coordinates can be restored at the beginning
of the regular sequence.
\end{proof}

\begin{lem}\label{op:irred}
Every point of $W_b$ gives an irreducible $H$-local system of class
$-[\lambda_{\rm op}]\in\pi_1(H)$ in the convention of torus degrees.
\end{lem}
\begin{proof}
The regular extension of the connection in \eqref{op:reg} comes with
an extended Borel reduction. Its simple second fundamental forms,
sections of $K\otimes\alpha_i(P_{T_H})^{-1}$, vanish to orders
$\langle\alpha_i,\lambda_{\rm op}\rangle$ at $x$ and nowhere else. The degree
of the torus bundle is consequently
\[
 h=(2g-2)\rho_H^\vee-\lambda_{\rm op} .
\]
The simple roots determine this degree since $H$ is semisimple.
The first summand belongs to $Q_H^\vee$, and $h$ is strictly
dominant even for $g=2$.

Suppose there is a horizontal reduction to a proper standard
parabolic $P$. On the dense open of constant relative position, work
locally in a frame making the two reductions $B_H$ and $wPw^{-1}$.
The connection matrix lies in $\operatorname{Ad}(w)\mathfrak p$.
Its components in all negative simple root spaces are nonzero by the
oper condition. Since this parabolic Lie algebra is torus-stable it
contains each such root space, hence the opposite Borel. Thus the
reductions are generically opposite.

Choose a nonzero dominant character $\chi$ of $T_H$ whose highest
weight line has stabiliser $P$, taking an integral multiple if needed.
In the associated representation bundle the horizontal reduction gives
a flat line of degree zero. Generic opposition gives a nonzero map
from this line to the lowest weight quotient line for $B_H$.
That quotient has degree $\langle w_0\chi,h\rangle<0$, an impossibility.
\end{proof}

\subsection{From local opers to a finite spectral class}

Let $\mathsf L_G$ denote the de Rham geometric Langlands equivalence,
and $\operatorname{Loc}$ critical localisation at $S$. We track the
endomorphisms in \eqref{op:koszul}, since knowing the image of $M$ as
an object alone would leave the specialisation undetermined.
When composing localisation with $\mathsf L_G$ we identify the
critical and half-canonical twists by \cite[(9.2), (14.3)]{GLC2}.

\begin{prop}\label{op:spectral}
Up to tensoring with a fixed shifted line, the class of
$\mathsf L_G(\operatorname{Loc} M_b)$ is
\begin{equation}\label{op:sum}
 \sum_{w\in |W_b(\lambda_{\rm op})|}
    \len(\cO_{W_b,w})\, [(\sigma_w)_*\CC],
 \qquad \sigma_w\colon\Spec\CC\longrightarrow\operatorname{LS}_H .
\end{equation}
Here the equality means a finite d\'evissage by the indicated objects
in the spectral category, with classes taken in the triangulated
subcategory they generate.
\end{prop}
\begin{proof}
For a fixed finite set, the diagram of
\cite[Theorem~18.5.2]{GLC2} is obtained by insertion at the point of
the Ran space as in \cite[\S\S11.1.5--11.1.7]{GLC2}. Its two routes
identify, up to the indicated shifted line, the desired image with
\[
 (r^{\rm glob})_*^{\rm IndCoh}\,
    \operatorname{ev}^{*,{\rm IndCoh}}\,
    \operatorname{FLE}(M_b).
\]
Here $\operatorname{ev}$ restricts a global monodromy-free oper to the
punctured formal discs with regular extensions of the local systems,
and $r^{\rm glob}$ forgets the oper structure.
These are the functors of \cite[\S17.4.2]{GLC2}.

First push the local image into meromorphic opers. The construction
of \cite[\S6.1.2--6.1.3, proof of Lemma~6.1.7]{GLC2} identifies this
composite with refined Drinfeld--Sokolov reduction. The chosen formal parameters
trivialise the torus twist of \cite[(6.7)]{GLC2}. At $x$ it gives
the structure sheaf of the $\lambda_{\rm op}$-regular oper locus by
\cite[proof of Lemma~7.3.10]{GLC2} and \cite[Theorems~1--2]{FG}.
At a vacuum point the identification with the structure sheaf of
regular opers comes from the map sending a central element $z$ to
$z$ applied to the unit of the reduction, by
\cite[(4.25), Theorem~4.8.3 and (6.8)]{GLC2}. Under this map the
endomorphism induced by $z$ is multiplication by its Feigin--Frenkel
function. Indeed on the image of any $z'$ it gives the image of
$zz'$. The local object is in the heart, so this determines the
degree-zero morphism. Use \cite[Theorem~5.1.2 and \S5.1.5]{GLC2}
for the normalisation throughout. Factorisation on the disjoint discs now gives
the external product of these structure sheaves with the Koszul
maps $q_j(y_{jk})-b_{jk}$.

We next justify the support calculation before applying $r^{\rm glob}$.
Let $A_b=\operatorname{ev}^{*,{\rm IndCoh}}\operatorname{FLE}(M_b)$.
The square \cite[(17.14)]{GLC2} computes its pushforward to
\emph{global meromorphic} opers by the corresponding pullback of the
local meromorphic object just described. Take the lattice allowing
poles of order $a_j$ at $x$ and no poles at the other points.
All local factors come by pushforward from that lattice.
By \cite[(17.4), Lemma~17.1.9 and (17.7)]{GLC2}, this pullback is
computed on the lattice by ordinary derived quasi-coherent pullback,
followed by pushforward from the corresponding global pole bound.
Here the bounded local space is pro-smooth and the global space
is smooth. The surjectivity of principal parts follows from
$H^1(C,K^{a_j})=0$. In particular imposing the pole bound introduces
no excess derived equations.

On this lattice the fixed residue and no-monodromy equations give a
Koszul resolution locally. Indeed they depend on finitely many jets,
and after fixing the residue the same initial-form argument as in
Lemma~\ref{op:finite}, treating the regular jets as parameters of
weight zero, proves regularity. Thus their derived pullback with the
auxiliary equations is precisely the global Koszul complex in that
lemma. The meromorphic pushforward of $A_b$ is therefore the ordinary
structure sheaf of $W_b$ extended by zero.

This pushforward is compact, since it comes from a coherent
sheaf with finite support on a bounded pole stage. By the
compactness criterion in the proof of \cite[Lemma~17.3.3]{GLC2},
$A_b$ is compact and has bounded coherent cohomology. The map to
meromorphic opers is an ind-closed immersion
\cite[\S3.2.6 and (17.9)]{GLC2}. Its pushforward on bounded
coherent objects commutes with cohomology. On the heart it is
exact and conservative, as one sees on classical closed stages by
restriction of scalars along a surjection. Since the pushforward
is concentrated in degree zero, so is $A_b$.

The extension of a local system over the disc is unique relative
to the punctured disc, since an isomorphism in horizontal frames
is constant. The simple sheaf at a closed point maps to the simple
sheaf at its image. Thus the lengths computed on meromorphic opers
give the same point multiplicities on global monodromy-free opers.
Pushing each point forward by
$r^{\rm glob}$ gives the claim. In particular these are pushforwards
from points, which retain the regular representation of any finite
automorphism group, as in \cite[proof of Theorem~6.1.3(4)]{GR1}.
Indeed Lemma~\ref{op:irred} places these points on the irreducible
locus. Since $H$ is semisimple, their stabilisers are finite. Hence
$H^0(C,\operatorname{ad}\sigma_w)$ vanishes, as does its Poincar\'e
dual $H^2(C,\operatorname{ad}\sigma_w)$. The spectral stack is
therefore smooth at these points.
\end{proof}

\subsection{What must be compared on the automorphic side}

Set $Y=\Bun_G$ and write $E_\lambda$ for the vector bundle on $Y$
associated with $V_\lambda$ by evaluation at $x$. In the left
$\mathcal D$-module convention, \cite[(10.15), (10.20)]{GLC2} give
\begin{equation}\label{op:ind}
 \operatorname{Loc}(M)=\operatorname{ind}^{\,l}_{\rm crit}(E_\lambda)
 =:\mathcal P_\lambda .
\end{equation}
Denote the resulting commuting endomorphisms by $T_{jk}$.
Let $p_j$ be the homogeneous primitive invariant coordinates on
$\mathfrak g^*$ corresponding to the chosen Kostant coordinates via
\cite[\S3.1.13]{BD}. Thus the Hitchin coordinates in the duality
normalisation of \cite[\S5.1.5]{GLC2} are
$h_{jk}(P,\phi)=p_j(\phi(y_{jk}))$.

\begin{hyp}[Filtered comparison]\label{op:hyp}
On the open of $Y$ with finite automorphism groups, in the order
filtration on $\mathcal P_\lambda$, the actual endomorphisms
$\operatorname{Loc}(z_{jk})$ of \eqref{op:ind} have order at most $a_j$
and degree-$a_j$ symbols
\begin{equation}\label{op:symbol}
 h_{jk}\,\operatorname{id}_{E_\lambda}.
\end{equation}
A fixed sign per coordinate, or any invertible homogeneous change
of invariant coordinates used consistently in \eqref{op:eval}, gives
the same conclusion.
\end{hyp}

Here is the calculation underlying the hypothesis. At $y=y_{jk}$ write
$\mathfrak l=\mathfrak g((t))$, $\mathfrak k=\mathfrak g[[t]]$.
The operator on the vacuum is specified by the image of its generating
vector. In the Poincar\'e--Birkhoff--Witt filtration this vector has
degree at most $a_j$. Its top part in $\Sym(\mathfrak l/\mathfrak k)$ is
the polynomial $\eta\mapsto p_j(\eta(0))$ on
$\mathfrak g^*[[t]]\,dt$, by \cite[\S5.1.5]{GLC2} and
\cite[\S\S2.5, 2.7, 3.1.13]{BD}. Subtracting the reference oper
contributes a scalar. Choose a lift by a finite sum of words in negative
loop modes.

On the space of bundles framed on the formal discs at $S$, the
infinitesimal change of clutching function by $u\in\mathfrak l$
acts on the base by the boundary homomorphism
\[
 \mathfrak l/\mathfrak k\longrightarrow H^1(C,\operatorname{ad}P).
\]
Its dual sends $\phi$ to the functional
$u\mapsto\operatorname{Res}_y\langle\phi,u\rangle$.
In particular $t^{-1}u_0$ pairs with $\phi(y)$.
The action on the framed space lifts this first-order operator.
Terms from a local trivialisation of the critical line act by
multiplication. A change of frame at $x$ acts on $V_\lambda$ by
a matrix of order zero, and the clutching at $y$ preserves the
trivialisation off $y$. A vertical derivative in a product acts on
an equivariance factor or differentiates a coefficient, reducing
the number of base derivatives. Therefore the ordinary
Harish-Chandra localisation of the finite lift has symbol
\eqref{op:symbol}, by multiplying these linear symbols.
The argument is independent of the lift by the arc relations.
It is the vector bundle version of \cite[\S1.2.3, (14)]{BD}.

For the comparison with \eqref{op:ind}, the relevant adjunction on
a quasi-compact open $U$ is
\[
 \operatorname{RHom}(\mathcal P_\lambda|_U,\mathcal B)
 \simeq
 \operatorname{RHom}_{\rm KL}
       (M,\Gamma_{G,{\rm crit},S,U}\mathcal B).
\]
The identity corresponds, after forgetting to arc representations,
to the inclusion of the degree-zero generators by
\cite[(10.9), (10.14)]{GLC2}. Precomposing this map of Kac--Moody
modules by $z_{jk}$ applies the finite lift to the generator at $y$.
Consequently it suffices to identify the infinitesimal loop action
on these sections in the enhanced global sections functor of
\cite[\S\S10.2.1--10.2.4]{GLC2}, through its highest differential
order, with the framed action just computed. The unfiltered
isomorphism \eqref{op:ind} by itself does not establish this identification.
We leave this last comparison as the explicit hypothesis above.

\begin{prop}\label{op:auto}
Assuming Hypothesis~\ref{op:hyp}, critical localisation of $M_b$
has a single nonzero cohomology module $\mathcal H_b$ in the left
convention, and
\[
 \CCyc(\mathcal H_b)=r[\Nilp_G].
\]
\end{prop}
\begin{proof}
On a smooth chart $U\to Y$ of relative dimension $s$, put
$Z=U\times_Y T^*Y\subset T^*U$. Locally the relative tangent
generators give $s$ linear moment equations cutting out $Z$.
By very goodness \cite[Proposition~2.1.2 and \S1.1.1]{BD},
$Z$ has the expected codimension $s$, and its restriction over
the finite-stabiliser locus is dense. The equations form a regular
sequence in the smooth ambient space. In particular $Z$ is
Cohen--Macaulay and has no embedded components.
In a local trivialisation of $E_\lambda$ the smooth pullback of
$\mathcal P_\lambda$ has associated graded $\cO_Z^{\oplus r}$,
by \cite[\S\S1.1.3--1.1.6]{BD}. Equivalently, filter the relative
Spencer resolution by order shifted by exterior degree. Its graded
complex resolves the moment equations by the regular sequence just
described.

The comparison over the finite-stabiliser locus now extends to $U$.
On a sufficiently small chart the images of a finite set of generators
have bounded order. Any symbol in order above $a_j$ vanishes on the
dense open, hence vanishes everywhere because the target graded
module is locally free over $\cO_Z$ with no associated components in
the complement. Descend on order and apply the same argument to the
difference in degree $a_j$. This proves \eqref{op:symbol} on $Z$.

The functions $h_{jk}$ are pullbacks of a linear coordinate system
on the Hitchin base by \eqref{op:eval}. The Hitchin map is flat by
\cite[Theorem~2.2.4(iii)]{BD}, and $Z\to T^*Y$ is smooth. Thus these
functions form a regular sequence along their common zero locus.
One can also see this from Cohen--Macaulayness of $Z$ and the pure
codimension $\sum_j N_j=\dim Y$ of the zero fibre.
An invertible homogeneous change of generators is triangular by
degree, with invertible diagonal blocks and polynomial corrections
in lower degrees. It fixes the origin, so the ideal of the zero
fibre and regularity are preserved.
On this chart, with the smooth normalisation, the vertices of
the localised cube are in the heart by the Spencer resolution
above. Mapping spaces between objects of the heart are discrete.
Hence the total cofiber is represented by the ordinary Koszul
complex of the commuting operators $T_{jk}-b_{jk}$. This identifies
the differentials before taking their symbols.
Filter the localised Koszul complex \eqref{op:koszul}, shifting the
order on each summand by the sum of the corresponding $a_j$.
Its associated graded is the Koszul complex of $(h_{jk})$ with
coefficients in the pullback of $E_\lambda$. It resolves that
bundle on $U\times_Y\Nilp_G$. The filtration is exhaustive and
bounded below, so the same leading-term argument as before yields
exactness in negative degrees and this associated graded in degree
zero. Taking generic lengths gives the asserted cycle.
\end{proof}

\subsection{The conditional conclusion}

\begin{cor}\label{op:conditional}
If Hypothesis~\ref{op:hyp} holds for the insertions above, then
\eqref{op:goal} holds for connected semisimple $G$.
\end{cor}
\begin{proof}
All $\sigma_w$ are irreducible by Lemma~\ref{op:irred} and lie in
one irreducible component by \cite[Proposition~2.11.4]{BD}.
Their eigensheaves have a common cycle $A_\lambda$ by
\cite[Theorem~6.2.2]{GR1}. Inverting the equivalence on the finite
d\'evissage of Proposition~\ref{op:spectral}, the inverse images of
the point pushforwards are the canonical eigensheaves up to one
common shift by \cite[\S6.1.1]{GR1}. Passing to the left convention
also contributes a common shift. On a smooth chart this is the
dimension shift of \cite[Proposition~4.4.2]{GRo}, corrected by
the relative dimension in smooth descent. The stack $\Bun_G$ is
equidimensional. Additivity of characteristic cycles,
Proposition~\ref{op:auto} and Lemma~\ref{op:finite} therefore give
\[
 r[\Nilp_G]=\CCyc(\mathcal H_b)=\pm r A_\lambda .
\]
Both cycles are effective and the left side is nonzero, which fixes
the sign. The classes $-[\lambda_{\rm op}]$ exhaust $\pi_1(H)$.
Each class therefore has a representative $\sigma_w$, since
Lemma~\ref{op:finite} gives positive length. The same component
and constancy results now give the equality for every irreducible
parameter in that class.
\end{proof}

For example, for $G=\SL_2$ and $H=\PGL_2$ the nontrivial class uses
the two-dimensional representation. In scalar oper coordinates
$u''=q(t)u$, the local coefficient has the expansion
$q(t)=3/(4t^2)+c/t+d+\cdots$. The Frobenius solution of exponent
$-1/2$ has first correction $-ct$, and the resonance equation at
the next step is $d-c^2=0$. After fixing the auxiliary values, $d$
is affine in $c$. Thus one gets length two, including when the two
roots coincide. The calculation illustrates why the proposed
comparison uses lengths and requires no generic splitting of the
specialised module.

\section{Vector coordinates for opers with several defects}\label{sec:vec}

We return to the full flags of Sections~\ref{sec:regular}
and~\ref{sec:counting}. The question is whether the factors
$\binom ni$ in \eqref{eq:regprod} can be seen before taking a
length. We give a construction with two vectors of derivatives.
It applies to every minuscule index in type A and keeps the
nilpotent structure of the finite schemes. The last subsection
treats operators acting on vector-valued functions, where a
different phenomenon occurs.

\subsection{The evaluation family}
Use $H=\PGL_n$ and the auxiliary evaluations \eqref{op:eval} for
degrees $j=2,\ldots,n$. Let $X$ be a nonempty finite set of distinct
points disjoint from the auxiliary points. At $x\in X$ choose
$1\le k_x<n$ and impose \eqref{op:reg} with
$\lambda_x=\omega_{k_x}^\vee$, the fundamental coweight with
simple-root pairing one at $k_x$. Let $\mathcal W\to\mathcal B$
denote the family of these opers regular elsewhere, with auxiliary
values $\vct{\xi}\in\mathcal B=\bigoplus_{j=2}^n H^0(C,K^j)$,
identified by \eqref{op:eval} with their evaluation vectors.
The integers $b_i=\#\{x:k_x=i\}$ will always denote defects,
separately from the auxiliary values. Put
\[
  d_x=n-k_x,\qquad
  D_X=\prod_{x\in X}\binom n{k_x},\qquad
  P_X(u)=\prod_{x\in X}\gauss{n}{k_x}.
\]
Take Drinfeld--Sokolov coordinates for the principal triple,
as described below. The filtration at fixed $\vct{\xi}$ gives
weight $j-v$ to the coefficient of $t^{-v}$ in the $j$th
coordinate, $1\le v\le j$, where $t$ is a parameter at the
relevant point. The leading poles are fixed constants.

\begin{thm}[Minuscule oper fibres]\label{thm:blocks}
The evaluation family is finite free of rank $D_X$ and generically
\'etale. At every $\vct{\xi}$ the associated graded coordinate ring
of the fibre is
\begin{equation}\label{vec:gr}
 \gr\,\cO(\mathcal W_{\vct{\xi}})
 \simeq \bigotimes_{x\in X}
   \frac{\CC[a_{x,1},\ldots,a_{x,d_x}]}
        {(H_{x,k_x+1},\ldots,H_{x,n})},
 \qquad
 \sum_{\nu\ge0}H_{x,\nu}z^\nu
     =\left(1-\sum_{i=1}^{d_x}a_{x,i}z^i\right)^{-1},
\end{equation}
where $\deg a_{x,i}=i$. In particular the series is $P_X(u)$.
This associated graded algebra is the tensor product of the cohomology rings of
$\operatorname{Gr}(k_x,n)$ with degrees halved. If the $b_i$
satisfy \eqref{eq:strictflag}, every geometric point gives an
irreducible projective local system.
\end{thm}

The one-point length agrees with Lemma~\ref{op:finite}.
For stable flags with reduced total defect divisor the graded
presentation agrees with that of the upward-flow multiplicity
algebra in \cite[Theorem~3.10 and (3.2)]{Hau}. When the auxiliary
values also scale, the limiting family parametrises invariant planes
for the cyclic operators of \eqref{vec:hitch}. This comparison of
graded algebras and scaled limits uses no filtered localisation
hypothesis.

\subsection{Two blocks of derivatives}\label{sec:twoblocks}
Work at one point, suppress $x$ and put $k=k_x$, $d'=n-k$,
$D=\partial_t$. Choose a local projective parameter and a scalar
density frame. In the horizontal equation $Y'=A Y$ take the
subdiagonal entries of the regular oper form to be one, except
for $A_{k+1,k}=t$, and allow a traceless upper triangular part.
This amounts to choosing signs of the simple root vectors in
\eqref{op:reg}. We use the last horizontal component and the
upper unipotent gauge convention of \cite[\S2]{FG}.

On the punctured disc write the normalised scalar oper as
\[
  L=D^n+\sum_{j=2}^n v_j(t)D^{n-j}.
\]
For example, in a principal frame one may use
$Y'=(J-\sum_{j=2}^n q_j E^{j-1})Y$, where $J$ has unit
subdiagonal and $E_{i,i+1}=i(n-i)$, all other entries zero.
Here $q_j$ are total local coordinates, including any reference
term. Solving upwards from the last row gives
\begin{equation}\label{vec:tri}
 v_j=c_jq_j+\text{a differential polynomial in }q_2,\ldots,q_{j-1},
 \qquad c_j\ne0 .
\end{equation}
In fact the recursion is homogeneous with $D$ of weight one and
$q_j$ of weight $j$. A term containing $q_j$ in degree $j$ is
therefore linear without derivatives. For constant coefficients
the scalar polynomial is the characteristic polynomial, by the
cyclic last row. Its linear coefficient in $q_j$ is
$c_j=\tr(J^{j-1}E^{j-1})\ne0$. Independent rescalings of the
$q_j$ are harmless.

Conjugate on the punctured disc by a scalar,
\[
 \widetilde L=t^{k/n}Lt^{-k/n}
   =D^n-\frac{k}{t}D^{n-1}+\sum_{j=2}^n R_j(t)D^{n-j}.
\]
This just replaces $D$ by $D-k/(nt)$, preserving
\eqref{vec:tri} with $t^{-1}$ of weight one. The fractional
power is a device for the scalar equation. The corresponding
projective gauge uses only integral powers.

\begin{lem}\label{lem:block}
The regularity condition at $x$ is equivalent, over complex
coefficient algebras, to the factorisation with remainder
\begin{equation}\label{vec:fact}
 \begin{split}
 \widetilde L&=t B t^{-1}M+t\sum_{i=1}^{d'} C_i(t)D^{d'-i},\\
 M&=D^{d'}-\sum_{i=1}^{d'}a_iD^{d'-i},\qquad
 B=D^k+\sum_{v=1}^k \beta_v(t)D^{k-v}.
 \end{split}
\end{equation}
Here $a_i$ are constant in $t$, $\beta_v,C_i$ are regular, and
$\beta_1=a_1$. The data are unique.
\end{lem}
\begin{proof}
In the regular frame put $f=Y_n$. The rows $D^i f$ for
$0\le i<d'$ have successive pivots $Y_{n-i}$ with coefficient one.
Hence
\[
 D^{d'}f=tY_k+\sum_{i=1}^{d'}\alpha_i(t)D^{d'-i}f .
\]
Take $a_i=\alpha_i(0)$ and $w=t^{-1}Mf$. The row $w$ is
$Y_k$ plus a regular combination of the last $d'$ rows. Its
first $k-1$ derivatives complete the frame to
\begin{equation}\label{vec:frame}
  (D^{k-1}w,\ldots,w,\ D^{d'-1}f,\ldots,f)^{\mathsf t}.
\end{equation}
The change is upper unipotent. The top equation reads
$Bw+\sum C_iD^{d'-i}f=0$, and trace zero gives $\beta_1=a_1$.
The derivative frame of $f$ alone has determinant $t^k$ relative
to \eqref{vec:frame}, since each of its first $k$ pivots is $t$.
Thus the trace-free cyclic component is $t^{-k/n}f$. Substitution
gives \eqref{vec:fact}.

Conversely \eqref{vec:frame}, with $Mf=tw$ and the displayed
top equation, gives a regular trace-free system with the required
subdiagonal. Its cyclic scalar operator on the punctured disc is
$L$ after normalisation. Indeed the reversed derivative frame
uses the indicated diagonal powers of $t$ and upper triangular
row operations. After normalising the simple root entries the
remaining change is upper unipotent projectively. These
calculations are operations on rows of a connection and require
no choice of solutions over a reduced base. Finally,
\begin{equation}\label{vec:recover}
  [t^{-k}]R_{k+i}=(-1)^{k+1}k!\,a_i\qquad(1\le i\le d'),
\end{equation}
since only $tD^kt^{-1}$ can contribute a pole of order $k$.
Comparison of successive coefficients now determines the
$\beta_v$ and then the $C_i$. This also gives descent of the
data from any local choice of frame.
\end{proof}

\subsection{Elimination and the two filtrations}
\begin{proof}[Proof of Theorem~\ref{thm:blocks}]
By $H^1(K^j)=0$ for $j\ge2$, principal parts at the points of $X$
together with \eqref{op:eval} are affine coordinates
for each $q_j$ with poles bounded by $j$ at the points of $X$.
Every regular Taylor coefficient is affine in those coordinates.
The pole bounds also follow from \eqref{vec:fact} and
\eqref{vec:tri} inductively. At first give the auxiliary data
weight zero. Give $a_{x,i}$ weight $i$.

Set $A_0=\beta_0=1$, $A_i=-a_i$ for $1\le i\le d'$, taking
coefficients outside the indicated ranges to be zero. The
coefficient of $D^{n-j}$ in $tBt^{-1}M$ is
\begin{equation}\label{vec:triang}
 \sum_{\substack{i+v+e=j\\0\le e\le k-v}}
   A_i\beta_v(t)(-1)^e\frac{(k-v)!}{(k-v-e)!}\,t^{-e}.
\end{equation}
At $j=1$ we obtain $\beta_1=a_1$. At each subsequent $j$ match
the negative powers first at every point. By \eqref{vec:tri}
this solves uniquely for all principal parts of $q_j$ since the
term $\beta_j$, when present, is regular. Interpolate $q_j$
globally. For $j\le k$ take $\beta_j$ equal to the remaining
regular difference. For $j>k$ require the constant term of the
difference to vanish, giving one equation $F_{x,j}=0$.
The remaining multiple of $t$ gives $C_{j-k}$. This is polynomial
elimination, involving only finitely many Taylor coefficients
for any of the final equations. In particular no radical is taken.

We give the weight check in detail because interpolation couples
different points. By induction $[t^{-e}]q_j$ has weight at most
$j-e$ for $e>0$, and the Taylor coefficients of $\beta_v$ have
weight at most $v$. A term involving $[t^u]\beta_v$ in the coefficient
of $t^{-e}$ in \eqref{vec:triang} comes from the summand with pole
exponent $e+u$. Thus $i+v=j-e-u\le j-e$, since $u\ge0$. On the scalar side a derivative increases the
local degree and the pole bound by one, and a Taylor coefficient
$[t^a]q_i$ of nonnegative order has weight at most $i-1$
after interpolation. This proves the negative-power bound by
products and differentiation. More explicitly, a coefficient
of $q_i$ of exponent $a$ has weight at most $i+a$, with strict
inequality for $a\ge0$. The same estimate adds under products
and is preserved by differentiation with the local degree raised
by one. A constant term needs a regular coefficient, so
$[t^0]R_j$ has weight at most $j-1$. There is also a uniform
bound in either filtration. Every coefficient of $q_i$ has weight
at most $i$, and differentiation does not increase coefficient
weight. Thus each coefficient of $R_j$ has weight at most $j$,
and induction in \eqref{vec:triang} gives the same bound for
$\beta_j$. Applying the negative-power bound at exponent $-k$
in the original principal-part coordinates, before elimination,
gives the reverse bound on the $a_i$ by \eqref{vec:recover}.

Let $A(z)=1-\sum a_i z^i$. Only $e=0$ in
\eqref{vec:triang} can contribute weight $j$ to the constant term.
Consequently the highest parts of $\beta_j(0)$ for $j\le k$
are the coefficients $H_j$ of $1/A(z)$. Up to sign the leading
equations for $k<j\le n$ are
\[
 [z^j]\,A(z)\sum_{v=0}^k H_v z^v=0.
\]
Multiplication by $1/A(z)$ modulo $z^{n+1}$ identifies their
ideal with $(H_{k+1},\ldots,H_n)$. The common zero is the origin,
since two polynomials of degrees at most $d'$ and $k$ with
constant term one and product one must be constant. These $d'$
forms in $d'$ variables are a regular sequence. The leading
systems at distinct points are independent.

The filtered Koszul argument of Lemma~\ref{op:finite}, or
successive division by equations with non-zero-divisor leading
forms, gives \eqref{vec:gr}, also over the polynomial ring of
auxiliary values placed in degree zero. Lifting a homogeneous
basis gives a free module over that ring, by induction on weight
for spanning and comparison of highest terms for independence.
The local Hilbert series is
$\prod_{j=k+1}^{n}(1-u^j)/\prod_{i=1}^{d'}(1-u^i)
=\gauss{n}{k}$. The relation of inverse total Chern classes is
the Grassmannian presentation, with the signs absorbed in the
$a_i$. Equivalently, the tautological Chern classes generate
by Giambelli, and the dimension equals the number of Schubert
cells. This proves the ring and rank assertions.

For irreducibility let $h=2p\rho_H^\vee-\sum_x\omega_{k_x}^\vee$
be the torus degree of the extended oper flag. For the fundamental
weights of type A,
\[
 \langle\omega_a,h\rangle=p\,a(n-a)-
   \sum_i\frac{\min(a,i)(n-\max(a,i))}{n} b_i>0
\]
by \eqref{eq:strictflag}. It suffices to use positive integral
multiples descending to $\PGL_n$. A horizontal parabolic would be
generically opposite to the oper flag by the negative simple
root argument of Lemma~\ref{op:irred}. Its highest weight line
would then map nontrivially from degree zero to a lowest weight
quotient of negative degree, since $w_0\omega_a=-\omega_{n-a}$.
This proves irreducibility. In particular strict dominance of
$h$ itself is unnecessary. In the convention
$[\omega_i^\vee]=i$ in $\pi_1(\PGL_n)=\ZZ/n\ZZ$, the class of
the local system is $-\sum_x k_x$. For a flag of degree $d$
satisfying \eqref{eq:reslabel} this is $-d\bmod n$. The multiplicity comparison uses the same
indices on the two sides with this sign understood.

To see generic reducedness, scale the auxiliary values in degree
$j$ by $s^{-j}$ and the variables $a_{x,i}$ by $s^{-i}$.
Multiply each residual equation of index $j$ by $s^j$. The
result extends polynomially to $s=0$. Indeed if auxiliary values
now have weight $j$, regular coefficients of $q_j$ have weight
at most $j$, and equality in the bound $j+a$ for $a\ge0$ is
possible only at $a=0$. The weight-$j$ part at $a=0$ is the
value $\eta_j(x)$ of the holomorphic differential interpolating
the unscaled degree-$j$ data. In the constant term of a product
equality therefore requires only constant coefficients, no
derivatives and no negative powers. On the right of
\eqref{vec:triang} the terms with $e>0$ still have weight $<j$.
After reversing the coefficient polynomials the limiting equations
are precisely
\begin{equation}\label{vec:hitch}
 P_x(z) Q_x(z)=\chi_x(z),\qquad
 \chi_x(z)=\det\left(zI-J+\sum_{j=2}^n\eta_j(x) E^{j-1}\right),
\end{equation}
where $P_x=z^{d'}-\sum a_i z^{d'-i}$ and $Q_x$ is monic of
degree $k$. The first $k$ coefficients determine $Q_x$ uniquely.
This description uses the principal-frame normalisation above.

Taking only $\eta_n$ nonzero, with no zero at any $x$, gives
$\chi_x=z^n+c_n\eta_n(x)$, with distinct roots. Such sections
exist by base-point freeness. Every monic factorisation is simple,
since $\dot P Q+P\dot Q=0$ and coprimality force both variations
to vanish. The $D_X$ choices therefore lift to distinct solutions
for sufficiently small nonzero $s$ by the implicit function
theorem. Freeness leaves no other length. This proves generic
\'etaleness.
\end{proof}

The two uses of weights have different fibres. For fixed auxiliary
values the initial equation is $P_xQ_x=z^n$. Allowing the values
to scale gives the varying characteristic polynomial in
\eqref{vec:hitch}. Both equations describe invariant $k_x$-planes
for a cyclic operator. Over any base ring $A$ the cyclic module is
$A[z]/(\chi_x)$. The quotient by an invariant plane is locally free
of rank $d_x$. The images of $1,\ldots,z^{d_x-1}$ form a basis
on each residue field by cyclicity and hence a basis over $A$.
The monic relation is $P_x$ and division gives $\chi_x=P_xQ_x$.
Conversely the ideal of $P_x$ modulo $\chi_x$ is the required
direct summand. Both constructions commute with base change.
This identifies the entire invariant-plane scheme, including its
nonreduced fibre. The reduced-input transverse intersection in
Lemma~\ref{lem:transHecke} is a different local calculation.

\subsection{Monodromy and the regular coefficients}

\begin{cor}\label{cor:orbit}
For a stable label $\vct b$ with positive total defect, choose distinct points for its
defects. The length of the evaluation fibre is the multiplicity
\eqref{eq:regprod}. On a suitable line of auxiliary values, the
monodromy around infinity rotates simultaneously the root sets
of the factors in \eqref{vec:hitch}. Its power of order $h$ on
the underlying $n$ roots fixes
\begin{equation}\label{eq:fixrot}
 \prod_{x\in X}\binom{n/h}{k_x/h}
\end{equation}
sheets if $h\mid k_x$ for every $x$, and none otherwise.
Every orbit has size divisible by $n/\gcd(n,d)$.
\end{cor}
\begin{proof}
Take the line with degree-$n$ data $v\eta_n$ as in the proof
and all lower data zero. Put $v=s^{-n}$. At $s=0$ the scaled
sheets are indexed by subsets of sizes $k_x$ of the roots of
$z^n+c_n\eta_n(x)$. The solutions extend separately across zero.
Under $s\mapsto\zeta s$ for $\zeta^n=1$, the rescaled coefficients
of index $i$ for the same unscaled solution change by $\zeta^i$.
Thus the permutation of the limiting labels is simultaneous
rotation, up to inversion. A fixed subset must be a union of
$h$-cycles. This proves \eqref{eq:fixrot}. A stabiliser of order
$h$ consequently divides $n$ and every $k_x$, hence also
$d\equiv\sum k_x\bmod n$. The length assertion follows from
Theorem~\ref{thm:blocks} and \eqref{eq:regprod}.
\end{proof}

For $n=6,d=2$, a single defect of index two gives three fixed
sheets under the half-turn, forming a single orbit of length
three. The other twelve sheets form two orbits of six. Two
defects of index one give six orbits of six. Thus the degrees
$15$ and $36$ in the rank-six example of Section~\ref{sec:integral} have a
common divisor visible one orbit at a time.

\begin{prop}\label{prop:monodromy}
Suppose that $K^n$ separates the
points of $X$ pairwise. The monodromy on a general fibre contains,
up to labelling, the product of the groups $S_n$ acting on the
chosen subsets independently at each point. In particular the
cover over the \'etale locus is connected.
\end{prop}
\begin{proof}
First work in the limiting family \eqref{vec:hitch}. At each $x$ the
coefficient map is evaluation onto $\CC^{n-1}$ followed by a
triangular polynomial automorphism with nonzero diagonal by
\eqref{vec:tri}. The discriminant divisor at $x$ is irreducible,
with a general point giving one double root. Indeed the locus of
ordered roots of sum zero with the first two equal is irreducible
and maps onto this divisor. The different divisors are distinct
by taking only $\eta_n$ nonzero, vanishing at one point but not
the other. Over the complement of one discriminant the monodromy
of the ordered roots is $S_n$, by connectedness of the ordered
configuration space with sum zero and the affine factors in
the evaluation map. Removing the other divisors preserves this
surjectivity since loops can be moved off complex hypersurfaces.
A small meridian at a general point of one divisor interchanges
two roots there and fixes all the other root sets. Conjugation
gives all transpositions in each factor separately. Finally take
finitely many based loops realising generators. On their compact
union the distinct factorisations continue for all sufficiently
small $s$ by the same simple-root argument as above. Rescaling
back gives the claimed permutations for the oper family. Pairwise
separation holds, for example, if $n\ge3$, since then
$\deg K^n\ge2g+1$.
\end{proof}

\paragraph{Local degrees and splitting near infinity.}
The rotation in Corollary~\ref{cor:orbit} also controls individual
arithmetic fibres. Work with an $\ell$-adic realisation of the
finite polynomial equations on its line. Thus take the coefficients
of the scaled equations over a finite extension $F/\mathbb Q_\ell$,
enlarged so that $\mu_n\subset F$ and all the limiting polynomials
$z^n+c_n\eta_n(x)$ split there. This concerns the polynomial family
in characteristic zero. No integral model of the oper stack is needed.
Write $\pi$ for a uniformiser, $v_F(\pi)=1$, and $q$ for the
residue cardinality. Set
\[
 c=\gcd(n,(k_x)_{x\in X}),\qquad D=n/c .
\]

\begin{prop}\label{prop:operlocal}
On the line of Corollary~\ref{cor:orbit} write $v^{-1}=t=\pi^B u$
with $u\in\cO_F^\times$. For all sufficiently large integers $B$,
uniformly in $u$, the fibre is \'etale and the least degree
$\delta$ of a closed point equals its index. More precisely,
\[
 \delta=[F(t^{1/D}):F].
\]
Every residue field contains $F(t^{1/D})$ inside an algebraic
closure, and one equals it. For normalised Haar measure on the
units and any $r\ge1$, put $N=D/\gcd(D,r)$. Then
\begin{equation}\label{eq:operlocal}
 \Pr\{\delta\text{ divides }r\}=\frac{\mathbf 1_{N\mid B}}{N q^{v_F(N)}} .
\end{equation}
\end{prop}
\begin{proof}
Put $s^n=t$. The scaled equations at $s=0$ have $D_X$ simple
solutions over $F$ by \eqref{vec:hitch}. The nonarchimedean
implicit function theorem continues each as a convergent series
over $F$ on a common disc. Indeed, after translating a solution
to zero and multiplying by the inverse Jacobian, the equations
are $Y=R(s,Y)$ with $R(0,0)=0$ and $\partial_Y R(0,0)=0$.
On a sufficiently small closed ball in $Y$, then a sufficiently
small disc in $s$, iteration is a strict contraction into that
ball, also over finite extensions of $F$. Disjoint balls and
freeness account for every solution. This proves uniformity even
when $\ell\mid n$.

Since $\mu_n\subset F$, the extension $F(s)/F$ is Galois. Its
group embeds in $\mu_n$ by
$\sigma\mapsto\sigma(s)/s$. Uniqueness of the lifts and rescaling
as in Corollary~\ref{cor:orbit} identify its action with simultaneous
rotation, up to inversion. A stabiliser in $\mu_n$ has order
dividing $c$ since its orbits in each chosen subset have that
order. Conversely, choose each subset to be a union of
$\mu_c$-orbits. The stabiliser in $\mu_n$ is then exactly $\mu_c$.
Intersecting with the Galois group gives the stabiliser of
$s^c=t^{1/D}$, proving the field and index assertions.

The image of $\sigma\mapsto\sigma(s^c)/s^c$ has order dividing
$r$ precisely when $(s^c)^{\gcd(D,r)}=t^{1/N}$ belongs to $F$.
Equivalently $N\mid B$ and $u\in(\cO_F^\times)^N$.
For $a>v_F(N)$ sufficiently large the $N$th power maps
$U_a=1+\pi^a\cO_F$ bijectively onto $U_{a+v_F(N)}$.
Indeed $((1+\pi^a z)^N-1)/(N\pi^a)$ is $z$ plus a polynomial
with coefficients in $\pi\cO_F$, so inversion is a contraction.
The preimage of $U_{a+v_F(N)}$ among units is $\mu_N U_a$.
Its $N$ cosets of $U_a$ are distinct, giving index $Nq^{v_F(N)}$
for the power subgroup and proving \eqref{eq:operlocal}.
\end{proof}

If $\gcd(B,n)=1$ the valuation alone forces $\delta=D$.
Thus for $n=6$ the two labels above have least degrees three and
six respectively, although their degree classes agree.
For one end index in rank three and $3\mid B$, existence of an
$F$-point is equivalent to complete splitting. Its probability
is $1/3$ if $\ell\ne3$ and $1/(3q^{v_F(3)})$ if $\ell=3$.
For a concrete instance take the subfamily $y^3-v$ of
\eqref{eq:depressed} below. Here the power test is exact for
every $B$. Over $\mathbb Q_3(\mu_3)$, the element $1-\zeta_3$
for a primitive cube root satisfies the Eisenstein equation
$z^2-3z+3=0$, so $q=3$, $v_F(3)=2$ and the probability is $1/27$
for $3\mid B$ and zero otherwise.

One can detect wild ramification in the same calculation. If
$\gcd(B,n)=1$, the extension $F(s)/F$ has degree $n$ and every
rotation orbit of size $e$ gives the field $F(t^{1/e})$.
Choose $a,b$ with $aB+be=1$. The element
$(t^{1/e})^a\pi^b$ is a root of $z^e-\pi u^a$ and generates
the field. The displayed polynomial is Eisenstein. The first $e$
powers, starting with one, have valuations in $[0,1)$ distinct
modulo $\ZZ$. A linear combination over $F$ is therefore integral
precisely when all coefficients are integral. Taking
the norm of the derivative gives the discriminant exponent of
the maximal order of the fibre algebra as
\[
       \sum_{\text{orbits}}(e-1+e\,v_F(e)).
\]
For the two rank-six labels above at residue characteristic three
with $v_F(3)=2$ the exponents are $42$ and $102$, respectively.
This concerns the maximal order. The equations of a chosen
integral model may give a smaller order.

\subsection{The two end indices and the cubic}

For one point of index $1$ or $n-1$ we can describe the family
even along its ramification locus.
\begin{prop}\label{prop:depressed}
Up to polynomial coordinates on the auxiliary space and a
translation of a weight-one generator, the family at an end
index is the universal trace-free polynomial
\begin{equation}\label{eq:depressed}
 y^n+u_2 y^{n-2}+\cdots+u_n=0
\end{equation}
times an affine space. A root of multiplicity $r$ contributes
the local ring $\CC[\epsilon]/(\epsilon^r)$.
\end{prop}
\begin{proof}
Take $k=1$. In \eqref{vec:triang} we have $\beta_1=a_1$.
For $2\le j\le n-1$ the constant coefficient comparison is
linear in $a_j$ with unit coefficient, as the left side uses
only $a_1,\ldots,a_{j-1}$. Indeed the principal parts solved
through index $j$ involve no $a_i$ with $i\ge j$ by the
negative-power bound. This eliminates $a_2,\ldots,a_{n-1}$
polynomially. The same calculation with the combined weights
of the last part of the proof of Theorem~\ref{thm:blocks} shows
that the remaining equation has weight at most $n$. In top weight
$Q_x=z+a_1$ in \eqref{vec:hitch}, so monic division leaves the
remainder $\chi_x(-a_1)$ up to sign. Thus the equation is monic
after a constant normalisation in $y=-a_1$, and its $y^{n-1}$
coefficient is constant. A fixed translation removes it.

For $j\ge2$ the coefficient of $y^{n-j}$ now has the form
$c_j\eta_j(x)$ plus a polynomial in lower-degree data.
Indeed the part of weight $j$ is the corresponding characteristic
coefficient by \eqref{vec:hitch}, and lower-weight terms cannot
involve degree-$j$ data. Complete each nonzero functional
$\eta_j\mapsto\eta_j(x)$ to linear coordinates. Keep the complementary
coordinates unchanged and replace each evaluation coordinate by
the corresponding coefficient. The change is triangular by degree
with diagonal entries $c_j\ne0$ on the replaced coordinates, hence
invertible. This proves \eqref{eq:depressed}.
For $k=n-1$ one has $d'=1$ and a single variable $a_1$. The
top remainder is directly $\chi_x(a_1)$, since $P_x=z-a_1$.
The same argument applies. The last assertion follows by local
factorisation.
\end{proof}

For $n=2$ this is the quadratic at the end of
Appendix~\ref{sec:opers}. For $n=3$, $k=1$, write
\[
 L=D^3+v_2D+v_3,\qquad
 \begin{aligned}
 v_2&=-4/(3t^2)+c/t+d_0+e_0t+\cdots,\\
 v_3&=16/(27t^3)+a/t^2+b/t+z_0+\cdots .
 \end{aligned}
\]
These leading coefficients cancel the unwanted highest poles
after $D\mapsto D-1/(3t)$. The resulting $R_2,R_3$ start with
\[
 c/t+d_0+\cdots,\qquad
 (a-c/3)t^{-2}+(b-d_0/3)t^{-1}+z_0-e_0/3+\cdots .
\]
Comparing with $(D-1/t+a_1)(D^2-a_1D-a_2)$ modulo regular
terms divisible by $t$ gives
\[
 a_1=c,\quad a=c/3,\quad a_2=-d_0-c^2=b-d_0/3,\qquad
 c^3+cd_0+e_0/3-z_0=0 .
\]
Here the regular jets vary with the principal parts by global
interpolation. In coordinates \eqref{eq:depressed}, multiplication
by $y$ in the basis $1,y,y^2$ has matrix
\[
 \begin{pmatrix}0&0&-u_3\\1&0&-u_2\\0&1&0\end{pmatrix}.
\]
Off $4u_2^3+27u_3^2=0$ the fibre has three distinct points.
On the smooth part of this cusp the local lengths are $2,1$,
and at its tip there is one length-three point. Thus both
nonzero obstruction classes in Example~\ref{projectiveexample}
admit a one-point construction with these collisions. The length
three counts the spectral scheme. The number $29\,538$ there is
a subregular microstalk dimension for an individual parameter.
It does not follow by counting roots of the cubic.

For the three flags of Table~\ref{table}, the respective graded
rings in \eqref{vec:gr} are tensor powers of
$\CC[y]/(y^3)$ of orders one, two and three. Their lengths are
$3,9,27$. This calculation uses distinct marked points, even
when solutions of the evaluation equations coalesce. It gives
no assertion about fusion of the marked points or a filtration
on the eigensheaf.

\subsection{A numerical test at the first wobbly value}

Assume $n\ge3$. There is a further comparison for $k=1$ in the notation of
Theorem~\ref{localmain}, now meaning $\nu=p+1$. Recall that
$m=n-1$, $T=2mp-1$ and $N=T+g=(2n-1)p$. Use $N$
distinct end-index defects to obtain the graded ring
$\CC[y_1,\ldots,y_N]/(y_1^n,\ldots,y_N^n)$ of \eqref{vec:gr}.
These auxiliary defects always lie outside the strict stability
range. Adding \eqref{eq:strictflag} for $a=1$ and $a=n-1$ would
give $\sum_i b_i<2p(n-1)$, whereas $\sum_i b_i=N=(2n-1)p$.
We use the graded ring in Theorem~\ref{thm:blocks} here. Its
irreducibility criterion gives no conclusion for this label.

Scale the first $T$ variables simultaneously by $\mu_m$.
A nonidentity element has trace $1$ on each active factor, since
$1+\zeta+\cdots+\zeta^{m}=1$. Averaging traces therefore gives
\[
 \dim\big(\gr\,\cO(\mathcal W_{\vct{\xi}})\big)^{\mu_m}
       =n^g\frac{n^T+m-1}{m}=M_{n,g}(p+1).
\]
This gives $9(27+1)/2=126$ and $27(2187+1)/2=29\,538$ in
the two rank-three examples.

One can recover the whole polynomial \eqref{hilbfirst} by
a statistic on the invariant monomial basis. Leave the last $g$
exponents unchanged. If any of the first $T$ exponents is positive,
replace the first such exponent by one when computing total degree.
For a given nonempty active support of size $j$ the omitted exponent
in $\{1,\ldots,m\}$ is uniquely determined by the other $j-1$
exponents and the zero-sum condition modulo $m$. The enumerator is
\[
 L_n(u)^g\left(1+\sum_{j=1}^T\binom Tj u^j L_m(u)^{j-1}\right)
   =L_n(u)^g\,\frac{L_n(u)^T+L_m(u)-1}{L_m(u)} .
\]
Here $L_n=1+uL_m$. The statistic is essential. The natural grading
on the invariants gives $g$ in degree one, while \eqref{hilbfirst} gives $N$.

\subsection{Matrix coefficients}

The jet vector \eqref{vec:frame} describes an ordinary projective
oper. A genuinely vector-valued unknown gives a second test, in
the matrix-oper sense of Ben-Zvi and Biswas \cite[\S2.8]{BB}.
Choose a local scalar density frame and a flat frame of the trivial rank-$r$ bundle. Consider
\[
 U''=\left(\frac{3I_r}{4t^2}+\frac{A}{t}+D_0+\cdots\right)U .
\]
With $U=t^{-1/2}\sum_{j\ge0}v_jt^j$ the factors of the indicial
recursion are $j(j-2)$. Thus $v_1=-Av_0$, and the resonance
condition for every initial vector is $D_0=A^2$. Higher equations
are invertible after $v_2$ is chosen. This computation works
over every complex algebra of parameters.
In the second-order family with zero first-derivative coefficient,
use the same quadratic evaluation points in each entry after
subtracting a scalar reference projective connection. Entrywise
interpolation gives $D_0=D_*+\ell A$ with a common scalar $\ell$.
Hence $X=A-\ell I_r/2$ satisfies
\[
 X^2=B,\qquad B=D_*+\ell^2 I_r/4 .
\]

\begin{prop}\label{prop:square}
Suppose $B$ is cyclic, with $s$ distinct nonzero eigenvalues.
Let $b$ be the multiplicity of zero in its characteristic
polynomial. The scheme of solutions in the fixed frame consists
of $2^s$ reduced points for $b=0$, of $2^s$ double points for
$b=1$, and is empty for $b\ge2$.
\end{prop}
\begin{proof}
The relation $X^2=B$ implies $XB=BX$. In a cyclic basis the
commutant is $\CC[B]$, since a commuting map is determined by
the image of the cyclic vector. The same argument after every
base change gives the scheme of square roots of the class of
$z$ in $\CC[z]/(\det(zI_r-B))$. Split this algebra by eigenvalue.
At $\lambda\ne0$ of multiplicity $h$ the constant coefficient of
a root in $\CC[\epsilon]/(\epsilon^h)$ satisfies $x_0^2=\lambda$.
Each further coefficient is uniquely determined by division by
$2x_0$, a unit. At zero one obtains $x_0^2=0$ for $b=1$.
For $b\ge2$ the additional equation $2x_0x_1=1$ contradicts
nilpotence of $x_0$ even scheme-theoretically.
\end{proof}

In rank three a simple nonzero spectrum gives eight reduced roots.
A single size-three Jordan block with nonzero eigenvalue gives two,
whereas a nilpotent block of size three gives none. Without
cyclicity finiteness can fail.
For $B=0$ and $r\ge2$ every multiple of $E_{12}$ is a solution.
Every $B$ occurs by base-point freeness of $K^2$, applied entrywise.
These counts are in a fixed frame.

\clearpage
\section{A pencil of extensions in genus two}\label{app:pencil}
We recover $126$ from a global intersection number. Use the
component list in the proof of Theorem~\ref{rankthree}, with
$(a,b)=(b_2,b_1)$ for regular fields and $\rho=\deg B$ before
duality for subregular fields. We take the regular scheme
coefficients from Theorem~\ref{reggl} and leave the two
subregular coefficients $m_2,m_5$ unknown. This argument is
independent of Appendix~\ref{app} and of \eqref{bin}. It computes
one polar degree component by component. The evaluation of
all the Euler obstructions in \eqref{recformula} is a different
problem.

\subsection{The total degree}
Let $X$ be a smooth projective complex curve of genus two and $K$ its canonical bundle. Take a general stable rank-two bundle $V$ of degree zero and a general line $L$ of degree one. Take $V$ very stable, meaning that it admits no nonzero nilpotent Higgs field. This last condition follows also from the rank-two dimension count. A nonzero nilpotent field would give a subline $N$ of degree $-1$ with $N^2K=\det V$ by stability. For a fixed determinant these finitely many possibilities give projective extension spaces of dimension two, below the moduli dimension three. Similarly the degree-one quotients of $V$ vary in dimension one as explained below, so $\Hom(V,L)=0$. By duality and Riemann--Roch both $V^*L$ and $VL^{-1}K$ are acyclic.

Use extensions
\[
0\longrightarrow V\longrightarrow E_e\longrightarrow L\longrightarrow0,
\qquad e\in W_0=H^1(VL^{-1})\simeq\CC^4 .
\]
For $e\ne0$ the bundle is stable. A destabilising line would have to split the extension. Any plane not contained in $V$ intersects $V$ in a line of degree at most $-1$ and hence has degree at most zero. Choose a general projective line $P\subset\PP W_0$, and on $X\times P$ use the extension with left term $V\otimes\cO_P(1)$. We count nonzero nilpotent Higgs fields up to scale in this family.

\paragraph{Genericity convention.}
Allow $V,L$ to vary first. The morphism forgetting the indicated filtration is representable and \'etale along this family because its relative tangent and obstruction are $H^0(V^*L)$ and $H^1(V^*L)$. Over stable bundles the projective extension parameters together with $V,L$ have dimension $3+5+2=10$, the dimension of ordinary stable rank-three bundles. The projectivised nilpotent cone on this open has pure dimension nine, by \cite{Bo}, with scalar inertia removed. Thus a constructible subset of dimension at most eight pulls back, for general $V,L$, to dimension at most one in the projectivised field family, and misses a general pencil. A nine-dimensional stratum either misses the pencil or gives finitely many points there. Strata that do not dominate the space of pairs $(V,L)$ are absent for a general pair. For a nine-dimensional stratum dominating the space of pairs, the general fibre has dimension two and its image in $\PP W_0$ must be a surface to contribute. Generic smoothness in characteristic zero and a general line then give reduced transverse intersection on the reduced stratum. This argument can be applied to flag incidences as well, without assuming the images are generically one-to-one. The generic lengths on the nilpotent cone persist in this intersection by the filtration argument of Lemma~\ref{slice}. Only finite-type loci over the stable open are involved.

\paragraph{Direct characteristic equations.}
With $\pi:X\times P\to P$, put $\mathcal A=\pi_*(\End_0(E)K)$.
Its higher direct image vanishes by stability and duality. In $K$-theory $\End_0(E)K$ has class
\[
 [\End(V)K]+[VL^{-1}K(1)]+[V^*LK(-1)].
\]
The three Euler characteristics on $X$ are $4,0,4$, so $\mathcal A$ has rank eight and degree $-4$. On the projective bundle of lines $\PP(\mathcal A)$ put $\xi=c_1(\cO(1))$. The three quadratic and five cubic equations have classes $2\xi$ and $3\xi$. The dimension argument above makes this a proper complete intersection. The projective bundle formula gives total scheme length
\[
 2^3 3^5\int_{\PP(\mathcal A)}\xi^8=1944\cdot4=7776.
\]

\subsection{Separating four of the five nonzero labels}
We give details for the counts on the reductions. Use the following standard conventions for computations on products of curves. A point class on $X$ is denoted by $p$. For a family of normalised line bundles parametrised by $f:T\to\Pic^d X$, the mixed part $\mu$ of the first Chern class has square of degree $-2\deg f^*\theta$, where $\theta$ is the principal polarisation. This follows by expanding the Poincar\'e class in a symplectic basis. Thus $\theta^2=2$ on the Jacobian. We use Riemann--Roch for projection to $T$ with Todd factor $1-p$.

\paragraph{The quotient curve.}
Write $\Theta=\{Q\in\Pic^1 X:\Hom(V,Q)\ne0\}$. Nonzero maps are surjections by stability, and their space is one-dimensional. Indeed two independent ones are independent at every point by surjectivity of all nonzero linear combinations, an impossibility by degree. By Serre duality $\Hom(Q,VK)$ is also one-dimensional. For generators $q:V\to Q$ and $r:Q\to VK$, the composite $qr$ is nonzero since otherwise $rq$ would be nilpotent. This is the differential of the local determinant equation, by the cup-product obstruction to lifting $q$. Consequently $\Theta$ is smooth. Its class is $2\theta$ by the determinant of cohomology of $V^*Q$ and Riemann--Roch. The determinant is nonzero generically by the same differential argument. Since $2\theta$ is ample, the ideal sequence, Serre duality and Kodaira vanishing give connectedness. Adjunction gives $\deg K_\Theta=8$, so $\Theta$ has genus five. The analogous maximal subline curve in $\Pic^{-1}$ is obtained by $Q\mapsto \det V/Q$.

\paragraph{Raw label $2$.}
The top line $Q$ has degree one. Its quotient map on $E_e$ restricts to a nonzero map on $V$, since otherwise $Q=L$ and the field would require a nonzero map $L\to VK$ for its square-zero image. Hence $Q\in\Theta$. The map $q:V\to Q$ extends uniquely to $t:E_e\to Q$ precisely when $e$ annihilates $\eta_Q=\sigma q$, where $\sigma$ generates $\Hom(Q,LK)$, a line since $Q\ne L$. The same condition permits a lift $s:Q\to E_eK$ of $\sigma$, unique up to adding $r$. A lift projecting to zero cannot give a field since $qr\ne0$.

The condition $ts=0$ determines the adjustment by $r$ and one additional scalar equation. This last equation is precisely $\eta'_Q(e)=0$, with derivative along $\Theta$. To see it, let $d\in H^1(\cO_X)$ be a nonzero tangent to $\Theta$. Its annihilator in $H^0(K)$ is spanned by $qr$. Represent $e,d$ by Dolbeault forms $c,d$ and write $t=(q,a)$ and $s=(u,\sigma)$ in a smooth splitting. Thus $\bar\partial a=qc$, $\bar\partial u=-c\sigma$, $\bar\partial\dot q=-dq$, $\bar\partial\dot\sigma=\sigma d$ give
\[
 \bar\partial(\dot\sigma a-\dot q u)=d\,(q u+a\sigma)+\dot\eta_Q c.
\]
Integration gives the assertion. These equations also describe the
local incidence scheme. On $\eta_Q(e)=0$ the lifts are obtained
locally by solving linear systems of constant rank. The component
of $ts$ along $qr$ eliminates the one free scalar in the lift of
$s$. Modulo $\langle qr\rangle$ the remaining equation is the
derivative equation, up to a unit. Thus the first jet calculation
retains multiplicities.

The field is $st$. Any zero of $s$ would give a nonconstant-type rank-one field on the curve and is excluded by the dimension argument for the nongeneric locus.

The map $Q\mapsto[\eta_Q]$ is an immersion, since the saturated kernel of $\eta_Q$ recovers $q$, also infinitesimally on the open where $\sigma$ is nonzero. Its line of sections has degree $-8$. Indeed the line $\Hom(Q,LK)$ has degree $-4$ by Riemann--Roch. The other line $\Hom(V,Q)$ has degree $-4$ as well. On $\Pic^1$ the derived pushforward of $V^*Q$ has Chern character $-2\theta$ and only a degree-one sheaf $i_*M$ supported on $\Theta$. The simple determinant zero gives a line $M$ and $\deg M=\Theta^2/2=4$. Restriction of the two-term complex gives $\Hom(V,Q)=M(-\Theta)$. The tangent-annihilation count is therefore the degree of the first jet bundle of the dual line, namely $2\cdot8+8=24$. This counts pairs over the pencil, or equivalently ramification of the base-point-free degree-eight pencil on $\Theta$.

\paragraph{Raw label $5$.}
The bottom line $U$ has degree zero, so it must project to $L(-x)$ for $x\in X$. Liftability means that $e$ belongs to the rank-two subspace $V_x L_x^{-1}T_xX\subset W_0$ of principal parts. These planes have degree $-6$ as a subbundle, giving six pairs over the pencil. The lift is unique by stability of $V$. Even the six extension
points are distinct. For different $x,y$, a common direction
would come from $H^0(VL^{-1}(x+y))$ by the principal-part sequence.
This space has dimension at most one by the maximal subline
description. Its nonvanishing cuts out at most a curve in
$\operatorname{Sym}^2 X$, since the degree-two Abel map is birational
and $K$ is excluded by acyclicity. A general pencil misses the
corresponding directions. By Riemann--Roch the bundle $(E_e/U)^\vee UK$ has Euler characteristic one, so there is at least one field. An excess dimension or a zero of the field on the curve would put the point outside the general stratum, excluded by the dimension argument above.

\paragraph{Regular label $(1,2)$.}
Here bottom and top have degrees zero and one. Write $U=L(-x)$ as above. The top $Q$ is a quotient of $V$ since a map factoring through $L$ cannot kill $U$. Put $N=\ker(V\to Q)$. The extension direction over $x$ must lie in $N_x$ by compatibility with the quotient killing $U$. Indeed $E_e/U$ is the upper modification of $V$ in that direction. The middle line is $N(x)$, and by Riemann--Roch and duality for a line of degree one the top arrow requires $H^0(Q^2(\det V)^{-1}(-x))\ne0$. For fixed $Q$ this imposes finitely many $x$, because $Q^2\ne K\det V$ by very stability. Thus the image is at most a curve and misses the pencil.

\paragraph{Regular label $(2,0)$.}
For the generic field the graded lines $U,B,Q$ have degrees $-1,1,1$ and $B=UK$. We can restrict to $B\ne Q$, since equality is a proper specialisation of the defect divisor to the canonical system. On the stack of these flags the top arrow is unique up to scale. The obstruction to lifting both arrows is in $H^1(BQ^{-1})$ of dimension one. Each adjacent extension maps onto that space as the relevant arrow gives an inclusion with torsion quotient, or an isomorphism. Thus for general extensions there is one projective lift, with both arrows nonzero, since $H^0(BQ^{-1})=0$. The flag stack has dimension eight, from two line parameters, their three scalars and extension dimension $7$. Removing the common scalar inertia gives dimension nine on the stable open. Vanishing of either column imposes a further condition, so the corresponding coarse locus has dimension at most eight and misses a general pencil.

The bottom cannot lie in $V$, since $B$ would have to map nontrivially to $L$ or $V/U$, forcing respectively $\Hom(L,VK)\ne0$ or a nonzero nilpotent Higgs field on $V$. Thus $U=L(-D)$ for an effective divisor of degree two. The restriction $V\to Q$ is nonzero, so $Q\in\Theta$. Put $N=\ker(V\to Q)$ and $P_2=\ker(E\to Q)$. Then $P_2$ is an extension of $L$ by $N$, and determinants give
\[
 NL=U^2K,\qquad N=LK(-2D),\qquad B=N(D).
\]
Conversely these flags arise by requiring the extension to lie in the image of the principal parts
\[
 S_D=H^0\big((N(D)/N)L^{-1}\big)\longrightarrow H^1(NL^{-1})
 \longrightarrow W_0 .
\]
Indeed the lifted copy of $L(-D)$ must be in $P_2$ and the kernel of restriction to $L(-D)$ consists of these principal parts. Both arrows are injective since $H^0(N(D)L^{-1})=H^0(K(-D))=0$ and $Q\ne L$. The first vanishing uses $D\not\sim K$, by $\Hom(L,VK)=0$. Failure of saturation corresponds to principal parts supported on a proper subdivisor, a locus of dimension at most one after projectivisation over the parameter curve. The lift and the quotient are unique up to scale.

The parameter curve $T_2$ is the pullback of the maximal subline curve along $\cO(D)\mapsto LK(-2D)$ in $\Pic^2$. Every class other than $K$ has a unique effective representative. On this parameter curve $B=Q$ would imply
$\cO(D)=QN^{-1}$ and then $L=Q^3(\det V)^{-1}K^{-1}$,
excluded for general $L$ since $Q$ varies on a curve.
The cover of the subline curve has degree 16, and $[T_2]=8\theta$. Write $u$ for a point class of $T_2$ and $\mu$ for the mixed Poincar\'e class of $D$. Then
\[
 [D]=2p+\mu+16u,\quad \mu^2=-32,\quad
 c_1(N)=-p-2\mu-64u.
\]
These numerical equalities also use total degrees. Here the coefficient 16 is the degree of intersection with the translate of the Abel curve imposing a specified point in $D$. The last coefficient comes from the line of inclusions of the normalised maximal subline into $V$, of degree $-4$ by the same calculation as for $\Theta$, pulled back by the degree-16 map. Riemann--Roch gives
\[
 \deg S=\int_{X\times T_2}\left((c_1(N)-p)[D]+[D]^2/2-p[D]\right)=-96.
\]
The projective bundle of lines in $S$ therefore gives 96 flags on a general pencil, counted with the flags retained.

\subsection{The one-defect label (0,1)}
The bottom, middle and top lines are now $U,B,Q$ of degrees $-1,0,2$ with $B=UK(-x)$ and $Q=BK$. Use the smooth degree-81 \'etale cover
\[
 T=\{(U_0,x):U_0^3=\det(V)L K^{-3}(2x)\}\longrightarrow X
\]
of cube roots in $\Pic^{-1}$. Use $U_0,Q_0$ also for the normalised bundles over $X\times T$, with $Q_0$ fibrewise $U_0K^2(-x)$. Denote the numerical class of degree one on $T$ by $u$, and the class of a point on $P$ by $h_1$. The cover $T$ is connected since the Abel map surjects on first homology and multiplication by two is invertible modulo three. The pullback degrees of $\theta$ for $U_0,Q_0,Q_0U_0^{-1}$ are $72,18,162$ respectively, since the mixed classes are $2/3,-1/3,-1$ times that of the moving point $x$.

On $T\times P$ write $\pi$ for projection from the product with $X$, and set
\[
 S=R\pi_*(EU_0^{-1}),\quad R=R\pi_*(E^*Q_0),\quad
 W=\pi_*(Q_0U_0^{-1}).
\]
The line $Q_0U_0^{-1}$ has no higher cohomology on the fibres. Form the incidence $F$ of pairs of nonzero maps $s:U_0\to E$, $t:E\to Q_0$ modulo independent scalars with $ts=0$. Resolve $S,R$ by vector bundles in degrees zero and one, for example by twisting by sufficiently large disjoint effective divisors. Choose lines in their respective degree-zero terms with hyperplane classes $l,r_0$, impose vanishing of the two differentials on the lines, then impose composition zero in $W(l+r_0)$. The universal lines become $U=U_0(-l)$ and $Q=Q_0(r_0)$, with $B=\det E/(UQ)$. These twists are from the parameter space. The next argument checks expected dimension and gives the correction to the obstruction determinant. In the open of subbundle flags the expected codimensions also hold scheme-theoretically by the deformation calculation.
\paragraph{The open flags and their boundary.}
We justify the divisor calculation on the incidence curve $F$.
First allow $V,L$ and the extension to vary. On the open under
consideration the extension stack maps \'etale to the stack of bundles
$E$, since both cohomology groups of $V^\vee L$ vanish. Thus dimension
and smoothness may be checked on the latter stack. For the incidence
of nonzero maps $s:U\to E$, $t:E\to Q$ with $ts=0$, taken up to
the two scalars, let $D_1,D_2$ be their zero divisors and put
$r=\deg D_1$, $a=\deg D_2$. Saturating the flag gives graded lines
\[
 U(D_1),\qquad B(-D_1+D_2),\qquad Q(-D_2).
\]
Stability gives $r,a\leq 1$. The stratum for these lengths is smooth
of stack dimension $9-r-a$. Indeed $U,x,D_1,D_2$ vary in dimension
$3+r+a$, the three graded lines have three scalar automorphisms,
and the successive extension stacks have total relative dimension
$\sum_{i<j}-\chi(G_iG_j^{-1})=9-2r-2a$ for the displayed grades $G_i$.
Conversely the saturated flag and the two divisors recover the maps
up to their scalars.

The base of $V,L$ has stack dimension five. Thus a general fibre,
followed away from the zero extension by projectivisation and a general
line in the projective extension space, cuts the dimensions above by
$5+1+2$. Here projectivisation is taken on the extension vector space
after fixing actual representatives for $V,L$. Strata of dimension at
most seven are missed. Generic smoothness in characteristic zero and
Bertini applied to the pullback of hyperplanes give transverse cuts on
the smooth strata that remain. These statements apply on finite-type
opens, since stability and the displayed graded degrees bound the
families.

The total incidence is smooth at a single simple defect. With
$U,Q,x$ fixed, preserving the determinant
$\det E\simeq UBQ$, use the deformation complex in degrees zero
through two
\[
 \operatorname{End}_0 E
 \longrightarrow \operatorname{Hom}(U,E)\oplus\operatorname{Hom}(E,Q)
 \longrightarrow \operatorname{Hom}(U,Q),
 \quad A\longmapsto(As,-tA),\quad
 (b,c)\longmapsto tb+cs .
\]
Here the terms denote sheaves on $X$. The second arrow is onto since
one flag map has full rank everywhere. The middle cohomology is
supported at the defect and has length two. Indeed at a lower defect
take $s=(z,0,0)^{\mathsf t}$ and $t=(0,0,1)$. The relation determines
$b_3=-zc_1$. Changes of frame remove $c$ and change $b_1,b_2$ by
arbitrary multiples of $z$. The trace condition is absorbed in
the middle diagonal entry, which acts on neither flag map.
The two remaining values move the defect
and smooth it, respectively. At an upper defect the argument is dual.
One may rigidify the line scalars and determinant isomorphism
while performing this smoothness check and then forget those choices.
The obstruction hypercohomology in degree two vanishes and the tangent
hypercohomology surjects onto the sections of this torsion sheaf. Consequently the general
curve $F$ is smooth and transverse to the simple-defect locus.
For example at a lower defect $y$ one may use, in local frames on
$X\times F$, the model
\[
       s=(z,\lambda,0)^{\mathsf t},\qquad t=(0,0,1),
\]
where $\lambda$ is a parameter on $F$ and $z$ a relative coordinate
vanishing at the defect. The other model is dual.

On the open of subbundle flags write $\beta,\alpha$ for the lower
and upper adjacent extension classes. Fibrewise they belong to
$H^1(K^{-1}(x))$ and $H^1(K^{-1})$, respectively. The two arrows of
a strictly lowering Higgs field are scalar multiples of $s_x$, the
canonical section of $\mathcal O_X(x)$, and of $1$. The obstruction
to lifting them to the full field is the linear combination of
$\beta$ and $s_x\alpha$ obtained by comparing the two adjacent
extensions. Indeed the two off-diagonal entries in the change of
splittings contribute the pushout of the upper extension and the
pullback of the lower extension with opposite signs. The remaining
entry lies in $KUQ^{-1}=K^{-1}(x)$, with no sections. Thus a dependence
of the two columns gives a unique projective field when neither column
vanishes. The columns vary independently on the universal flag stack
since extensions of the two adjacent pairs lift on a curve and
$H^1(K^{-1})\to H^1(K^{-1}(x))$ is onto. Each zero-column locus
has codimension two. The determinant is reduced and smooth away from
the simultaneous vanishing of the columns. By the preceding dimension
argument its zeros on $F$ are simple with both arrows nonzero. The
saturated kernel flag uniquely recovers the corresponding incidence
point.

The determinant extends meromorphically, with one simple pole at
each boundary point. To see the order at a lower defect, use the
quotient row $(-\lambda,z)$ on the first two coordinates. Its
splittings $(0,1/z)^{\mathsf t}$ and $(-1/\lambda,0)^{\mathsf t}$
differ by $s$ times $1/(\lambda z)$, up to
sign. Thus the residue of $\beta$ is the principal part $1/z$ at
$y$, which by Serre duality is evaluation on $H^0(K^2(-x))$ up
to a unit. The upper extension extends by pushing along this quotient
row. On the special fibre it is the image under
$H^1(K^{-1}(-y))\to H^1(K^{-1})$ of a freely varying class.
The residue is nonzero for general $y$ and the second column is
general. Dually at an upper defect the residue of $s_x\alpha$ pairs
with sections of $K^2(-x)$ by evaluation after multiplication by $s_x$.
The lower class is then the image under
$H^1(K^{-1}(x-y))\to H^1(K^{-1}(x))$ of a general class.
These cohomology maps are onto. 

More explicitly, write $\iota$ for the hyperelliptic involution.
The base point of $|K^2(-x)|$ is $\iota(x)$, since
$K^2(-x)\simeq K(\iota(x))$. In the upper model
$s=(1,0,0)^{\mathsf t}$, $t=(0,\lambda,z)$, the splittings
of the last two entries of $t$ differ by a generator of their
kernel times $\pm 1/(\lambda z)$. Multiplication by $s_x$ in
this case adds $y=x$ to the exceptional set for the residue.
Both $y=x$ and $y=\iota(x)$ are avoided in the general cut.

For the other pairs let $\omega_0$ span $H^0(K^2(-x-y))$,
the one-dimensional kernel of evaluation at $y$ on $H^0(K^2(-x))$.
At a lower defect the determinant loses its pole exactly when
the saturated upper class $\alpha'\in H^1(K^{-1}(-y))$ annihilates
the image of $\omega_0$ under
\[
 H^0(K^2(-x-y))\hookrightarrow H^0(K^2(-x))
                     \hookrightarrow H^0(K^2(y)).
\]
At an upper defect the analogous condition on the saturated lower
class $\beta'\in H^1(K^{-1}(x-y))$ uses the inclusions into
$H^0(K^2(-x))$ and then $H^0(K^2(-x+y))$. Equivalently $\beta'$
comes from principal parts of order at most two at $y$ in
$K^{-1}(x-y)$. This is a plane in a three-dimensional space since
$H^0(K^{-1}(x+y))=0$. Both tests follow by dualising the maps
to the common obstruction space. Each is a proper linear condition
on a free adjacent extension class. Thus even on the lower boundary
over the six incidences of raw label five, the flags avoid cancellation.
Indeed the exceptional loci have stack dimension at most seven
\emph{before} fixing $V,L$ and cutting by the pencil.

This proves the pole assertion.

Finally, on $X\times F$ the class $[E]-[U]-[Q]$ equals
$[\ker t/\operatorname{im}s]-[\operatorname{coker}t]$ in $K$-theory.
The local models identify the first sheaf with its double dual
$B=\det E\otimes U^{-1}Q^{-1}$ tensored by the ideal of the lower
defect points. The second is of length one at each upper defect and
zero elsewhere. Both types therefore contribute with the same sign
to the second Chern class. The total pole degree is
$\int_{X\times F} c_2(E-U-Q)$.

\paragraph{Intersection numbers.}
Resolve the two spaces of sections by allowing poles on disjoint
sufficiently large fixed divisors $D_s,D_t$, respectively. Over
the product of projective bundles let $B_s,B_t$ denote the two
bundles of principal parts, including the respective tautological
twists, and put
\[
 W'=\pi_*(Q_0U_0^{-1}(D_s+D_t))(l+r_0).
\]
The quotient by $W(l+r_0)$ is the bundle of principal parts at
$D_s+D_t$, by vanishing of the first cohomology. Consider the
surjection
\[
 B_s\oplus B_t\oplus W'\longrightarrow W'/W(l+r_0),\quad
 (b,c,w)\longmapsto [w]-t|_{D_s} b-cs|_{D_t}.
\]
Here $s,t$ are the universal meromorphic maps. Each is regular on
the pole divisor of the other. Hence the section
$(\operatorname{pp}(s),\operatorname{pp}(t),ts)$ lies in the kernel,
an extension of $B_s\oplus B_t$ by $W(l+r_0)$. Its zero scheme
is $F$. As this has the expected codimension, its class is the
product of the top Chern classes of these three bundles.

Riemann--Roch gives the following classes, with $s_i$ the degree-$i$ part of $1/c$.
\[
\begin{array}{c|ccc}
 &\rk& c_1 &s_2\\ \hline
 S&1&-216u&-144uh_1\\
 R&2&-54u-2h_1&144uh_1\\
 W&2&-162u&0
\end{array}
\]
For example the $V$ summand of $S$ has rank zero after pushforward and first Chern class $-144u$ before twisting by $\cO_P(1)$. The $V^*$ summand of $R$ has rank two and first Chern class $-36u$ before twisting by $\cO_P(-1)$. The projective bundle formula after the two differentials pushes $l^i r_0^j$ to $s_i(S)s_{j-1}(R)$, with negative indices zero. Multiply the integrand first by
$(l+r_0)^2-162u(l+r_0)$ for the composition. It follows that
\[
 \int_F (u,h_1,l,r_0)=(2,324,144,540).
\]
The determinant of the map from the two arrow spaces to the obstruction space lies in the determinant of $R^1\pi_*(KUQ^{-1})$ divided by the determinants of $\pi_*(KUB^{-1})$ and $\pi_*(KBQ^{-1})$. Here $\pi$ now projects to $F$. Its degree is
\[
 \int_F(-l-r_0+243u)=-198.
\]
Indeed, omitting base twists, the two source lines on $X$ are $\cO_X(x)$ and $\cO_X$, and the target comes from $K^{-1}(x)$. Write $KUB^{-1}=\cO(\Gamma_x)\otimes J_1$ and $KBQ^{-1}=J_2$ pulled back in the second case. Then $c_1(J_1J_2)=-l-r_0-81u$, and $c_1(R^1\pi_* K^{-1}(\Gamma_x))=324u$ numerically, of degree $648$, by the evaluation sequence for $K^2$. Individually, the degrees of $\det R^1\pi_*(KUQ^{-1})$, $J_1$
and $J_2$ are $-1044,-558,-288$. Indeed $B=\det E/(UQ)$
has base degree $2\cdot324+144-540=252$, and the graph
$\Gamma_x$ contributes base degree $81\cdot2$ in $KUB^{-1}$.
This gives the displayed degree.

For the poles, use $\delta$ to record total degree on $F$, and $\mu_U,\mu_Q$ for the mixed classes. All expressions with $\delta$ are shorthand under integration, summed over the components of $F$ if necessary. Then
\[
\begin{gathered}
 c_1(U)=-p+\mu_U-144\delta,\qquad c_1(Q)=2p+\mu_Q+540\delta,\\
 \mu_U^2=-288,\quad \mu_Q^2=-72,\quad \mu_U\mu_Q=144,\\
 c_1(E)=p+648\delta,\qquad \int c_2(E)=648 .
\end{gathered}
\]
Expansion of $c(E)/(c(U)c(Q))$ gives $1008$ poles. The number of regular fields of label $(0,1)$ is consequently $1008-198=810$.

\paragraph{Separate counts of the two kinds of defect.}
We give a second computation of the pole degree, independent of
the intersection numbers on $F$. All counts retain the flags.
Write $D=\det(V)L$. At a lower defect $y$ the saturated line is
$U^+=U(y)=L(-w)$, one of the six incidences of raw label five.
Substitution in $U^3=D K^{-3}(2x)$ gives
\[
 \cO_X(2x+3y)=(U^+)^3K^3D^{-1}.
\]
The weighted Abel map $(x,y)\mapsto\cO_X(ax+by)$ for positive
$a,b$ has degree $2a^2b^2$. Indeed this is the intersection
of the two Abel curves pushed forward by multiplication by $a$
and $b$, with a general translation and inversion of one of them.
Their classes are $a^2\theta$ and $b^2\theta$ by the projection
formula. Here the right side is $L^2K^3(\det V)^{-1}(-3w)$.
For general $V,L$ only finitely many $w$ can give a nongeneral
fibre of this map, since the translating class is general.
A general pencil misses the finitely many corresponding lines of
principal parts. Thus there are $72$ reduced pairs for each $U^+$.
For each pair $Q=UK^2(-x)$ is prescribed and
$(E/U^+)^\vee Q$ has Euler characteristic one. A map to $Q$
exists, is unique up to scale by finiteness of the boundary,
and is surjective by exclusion of simultaneous defects.
The lower count is $6\cdot72=432$.

At an upper defect $y$ put $A=Q(-y)$. A quotient to $A$ factoring
through $L$ would have $A=L$ and kernel $V$. In that case the
map $U\to V$ and the quotient through $L$ would give boundary
flags for every member of the pencil, contradicting finiteness.
Thus $A\in\Theta$. As in the calculation for raw label two,
$q:V\to A$ extends uniquely up to scale at the unique point
$e(A)$ of the pencil annihilating $\eta_A$. The map
$e:\Theta\to P$ has degree eight. Since $U=AK^{-2}(x+y)$, the
parameters for these quotients form the curve
\[
 C'=\{(A,x,y)\in\Theta\times X\times X:
             A^3(x+3y)\simeq D K^3\}.
\]
This curve is smooth for general $L$ by generic smoothness of
the indicated product map to the Picard variety. It has degree
$18$ over $\Theta$ by the weighted Abel calculation. In fact
$(x,y)\mapsto\cO_X(x+3y)$ is finite. A positive-dimensional
fibre would imply that the image of the Abel curve under
multiplication by three is a translate of its inverse. This would
give a self-map of $X$ of degree nine by the degree of the
theta polarisation, contrary to Riemann--Hurwitz.

On $X\times X$ write $p_x,p_y$ for the point classes and
$\mu_\Delta=[\Delta]-p_x-p_y$. Projection of $[C']$ to this
surface gives
\[
 18(2p_x+18p_y-3\mu_\Delta).
\]
Indeed the pushforward of $\Theta$ by multiplication by three has
class $18\theta$, and the class in parentheses is the pullback
of $\theta$ by the weighted Abel map. For weights $(1,1)$, pull back the translate
$\{\cO_X(w+z):z\in X\}$ for fixed general $w$. The preimage has
the two fibres over $w$ and the graph of $\iota$, each once.
Indeed the only nonunique effective divisors of degree two move in
$|K|$, and the degree on either fibre is two. The graph has class
$2p_x+2p_y-[\Delta]$ by pulling back the diagonal under the
hyperelliptic map on both factors. This gives mixed term
$-\mu_\Delta$, which scales by three for weights $(1,3)$ by
bilinearity of the Poincar\'e class.

In $X\times C'$ let $\mu_x,\mu_y,\mu_A,\mu_U$ be the mixed classes
of the moving points and lines. Products below denote integrals.
The projections to $x,y$ have degrees $324,36$, respectively, and
\[
 \mu_x^2=-1296,\qquad \mu_y^2=-144,\qquad \mu_x\mu_y=216 .
\]
For the last equality the composition of the two mixed diagonal
classes over $X$ is $\mu_\Delta$, with $\mu_\Delta^2=-4$.
Since $3\mu_A=-\mu_x-3\mu_y$ and $\mu_U=2\mu_x/3$, this gives
\[
 \mu_A^2=-144,\qquad \mu_U^2=-576,\qquad \mu_A\mu_U=144 .
\]

Let $A_0$ be the normalised family of $A$'s, and $H$ the line
of maps $V\to A_0$ pulled back from $\Theta$. It has degree
$-4\cdot18=-72$, while the pullback of $\cO_P(1)$ has degree
$8\cdot18=144$. The universal quotient of $E$ is therefore
$A_{\rm can}=A_0\otimes H^\vee\otimes e^*\cO_P(1)$, with base
twist of degree $216$. Indeed the universal map on $V(1)$ extends
fibrewise and the extensions glue uniquely since $\Hom(L,A)=0$.
For $P_2=\ker(E\to A_{\rm can})$, subtraction of Chern characters
gives $c_1(P_2)=-\mu_A$ up to a base class and
$\int\operatorname{ch}_2(P_2)=-216-\mu_A^2/2=-144$.

The remaining condition is a nonzero map $U\to P_2$.
The bundle $U^{-1}P_2$ has fibrewise Euler characteristic zero,
so its determinant locus on $C'$ has degree
\[
 -\deg c_1(R\pi_*(U^{-1}P_2))
 =-\left(-144+\mu_A\mu_U+\mu_U^2\right)=576
\]
by Riemann--Roch, with $\pi:X\times C'\to C'$. The base twists
cancel because the Euler characteristic is zero. This counts the
upper defects with their incidence multiplicities. Indeed the
construction recovers the quotient in families, using the smooth
determinant divisor $\Theta$ and the linear condition defining
$e(A)$. The remaining map is a line in the kernel of a square
presentation matrix. Finiteness excludes a kernel of dimension
two or more, and eliminating an invertible minor identifies the
incidence locally with the determinant scheme. The transverse
boundary cut makes its points simple. This confirms the total
$432+576=1008$.

\subsection{A separate calculation of the low coefficient}
The coefficient of raw label five can be recovered
using the upward cell of a fixed Higgs bundle. Pass to the dual
degree $-1$, so the oriented label is one. In this paragraph only
let $U,W$ be general lines of degrees $-2,1$, put $L=UK$, and let
$V$ be a general extension of $W$ by $U$ with class
$\beta\in H^1(UW^{-1})$, a space of dimension four.
The bundle $V$ is stable. Indeed a subline of nonnegative degree
would lift $W(-D)$ for an effective $D$ of degree at most one, putting
$\beta$ in a union of dimension at most two. The fixed Higgs bundle
$F= L\oplus V$ with its single arrow $L\simeq UK\subset VK$
is stable as well. An invariant line is in $V$, and an invariant plane
distinct from $V$ contains $U$ and has quotient in $L$.

Take a nilpotent pair in the upward cell of $F$. By
\cite[Proposition~3.4]{HH} it has
$0\to L\to E\to V\to0$ and its arrow on $L$ projects to the given
inclusion. In particular $L$ and the image of $LK^{-1}=U$ under
the Higgs field span a split subbundle of $E$ with quotient $W$.
Denote the projection of the arrow on that copy of $U$ to $WK$ by
$a\in H^0(A)$, where $A=KWU^{-1}$ has degree five.
If $a\ne0$, put $D=\operatorname{div}(a)$. Over the finite scheme $D$
the plane is invariant, so the induced scalar $z\in H^0(K|_D)$
satisfies $z^3=0$ by Cayley--Hamilton. It has boundary $\pm\beta$
in $H^1(K(-D))=H^1(UW^{-1})$, using $a$ to identify the lines.
Indeed local lifts of $W$ to $E$ differ by maps into $L\oplus U$.
Their $U$ components represent $\beta$, and the corresponding local
lifts of the scalar differ by $a$ times these components.

For a multiplicity pattern $(d_1,\ldots,d_j)$ of $D$ the divisors
vary in dimension at most $j-2$ for general $A$ (an empty fibre
is allowed), by the dimension theorem for the weighted Abel map.
The allowable $z$ vary in dimension $\sum_i\lfloor 2d_i/3\rfloor$.
The sum is at most three after adding $j-2$, since
$1+\lfloor 2d_i/3\rfloor\le d_i$. Rescaling $a$ is absorbed
by rescaling $z$. The general $\beta$ is therefore excluded.
Consequently $a=0$. The induced field on $W$ is zero, and
nilpotence on the plane forces the arrow from $U$ to be zero as
well. The field projected from $W$ to $LK$ is a global section
of $KLW^{-1}$ and vanishes by generality. Projection to $UK=L$
now gives a retraction $E\to L$ restricting to the identity on $L$.
In this splitting the field is precisely the fixed one.

Thus $F$ is very stable. The positive tangent weights are one and
two. The weight-two space $H^0(V^*LK)$ has dimension three by
stability and Riemann--Roch, leaving seven weight-one directions
since the cell has dimension ten. Hausel--Hitchin \cite[Corollary~5.4]{HH}
gives the virtual multiplicity
\[
  \frac{(1-t)^2(1-t^2)^3(1-t^3)^5}{(1-t)^7(1-t^2)^3}
      =(1+t+t^2)^5,
\]
hence
$3^5=243$ for the component. The downward component is the one
of this label by the fixed-limit description in Section~\ref{sec:fixed}.

\subsection{The numerical implication}
Summing the five contributions with the regular coefficients gives
\[
 7776=3\cdot810+9\cdot96+27\cdot0+6m_5+24m_2,
 \qquad m_5+4m_2=747 .
\]
Inserting the independently computed $m_5=243$ gives $m_2=126$.
The last contribution in the table is the residual degree.
\begin{center}
\begin{tabular}{@{}lrrr@{}}
\toprule
Label in degree one & Incidences & Coefficient & Contribution\\
\midrule
$(0,1)$ & $810$ & $3$ & $2430$\\
$(2,0)$ & $96$ & $9$ & $864$\\
$(1,2)$ & $0$ & $27$ & $0$\\
$\rho=5$ & $6$ & $243$ & $1458$\\
$\rho=2$ & $24$ & $m_2=126$ & $3024$\\
\midrule
Total & & & $7776$\\
\bottomrule
\end{tabular}
\end{center}

\subsection{The Euler test on the split extension}
The same extension space gives a consistency check on
Lemma~\ref{levizero}. Here we use the general linear comparison
to interpret the restricted scheme cycle as a characteristic cycle.
Identify $W_0^*=H^0(V^\vee LK)$ and include $e=0$, where $E_e$ splits.

\paragraph{The axes.}
Restriction of a Higgs field to the cotangent space of the extension
slice records its lower-left block $\gamma:V\to LK$, by the trace
pairing. Use the trace-free condition to write the field locally as
$\left(\begin{smallmatrix}a&b\\ \gamma&-\tr a\end{smallmatrix}\right)$.
In splittings differing by an extension cocycle $c$ the new entries are
\[
 a'=a+c\gamma,\qquad
 b'=b-(a+\tr a)c-c\gamma c.
\]
The obstruction in $H^1(\End(V)K)$ to the first equation is precisely
$\gamma(e)=0$ by simplicity and Serre duality. On this incidence one
can choose a bilinear particular solution and add
$a_0\in H^0(\End(V)K)$ of dimension five. Use an affine two-open cover
and choose a linear right inverse to the coboundary on the finite span
of coboundaries arising here. The second equation has a unique solution
by acyclicity. These linear splittings work over infinitesimal bases.
If $\gamma=0$, nilpotence first forces $a=0$ by very stability, then
$b=0$. This proves the non-characteristic condition. For $e=0$, the
same triangular argument forces $a=b=0$ for any $\gamma$ on the
reduction.

Here is the dimension justification for using the actual restricted
equations. Varying $V,L$ first, the extension stack is \'etale over
$\Bun_3$ at the points in question since both cohomology groups of
$V^\vee L$ vanish. Over fixed representatives the fibre of the map
to $\Bun_2\times\Bun_1$ is the extension space, as $\Hom(L,V)=0$.
The nilpotent stack has pure dimension nine by \cite{Bo}, and the base of
pairs has stack dimension five. Thus the general fibre has dimension
at most four for each component. This can be checked over bounded
charts. The trace-free equations above give nine equations in
$4+4+5=13$ variables, so the intersection has dimension four and is a
complete intersection. Equivalently, after smooth base change to a
scheme chart of the stack of pairs, generic flatness and restriction
to a general fibre give the same fundamental cycle. Projection to
$(e,\gamma)$ is finite on the nilpotent equations. In fact, after
homogenising in $a_0$ the leading invariants are those of
$\operatorname{diag}(a_0,-\tr a_0)$, with no common point at infinity,
and the fibres are affine. The smooth chart version of \cite[Theorem~3.51]{MS} therefore computes the restricted cycle with these
multiplicities, up to the common normalising sign of the pullback.

\paragraph{Interior polar degrees.}
Under independent scaling of $e,\gamma$, the variables $a,b$ have
bidegrees $(1,1),(2,1)$. On the open where both $e,\gamma$ are nonzero
pass to $\PP^3\times\PP^3$ and write $s,t$ for the two hyperplane
classes, $h=s+t$. Work over the smooth incidence $\gamma(e)=0$ of
class $h$. The projective compactification of the five $a_0$ variables
is the bundle of lines
$\pi:\PP(\cO\oplus\cO(1,1)^{\oplus5})\to\{\gamma(e)=0\}$.
Write $\xi=c_1(\cO_\pi(1))$. The three quadrics and five cubics
have classes $2(\xi+h)$ and $3(\xi+h)$, with empty intersection at
infinity. They meet properly by the dimension calculation.
Twisting by $\cO(-1,-1)$ and using the projective bundle formula
gives $\pi_*(\xi+h)^8=h^3$. The total projectivised class is
\[
 1944(s+t)^4=7776s^3t+11664s^2t^2+7776st^3
      \pmod{s^4,t^4}.
\]
Both projections of this interior incidence have at most two-dimensional
image. For a general fixed nonzero $\gamma$ the equations in $(e,a_0)$
therefore have only the origin. They are homogeneous of degrees
$1,2,2,2,3,3,3,3,3$ in those nine variables. This gives length $1944$
on the vertical axis. Fixing a general $e$ and using $(\gamma,a_0)$
gives the same length on the zero section. Neither calculation inserts
the number $126$.

\paragraph{Euler cancellation.}
For the cone over a projective variety $D\subset\PP^3$ of dimension
$d<3$, write $c_j$ for the degree of its $j$-dimensional Chern--Mather
class. Aluffi \cite[Corollary~2.3 and Proposition~3.17]{Al} gives the
conormal polynomial and the Euler obstruction at the vertex.
The former is $\sum_j(-1)^{d+j}c_j(s+t)^{j+1}s^{3-j}$, with the
$s^4$ term discarded. Evaluation of the remaining polynomial at
$(1,-1)$ gives $(-1)^{d+1}\sum_j(-1)^jc_j$, precisely the signed
obstruction at the vertex. Apply this linearly to the conic
Lagrangian cycle on the extension space. The two axes have signs
$(-1)^4$ and $(-1)^0$. In the convention with positive zero-section
term the test gives
\[
 \boxed{1944-7776+11664-7776+1944=0.}
\]
This aggregate test verifies compatibility with Lemma~\ref{levizero} at the
split point. It does not separate individual multiplicities.
Indeed the cancellation is automatic for the total class
$1944(s+t)^4$ at $(s,t)=(1,-1)$. The calculation with a pencil
intersects this class with $s^2$, where $s$ is the hyperplane
class in the extension variable $e$. It therefore isolates the
coefficient of $st^3$ and separates its contributions.

\section*{Acknowledgements}
\addcontentsline{toc}{section}{Acknowledgements}
The author acknowledges partial support from the Natural Sciences
and Engineering Research Council of Canada (NSERC) through a
Discovery Grant. The author thanks Anthropic and the University
of Saskatchewan for making Claude, including its Fable model,
available for research. (The author accessed OpenAI's ChatGPT
reasoning models directly through an individual account.)

\section*{Computational checks and contributions}
\addcontentsline{toc}{section}{Computational checks and contributions}
The repository at \url{https://github.com/StevenRayan/HitchinLanglands}
contains the Lean proofs, verification scripts and recorded outputs.

\addtocontents{toc}{\protect\setcounter{tocdepth}{2}}
\subsection*{Formal proofs in Lean 4}\label{sec:lean}
\addcontentsline{toc}{subsection}{Formal proofs in Lean 4}
We used Lean~4.19.0 and its standard library to check the
following arguments for arbitrary inputs satisfying the stated
hypotheses. The six files contain 103 theorem declarations,
including auxiliary lemmas. We give the main theorem names to
make the correspondence with the text explicit.

\paragraph{Kernel flags.}
In Lemmas~\ref{lem:regularflags} and \ref{triangular}, the
geometric input at a point of a gap is a sequence of nonnegative
integer losses with zero endpoints and the bounds
$2r_j\le r_{j-1}+r_{j+1}+e_j$, where $\sum e_j\le1$.
The theorem \texttt{plateau} proves that every loss vanishes.
For the comparison of degrees in Lemma~\ref{triangular},
\texttt{telescope\_D} and \texttt{telescope\_W} sum the second
differences \eqref{gapdiff}. Given the torsion bound and the
endpoint conditions, \texttt{triangular} proves the lexicographic
alternative for any finite sequence of adjacent gaps, including
empty gaps.

\paragraph{Subregular multiplicities.}
Theorems \texttt{allocate} and \texttt{scaled\_bounds} verify the
allocation inequalities of Lemma~\ref{inequalities}, including
their form after clearing denominators. In \texttt{explicit\_sum}
we identify Pascal iteration on
$k\mapsto m^{\max(-k,k-1)}$ with the binomial sum $f_k$ in
Section~\ref{sec:erdos}. Starting after the integrations in
Section~\ref{sec:volume}, \texttt{multiplicity\_expression} proves
that combining the two section polynomials and cancelling their
values at two gives $n^g f_k$ for $1\le k\le mp$.
Theorems \texttt{reflection} and
\texttt{recurrence} prove the symmetry and \eqref{eq:reverse}.
For $m\ge2$, \texttt{strict\_convexity} and \texttt{unique\_minimum}
give strict convexity and the unique minimum at $H$ when $T=2H-1$.
This last result concerns the sequence indexed by $k$. The
extremal problem over all increasing Boolean gradings uses
Erd\H{o}s's theorem in the text.

\paragraph{Congruences.}
Fix $n\ge3$, $g\ge2$ and $q\ge2$. Given the formulas for $C_2$
and $C_3$ in Theorem~\ref{thm:congruence}, the Lean theorem
\texttt{recover\_at\_rank\_genus} proves uniqueness of the oriented
label. The key inequality for $0\le s\le r$ is
\[
       q^r\le q^r+q^s-1<q^{r+1}.
\]
Thus the positive-label count determines $r$ even when $q=2$
and $r=s$. The theorem
\texttt{varying\_q\_collision} verifies the example with two
different residue cardinalities.
Writing $M$ for the right hand side of \eqref{bin},
\texttt{rank\_three\_valuation} proves for every $g\ge2$ and
$r\ge0$ that
\[
 3^{g+r}\mid M_{3,g}(g+1)\quad\Longleftrightarrow\quad
 3^r\mid 8g-3 .
\]
\paragraph{Counting finite words.}
The theorem \texttt{equation\_1\_3} relates the integer function
used in Lean to \eqref{bin}, with $k=\nu-(g-1)$. To prove the
finite part of \eqref{eq:congruence}, encode a block of $j$
coordinates at depth $a$ by a word on $q^j$ letters, with zero
distinguished. The lemmas \texttt{mem\_words} and
\texttt{words\_nodup} show that all such words occur exactly once.
Their order is the index of the first nonzero letter, starting
at zero, or $a$ for the zero word. By \texttt{order\_card} the
number at order $i<a$ is $(q^j-1)q^{j(a-i-1)}$ and at $a$ it is one.
Use four words for the blocks of sizes $1,r,s,g$, with orders
$x,u,v,z$. Count those of orders at least $\lceil a/n\rceil$
with $\min(x,u)+\min(x,v)\ge a$. The theorem
\texttt{word\_depth\_identity} converts this enumeration to
\texttt{depth\_identity} and hence to \eqref{eq:congruence}
multiplied by $q^{Na}$ for $q\ge2$, $a\ge1$, $n\ge3$.
The two blocks are retained separately when $r=s$.
The lemma \texttt{count\_hypotheses} supplies the block constraints
for the positive shifted labels. This proof uses no ring operations
on the alphabet.

The \texttt{lean/} directory of the repository contains
the six source files, the toolchain specification, replay
instructions and the axiom report for each theorem. The proofs
use only the standard axioms of Lean, with no admitted steps.
Section~\ref{sec:scope} explains which implications depend on
mathematical inputs outside these files.

\subsection*{Finite computational checks}
\addcontentsline{toc}{subsection}{Finite computational checks}
The original sixteen Python scripts in the repository use exact
arithmetic. The filenames below omit the common prefix and suffix.
Their recorded outputs give the parameter ranges. These finite
checks concern the calculations, while the geometric comparisons
rely on the arguments in the text.

For the kernel flags, \texttt{flags\_v4} checks $7\,336$ partitions,
$349\,524$ gap vectors and $87\,381$ local vectors.
The script \texttt{smith\_v4} computes $617$ Smith forms and
\texttt{frames\_v4} checks $1\,520$ companion frames. The scripts
\texttt{check\_v4} and \texttt{arithmetic\_v4} test the ideals,
volumes, Hilbert series and the gcd, including $32\,895$ pairs of
ranks and residues. The interpolation in Appendix~\ref{app} is in
\texttt{jets\_v4}. The independent volume calculation in
\texttt{crosscheck\_v9} uses lattice counts for 30 polyhedra and a
Gr\"obner basis check of the four obstruction equations.

For Sections~\ref{sec:slicecongruence}--\ref{sec:adicwall},
\texttt{density\_v10} compares $14\,028$ congruence counts and
checks recovery and reduced denominators in 360 cases.
The script \texttt{monodromy\_v10} uses finite differences of
lattice counts on 345 facets, including repetitions.
The script \texttt{wall\_v10} compares $2\,250$ binomial sums,
checks Hensel lifting and complete residue counts, and certifies
squarefreeness in 384 examples by reduction at auxiliary primes.

The script \texttt{marked\_v10} tests $30\,522$ families of orbit
partitions. The script \texttt{counts\_v7} compares the Euler
product with slope enumeration and tests $221\,465$ digit
allocations. For Corollary~\ref{cor:ito}, \texttt{schur\_v9} checks
455 integral ideals by Hermite normal forms. The script
\texttt{flaglimits\_v10} tests $15\,640$ valuation bounds and
$1\,299$ first differences modulo prime powers.
The script \texttt{opers\_v7} tests the operator identities on
$2\,100$ Laurent monomials, factorisations and rotation counts.
The script \texttt{local\_v10} tests $6\,037$ flag lists, $1\,500$
rotation cases and the unit cubes in the ramified cubic example.

A further script, \texttt{independent\_v13}, gives $462$ comparisons
of strict and weak degree-list counts, $57$ direct counts on $J$
and $1\,130$ checks of first discrepancies under the unit hypothesis.

Seven more scripts bring the suite to 24. The scripts
\texttt{curve\_v15} and \texttt{divisors\_v15} check the discriminant
and ordinary powers in Appendix~\ref{app}.
The script \texttt{cubic\_v15} computes the restricted determinant
and compares its coefficients with interpolation over $\mathbb Q$.
The scripts \texttt{pencil\_v15}, \texttt{boundary\_v15} and
\texttt{defects\_v15} check intersection numbers and local identities
in Appendix~\ref{app:pencil}. The script \texttt{minors\_v15}
tests the transition calculation in ranks three through seven.
Two additional scripts using Singular test cyclic Hilbert charts
and sample local ideals. These samples impose the specified
quadrics and vary the higher terms. The geometric length follows
from the bounds in Appendix~\ref{app}.

\subsection*{Human and machine contributions}
\addcontentsline{toc}{subsection}{Human and machine contributions}
Steven Rayan proposed the research programme in this manuscript linking Hitchin
multiplicities to geometric Langlands and directed its extension
to all ranks and to Hecke eigensheaves on moduli spaces.
The kernel quotients $U_{j+1}\to U_jK$ in Section~\ref{sec:rigidity}
form a holomorphic chain. Their use here continues Rayan's
study of stable chains for co-Higgs bundles on $\PP^1$
\cite[\S9]{Rco}, his work with Sundbo on twisted quivers
\cite{RSu} and his work with Azam on moduli stacks of quiver
bundles \cite{AR}.

Section~\ref{sec:counting} returns to the comparison with
subset sums that Rayan made in \cite[pp.~14--15]{RS}. It extends his cyclic
enumeration of coprime degree lists \cite[Corollary~6.3]{R}
to stable full-flag labels for the canonical twist in higher genus,
including noncoprime degrees. His rank-two calculation of transverse
lengths on the projective line \cite[Theorem~9.9]{R} also motivates
the use of local rings in ranks $n\ge3$ to compute constant
subregular multiplicities and hence generic microstalk dimensions.

The manuscript grew out of an exchange in which Rayan interrogated arguments and
formulas proposed by ChatGPT, questioned their range of validity and called for further
derivations and checks. Rayan furthermore suggested testing established counting results of
Erd\H{o}s against the multiplicity calculations and introduced vector-valued oper coordinates. These
suggestions and actions led to the treatment of stable flags in Section~\ref{sec:counting}
and to the study of several minuscule defects in Appendix~\ref{sec:vec}.

Rayan then proposed using $p$-adic techniques to sharpen the
results in several parts of the manuscript. This suggestion led to
congruences for characteristic cycles in
Section~\ref{sec:adicrigidity}, the local zeta and monodromy
calculations on transverse slices in
Sections~\ref{sec:slicecongruence}--\ref{sec:localmono}, and the
study of how the valuations of microstalk dimensions vary with the
genus in Section~\ref{sec:adicwall}. It also prompted the investigation
of marked spectral fibres in Section~\ref{sec:markedindex},
limits of strict and weak flag counts in Section~\ref{sec:adicflags},
and splitting of oper fibres over local fields in
Proposition~\ref{prop:operlocal}.

At Rayan's request, Claude-Fable-5.2 provided two computational
and mathematical reviews. The first prompted the split-bundle test
and a calculation on an explicit curve. In the second review it
rederived the local bounds and the pencil calculation, gave a
separate enumeration of the two boundary contributions,
and reported replaying the 87 Lean declarations then available.
The repository includes its checking programs.
ChatGPT reproduced the second review's recorded outputs.
The calculation by principal parts in Appendix~\ref{app},
the argument using minors in Section~\ref{sec:schur} and the 16
declarations on finite words were added after that review.

The collaboration between the author and OpenAI's \mbox{ChatGPT-o3}
began in July 2025 and was completed in December 2026 by the author
with support from \mbox{ChatGPT-Astra-6.3}.
In response to Rayan's questions, directions, and conjectural
relationships, ChatGPT assembled argumentation and formulas,
and ran verification scripts. At Rayan's request, ChatGPT also
formalised the discrete arguments listed above in Lean~4 and
checked individual arguments and references. Section~\ref{sec:scope}
explains the limits of the formalisation.

\begingroup
\small\linespread{0.961}\selectfont\raggedright

\endgroup
\end{document}